\documentclass[11pt,a4paper,reqno]{amsart}
\usepackage[T1]{fontenc}
\usepackage{lmodern}
\usepackage[foot]{amsaddr}
\usepackage{amsmath,amssymb,mathtools,microtype,enumitem}
\usepackage[a4paper,top=25mm,bottom=25mm,left=27mm,right=27mm,headsep=13pt,headheight=15pt]{geometry}
\usepackage{xcolor,needspace}
\definecolor{link}{HTML}{174D62}
\usepackage[colorlinks=true,linkcolor=link,citecolor=link,urlcolor=link,bookmarksnumbered=true]{hyperref}
\hypersetup{pdftitle={A variational criterion for the mixed Christoffel--Minkowski problem},pdfauthor={}}
\newtheorem{theorem}{Theorem}[section]
\newtheorem{lemma}[theorem]{Lemma}
\newtheorem{auxlemma}{Lemma}[theorem]

\newtheorem{proposition}[theorem]{Proposition}
\newtheorem{corollary}[theorem]{Corollary}
\theoremstyle{definition}
\newtheorem{definition}[theorem]{Definition}
\newtheorem{example}[theorem]{Example}
\theoremstyle{remark}
\newtheorem{remark}[theorem]{Remark}
\numberwithin{equation}{section}
\newcommand{\R}{\mathbb R}
\newcommand{\K}{\mathcal K^n}
\newcommand{\Sph}{S^{n-1}}
\newcommand{\C}{\mathcal C}
\newcommand{\dd}{\,\mathrm d}
\DeclareMathOperator{\supp}{supp}
\DeclareMathOperator{\bd}{bd}
\DeclareMathOperator{\lin}{lin}
\DeclareMathOperator{\diam}{diam}
\newcommand{\HH}{\mathcal H}
\newcommand{\PP}{\mathcal P_*}
\newcommand{\arxiv}[1]{\mbox{\href{https://arxiv.org/abs/#1}{arXiv:#1}}}
\setlist[enumerate,1]{label=\textup{(\roman*)},leftmargin=2.2em,itemsep=2pt,topsep=4pt}
\setlist[itemize,1]{leftmargin=1.6em,itemsep=2pt,topsep=4pt}
\allowdisplaybreaks[1]
\title[The mixed Christoffel--Minkowski problem]{A variational criterion for the mixed\\ Christoffel--Minkowski problem}
\date{18 December 2026}
\author[E.~Dare]{Emil Dare}
\email{dare@math.au.dk}

\author[D.~Hug]{Daniel Hug}
\address{D.~Hug: Department of Mathematics, Karlsruhe Institute of Technology, Karlsruhe, Germany}
\email{daniel.hug@kit.edu}
\author[M.~Kiderlen]{Markus Kiderlen}
\address{E.~Dare, M.~Kiderlen: Department of Mathematics, Aarhus University, Aarhus, Denmark}
\email{kiderlen@math.au.dk}

\thanks{
	\textbf{AI disclosure and chronology.} 
	We encourage the reader to read this disclosure first.
	The mathematical content of this manuscript was developed with
	substantial assistance from OpenAI's ChatGPT, including the development of proofs, refinements of arguments, and the preparation of this early manuscript.
	\\
	Given the rapid developments surrounding the Christoffel--Minkowski
	problem, we find it appropriate to record a brief chronology. This project was started with the arrival of ChatGPT Astra 6.3 on December 12, 2026, leading to Corollary \ref{cor:ordinary}. By internal discussion, this result was lifted to mixed bodies in Theorem \ref{thm:main}. While we were working on the draft, related preprints were posted, first \cite{hx} by Hu and Xiong, shortly afterwards \cite{mu2} by Mussnig and Ulivelli, 
	and on 16 December 2026 the paper \cite {xi} by Dongmeng Xi. The present paper therefore also outlines connections to these recent results.  Daniel Hug is grateful to Dongmeng Xi for having made his preprint available to him as early as 15 December 2026.}

\begin{document}

	\begin{abstract}
		We establish a variational criterion for the mixed
		Christoffel--Minkowski problem of prescribing a mixed area
		measure of convex bodies in $\mathbb R^n$, one of which
		occurs $k$ times and is unknown, while the remaining bodies
		are fixed.
		
		Let $\mathcal C$ be a tuple of $(n-1-k)$ fixed bodies and assume
		that $V(B^n[k+1],\mathcal C)>0$. For every centered
		probability measure $\rho$ on $S^{n-1}$ whose support
		spans $\mathbb R^n$, we maximize $V(L[k+1],\mathcal C)$
		subject to $\int_{S^{n-1}} h_L\,d\rho=1$.
		We prove that the maximum is attained, that all maximizers
		have the same mixed area measure, and that
		$S(K[k],\mathcal C,\cdot)=\rho$ admits a solution if and
		only if replacing one copy of a maximizer by the Euclidean
		unit ball leaves the mixed volume unchanged.
		This extends a criterion of Hu and Xiong for ordinary
		area measures.
		
		After a suitable dilation, the maximizers are precisely
		the weak solutions in the sense of Xi that minimize the
		corresponding mixed volume. For $1\le k\le n-2$ every
		such $\rho$ admits a continuum of weak solutions. Yet for
		any fixed reference body, a generic $\rho$ is mutually singular
		with every mixed area measure containing that body as an
		argument. For ordinary area measures we also characterize
		solutions with at most $N$ vertices.
		
		At bodies with interior we characterize all continuous perturbations
		for which the mixed volume of the Wulff shape has a two-sided
		derivative. For $1\le k\le n-2$ we express Xi's sufficient
		condition for positive continuous densities in terms of mixed area
		measures of projections. We prove existence and uniqueness under
		the resulting tests even when individual reference support functions
		fail to be differentiable. Strict positivity of the projected
		densities ensures that the solution has interior. When zeros
		are allowed, we characterize the $(k+1)$-dimensional solutions
		by the vanishing of projected densities.
	\end{abstract}
	\maketitle
	
	\markboth{The mixed Christoffel--Minkowski problem}{The mixed Christoffel--Minkowski problem}
	
	\newpage
	
	\setcounter{tocdepth}{1}
	\tableofcontents
	%\newpage 
	
	\section{Introduction and main results}
	\label{sec:main}
	
	Minkowski's existence theorem for polytopes starts with finitely many
	distinct unit normals $u_1,\ldots,u_m$ and positive facet areas
	$a_1,\ldots,a_m$. If the normals span $\mathbb R^n$ and their
	area-weighted sum vanishes, there exists a polytope with these facet
	normals and areas. In other words, the prescribed measure
	$\rho=\sum_{i=1}^m a_i\delta_{u_i}$ is the surface area measure of
	a polytope. Approximation then leads to the theorem for general
	surface area measures \cite[\S8.2]{sch}. What takes the place of
	this argument for area measures of lower order?
	
	Already for a polytope the nature of the prescribed measure changes.
	A $k$-face contributes its $k$-volume as a weight on a spherical cell
	of dimension $n-1-k$. For $k=1$ Schneider \cite{polSch} showed how
	local balance on a spherical complex permits reconstruction from the
	edge lengths. We give an analytic proof of this result
	(Theorem~\ref{pol:schneider}). The Christoffel equation prescribes
	the trace of the Hessian of the positively homogeneous support
	function. Balance allows us to recover the entire Hessian from the
	weighted cells and to show that it is positive semidefinite. For $2\le k\le n-2$ even
	the sum of two $k$th area measures need not be a $k$th area measure
	\cite[\S8.4]{sch}. Which locally consistent weights can occur together
	on a single body? Even on the six coordinate circles in $S^3$ the
	three products of the weights on complementary circles must be equal
	(Example~\ref{pol:box}).
	
	Every probability measure on $S^{n-1}$ with zero first moment and
	support spanning $\mathbb R^n$ is a weak limit of surface area
	measures of polytopes. For $1\le k<n-1$, approximation by $k$th
	area measures of polytopes may fail even under these assumptions.
	In fact, such an approximation exists if and only if the prescribed
	measure is itself a $k$th area measure (see Section~\ref{sec:polytopes}).

	We seek a criterion for solvability in the more general setting of
	mixed area measures. For notation and terminology we refer to Section \ref{subsec:Notnor} and to the monograph \cite{sch}. Fix $1\le k\le n-1$
	and a tuple $\mathcal C$ of $n-1-k$ compact convex sets in $\mathbb R^n$.
	These reference bodies may differ and may have empty interior.
	The \emph{datum} is a prescribed nonzero finite Borel measure $\rho$
	on $S^{n-1}$. We seek a compact convex set $K$ such that
	$S(K[k],\mathcal C,\cdot)=\rho$, where $K[k]$ denotes $k$ copies of
	$K$. We call such a solution \emph{exact} to emphasize equality of
	the measures on every Borel set. This entails no regularity or
	interior assumption on $K$. With the unit ball $B^n$ in each fixed position
	we recover the ordinary $k$th area measure. See \cite[\S5.3.1]{hyz}
	for one repeated reference body and \cite{bho,mu} for rotational
	symmetry.
	
	\Needspace{6\baselineskip}
	\emph{A variational approach.}
	Return to the facet normals and areas in the first paragraph.
	For a compact convex set $L$ with support function $h_L$, we have
	\[
	\sum_{i=1}^m a_i h_L(u_i)=\int_{S^{n-1}} h_L\,\mathrm d\rho .
	\]
	The integral on the right extends this weighted sum of support
	numbers to arbitrary finite measures on the sphere. By homogeneity we may take $\rho$ to have
	mass one. Its first moment must vanish for a solution to exist.
	Suppose also that its support spans $\mathbb R^n$. Then the integral
	is translation invariant and positive for every nonsingleton $L$.
	Requiring it to equal one fixes the scale of $L$.
	
	Can one recognize a solution, up to scale, by an extremal property?
	If $K$ solves the measure equation, then
	$\int_{S^{n-1}} h_L\,\mathrm d\rho=nV_{\mathcal C}(K[k],L)$
	by the definition of mixed area measures. Here the subscript records
	the fixed reference bodies. Consider the supremum
	\[
	M=\sup\left\{V_{\mathcal C}(L[k+1]) :
	\int_{S^{n-1}} h_L\,\mathrm d\rho=1\right\},
	\]
	where $L$ ranges over compact convex sets in $\mathbb R^n$. By the
	Minkowski inequality for mixed volumes, the normalized dilate
	$\bigl(\int_{S^{n-1}} h_K\,\mathrm d\rho\bigr)^{-1}K$ attains $M$.
	For $k=n-1$ this is ordinary volume maximization.
	
	We now reverse the argument. The supremum $M$ is attained even when
	the measure equation has no solution. Assume $V_{\mathcal C}(B^n[k+1])>0$.
	Since the unit ball satisfies the constraint, $M>0$.
	By Theorem~\ref{thm:main}, all maximizers, after dilation by
	$(nM)^{-1/k}$, yield the same mixed area measure $\eta$. The first
	variation gives $\int h_L\,\mathrm d\eta\le\int h_L\,\mathrm d\rho$
	for every $L$. The decisive observation is that equality for the unit
	ball alone forces $\eta=\rho$. Since $h_{B^n}=1$, it suffices to
	compare two masses. A strict inequality rules out every solution.
	The loss in mixed volume at a trial body controls the error in this
	comparison.

	We briefly indicate how this criterion relates to two recent works.
	A more detailed comparison follows later in this introduction, once
	the notation and main results are in place.
	
	\emph{The facet comparison of Hu and Xiong.}
	Can one test $\rho$ without first finding a maximizer? For ordinary
	area measures Hu and Xiong \cite{hx} do so with the aid of auxiliary
	simple polytopes. They split $\rho$ among the facets of a test
	polytope, whose geometry prescribes the first moments of the parts
	up to a common factor $\lambda$. Their condition (C3) imposes a
	lower bound on the relative mean distance of such a splitting in
	terms of $\lambda$. In their proof \cite[Lemma~3.2 and \S4.1, Step~4]{hx}
	they identify (C3) with the mass equality at a suitably rescaled
	maximizer. Condition (C2) then determines whether the solution has
	interior.
	
	We extend the comparison to mixed area measures. If the equation is
	solvable, the relative mean distance is at least $(1-\lambda)^2/k$.
	This improves the coefficient of Hu and Xiong from $1/(2k)$ to the
	optimal $1/k$. Even when the equation has no solution, the tests
	recover the mass of $\eta$. Along any sequence of such splittings
	with relative mean distance tending to zero, $\lambda$ converges to
	this mass.
	
	\emph{Weak solutions in the sense of Xi.}
	Equality of measures can be tested against all continuous functions
	on the sphere. In his definition of a weak solution, Dongmeng Xi
	\cite[(1.4) and (1.10)]{xi} restricts the tests to functions adapted
	to the normal cones of the candidate body. The geometric motivation
	for this choice comes from his extension of Aleksandrov's variation
	formula to mixed volumes \cite[Theorem~A]{xi}. For every function
	in his class, the corresponding Wulff variation admits a two-sided
	derivative of the mixed volume, for every choice of full-dimensional
	reference bodies. This variation formula is the basis of his
	existence theorem for weak solutions \cite[Theorem~B]{xi}.
	Xi also uses one-sided variations to obtain further necessary
	inequalities at a minimizer \cite[Proposition~5.3 and Theorem~5.4]{xi}.
	For a body of smaller dimension the choice of directions in the
	Wulff construction matters here. We explain the distinction in
	Example~\ref{wul:flat} and derive the inequalities directly in
	Proposition~\ref{weak:tests}.
	
	How restrictive is Xi's choice of test functions?
	In \cite[Remark~3.6(2)]{xi} he suggests interpreting his function
	space as a tangent space at the candidate body. This raises the
	question whether it exhausts the directions of two-sided
	differentiability of the mixed volume.
	
	For bodies with interior we give a complete answer in
	Section~\ref{sec:wulff}.
	We show that Xi's condition on the normal cones is both necessary
	and sufficient for the pointwise differentiability of the support
	function required in his argument. Differentiability of the mixed
	volume, however, requires this pointwise property only almost
	everywhere with respect to the corresponding mixed area measure.
	We characterize all continuous perturbations giving rise to a
	two-sided derivative. The resulting space can depend essentially
	on the reference bodies. More surprisingly, for $1\le k\le n-2$
	there are bodies for which every continuous perturbation gives
	a two-sided derivative for every choice of reference bodies,
	although even the constant function~$1$ fails Xi's condition.
	
	A change of scale relates Xi's minimization to our maximization.
	We show that this variational principle selects precisely the weak
	solutions $K$ minimizing $V_{\mathcal C}(K[k+1])$. Whenever an exact
	solution exists, this minimum characterizes all exact solutions.
	For ordinary area measures with $k<n-1$, every $\rho$ as above
	admits a continuum of translation classes of weak solutions. Only
	one of these classes attains the minimum.
	
	We also explain how two measures can agree on Xi's tests and
	still differ. At a minimizer we represent their discrepancy by
	a kernel supported on pairs of directions belonging to a common
	normal cone. This representation has a further application to
	the question of when a variational solution is exact.
	
	\emph{A sufficient condition for positive densities.}
	Can one recognize from the prescribed measure and the reference
	bodies that the selected weak solution is exact?
	For $1\le k\le n-2$, strictly positive continuous densities and
	reference bodies of class $C^{2,+}$, Xi \cite[Theorems~B and~7.2]{xi} gives a
	sufficient condition. It requires joint quasiconvexity in a
	direction variable and a positive definite matrix, for each
	subspace of dimension between $1$ and $n-k$
	\cite[(1.12) and~(7.3)]{xi}. For ball references Xi observes
	that it reduces to the convexity condition of Guan and Ma
	\cite{gm}.
	
	We show that it suffices to check quasiconvexity on two-dimensional
	subspaces (Theorem~\ref{xi:planes}). We then eliminate the matrix
	variable altogether. Project the reference bodies orthogonally
	onto an $(n-k)$-dimensional subspace. There are just enough of
	them to form a mixed area measure in that subspace. For $k\ge2$,
	divide its density by the restriction of the prescribed density
	and take the $k$th root. Xi's condition holds precisely when
	this gives a support function in every such subspace. For $k=1$
	one must also compare projections onto pairs of hyperplanes.
	
	The geometric formulation extends the range of the existence
	theorem. The projected measures can have continuous densities
	even if a reference support function fails to be differentiable.
	We prove that the same tests still imply existence and uniqueness
	up to translation (Theorem~\ref{xi:density}). We also distinguish
	the hypotheses ensuring that the solution has interior.
	
	Here is how the kernel enters the proof. For a variational
	solution $K$ we first establish that its mixed area measure has
	a density $g$. Denote the prescribed density by $\varphi$.
	Suppose the two measures differ. After cancelling their common
	part, we use the kernel to find an outer unit normal $u$ with
	$g(u)>\varphi(u)$ and to express $u$ as a positive linear
	combination of at most $n-k$ outer unit normals $w_i$ with
	$g(w_i)<\varphi(w_i)$. All these normals belong to the normal
	cone of $K$ at a common boundary point.
	
	Although $g$ is determined only almost everywhere, the kernel
	identity lets us choose all these normals where the support
	functions have second-order expansions and the mixed discriminant
	formula for $g$ holds. This simultaneous choice is possible
	because both measures left after cancellation are absolutely
	continuous, even though the individual measures in the kernel
	may be singular.
	
	The key observation is that $g(w_i)\le\varphi(w_i)$ for all $i$
	implies $g(u)\le\varphi(u)$ in this configuration. We deduce this
	from the projection tests by extending Xi's inverse-Hessian
	comparison to finitely many normals. This contradicts the choice
	of $u$ and proves that every variational solution is exact.
	
	\subsection{Notation and normalizations}\label{subsec:Notnor}
	Let $n\ge2$. Write $\K$ for the family of nonempty compact convex subsets of $\R^n$, with the Hausdorff
	metric. We allow convex bodies of all dimensions and specify when interior in $\R^n$ is required.
	Following \cite{sch}, write $o$ for the origin, $B^n$ for the Euclidean
	unit ball and $\Sph$ for the unit sphere. The Euclidean inner product and norm are denoted by $\langle\cdot,\cdot\rangle$ and $\|\cdot\|$, and $\lin$ denotes linear span. Write $\HH^j$ for $j$-dimensional Hausdorff measure,
	which agrees with $j$-dimensional volume on $j$-dimensional affine subspaces, and set
	$\kappa_j=\HH^j(B^j)$ for $j\ge1$ and $\kappa_0=1$. We write $h_L(\cdot)=\max_{x\in L}\langle x,\cdot\rangle$
	for the support function of $L\in\K$. Support functions are sublinear, and Hausdorff
	convergence is uniform convergence of their restrictions to the
	sphere \cite[\S\S1.7--1.8]{sch}. For a finite positive Borel measure
	$\eta$ on $\Sph$ put
	\[
	\eta(f)=\int_{\Sph} f(u)\dd\eta(u),\qquad |\eta|=\eta(1).
	\]
	We write $V(K_1,\ldots,K_n)$ for mixed volume, normalized by
	$V(K[n])=V_n(K)$, with brackets indicating repeated arguments.
	We use continuity, symmetry, Minkowski multilinearity, translation
	invariance and monotonicity of mixed volume \cite[Ch.~5]{sch}.
	The mixed area measure of $K_1,\ldots,K_{n-1}$ is characterized by
	\begin{equation}\label{eq:mixed}
		\int_{\Sph} h_L(u)\,S(K_1,\ldots,K_{n-1},\mathrm du)
		=nV(K_1,\ldots,K_{n-1},L),\quad L\in \K.
	\end{equation}
	Mixed area measures are positive, symmetric, Minkowski multilinear and weakly continuous in
	the arguments \cite[\S5.1]{sch}. In particular $S_{n-1}(K,\cdot)=S(K[n-1],\cdot)$ is the classical
	surface area measure.
	
	Fix $1\le k\le n-1$ and a tuple
	$\C=(C_1,\ldots,C_{n-1-k})$ of bodies in $\K$. For the empty tuple
	the same conventions apply. Write
	\[
	V_\C(L_1,\ldots,L_{k+1})=V(L_1,\ldots,L_{k+1},\C),\qquad
	S_\C(K)=S(K[k],\C,\cdot).
	\]
	In particular $S_\C(K)(h_L)=nV_\C(K[k],L)$. Thus
	\[
	V_\C(K[k+1])=V_\C(K[k],K)=\frac1n S_\C(K)(h_K).
	\]
	Replacing one of the $k+1$ copies of $K$ by $L$ gives the mixed
	volume governing the first variation of $V_\C(K[k+1])$. Throughout we assume
	$V_\C(B^n[k+1])>0$. Otherwise comparison with dilates of the ball
	gives $|S_\C(K)|=nV_\C(K[k],B^n)=0$ for every $K$.
	
	A point realizes the zero measure. If a Borel measure $\mu$ on $S^{n-1}$  has mass $M>0$ 
	and $K$ realizes $\rho=\mu/M$, then $M^{1/k}K$ realizes $\mu$ by homogeneity. We therefore ask
	when
	\begin{equation}\label{eq:problem}
		S_\C(K)=\rho,\qquad K\in\K ,
	\end{equation}
	for a probability measure $\rho$. For bodies of revolution, Mussnig and Ulivelli \cite{mu} considered \eqref{eq:problem} with balls as reference bodies. Write $\PP$ for the probability  measures which are \emph{centered} and
	\emph{spanning}, that is,
	\[
	\int_{S^{n-1}} u\dd\rho(u)=o,\qquad
	\lin(\supp\rho)=\R^n.
	\]
	Centering is necessary by \eqref{eq:mixed} applied to singletons. The second condition is equivalent to positive definiteness of the
	second moment matrix
	\begin{equation}\label{eq:second-moment}
		T_\rho=\int_{\Sph}uu^\top\dd\rho(u),
	\end{equation}
	since $v^\top T_\rho v=\int_{\Sph}\langle u,v\rangle^2\dd\rho(u)$.

	\paragraph{\itshape Feasible bodies.}
	For $\rho\in\PP$ we call a body \emph{feasible} if it belongs to
	\[
	\mathcal A_\rho=\{E\in\K:o\in E,\ \rho(h_E)=1\}.
	\]
	Centering gives
	$\rho(h_{x+tK})=t\rho(h_K)$ for $x\in\R^n$ and $t>0$. If $K$ contains
	distinct points $a,b$, then
	\[
	\rho(h_K)\ge \rho(h_{[a,b]})
	=\tfrac12\int_{\Sph}|\langle a-b,u\rangle|\dd\rho(u)>0
	\]
	by centering and spanning. Thus exactly one positive dilate of $K$
	satisfies the integral constraint, namely $K/\rho(h_K)$. This is
	what we mean by fixing the scale of a competitor. We may then
	translate the body to contain $o$. This bounds the possible
	translations without selecting a particular one. The unit ball
	$B^n$ is feasible for every $\rho\in\PP$, irrespective of solvability
	of \eqref{eq:problem}.
	
	\paragraph{\itshape Ordinary area measures.}
	Following Schneider \cite[\S4.2, (4.20)]{sch} we write $\Psi_k$
	for the area measure with mass $V_k(K)$ and
	$S_k(K,\cdot)=S(K[k],B^n[n-1-k],\cdot)$ for the corresponding
	area measure in the mixed-volume normalization. Thus,
	\begin{align}
		V_n(K+tB^n)&=\sum_{j=0}^n\kappa_{n-j}V_j(K)t^{n-j},
		& V_j(B^n)&=\binom nj\frac{\kappa_n}{\kappa_{n-j}},\label{eq:steiner}\\
		\Psi_k(K,\cdot)&=\frac{V_k(B^n)}{n\kappa_n}S_k(K,\cdot),
		& |\Psi_k(K,\cdot)|&=V_k(K).\label{eq:normal}
	\end{align}
	Thus $S_k(K,\cdot)=n\kappa_{n-k}\Psi_k(K,\cdot)/\binom nk$.
	In particular $\Psi_{n-1}$ is half the classical surface area measure.
	Comparing coefficients gives
	$V(K[j],B^n[n-j])=\kappa_n V_j(K)/V_j(B^n)$.
	
	For $K\in\K$ let $F(K,u)=\{x\in K:\langle x,u\rangle=h_K(u)\}$
	be its support face in direction $u$ and let
	$N(K,F)=\{v\in\R^n:F\subseteq F(K,v)\}$ be the normal cone at $F$.
	We write $N(K,x)$ for $N(K,\{x\})$. For a polytope $P$, let
	$\mathcal F_k(P)$ denote its $k$-faces, including $P$ itself if
	$\dim P=k$. In this notation Schneider's face formula
	\cite[\S4.2, (4.24)]{sch} reads
	\begin{equation}\label{eq:face}
		\Psi_k(P,\cdot)=\frac{1}{(n-k)\kappa_{n-k}}
		\sum_{F\in\mathcal F_k(P)}\HH^k(F)\,
		\HH^{n-1-k}\!\restriction\big(N(P,F)\cap\Sph\big).
	\end{equation}
	
	\subsection{The variational criterion}
	A \emph{maximizer}, or \emph{extremizer}, is a feasible body $E$ at
	which $V_\C(E[k+1])$ attains its largest value. We write
	\[
	\mathcal M_\rho=\underset{E\in\mathcal A_\rho}{\operatorname{arg\,max}}\ V_\C(E[k+1]).
	\]
	Equivalently, we maximize the quotient
	$V_\C(K[k+1])/\rho(h_K)^{k+1}$ over nonsingletons and choose feasible
	representatives. The quotient is unchanged by translation and positive
	dilation. Every maximizer has positive mixed volume by comparison
	with $B^n$.
	
	\begin{theorem}[Mixed scalar criterion]\label{thm:main}
		Let $\rho\in\PP$ and $V_\C(B^n[k+1])>0$. Then $\mathcal M_\rho$ is nonempty and all its elements have the
		same mixed area measure. For any $E\in\mathcal M_\rho$ the number
		\begin{equation}\label{eq:scalar}
			c_\C(\rho)=\frac{V_\C(E[k],B^n)}{V_\C(E[k],E)}\in(0,1]
		\end{equation}
		is independent of $E$. Equation \eqref{eq:problem} has a solution if and only if $c_\C(\rho)=1$.
		In that case all solutions, up to translation, are
		\[
		\big(nV_\C(E[k+1])\big)^{-1/k}E,\qquad E\in\mathcal M_\rho .
		\]
	\end{theorem}
	
	\paragraph{\itshape Why a single number suffices.}
	Although \eqref{eq:scalar} involves a maximizer $E$, its evaluation
	requires only two mixed volumes. Why can these decide equality of
	measures? For the candidate $K=(nV_\C(E[k],E))^{-1/k}E$ put
	$\eta=S_\C(K)=S_\C(E)/(nV_\C(E[k],E))$. Maximality of $E$ gives,
	by the first variation,
	\[
	\eta(h_L)\le\rho(h_L)\quad(L\in\K),
	\qquad \eta(1)=c_\C(\rho).
	\]
	In general, comparison on support functions permits even mutually
	singular measures. But the constant $1$ is the support function of
	the ball, and one can perturb it in \emph{both} directions by any
	smooth function. If the inequality is an equality at $1$, testing
	with $1\pm\varepsilon f$ gives equality at $f$.
	The converse is just as important. Every solution, after normalization,
	maximizes the same functional, and all maximizers give the same $\eta$.
	Consequently a strict deficit at one maximizer settles nonexistence.
	The restriction to maximizers is essential. At the feasible body
	$B^n$ the quotient in \eqref{eq:scalar} equals one for every datum.
	
	\paragraph{\itshape How accurately must one maximize?}
	For a feasible trial body $H$ with positive objective let $q$ be the
	quotient in \eqref{eq:scalar} evaluated at $H$ and let $t$ be the
	fraction of the maximum attained by $H$. We prove in
	Section~\ref{sec:comparison}, immediately after
	Proposition~\ref{cmp:twobody}, that
	\begin{equation}\label{eq:trial}
		\left|1-\left(\frac{c_\C(\rho)}{q}\right)^{1/k}\right|
		\le \sqrt{1-t^{1/k}},\qquad
		t=\frac{V_\C(H[k+1])}{V_\C(E[k+1])}.
	\end{equation}
	Any upper bound on the maximum therefore gives an interval for
	$c_\C(\rho)$. In particular, every maximizing sequence recovers the
	scalar. In fact \eqref{cmp:trial} also controls the discrepancy of the
	normalized mixed area measures on all support functions of bodies in
	the unit ball. Equality in \eqref{eq:trial} characterizes maximizing
	bodies, even for data with $c_\C(\rho)<1$. We give
	finite families of polytopes for which these intervals shrink to a
	point. Given exact evaluations of the constraint and mixed volumes, a
	strict deficit can thus be detected at a finite stage.
	Certifying $c_\C(\rho)=1$ generally calls for a further argument. For rotationally
	symmetric data we compute the deficit by one-dimensional integrals
	(Proposition~\ref{rot:deficit}). In Example~\ref{rot:example} the
	maximization itself yields the solution with support function
	$1+\langle u,e\rangle^2/2$ for a density outside Xi's sufficient
	condition.
	
	\paragraph{\itshape How much can the maximizing body vary?}
	The equality of the measures for all maximizers also has consequences
	for the ordinary problem. Hu and Xiong \cite[Lemma~3.1]{hx} prove uniqueness
	up to translation if one maximizer has interior. The following linear
	criterion will give ordinary uniqueness also when all maximizers lie
	in proper affine subspaces.
	
	Define the linear map $\mathcal T_\C$ on differences of support functions by extending
	\[
	\mathcal T_\C h_L=S(L,B^n[k-1],\C,\cdot).
	\]
	This is well defined by additivity and the determination of a convex set by its support function.
	We call a body \emph{smooth} if it has interior and each boundary point has a unique outer unit
	normal.
	
	\begin{lemma}[Linear criterion for uniqueness]\label{lem:linear}
		Let $E,H\in\K$ with $V_\C(E[k+1])>0$ and put $E_t=(1-t)E+tH$.
		The following are equivalent.
		\begin{enumerate}
			\item $S_\C(H)=S_\C(E)$.
			\item $\mathcal T_\C(h_H-h_E)=0$.
			\item $V_\C(E_t[k+1])$ is constant for $0\le t\le1$.
		\end{enumerate}
		If $E\in\mathcal M_\rho$ and $H\in\mathcal A_\rho$, each condition
		is equivalent to $H\in\mathcal M_\rho$.
		If all the reference bodies are smooth, including the case of an empty tuple, the maximizer is
		unique up to translation.
	\end{lemma}
	
	\begin{corollary}[Ordinary area measures]\label{cor:ordinary}
		For $\rho\in\PP$ there is, up to translation, a unique maximizer $E$ of $V_{k+1}$ on $\mathcal A_\rho$. Then
		\begin{equation}\label{eq:ordinary}
			\rho=\Psi_k(K,\cdot)\ \text{for some }K\in\K
			\quad\Longleftrightarrow\quad
			\frac{V_k(E)}{V_k(B^n)}=\frac{V_{k+1}(E)}{V_{k+1}(B^n)} .
		\end{equation}
		When equality holds, all solutions are translates of $V_k(E)^{-1/k}E$. They have interior
		precisely when $\lambda_{\max}(T_\rho)<1/(n-k)$.
	\end{corollary}
	We remark that, up to normalization, \eqref{eq:ordinary} coincides with the
	criterion obtained by Mussnig and Ulivelli
	\cite[Theorem~1.1(iii)]{mu2}, see also \cite[(3.4)]{mu2}.
	\paragraph{\itshape Exact, variational and weak solutions.}
	We return to \eqref{eq:problem} with $\rho\in\PP$, so for ball
	references we use $S_k$ in the normalization of \eqref{eq:normal}.
	For $V_\C(K[k+1])>0$, there are three ways of comparing $S_\C(K)$
	with $\rho$ (Definition~\ref{weak:definition}).
	\begin{itemize}
		\item An \emph{exact solution} satisfies $S_\C(K)=\rho$ on every Borel set.
		Equivalently, the integrals agree for every continuous function on $\Sph$.
		\item A \emph{variational solution} satisfies
		\[
		S_\C(K)(h_L)\le\rho(h_L)\quad(L\in\K),\qquad
		S_\C(K)(h_K)=\rho(h_K).
		\]
		\item A \emph{weak solution in Xi's sense} satisfies
		$S_\C(K)(f)=\rho(f)$ for every continuous $f$ on $\Sph$ whose
		positively homogeneous extension of degree one is linear on each
		normal cone $N(K,x)$ of dimension at most $n-k$. The linear
		functional may vary from cone to cone. If $K$ is smooth, its
		boundary normal cones are rays. All continuous tests are then
		allowed, so a smooth weak solution is exact.
	\end{itemize}
	
	\paragraph{\itshape Which dilation of a feasible body?}
	All three notions require equality at $h_K$. Indeed, $h_K$ is a
	weak test since $h_K(u)=\langle x,u\rangle$ on $N(K,x)$. By
	\eqref{eq:mixed} this common condition reads
	\[
	\rho(h_K)=nV_\C(K[k],K).
	\]
	Under dilation the two sides have degrees one and $k+1$, respectively.
	Hence for each feasible $E$ with $V_\C(E[k+1])>0$ there is exactly
	one positive dilate $K=tE$ satisfying this identity. Since
	$\rho(h_E)=1$, we obtain
	\[
	t=\rho(h_K)=\big(nV_\C(E[k],E)\big)^{-1/k},\qquad
	E=K/\rho(h_K).
	\]
	The first variation \eqref{eq:variation} and its converse show that
	$E$ is a maximizer precisely when $K$ is variational
	(see \eqref{weak:extremum}). The formula for $t$ explains why a
	maximum becomes a minimum. The larger $V_\C(E[k+1])$ is, the smaller
	$\rho(h_K)$ is, and the latter equals $nV_\C(K[k+1])$ at the
	scale common to all three notions of solution.
	
	\paragraph{\itshape What the weak identities determine.}
	Theorem~\ref{weak:selection} shows that
	\[
	\text{exact}\ \Longrightarrow\ \text{variational}\
	\Longrightarrow\ \text{weak in Xi's sense}.
	\]
	It follows that the weak solutions of least mixed volume are precisely
	the variational solutions. Among them, the single further test
	$|S_\C(K)|=1$ characterizes exact solutions. For weak solutions in
	general even equality of the masses does not suffice. The family in
	Theorem~\ref{pol:rigid} has a common weak solution of the correct
	mass, yet only one member is realizable.
	
	Both implications can be strict already for the first area measure
	in $\R^3$. For uniform probability on the six facet normals of
	$P=[-1,1]^3$, the cube $P$ is a maximizer and $P/24$ is variational.
	Its first area measure has mass $\pi/4<1$ (Example~\ref{weak:cube}).
	For uniform probability on $S^2$, the unit ball is a maximizer and
	$B^3/(4\pi)$ is exact. The same datum admits a solid cylinder as a
	weak solution (Proposition~\ref{rot:cylinder} and the calculation
	following it). Its first area measure has mass $(\pi-1)/2>1$, so
	the variational inequality fails at $L=B^3$. Why do the weak tests
	miss this? The homogeneous extension of $h_{B^3}=1$ is the Euclidean
	norm, which is nonlinear on the two-dimensional normal cones at the
	rim of the cylinder.
	
	Proposition~\ref{weak:tests} expresses $1-c_\C(\rho)$ as an integral
	of squared distances between normals at common support points.
	For $k<n-1$, Theorem~\ref{flat:theorem} reduces the weak problem in
	a $(k+1)$-dimensional subspace to the surface area problem there
	whenever the projections of the reference bodies onto its orthogonal
	complement have positive mixed volume. Every datum in $\PP$ therefore
	admits a continuum of translation classes of weak solutions.
	
	\paragraph{\itshape Stationarity and weak solutions.}
	The distinction between Xi's test functions and the full space
	of directions of differentiability also has consequences for
	the notion of weak solution. Suppose that $K$ has interior.
	Denote by $\mathcal D(K,\mathcal C)$ the space of continuous
	functions $f$ for which the mixed volume
	\[
	V_{\mathcal C}(K_t[k+1]),
	\qquad K_t=[h_K+tf],
	\]
	admits a two-sided derivative at $t=0$, where brackets denote
	the Wulff shape. By Theorem~\ref{wul:main} this space contains Xi's test
	space $\mathcal X_k(K)$. We call $K$ \emph{stationary in all
		two-sided directions} if
	\[
	S_{\mathcal C}(K)(f)=\rho(f)
	\qquad(f\in\mathcal D(K,\mathcal C)).
	\]
	For bodies with interior we obtain the implications
	\[
	\begin{gathered}
		\text{exact}
		\ \Longrightarrow\ \text{variational}
		\ \Longrightarrow\ \text{stationary in all two-sided directions}\\
		\Longrightarrow\ \text{weak in Xi's sense}.
	\end{gathered}
	\]
	Each implication can be strict, already for $k=1$ in $\R^3$
	(Examples~\ref{weak:cube} and~\ref{wul:poly}). Thus a weak solution in Xi's sense
	need not satisfy the first variation identity in every direction
	in which the mixed volume is differentiable. Even imposing
	all these identities does not in general recover the variational
	inequalities. For ordinary area measures with $k<n-1$ and uniform
	spherical measure, every neighbourhood of the exact ball contains
	a continuum of nonvariational weak solutions with interior that
	are stationary in all two-sided directions
	(Proposition~\ref{rot:nonisolated}).
	
	\paragraph{\itshape A density criterion in terms of projections.}
	Let $1\le k\le n-2$, $\omega=\HH^{n-1}\!\restriction\Sph$ and
	$\mu=\varphi\omega$ with $\varphi$ strictly positive and continuous.
	Put $\rho=\mu/|\mu|$. The three notions of solution for $\mu$ are
	defined as above with $\rho$ replaced by $\mu$.
	A reference body is of class $C^{2,+}$ if its support function
	is $C^2$ off the origin and its Hessian at each $u\in\Sph$ is
	positive definite on $u^\perp$.
	
	For an $(n-k)$-dimensional linear subspace $E$ write $S(E)=E\cap\Sph$
	and denote orthogonal projection onto $E$ by a vertical bar.
	We shall require the mixed area measure of the projections in
	$E$ to have a continuous density $s_E\ge0$, that is,
	\begin{equation}\label{xi:projected}
		S_E(C_1|E,\ldots,C_{n-1-k}|E,\cdot)
		=s_E\,\HH^{n-1-k}\!\restriction S(E).
	\end{equation}
	Here $S_E$ is formed in $E$. Continuity specifies the density
	uniquely, also on the smaller spheres used below. We restrict
	$\varphi$ to the indicated sphere. A function there is a support
	function if its positively one-homogeneous extension is convex.
	It may be the support function of a lower-dimensional set.
	
	What does \eqref{xi:projected} require of the individual reference
	bodies? If their support functions are $C^2$, the projected
	densities are continuous by the mixed discriminant formula
	\eqref{xi:sE}. With several references, however, the mixed density
	can be regular even when an individual support function is singular.
	In Example~\ref{xi:rough} both reference bodies have interior, one
	has a facet, and all the support functions in the test below are
	ellipsoidal norms. With a single reference, the projections are
	planar and the test, together with \eqref{xi:projected}, forces
	$C^2$ regularity (Corollary~\ref{xi:circle}).
	
	For unit ball references $s_E=1$ on every $S(E)$. In this case
	the test reduces to requiring that $\varphi^{-1/k}$ be a support
	function on $\Sph$. For general references at order one it can be
	essential to compare \emph{distinct} hyperplanes
	(Example~\ref{xi:pair-example}).
	
	\Needspace{18\baselineskip}
	\begin{theorem}[A projection criterion for positive densities]\label{xi:density}
		Let $1\le k\le n-2$ and let $\mu=\varphi\omega$ be centered with
		$\varphi$ strictly positive and continuous. Suppose that
		$V_\C(B^n[k+1])>0$ and that \eqref{xi:projected} holds with
		$s_E$ continuous and nonnegative for every $(n-k)$-dimensional
		linear subspace $E$. Impose the following test at order $k$.
		\begin{enumerate}
			\item For $2\le k\le n-2$, for every $(n-k)$-dimensional
			linear subspace $E$,
			\[
			\left(\frac{s_E}{\varphi}\right)^{1/k}
			\quad\text{is a support function on } S(E).
			\]
			\item For $k=1$, for every pair of linear hyperplanes $E,F$,
			possibly equal, and every $a,b\ge0$,
			\[
			\frac{(a\sqrt{s_E}+b\sqrt{s_F})^2}{\varphi}
			\quad\text{is a support function on } S(E\cap F).
			\]
		\end{enumerate}
		Then every variational solution $K$ for $\mu$ satisfies $S_\C(K)=\mu$.
		In particular $c_\C(\rho)=1$ and the measure equation has a unique
		solution up to translation. If in addition $s_E(u)>0$ for every
		$E$ and every $u\in S(E)$, the solution has interior.
	\end{theorem}
	
	For $C^{2,+}$ references the tests are equivalent to Xi's
	quasiconvexity condition \cite[(1.12)]{xi}, and all the projected
	densities are strictly positive. In this case existence of a
	solution with interior and uniqueness up to translation are due to
	Xi \cite[Theorems~B and~7.2]{xi}. Section~\ref{sec:density} proves the
	equivalence and gives a different proof of the existence assertion.
	
	The distinction between positivity of the prescribed density
	$\varphi$ and positivity of the projected densities $s_E$ is
	important for the relation between weak and exact solutions.
	Under the hypotheses and tests of Theorem~\ref{xi:density},
	every $(k+1)$-plane occurs as the direction space of a weak
	solution by Lemma~\ref{xi:ranklemma} and Theorem~\ref{flat:theorem}.
	If all $s_E$ are strictly positive, none of these solutions is
	exact, since the exact solution has interior. If the $s_E$ may
	vanish, one of these translation classes can furnish the unique
	exact solution, even for uniform spherical measure and an analytic
	reference support function. In Example~\ref{xi:analytic} we compute
	the entire family and see how minimizing the mixed volume singles
	out this class.
	
	In fact the zeros alone decide whether a prescribed $(k+1)$-plane
	$U$ carries the exact solution. For each $(n-k)$-plane $E$
	containing $U^\perp$, the density $s_E$ must vanish on $S(U^\perp)$,
	and this condition suffices. Once the hypotheses and tests of
	Theorem~\ref{xi:density} hold, we can decide this for a given $U$
	by evaluating the projected densities at $2(k+1)(n-1-k)$ pairs
	of subspaces and directions (Corollary~\ref{xi:flatcriterion}). With a single
	reference body $C$ this gives a complete interior criterion. The
	solution has empty interior precisely when the Hessian of $h_C$
	vanishes at both points of some antipodal pair
	(Corollary~\ref{xi:oneinterior}).
	
	Two examples in Section~\ref{rot:xi} clarify the scope of the theorem.
	For ball references and uniform spherical measure the test holds,
	yet the weak cylinder described above is stationary in every two-sided direction
	(Section~\ref{wul:examples}) and fails to be exact. Conversely, for every $1\le k\le n-2$,
	Example~\ref{rot:example} gives a smooth strictly positive density
	which fails the test. The criterion of Theorem~\ref{thm:main}
	establishes existence in that example and leads to an explicit
	maximizer.
	
	\paragraph{\itshape Interior and absolute continuity.}
	Two steps in the proof have consequences beyond the density
	criterion. For bounded densities and $C^{2,+}$ references,
	Xi obtains interior of the minimizing body and absolute continuity
	of its mixed area measure \cite[Lemma~5.7 and Corollary~5.9]{xi}.
	We separate the assumptions needed for these conclusions.
	Neither requires quasiconvexity. Here $\mu$ may be any positive
	multiple of a centered spanning probability measure.
	
	If each reference body has a ball of positive radius as a
	Minkowski summand, then for every variational solution $K$
	\[
	\mu=\varphi\omega,\quad
	\varphi\in L^{(n-1)/k}(\omega)
	\quad\Longrightarrow\quad
	\operatorname{int}K\ne\emptyset .
	\]
	To see the role of the exponent, suppose that $K$ has dimension
	$\ell<n$ and let $P_U$ be orthogonal projection onto its direction
	space $U$. Proposition~\ref{xi:interior} gives a lower bound for
	$\mu\{u:\|P_Uu\|\le s\}$ by a positive constant times $s^{\ell-k}$
	for all sufficiently small $s>0$. This excludes dimension $\ell$
	already for $\varphi\in L^{\ell/k}(\omega)$. The unit ball in $U$
	with ball references shows that each of these exponents is sharp.
	Some assumption on the references is needed. Already in $\R^3$
	a planar disc can be an exact solution
	for a constant positive density and a reference body with interior
	and $C^2$ support function (Example~\ref{xi:disk}).
	
	For absolute continuity it suffices to test the fixed references
	against the ball. Lemma~\ref{xi:ac} shows that for every variational
	solution $K$,
	\[
	S_\C(B^n)\ll\omega,\quad \mu\ll\omega
	\quad\Longrightarrow\quad S_\C(K)\ll\omega .
	\]
	This holds for arbitrary integrable densities, even if $K$ has
	empty interior. The first assumption holds, for instance, if
	each reference body slides freely inside a ball. The distinction
	between this condition and a ball rolling freely inside each
	reference body is explained in Section~\ref{xi:rolling}.
	
	\paragraph{\itshape Tests on polytopes.}
	A splitting of $\rho$ among the facets of a simple polytope is
	\emph{admissible} for a multiplier $\lambda$ if the parts have the
	first moments prescribed in \eqref{cmp:splitting}. For each such
	splitting, solvability implies that the relative mean distance
	$\delta$ of Hu and Xiong in \eqref{cmp:distance} satisfies
	\[
	\delta\ge (1-\lambda)^2/k.
	\]
	We prove this with the optimal coefficient. More generally, for
	arbitrary data every sequence of admissible splittings with
	$\delta\to0$ recovers $c_\C(\rho)$ as the limit of its multipliers.
	Theorem~\ref{cmp:facet} supplies such sequences. The normalized test
	polytopes themselves form a maximizing sequence by
	\eqref{cmp:recoveryshape}. For ordinary area measures they converge
	up to translation to the unique maximizer. A different
	question is whether the solution itself can have at most $N$ vertices.
	Theorem~\ref{pol:vertices} answers it by comparing maxima over
	polytopes with at most $N$ and $2N$ vertices and testing the
	scalar equality at a maximizer for the smaller problem.
	
	\paragraph{\itshape Rigidity and generic nonexistence.}
	Goodey \cite{good} studied the size of the range of ordinary area
	measures in the sense of Baire category. For $1\le k\le n-2$ fix
	one reference body. A generic centered spanning probability is
	concentrated on a set of Hausdorff dimension zero which is null
	for \emph{every} mixed area measure having that body as an
	argument. This holds even with prescribed second moment tensor
	(Theorem~\ref{gen:singular}). For smooth references the variational
	solution generically has interior. For ordinary area measures a
	generic probability in $\PP$ has weak solutions in every dimension
	from $k+1$ to $n$ (Theorem~\ref{gen:weak}).
	
	For $2\le k\le n-2$ realizability in the ordinary problem remains
	nowhere dense even among measures satisfying the strict tensor bound
	and every continuous linear inequality valid for normalized area
	measures (Theorem~\ref{gen:hull}). Yet the rotational average of
	every such measure about \emph{each} axis is realizable
	(Corollary~\ref{gen:averages}).
	
	Section~\ref{sec:kernel} proves Theorem~\ref{thm:main} and
	Lemma~\ref{lem:linear}, then treats uniqueness for fixed references
	and data supported on proper subspaces.
	Section~\ref{sec:ordinary} gives the ordinary criterion and its classical
	endpoints. Sections~\ref{sec:weak} and~\ref{sec:comparison} develop the
	comparisons with Xi and with Hu and Xiong. We then study polytopal
	solutions, rotational symmetry and generic data in
	Sections~\ref{sec:polytopes}--\ref{sec:generic}. The main proofs in
	the final two sections can be read directly after
	Section~\ref{sec:weak}. Section~\ref{sec:wulff}
	characterizes the two-sided Wulff variations and recovers
	Xi's Theorem~A. Section~\ref{sec:density} proves the projection
	criterion of Theorem~\ref{xi:density} by comparison at finitely
	many normals and explains how it extends Xi's density theorem.
	
	\section{The scalar criterion and uniqueness of maximizers}\label{sec:kernel}
	
	\subsection{The first variation and proof of Theorem~\ref{thm:main}}\label{sec:firstvariation}
	Compactness gives a maximizer, and the first variation gives an
	inequality on support functions. At equal mass this inequality
	determines the measure. To see why the scalar test is independent of
	the maximizer, we compare the first variations along a segment of
	maximizers.
	
	The compactness estimate is a version of \cite[Lemma~3]{cy}.
	The equal-mass lemma is the spherical case of an observation of
	Schrott and Toneian \cite[Lemma~2.3 and Remark~2.10]{st}.
	Hu and Xiong \cite[Lemma~2.4]{hx} give a quantitative signed-measure
	estimate using the same two perturbations of the ball.
	
	\begin{lemma}[Compactness]\label{lem:compact}
		If $\rho\in\PP$ and $\alpha_\rho=\min_{v\in\Sph}\int|\langle v,u\rangle|\dd\rho(u)$, then
		\[
		\rho(h_L)\ge\tfrac12\alpha_\rho\diam L,\qquad
		\alpha_\rho\ge\lambda_{\min}(T_\rho)>0 .
		\]
		In particular $\mathcal A_\rho$ is compact.
	\end{lemma}
	\begin{proof}
		A diameter segment with midpoint $x$, length $a$ and direction $v$ gives $h_L(u)\ge\langle
		x,u\rangle+(a/2)|\langle v,u\rangle|$. Integrate and use centering. The second bound follows from
		$|s|\ge s^2$ for $|s|\le1$. Thus $\mathcal A_\rho$ lies in the family of compact convex subsets of
		$(2/\alpha_\rho)B^n$ and is closed there. Apply Blaschke's selection theorem
		\cite[Theorem~1.8.7]{sch}.
	\end{proof}
	
	\begin{lemma}[Domination at equal mass]\label{lem:dom}
		Let $\eta,\rho$ be finite positive measures of equal mass. If $\eta(h_L)\le\rho(h_L)$ for every
		$L\in\K$ containing the origin, then $\eta=\rho$.
	\end{lemma}
	\begin{proof}
		For $f\in C^2(\Sph)$ and sufficiently small $\varepsilon>0$, both
		$1+\varepsilon f$ and $1-\varepsilon f$ are positive support functions
		\cite[Lemma~1.7.8]{sch}. The corresponding bodies contain the origin.
		Testing with both signs and cancelling the equal masses gives $\eta(f)=\rho(f)$.
		Since $C^2(\Sph)$ is dense in $C(\Sph)$, the measures agree.
	\end{proof}
	
	We recall explicitly the consequence of Aleksandrov--Fenchel used below. For $X,Y\in\K$, the mixed
	coefficients $a_i=V_\C(X[k+1-i],Y[i])$ satisfy $a_i^2\ge a_{i-1}a_{i+1}$ \cite[\S7.3]{sch}. For
	positive coefficients, concavity of $\log a_i$ gives $a_i\ge a_0^{1-i/(k+1)}a_{k+1}^{i/(k+1)}$. Apply this
	first to $X+\delta B^n,Y+\delta B^n$, whose coefficients are at least $\delta^{k+1} V_\C(B^n[k+1])>0$, and let
	$\delta\downarrow0$. In particular
	\begin{equation}\label{eq:mink}
		V_\C(X[k],Y)\ge V_\C(X[k+1])^{k/(k+1)} V_\C(Y[k+1])^{1/(k+1)}.
	\end{equation}
	The binomial expansion and the same bounds show that $K\mapsto V_\C(K[k+1])^{1/(k+1)}$ is concave under Minkowski interpolation.
	
	\begin{lemma}[Constant segments]\label{lem:segment}
		If $X_t=(1-t)X+tY$ and $V_\C(X_t[k+1])=a>0$ for $0\le t\le1$, then $V_\C(X[k],L)=V_\C(Y[k],L)$ for every $L\in\K$.
	\end{lemma}
	\begin{proof}
		The endpoint derivatives give $V_\C(X[k],Y)=V_\C(Y[k],X)=a$. For $s\ge0$, \eqref{eq:mink} implies
		\[
		\big(a+s V_\C(X[k],L)\big)^{k+1}\ge a^k V_\C((Y+sL)[k+1]).
		\]
		The two sides agree at zero. Taking right derivatives gives $V_\C(X[k],L)\ge V_\C(Y[k],L)$. Interchange $X$ and $Y$.
	\end{proof}
	
	\begin{proof}[Proof of Theorem~\ref{thm:main}]
		For ball references the calculation below is the first variation in
		\cite[(3.4) and Lemma~3.2]{hx} after raising their objective
		to the power $k+1$.
		Lemma~\ref{lem:compact} and continuity yield a maximizer $E$, and $V_\C(E[k+1])\ge V_\C(B^n[k+1])>0$ since $B^n$
		is feasible. For $o\in L$ and $t\ge0$ the set $(E+tL)/(1+t\rho(h_L))$ is feasible. Expanding
		\[
		V_\C((E+tL)[k+1])\le V_\C(E[k+1])(1+t\rho(h_L))^{k+1}
		\]
		at zero and dividing the derivatives by $k+1$ yields
		\begin{equation}\label{eq:variation}
			V_\C(E[k],L)\le V_\C(E[k+1])\rho(h_L)\qquad(L\in\K).
		\end{equation}
		Translation invariance extends the conclusion to all $L$. Conversely, if a feasible $E$ has
		positive objective and satisfies \eqref{eq:variation}, then \eqref{eq:mink} gives $V_\C(L[k+1])\le
		V_\C(E[k+1])$ for each feasible $L$. This proves the converse first variation.
		
		If $E,H$ both maximize, their Minkowski segment is feasible. Concavity of $K\mapsto V_\C(K[k+1])^{1/(k+1)}$ makes the
		objective constant there. Lemma~\ref{lem:segment} gives equality of the first variations. Testing
		$B^n$ gives equal masses, so \eqref{eq:mixed} and Lemma~\ref{lem:dom} give $S_\C(E)=S_\C(H)$.
		
		Write $\eta=S_\C(E)/(nV_\C(E[k],E))$. Its mass is $c_\C(\rho)$, positive by $E\subset RB^n$ for some $R$
		and bounded above by one by \eqref{eq:variation} at $B^n$. If this mass is one, Lemma~\ref{lem:dom}
		gives $\eta=\rho$ and homogeneity gives the asserted solution.
		
		Conversely, translate any solution $K$ so that $o\in K$. It is not a point, so $w=\rho(h_K)>0$ by
		Lemma~\ref{lem:compact}. For the feasible set $H=K/w$ we have
		\[
		V_\C(H[k],L)=\frac{\rho(h_L)}{nw^k},\qquad V_\C(H[k+1])=\frac{1}{nw^k}.
		\]
		Thus \eqref{eq:variation} holds with equality for every $L$. Its converse makes $H$ a maximizer,
		$c_\C(\rho)=1$, and the dilation in the theorem recovers $K$.
	\end{proof}
	
	For later use put $\nu_P=S_\C(P)/|S_\C(P)|$ whenever $V_\C(P[k],B^n)>0$. The first variation takes the form
	\begin{equation}\label{eq:domination}
		c_\C(\rho)\nu_E(h_L)\le\rho(h_L),\qquad
		c_\C(\rho)\nu_E(h_E)=1 .
	\end{equation}
	In particular the multiplier cannot be increased. Equality for one $L=L_0+\varepsilon B^n$ with
	$\varepsilon>0$ already implies equality for $B^n$, since the difference in \eqref{eq:domination} is
	nonnegative and Minkowski additive. Domination here is tested on support functions. Its
	distinction from domination on all Borel sets will be important in Section~\ref{sec:generic}.
	
	\subsection{The linear criterion for uniqueness}\label{sec:propagation}
	Theorem~\ref{thm:main} determines the mixed area measure common to all
	maximizers. To determine how much the maximizers themselves can vary,
	we prove Lemma~\ref{lem:linear}. Its proof uses the following special
	case of the smooth replacement theorem of Shenfeld and van Handel
	\cite[Corollary~14.3]{svh}. When a mixed volume or area measure has an
	argument $f=h_H-h_E$, we mean the corresponding difference.
	Multilinearity ensures independence of the representation.
	
	\begin{lemma}\label{lem:propagate}
		If $\mathcal T_\C f=0$, then
		\begin{equation}\label{eq:kernel}
			V_\C(f,L_1,\ldots,L_k)=0\qquad(L_i\in\K).
		\end{equation}
		Moreover, with $\Omega=\supp S_\C(B^n)$,
		\begin{equation}\label{eq:supp}
			\supp S(L_1,\ldots,L_k,\C,\cdot)\subset\Omega .
		\end{equation}
	\end{lemma}
	\begin{proof}
		For \eqref{eq:kernel} the case $k=1$ follows directly by
		integration against $h_{L_1}$. Let $k>1$ for this part of the proof.
		Suppose $0=\mathcal T_{\mathcal C}f=S(f,B^n[k-1],\mathcal C,\cdot)$. By \cite[Corollary~14.3]{svh} (the required positivity
		assumption is precisely $V_{\mathcal C}(B^n[k+1])>0$), we may replace the $k-1$ copies of $B^n$ in the last expression 
		by arbitrary smooth convex bodies $L_1,\ldots,L_{k-1}\in\mathcal K^n$, and obtain 
		\[
		S(f,L_1,\ldots,L_{k-1},\mathcal C,\cdot)=0. 
		\]
		This implies the same identity for arbitrary $L_1,\ldots,L_{k-1}\in\mathcal K^n$ by approximation with smooth bodies and weak continuity. Integration against $h_{L_k}$ gives \eqref{eq:kernel}.
		
		For every $k\ge1$, successive applications of \cite[Lemma~2.4]{svh} give
		\[
		\operatorname{supp} S(L_1,\ldots,L_k,\mathcal C,\cdot)
		\subseteq
		\operatorname{supp} S(B^n[k],\mathcal C,\cdot)
		=\Omega,
		\]
		which proves \eqref{eq:supp}.
	\end{proof}
	
	\begin{proof}[Proof of Lemma~\ref{lem:linear}]
		Assume \textup{(i)} and put $t_i=V_\C(H[i],E[k+1-i])$.
		Testing the measure identity with $h_E$ and $h_H$ gives
		\[
		t_0=t_k=V_\C(E[k+1])>0,\qquad t_1=t_{k+1}.
		\]
		Aleksandrov--Fenchel interpolation between indices $0$ and $k$
		gives $t_i>0$ for $0\le i\le k$, hence also $t_{k+1}>0$.
		The successive ratios $t_i/t_{i-1}$ are nonincreasing. The first
		and last are equal, so all are equal, necessarily to one since
		$t_k=t_0$. Multilinear expansion proves \textup{(iii)}.
		
		Assume \textup{(iii)} and put
		$G_j(t)=V_\C(E_t[j],B^n[k+1-j])$ for $2\le j\le k+1$.
		Then $G_{k+1}$ is constant and positive. Whenever $G_j$ is constant and positive,
		Lemma~\ref{lem:segment}, applied to any two points on this segment with fixed tuple $(B^n[k+1-j],\C)$,
		shows that
		\[
		V_\C(E_t[j-1],L,B^n[k+1-j])
		\]
		is independent of $t$ for every $L$. For $j>2$, taking $L=B^n$ yields constancy of $G_{j-1}$, and
		$G_j\le R G_{j-1}$ for $E_t\subset RB^n$ gives positivity. Descending to $j=2$ proves equality of
		the integrals of all support functions against $\mathcal T_\C h_E$ and $\mathcal T_\C h_H$. Apply
		Lemma~\ref{lem:dom}.
		
		Under \textup{(ii)}, Lemma~\ref{lem:propagate} makes every term of
		the following sum zero for each $L\in\K$,
		\[
		V_\C(H[k],L)-V_\C(E[k],L)
		=\sum_{i=0}^{k-1} V_\C(h_H-h_E,H[i],E[k-1-i],L).
		\]
		Thus \textup{(i)} follows by \eqref{eq:mixed} and Lemma~\ref{lem:dom}.
		
		If $E$ maximizes and $H$ is feasible, \textup{(iii)} implies
		that $H$ maximizes. Conversely any two maximizers satisfy
		\textup{(i)} by Theorem~\ref{thm:main}.
		Finally, if all $C_i$ are smooth, the identity for $\mathcal T_\C$ still
		holds after adding $B^n$ to both sets. Apply the mixed uniqueness theorem \cite[Theorem~8.1.3,
		$m=2$]{sch} to the two full-dimensional sets with smooth list $(B^n[k-1],\C)$. Cancelling $h_{B^n}$
		gives translation equivalence. In dimension two this is ordinary Christoffel uniqueness
		\cite[Theorem~8.3.6]{sch}.
	\end{proof}
	
	\subsection{When the references force uniqueness}\label{sec:references}
	The next statement distinguishes uniqueness of the maximizer for every datum from uniqueness for a
	particular right hand side. Write $U_L=\lin(L-L)$ for the direction space of $L$.
	We call a list \emph{essential} if for every nonempty sublist the sum of its direction spaces has
	dimension at least the number of entries in the sublist. For an $n$-tuple this is equivalent to
	positivity of its mixed volume \cite[Theorem~5.1.8]{sch}. In particular $V_\C(B^n[k+1])>0$ is equivalent
	to essentiality of $\C$.
	
	When the subscript denotes a subspace, $V_W$ and $S_W$ refer to mixed volumes and mixed area measures in
	$W$, with its induced Euclidean structure. If $W$ has dimension $1\le r\le n-1$, $U=W^\perp$ and a
	block $\mathcal A$ of $r$ arguments lies, after translation, in $W$, then for the remaining $n-r$
	arguments $\mathcal B$,
	\begin{equation}\label{eq:factor}
		V(\mathcal A,\mathcal B)=\binom nr^{-1}V_W(\mathcal A)V_U(\mathcal B|U).
	\end{equation}
	The notation $L|U$ denotes orthogonal projection, applied entrywise to lists. Formula
	\eqref{eq:factor} is the mixed volume product formula \cite[Theorem~5.3.1]{sch}.
	
	\begin{theorem}\label{thm:allunique}
		The following are equivalent.
		\begin{enumerate}
			\item For every $\rho\in\PP$ the maximizer is unique up to translation.
			\item The kernel of $\mathcal T_\C$ consists exactly of restrictions of linear functions.
			\item $\Omega=\Sph$ and
			\begin{equation}\label{eq:super}
				\dim\sum_{i\in I} U_{C_i}\ge |I|+2
				\qquad(\varnothing\ne I\subset\{1,\ldots,{n-1-k}\}).
			\end{equation}
		\end{enumerate}
		In the proof of this theorem only the implication
		\textup{(iii)}$\Rightarrow$\textup{(ii)} uses the supercritical equality
		theorem of Xiong and Zou \cite{xz}. We shall use this implication
		for uniqueness in Theorem~\ref{xi:density}.
	\end{theorem}
	\begin{proof}
		Lemma~\ref{lem:linear} proves (ii)$\Rightarrow$(i). Assume (i). First suppose
		$U=\lin\Omega$ is proper. Let $u,w$ be independent with laws
		$\nu_{B^n}=S_\C(B^n)/|S_\C(B^n)|$ and uniform probability measure on $\Sph\cap U^\perp$, respectively. The law
		$\rho$ of $(u+w)/\sqrt2$ belongs to $\PP$ by centering and positive definiteness on the two
		orthogonal summands. Conditional Jensen's inequality and \eqref{eq:mink} give
		\[
		\sqrt2\,\rho(h_L)\ge \nu_{B^n}(h_L)\ge
		(V_\C(L[k+1])/V_\C(B^n[k+1]))^{1/(k+1)}.
		\]
		By \eqref{eq:supp} and telescoping one argument at a time, $V_\C(L[k+1])$ depends only on
		$h_L|_\Omega$. For a unit vector $z\in U^\perp$, both $L=B^n\cap U$ and
		$L=\operatorname{conv}((B^n\cap U)\cup\{z\})$ agree with $B^n$ in those directions, and $h_L(u+w)=1$.
		Thus $\sqrt2 L$ is feasible and attains the upper bound in both cases. Their dimensions differ,
		contradicting (i).
		
		Hence $\Omega$ spans. Suppose $\mathcal T_\C(h_H-h_E)=0$ and translate $E,H$ to contain the
		origin. Put $P=B^n+E$, $Q=B^n+H$. By \eqref{eq:kernel}, telescoping gives $V_\C(P[k+1])=V_\C(Q[k+1])>0$ and
		$S_\C(P)=S_\C(Q)$. This common measure dominates $S_\C(B^n)$ by multilinearity. Its normalization
		$\rho$ spans, and $\rho(h_P)=\rho(h_Q)>0$ by \eqref{eq:mixed}. Dividing $P,Q$ by this number
		produces two maximizers by the converse to \eqref{eq:variation}. Apply (i) and cancel the ball.
		Translation invariance gives the reverse kernel inclusion.
		
		Assume (ii). If $\Omega$ misses a nonempty open patch, choose a nonzero smooth function $f$
		supported in a smaller patch with nonempty open complement. It is a difference of support
		functions by \cite[Lemma~1.7.8]{sch}. By \eqref{eq:supp}, $V_\C(f,L,B^n[k-1])=0$ for every
		$L$, so $\mathcal T_\C f=0$ by Lemma~\ref{lem:dom} applied to its two positive terms. This
		contradicts (ii). Thus $\Omega=\Sph$. Given $I\ne\varnothing$, put $W=\sum_{i\in I}U_{C_i}$.
		Testing $S_\C(B^n)$ with a nondegenerate segment in $W$ gives a positive integral. Essentiality of
		the resulting list implies $\dim W\ge |I|+1$. If equality holds, choose two nonhomothetic sets
		$P,Q$ with interior relative to $W$ and rescale to have
		\[
		V_W(P,\C_I)=V_W(Q,\C_I)>0 ,
		\]
		where $\C_I=(C_i)_{i\in I}$ is translated into $W$. Positivity follows by essentiality and $\dim
		W\ge2$ permits the choice. Factoring the block $(P,\C_I)$ or $(Q,\C_I)$ in \eqref{eq:factor} gives
		$\mathcal T_\C h_P=\mathcal T_\C h_Q$, a contradiction.
		
		Finally, under (iii), every nonempty sublist of $(B^n[k-1],\C)$ has direction sum of dimension at
		least its cardinality plus two. This follows from \eqref{eq:super} for sublists of $\C$ and from
		full dimension for a sublist containing $B^n$. This is precisely supercriticality. Translate entries
		to contain the origin in their relative interiors. For $n\ge3$, the supercritical equality theorem \cite[p.~3 and the argument
		following Lemma~3.8]{xz} states in this case that a difference $f$ with $V_\C(f,L,B^n[k-1])=0$
		for every $L$ agrees with a linear function on $\supp S(B^n[k],\C,\cdot)$. There are no critical
		subfamilies or auxiliary equations in this case. Since $\Omega=\Sph$, this proves (ii). For the
		empty tuple the assertion follows directly from Christoffel uniqueness.
	\end{proof}
	
	For example, if all the fixed sets have interior and one is a polytope, $\Omega$ spans by testing
	segments, but it misses the interior of a vertex normal cone. There the polytope has linear
	support function. Adding a multiple of it acts locally by translation, so locality of surface area
	measure and comparison of coefficients in the Minkowski sum give zero mixed area there
	\cite[\S\S4.2, 5.1]{sch}. For $\rho=\nu_{B^n}$ the ball is a maximizer by \eqref{eq:variation}. The
	perturbations $1+tf$ from the proof are feasible and give pairwise nontranslate maximizers for
	small $t$, since the constraint and objective depend only on the restriction to $\Omega$.
	
	\subsection{Reduction for nonspanning data}
	The compactness argument fails in directions perpendicular to the support. A factorization
	identifies exactly which part of the list can account for those directions.
	
	\begin{theorem}\label{thm:subspace}
		Let $\rho$ be a centered nonspanning probability measure. Put
		\[
		U=\lin(\supp\rho),\quad W=U^\perp,\quad r=\dim W,\quad
		I=\{i:U_{C_i}\subset W\},\quad j=|I|.
		\]
		Let $\mathcal D=(C_i|U)_{i\notin I}$. Equation~\eqref{eq:problem} has a solution precisely in the
		following two cases.
		\begin{enumerate}
			\item $r=j$ and $S_U(Y[k],\mathcal D,\cdot)=\rho$ has a solution in $U$.
			\item $r=j+k$ and $S_U(\mathcal D,\cdot)$ is a positive multiple of $\rho$.
		\end{enumerate}
		In dimension one the area measure with empty list gives unit mass at each of the two unit vectors.
	\end{theorem}
	\begin{proof}
		For a solution the list $(K[k],\C)$ is essential because $nV_\C(K[k],B^n)=1$. Call an
		index set tight if the sum of the corresponding direction spaces has dimension equal to its size.
		For $v\ne o$,
		\[
		v\in W \quad\Longleftrightarrow\quad
		0=\int|\langle v,u\rangle|\dd\rho(u)=nV_\C(K[k],[-v,v]).
		\]
		By the positivity criterion, adjoining this segment destroys essentiality exactly when $v$ belongs
		to the direction sum of a tight index set. For two tight sets $J,J'$ the dimension of the sum for
		$J\cup J'$ is at most $|J|+|J'|-|J\cap J'|$, by the dimension formula and essentiality for the
		intersection. Equality follows by essentiality for the union. Hence the union of all tight index
		sets is tight and has direction sum $W$. It contains every entry with direction space in $W$,
		since adjoining any omitted such entry would violate essentiality. In particular it contains all
		or none of the copies of $K$. This yields the two alternatives for $r$.
		
		Write $\mathcal A$ for the resulting block of $r$ entries and $\mathcal B$ for the others.
		Applying \eqref{eq:factor} with one more argument gives
		\begin{equation}\label{eq:lower}
			S(\mathcal A,\mathcal B,\cdot)=
			\frac{V_W(\mathcal A)}{\binom{n-1}{r}}S_U(\mathcal B|U,\cdot),
		\end{equation}
		where the measure on the right is extended by zero to $\Sph$. Indeed $h_{L|U}=h_L$ on $U$ and
		$n/\binom nr=(n-r)/\binom{n-1}r$. The identity on support functions determines the measures by
		Lemma~\ref{lem:dom}.
		
		In (i) the positive factor is $V_W(\C_I)/\binom{n-1}r$. The projected list of remaining references
		is essential, by applying essentiality to the union of $I$ with each sublist and subtracting $r$.
		Also $\dim U\ge k+1$. Formula \eqref{eq:lower} therefore gives the stated problem after a
		dilation. Conversely a solution $Y$ in $U$ lifts to $(\binom{n-1}r/V_W(\C_I))^{1/k}Y$.
		
		In (ii) the remaining projections are exactly $\mathcal D$, proving necessity. Conversely,
		essentiality gives $V_W((B^n\cap W)[k],\C_I)>0$. If $S_U(\mathcal D,\cdot)=a\rho$, $a>0$,
		then \eqref{eq:lower} gives the solution
		\[
		\left(\frac{\binom{n-1}r}{aV_W((B^n\cap W)[k],\C_I)}\right)^{1/k}(B^n\cap W).
		\]
	\end{proof}
	
	\section{Ordinary area measures and the classical endpoints}\label{sec:ordinary}
	
	Take $\C=B^n[{n-1-k}]$, by which we mean the list of ${n-1-k}$ copies of $B^n$. Write $c_k=c_{B^n[{n-1-k}]}$ and
	$\nu_K=\Psi_k(K,\cdot)/V_k(K)$ when $V_k(K)>0$. For $1\le j\le n$ let $V_j(L_1,\ldots,L_j)=\binom nj
	V(L_1,\ldots,L_j,B^n[n-j])/\kappa_{n-j}$ be the polarization of $V_j$. By \eqref{eq:normal},
	\begin{equation}\label{eq:intrinsic}
		\int_{\Sph}h_L(u)\,\Psi_k(K,\mathrm du)
		=\frac{V_k(B^n)}{V_{k+1}(B^n)}V_{k+1}(K[k],L),\qquad
		\nu_K(h_L)=\frac{V_{k+1}(K[k],L)}{V_{k+1}(K[k],B^n)}.
	\end{equation}
	
	\subsection{Two tests for the dimension}
	The projection identity in \cite[Lemma~2.2]{hx} and the tensor identity in \cite[Lemma~2.4 and
	Proposition~2.5]{dare} describe the same deformation at two different parameter values. The former already
	applies to lower-dimensional sets of positive $k$th intrinsic volume.
	We derive both identities from the same axial compression. For the possible support dimensions compare Weil
	\cite{weil} and Goodey \cite{good}.
	
	\begin{proposition}\label{prop:dimension}
		The measure $\Psi_k(K,\cdot)$ is nonzero exactly when $\dim K\ge k$. In that case $\nu_K$ spans if
		and only if $\dim K\ge k+1$. If $\dim K=k$, it is uniform on $\Sph\cap U_K^\perp$.
		
		Let $m=n-k$ and $\dim K\ge k$. For any $v\in\Sph$,
		\begin{equation}\label{eq:two-dim}
			\int|\langle v,u\rangle|\dd\nu_K(u)\le \frac{2\kappa_{m-1}}{m\kappa_m},\qquad
			v^\top T_{\nu_K}v\le\frac{1}{m},
		\end{equation}
		where $T_{\nu_K}$ is defined by \eqref{eq:second-moment}.
		Equality in either inequality holds exactly when $K$ lies in a translate of $v^\perp$. In
		particular both inequalities are strict in every direction precisely when $K$ has interior.
	\end{proposition}
	
	\begin{proof}
		The mass assertion follows from essentiality and \eqref{eq:normal}. If $\dim K=k$, apply
		\eqref{eq:lower} with the block $K[k]$ to get the uniform probability measure. If $\dim K\ge k+1$, the
		list $(K[k],B^n[{n-1-k}],[-v,v])$ is essential for each unit $v$, so $\nu_K(|\langle v,\cdot\rangle|)>0$.
		
		For $t\in\R$ let $D_t=I+(t-1)vv^\top$ and $f(t)=V_k(D_tK)$. The factorization \eqref{eq:factor}
		with the segment $[-v,v]$ gives
		\[
		V(K[k],B^n[{n-1-k}],[-v,v])=\frac2n V_{v^\perp}((K|v^\perp)[k],(B^n\cap v^\perp)[{n-1-k}]).
		\]
		The intrinsic volumes of $K|v^\perp$ computed in $v^\perp$ agree with those computed in $\R^n$
		\cite[\S4.2]{sch}. For instance, slice its ambient parallel body at height $s$ and integrate the
		relative Steiner polynomial at radius $\sqrt{t^2-s^2}$ over $-t\le s\le t$. Each coefficient
		$\kappa_{n-1-j}(t^2-s^2)^{(n-1-j)/2}$ integrates to $\kappa_{n-j}t^{n-j}$ by slicing a ball. Using
		$\binom{n-1}{k}/\binom nk=m/n$, we obtain
		\begin{equation}\label{eq:compression}
			\frac{f(0)}{f(1)}=\frac{m\kappa_m}{2\kappa_{m-1}}\int|\langle v,u\rangle|\dd\nu_K(u),\qquad
			\frac{f'(1)}{f(1)}=1-m\,v^\top T_{\nu_K}v .
		\end{equation}
		For the second identity, covariance of mixed volumes for $t>0$ gives
		\[
		\frac{f(t)}{f(1)}
		=t\frac{V(K[k],(D_t^{-1}B^n)[m])}{V(K[k],B^n[m])}.
		\]
		Uniformly on $\Sph$, $h_{D_t^{-1}B^n}(u)=1-(t-1)\langle v,u\rangle^2+O((t-1)^2)$. Replace the $m$
		ball arguments one at a time. After division by $t-1$ each difference converges, by
		\eqref{eq:mixed} and weak continuity, to $-V(K[k],B^n[m])v^\top T_{\nu_K}v$. Differentiating the
		prefactor gives \eqref{eq:compression}.
		
		The function $f$ is even by reflection. It is also convex. Indeed, by Kubota's formula
		\cite[(5.71)]{sch}, $f$ is a positive constant times the invariant average over $k$-planes $G$ of
		$\HH^k((D_tK)|G)$. If $w=v|G$ is zero this projection is fixed. Otherwise project its fibers onto
		$G\cap w^\perp$. The base is independent of $t$. Above any base point $y$, the fiber length is the
		maximum minus the minimum of
		\[
		\langle x,w/|w|\rangle+(t-1)\langle v,x\rangle |w|
		\]
		over $x\in K$ with $x|(G\cap w^\perp)=y$. This is a convex function of $t$, and integrating proves the assertion.
		
		If $v$ is not perpendicular to $U_K$, choose $G$ spanned by $v$ and $k-1$ orthonormal vectors in
		$U_K\cap v^\perp$. Then $K|G$ has dimension $k$, while $(D_0K)|G$ has dimension at most $k-1$. The
		midpoint inequality at $-1,0,1$ for this projected volume is strict and remains strict on an open
		set of planes by continuity. Averaging gives $f(0)<f(1)$ and convexity gives $f'(1)\ge
		f(1)-f(0)>0$. If $v\perp U_K$, translate $K$ into $v^\perp$ and $f$ is constant. Now use
		\eqref{eq:compression}.
	\end{proof}
	
	Keeping the intermediate bound $f'(1)\ge f(1)-f(0)$ gives a
	direct comparison between the two tests in \eqref{eq:two-dim},
	\[
	m\,v^\top T_{\nu_K}v
	\le \frac{m\kappa_m}{2\kappa_{m-1}}
	\int_{\Sph}|\langle v,u\rangle|\dd\nu_K(u)
	\le 1 .
	\]
	We return to this comparison for convex combinations in
	Section~\ref{sec:generic}.
	
	We are now in a position to prove Corollary~\ref{cor:ordinary}. 
	\begin{proof}[Proof of Corollary~\ref{cor:ordinary}]
		By \eqref{eq:steiner},
		\[
		V_\C(E[k+1])=\kappa_n\frac{V_{k+1}(E)}{V_{k+1}(B^n)},\qquad
		V_\C(E[k],B^n)=\kappa_n\frac{V_k(E)}{V_k(B^n)} .
		\]
		Thus the maximization problems coincide, and the change of normalization in \eqref{eq:normal}
		affects only the dilation. Apply Theorem~\ref{thm:main} and Lemma~\ref{lem:linear}. At equality
		$\rho=\nu_E$, so $V_k(E)^{-1/k}E$ realizes $\rho$. Proposition~\ref{prop:dimension} gives the last
		assertion.
	\end{proof}
	
	\subsection{The Minkowski and Christoffel problems}\label{sec:christoffel}
	We end the section on ordinary area measures by recovering the classical results of Minkowski and Berg for the two
	endpoint cases. Before this, we derive a sufficient condition for solvability of the mixed
	problem by considering inward variations of a maximizer.
	
	\begin{proposition}[Inward variation]\label{prop:inward}
		Let $\rho\in\PP$ and let $E\in\mathcal M_\rho$ have interior.
		Suppose that $S_\C(E)$-almost every $u$ is the unique outer unit
		normal at some point of $\bd E$. Then $c_\C(\rho)=1$.
		In particular, this holds if $E$ is smooth.
	\end{proposition}
	\begin{proof}
		Translate $E$ so that $rB^n\subset E\subset RB^n$ with $r>0$.
		For $0<t<r$ put
		\[
		E_{-t}=\{z:z+tB^n\subset E\},\qquad
		d_t=\frac{h_E-h_{E_{-t}}}{t}.
		\]
		The inclusions $(1-t/r)E\subset E_{-t}$ and $E_{-t}+tB^n\subset E$
		give $1\le d_t\le R/r$. Subtracting \eqref{eq:variation} for $E_{-t}$
		from the equality for $E$ yields
		\[
		1\le\rho(d_t)\le\frac{S_\C(E)(d_t)}{nV_\C(E[k+1])}.
		\]
		
		Let $u$ be the unique outer unit normal at $x\in\bd E$ and fix
		$\varepsilon>0$. For all sufficiently small $t>0$ we have
		\[
		h_E(v)-\langle x,v\rangle
		\ge t\big(1-(1+\varepsilon)\langle u,v\rangle\big)
		\qquad(v\in\Sph).
		\]
		Indeed, the right side is nonpositive in a neighbourhood of $u$,
		and the left side has a positive minimum on its complement.
		Thus $x-(1+\varepsilon)tu\in E_{-t}$ and $d_t(u)\le1+\varepsilon$.
		It follows that $d_t\to1$ almost everywhere with respect to $S_\C(E)$.
		Dominated convergence and \eqref{eq:scalar} give $1\le c_\C(\rho)\le1$.
	\end{proof}
	
	Proposition~\ref{prop:inward} is stronger than needed for Minkowski's
	existence theorem. It applies to every order $1\le k\le n-1$ and
	requires no smoothness of the reference bodies. In
	Corollary~\ref{wul:gap} we further weaken the hypothesis on the
	normal directions.
	
	For Minkowski's existence theorem
	and Berg's criterion for the Christoffel problem
	\cite{berg,firey} (see also \cite[Theorem~8.3.8]{sch}),  we introduce the following notation.
	Let $\Delta_S$ denote the Laplace--Beltrami operator on $\Sph$ with
	nonpositive spectrum and put $D=I+\Delta_S/(n-1)$. For a centered
	finite measure $\mu$ on $\Sph$, let $g_\mu$ be the unique distribution
	orthogonal to the coordinate functions satisfying
	\[
	Dg_\mu=\kappa_{n-1}\mu.
	\]
	On spherical harmonics of degree $\ell$, $D$ has multiplier
	$1-\ell(\ell+n-2)/(n-1)$. It vanishes only in degree one.
	Since $\mu$ annihilates the harmonics of degree one, inversion of
	the remaining multipliers defines $g_\mu$ by duality. See also \cite[Corollary~4.18 and
	Theorems~5.1--5.3]{berg}.
	
	\begin{corollary}[Minkowski and Berg]\label{cor:endpoints}
		Let $\rho\in\PP$ and let $E$ maximize $V_{k+1}$ on $\mathcal A_\rho$.
		\begin{enumerate}[ref=\thetheorem\textup{(\roman*)}]
			\item\label{cor:minkowski}
			For $k=n-1$, equality in \eqref{eq:ordinary} always holds.
			The body $(nV_n(E))^{-1/(n-1)}E$ has interior and is, up to
			translation, the unique convex body with surface area measure $\rho$.
			\item\label{cor:berg}
			For $k=1$, there exists $K\in\K$ with $\Psi_1(K,\cdot)=\rho$
			if and only if $g_\rho$ is a support function. In this case
			$g_\rho=h_E/V_1(E)$ after a suitable translation of $E$.
		\end{enumerate}
	\end{corollary}
	\begin{proof}
		\textup{(i)} For $k=n-1$, maximizing volume on $\mathcal A_\rho$
		is equivalent by dilation to Schneider's minimization of $\rho(h_L)/n$
		at unit volume \cite[Theorem~2.4.2]{schm}. For a related inward
		variation of facets see \cite[Theorem~1.3 and \S4.2]{hx}.
		
		Since $V_n(E)\ge V_n(B^n)>0$, $E$ has interior. Its surface area
		measure is the image of boundary area on the regular part of $\bd E$
		under the outer normal map \cite[\S4.2]{sch}. Hence
		Proposition~\ref{prop:inward} gives $c_{n-1}(\rho)=1$, which is
		the equality in \eqref{eq:ordinary} by \eqref{eq:steiner}.
		Theorem~\ref{thm:main} and Lemma~\ref{lem:linear} give the stated
		solution and its uniqueness up to translation.
		
		\textup{(ii)} We have, in the sense of distributions on $\Sph$,
		\begin{equation}\label{eq:christoffel}
			D h_K=\kappa_{n-1}\Psi_1(K,\cdot).
		\end{equation}
		Indeed, for smooth $h=h_K$ with $Q_h=\nabla_S^2h+hI\succ0$, the
		surface area measure of $B^n+tK$ has density $\det(I+tQ_h)$ with
		respect to $\HH^{n-1}$ \cite[\S\S2.5, 4.2]{sch}. 
		Comparing coefficients of $t$ gives $\operatorname{tr}Q_h/(n-1)
		=Dh$ as the density of $S_1(K,\cdot)$. Now apply \eqref{eq:normal} and
		approximate $h_K$ uniformly by smooth support functions with
		positive definite curvature matrices, using weak continuity
		of area measures and distributional continuity of $D$.

		By \eqref{eq:christoffel} and the description of the kernel of $D$,
		\[
		\Psi_1(K,\cdot)=\rho
		\quad\Longleftrightarrow\quad
		g_\rho=h_{K-x}\quad\text{for some }x\in\R^n.
		\]
		If a solution exists, Corollary~\ref{cor:ordinary} allows us to take
		$K=E/V_1(E)$. The positive width condition in \cite[Theorem~1.2]{hx}
		is equivalent to $K$ having interior.
	\end{proof}

	\section{Which weak solutions does the extremum select?}\label{sec:weak}
	
	The first variation \eqref{eq:variation} gives inequalities for all
	support functions. Xi \cite{xi} asks for equalities on a space of tests
	adapted to the competing body. To compare the two formulations we locate
	the directions in which the first variation allows the datum to differ
	from the mixed area measure. This also explains the geometric meaning
	of $1-c_\C(\rho)$.
	
	\subsection{The three solution concepts}
	Write $\mu=M\rho$ with $\rho\in\PP$ and $M>0$. We now give the definitions for
	data of arbitrary positive mass. We consider $K\in\K$ with
	$V_\C(K[k+1])>0$. By \cite[Thm.~5.1.8]{sch} this implies
	$\dim K\ge k+1$ and is equivalent to that condition if all references
	have interior, by the positivity criterion in Section~\ref{sec:references}. 
	
	We recall that $N(K,x)=\{v:\langle x,v\rangle=h_K(v)\}$
	for $x\in K$, and $N(K,G)=\bigcap_{x\in G}N(K,x)$ for a face $G$.
	We extend functions on the sphere to $\R^n$ by positive
	homogeneity of degree one, with value zero at $o$.
	
	Following Xi \cite[(1.4)]{xi}, we introduce the space of
	$k$-tangential functions
	\begin{equation}\label{weak:classes}
		\mathcal X_k(K)=
		\big\{f\in C(\Sph): f|_{N(K,x)}\text{ is linear whenever }
		\dim N(K,x)\le n-k\big\}.
	\end{equation}
	In Xi's notation this is $\mathcal F_k^S(K)$.
	The linear functional may depend on $x$. In particular,
	if $K$ is smooth, then $\mathcal X_k(K)=C(\Sph)$.
	
	\begin{definition}\label{weak:definition}
		Let $\alpha=S_\C(K)$.
		\begin{enumerate}
			\item $K$ is an \emph{exact solution} if $\alpha=\mu$ as measures.
			Exactness imposes no differentiability or interior assumption.
			\item $K$ is a \emph{variational solution} if
			\begin{equation}\label{weak:var}
				\alpha(h_L)\le\mu(h_L)\quad(L\in\K),\qquad \alpha(h_K)=\mu(h_K).
			\end{equation}
			\item $K$ is a \emph{weak solution in Xi's sense} if
			$\alpha(f)=\mu(f)$ for all $f\in\mathcal X_k(K)$. We use \emph{weak solution} in this sense.
		\end{enumerate}
	\end{definition}
	
	Translation and positive dilation preserve the normal cones, so the
	test class in \eqref{weak:classes} is unchanged. For all three
	notions, passing from $\rho$ to $M\rho$ therefore corresponds
	to dilation of the solution by $M^{1/k}$, by $k$-homogeneity of
	$S_\C$. Since $h_K$ belongs to
	$\mathcal X_k(K)$, all three conditions imply
	\begin{equation}\label{weak:scale}
		\mu(h_K)=nV_\C(K[k+1]).
	\end{equation}
	For a nonsingleton satisfying \eqref{weak:scale} the right side is
	positive by Lemma~\ref{lem:compact}. In particular, if $K=tE$ with
	$E$ feasible, then \eqref{weak:scale} becomes
	$Mt=nt^{k+1}V_\C(E[k+1])$.
	Up to translation we have
	\begin{equation}\label{weak:extremum}
		K\text{ is variational}\quad\Longleftrightarrow\quad
		K=\left(\frac{M}{nV_\C(E[k+1])}\right)^{1/k}E
		\quad\text{for some }E\in\mathcal M_\rho .
	\end{equation}
	Indeed \eqref{eq:variation} gives \eqref{weak:var} after this rescaling.
	Conversely translate $K$ to contain $o$ and put $E=K/\rho(h_K)$.
	Then \eqref{weak:scale} gives the stated factor and \eqref{weak:var}
	is precisely \eqref{eq:variation}, whose converse gives maximality.
	For any candidate $K$ of positive mixed volume, put
	$E=K/\rho(h_K)$ up to translation. Xi's objective becomes
	\[
	\log\mu(h_K)-\frac1{k+1}\log V_\C(K[k+1])
	=\log M-\frac1{k+1}\log V_\C(E[k+1]).
	\]
	His minimization and rescaling \cite[(3.6)--(3.7)]{xi} thus select
	exactly the bodies in \eqref{weak:extremum} when the references have
	interior.
	
	\subsection{Contact on normal cones}
	A kernel $q_u$ here is a family of finite positive measures on $\Sph$
	such that $u\mapsto q_u(A)$ is Borel for every Borel set $A$. The mass
	$|q_u|$ is allowed to vary.
	
	\begin{lemma}[Contact]\label{weak:contact}
		Suppose $\lambda,\gamma$ are finite positive measures on $\Sph$,
		$|\lambda|>0$, and $\lambda(h_L)\le\gamma(h_L)$ for every $L\in\K$.
		There is a kernel such that
		\begin{equation}\label{weak:kernel}
			\int q_u\dd\lambda(u)=\gamma,\qquad
			\int w\dd q_u(w)=u\quad\text{for }\lambda\text{-almost every }u .
		\end{equation}
		If equality holds at $L=K$, every such kernel satisfies
		\begin{equation}\label{weak:faces}
			F(K,u)\subseteq F(K,w)\quad(w\in\supp q_u)
			\quad\text{for }\lambda\text{-almost every }u.
		\end{equation}
	\end{lemma}
	\begin{proof}
		The kernel assertion is the spherical case of Schrott and Toneian
		\cite[Theorem~1.5]{st}. We give a direct proof by splitting first moments.
		The finite partitions below occur in Reshetnyak's notion of linear
		majorization \cite[\S2.1]{kut}.
		
		\emph{Finite splitting.}
		Write $m(\eta)=\int w\dd\eta(w)$. Given $v_1,\ldots,v_s\in\R^n$, we claim that
		\[
		\gamma=\sum_i\gamma_i,\quad \gamma_i\ge0,\quad m(\gamma_i)=v_i
		\quad\text{is possible if and only if}\quad
		\sum_i h_L(v_i)\le\gamma(h_L)\quad(L\in\K).
		\]
		Necessity follows from sublinearity. For sufficiency, the tuples
		$(m(\gamma_i))_i$ of all splittings form a compact convex set in
		$(\R^n)^s$ by weak compactness of positive measures of bounded mass
		on the sphere. Its support function at $x=(x_1,\ldots,x_s)$ is
		$\gamma(h_{L_x})$, where $L_x=\operatorname{conv}\{x_1,\ldots,x_s\}$.
		Indeed, assign each $w$ to the first index maximizing $\langle x_i,w\rangle$.
		This Borel assignment attains the upper bound. Since
		\[
		\sum_i\langle x_i,v_i\rangle\le\sum_i h_{L_x}(v_i)\le\gamma(h_{L_x}),
		\]
		the tuple $(v_i)_i$ belongs to the set, as claimed.
		
		\emph{Passage to a measure on the product.}
		Take finite Borel partitions of $\Sph$ with mesh tending to zero.
		For the cells $A$ of the $j$th partition with $\lambda(A)>0$ set
		$v_A=\int_A u\dd\lambda(u)$. Since
		$\sum_A h_L(v_A)\le\lambda(h_L)\le\gamma(h_L)$, we may split
		$\gamma$ into measures $\gamma_A$ with $m(\gamma_A)=v_A$. Put
		\[
		\pi_j=\sum_{\lambda(A)>0}
		\frac{\lambda\!\restriction A}{\lambda(A)}\otimes\gamma_A .
		\]
		Each $\pi_j$ has second marginal $\gamma$. By compactness, a
		subsequence converges weakly to a measure $\pi$ with the same second
		marginal. For every $f\in C(\Sph)$,
		\[
		\int f(u)w\dd\pi(u,w)=\int f(u)u\dd\lambda(u).
		\]
		Indeed, for $\pi_j$ the left side equals the right side with $f$
		replaced by its $\lambda$-average on each cell. The error tends to
		zero by uniform continuity. This equality of vector measures also
		holds for bounded Borel $f$.
		
		\emph{Recovery of the kernel.}
		The first marginal of $\pi$ need not be absolutely continuous with
		respect to $\lambda$. Choose a Borel $\lambda$-null set $N$ carrying
		its singular part. Write $\pi_0$ for the restriction of $\pi$ to
		$N^c\times\Sph$ and $\sigma$ for the second marginal of $\pi-\pi_0$.
		Taking $f=\mathbf1_N$ in the vector identity gives $m(\sigma)=o$.
		
		We disintegrate $\pi_0(\mathrm du,\mathrm dw)=\lambda(\mathrm du)Q_u(\mathrm dw)$
		as follows. Since the first marginal of $\pi_0$ is absolutely
		continuous with respect to $\lambda$, we may choose Borel
		Radon--Nikodym derivatives $u\mapsto Q_u(g)$ satisfying
		\[
		\int_A Q_u(g)\dd\lambda(u)=\int_{A\times\Sph}g(w)\dd\pi_0(u,w)
		\qquad(A\subseteq\Sph\text{ Borel})
		\]
		for $g$ in a countable dense rational vector subspace of $C(\Sph)$
		containing $1$. Outside one Borel null set these are rationally linear
		and positive in $g$, with $|Q_u(g)|\le Q_u(1)\|g\|_\infty$ and $Q_u(1)<\infty$.
		By continuity and the Riesz representation theorem they define
		finite positive measures $Q_u$. Set $Q_u=0$ on the null set.
		Uniform approximation extends the integral identity and measurability
		to every continuous $g$. Approximation of indicators of open sets
		from below and the monotone class theorem then give a Borel kernel
		and the asserted disintegration.
		
		The vector identity on $N^c$ implies $m(Q_u)=u$ for
		$\lambda$-almost every $u$, and $\int Q_u\dd\lambda(u)=\gamma-\sigma$.
		Thus $q_u=Q_u+\sigma/|\lambda|$ satisfies \eqref{weak:kernel}.
		This correction also occurs in \cite[proof of Proposition~3.12]{st}.
		
		\emph{Contact.}
		When equality holds at $K$, the correction is carried by directions orthogonal
		to $U_K$. Indeed, translate $K$ so that $o\in\operatorname{relint}K$.
		Then $0\le\sigma(h_K)\le\gamma(h_K)-\lambda(h_K)=0$, since
		$Q_u(h_K)\ge h_K(u)$ almost everywhere. Now $h_K$ vanishes precisely
		on $U_K^\perp$. In particular $\sigma=0$ if $K$ has interior.
		
		For any kernel satisfying \eqref{weak:kernel}, sublinearity gives $q_u(h_K)\ge h_K(u)$.
		At contact the integrals agree, so equality holds for $\lambda$-almost
		every $u$. For each such $u$ and every $x\in F(K,u)$ the nonnegative
		continuous function $w\mapsto h_K(w)-\langle x,w\rangle$ has zero
		$q_u$-integral. It vanishes on $\supp q_u$, proving \eqref{weak:faces}.
	\end{proof}
	
	\begin{proposition}[Weak tests and the deficit]\label{weak:tests}
		Let $K$ be variational, $\alpha=S_\C(K)$ and $c=c_\C(\rho)$.
		For every bounded Borel function $f$ on $\Sph$ whose extension is
		convex on the cones in \eqref{weak:classes},
		\begin{equation}\label{weak:ineq}
			\alpha(f)\le\mu(f).
		\end{equation}
		Equality holds on $\mathcal X_k(K)$. For any kernel in
		Lemma~\ref{weak:contact} for $\alpha,\mu$,
		\begin{equation}\label{weak:deficit}
			1-c=\frac1{2M}\int\!\!\int \|w-u\|^2\dd q_u(w)\dd\alpha(u).
		\end{equation}
	\end{proposition}
	\begin{proof}
		Apply van Handel and Wang \cite[Definition~1.7 and Theorem~1.8]{vw}
		to the mixed area measure with list $(K[k],\C)$, taking the sublist of
		the $k$ copies of $K$. Their sum is $kK$, whose normal cones are the
		corresponding cones of $K$. The conclusion is
		\begin{equation}\label{weak:cones}
			\dim N(K,F(K,u))\le n-k\quad\text{for }\alpha\text{-almost every }u .
		\end{equation}
		For $x$ in the relative interior of $F(K,u)$ this cone equals $N(K,x)$,
		since a linear functional maximized there is constant on the face.
		By \eqref{weak:faces} it contains $\supp q_u$. The moment identity
		implies $|q_u|\ge1$. Jensen's inequality for $q_u/|q_u|$ and homogeneity
		give $f(u)\le q_u(f)$, with equality for linear restrictions. Integrate
		to obtain \eqref{weak:ineq}. Finally
		$\int\|w-u\|^2\dd q_u(w)=2(|q_u|-1)$ by \eqref{weak:kernel}.
		Now use $\int|q_u|\dd\alpha(u)=M$ and $|\alpha|=Mc$ by
		\eqref{weak:extremum} and \eqref{eq:scalar}.
	\end{proof}
	
	Thus $c=1$ precisely when $q_u=\delta_u$ for $\alpha$-almost every $u$.
	The weak tests only record the first moment on the relevant cone.
	They are exactly the continuous tests for which both signs have convex
	restrictions there, since simultaneous convexity and concavity imply
	linearity by homogeneity.
	
	Xi's Theorem~A supplies a two-sided Wulff variation formula for this
	class. The preceding argument gives the weak existence assertion of
	his Theorem~B from \eqref{eq:variation} without Wulff differentiation.
	The additional one-sided inequalities of \cite[Theorem~5.4]{xi} apply
	to the normalized minimizer. They follow from \eqref{weak:ineq} for the
	nonnegative lower semicontinuous tests in \cite[(5.1)]{xi}, with
	boundedness understood on the sphere. Conversely, together with
	\eqref{weak:scale}, these inequalities imply \eqref{weak:var}, by
	translating arbitrary $L$ to contain $o$ and testing with its support
	function. Centering removes the translation.
	
	\subsection{Selection and comparison}
	The weak identities supply the scale in \eqref{weak:scale} even if
	the one-sided inequalities fail. On this scale the original maximum
	has a useful interpretation as a minimum.
	
	\begin{theorem}[Selection among weak solutions]\label{weak:selection}
		For $\mu=M\rho$ as above there is a variational solution, and
		\[
		\text{exact}\quad\Longrightarrow\quad\text{variational}
		\quad\Longrightarrow\quad\text{weak in Xi's sense}.
		\]
		The variational solutions are exactly the minimizers of $\mu(h_K)$
		among the weak solutions. More precisely, if $H$ is variational and $K$
		satisfies \eqref{weak:scale} with positive right side, then
		\begin{equation}\label{weak:comparison}
			S_\C(K)(h_H)
			\ \ge\ \mu(h_H)^{1/(k+1)}\,\mu(h_K)^{k/(k+1)}
			\ \ge\ \mu(h_H).
		\end{equation}
		Equality between the outer terms, or equality in the second inequality,
		is equivalent to $K$ being variational. All variational solutions have
		the same measure, and they are exact precisely when $c_\C(\rho)=1$.
		For smooth references they are unique up to translation.
	\end{theorem}
	\begin{proof}
		Existence and the assertions about the common measure, exactness and
		uniqueness follow from \eqref{weak:extremum}, Theorem~\ref{thm:main}
		and Lemma~\ref{lem:linear}. Exactness implies \eqref{weak:var} directly,
		and Proposition~\ref{weak:tests} gives the other implication.
		For $E=K/\rho(h_K)$ the scale identity gives
		\[
		V_\C(E[k+1])=\frac{M^{k+1}}{n\mu(h_K)^k}.
		\]
		After translation this body is feasible. Comparison with
		$H/\rho(h_H)$ proves $\mu(h_K)\ge\mu(h_H)$, with equality precisely
		for variational $K$ by \eqref{weak:extremum}. This proves the minimum
		assertion and the second inequality in \eqref{weak:comparison}.
		The first follows from \eqref{eq:mink} and \eqref{weak:scale}
		applied to both bodies. If $K$ is variational, testing
		\eqref{weak:var} with $L=H$ gives the reverse inequality between
		the outer terms. Conversely equality there entails equality in the
		second inequality.
	\end{proof}
	
	\subsection{Two consequences of contact}
	The deficit controls the distance between the two normalized measures,
	even if they are mutually singular. Contact also gives an identity on
	the boundary of the selected body.
	
	\begin{corollary}\label{weak:quant}
		Let $K$ be variational, $\alpha=S_\C(K)$, $\nu=\alpha/|\alpha|$ and
		$c=c_\C(\rho)$. For the quadratic Wasserstein distance on the sphere
		with Euclidean chord distance,
		\[
		W_2^2(\nu,\rho)\le 2(1-c^2)\le4(1-c).
		\]
		If $\mu\ll\HH^{n-1}\!\restriction\Sph$, then $F(K,u)$ is a singleton
		$\{X(u)\}$ almost everywhere for both $\mu$ and $\alpha$. For every
		bounded Borel $g:K\to\R$,
		\begin{equation}\label{weak:local}
			\int g(X(u))u\dd\alpha(u)=\int g(X(w))w\dd\mu(w).
		\end{equation}
	\end{corollary}
	\begin{proof}
		By definition $W_2^2$ is the infimum of $\int\|u-w\|^2\dd\pi(u,w)$
		over probability measures with the given marginals. Take $q_u$ in
		\eqref{weak:deficit}, write $a(u)=|q_u|\ge1$ almost everywhere, and put
		$\pi_0(\mathrm du,\mathrm dw)=c\,\nu(\mathrm du)q_u(\mathrm dw)/a(u)$.
		Its first marginal is $c\nu$, and its second marginal $\beta$ satisfies
		$\beta\le\rho$ by \eqref{weak:kernel}. Then
		$\pi=\pi_0+\nu\otimes(\rho-\beta)$ has marginals $\nu,\rho$.
		The product part integrates $\langle u,w\rangle$ to zero since $\nu$
		is centered. By the moment identity and Jensen's inequality,
		\[
		\int\langle u,w\rangle\dd\pi(u,w)
		=c\int a^{-1}\dd\nu\ge\frac{c}{\int a\dd\nu}=c^2.
		\]
		Use $\|u-w\|^2=2-2\langle u,w\rangle$.
		
		Under absolute continuity, differentiability almost everywhere of $h_K$
		and homogeneity give $F(K,w)=\{\nabla h_K(w)\}$ for $\mu$-almost every $w$.
		Define $X$ by this gradient, with a fixed value in $K$ elsewhere. This
		map is Borel by difference quotients. By \eqref{weak:kernel} and
		\eqref{weak:faces}, for $\alpha$-almost every $u$ we have
		$\varnothing\ne F(K,u)\subseteq\{X(w)\}$ for $q_u$-almost every $w$.
		As $|q_u|\ge1$, the face is a singleton and $X(u)=X(w)$ for these pairs.
		Integrating the moment identity against $g(X(u))\dd\alpha(u)$ proves
		\eqref{weak:local}.
	\end{proof}
	
	Equation \eqref{weak:local} is the integrated form of the vector
	identity indicated by Xi after \cite[Corollary~5.9, p.~31]{xi}.
	Under his hypotheses, inserting the two densities and disintegrating
	by the support point as in \cite[Theorem~4.1]{xi} gives the identity
	on almost every normal cone, since $g$ is arbitrary. The integrated
	form here needs only absolute continuity of the datum.
	For Borel $A\subseteq\bd K$, take $g(x)=x_j\mathbf1_A(x)$ in the $j$th
	component of \eqref{weak:local} and sum over $j$. The result is Xi's
	identity (5.12) for the two measures weighted by $h_K$ over normals at
	points of $A$, here without a boundedness assumption on the density.
	
	\subsection{What the weak identities miss}
	\begin{example}[A cube]\label{weak:cube}
		Take $n=3$, $k=1$ and $P=[-1,1]^3$. Each of its twelve edges gives a
		quarter circle $u(\theta)=a\cos\theta+b\sin\theta$, $0\le\theta\le\pi/2$,
		where $a,b$ are the adjacent unit facet normals. Let $\sigma,\eta,\tau$
		be the sums over all edges of the respective contributions
		\[
		\dd\theta,\qquad
		\sqrt2\,\delta_{(a+b)/\sqrt2},\qquad
		\delta_a+\delta_b .
		\]
		Each contribution has vector integral $a+b$, so the three measures
		agree on $\mathcal X_1(P)$. They are centered by symmetry and spanning
		since the edge bisectors, as well as the facet normals, span $\R^3$.
		By \eqref{eq:face} and \eqref{eq:normal}, $\sigma=S(P,B^3,\cdot)$ and
		$\tau=S(P,P,\cdot)$. Their masses satisfy
		$|\eta|=12\sqrt2<|\sigma|=6\pi<|\tau|=24$.
		
		For reference $B^3$ and datum $\tau$ the cube is variational. Indeed,
		integrating $h_L(u(\theta))\le h_L(a)\cos\theta+h_L(b)\sin\theta$ gives
		$\sigma(h_L)\le\tau(h_L)$ with equality for $L=P$. For the probability $\tau/24$ the corresponding variational
		solution is $P/24$, since $k=1$. As $(\tau/24)(h_P)=1$, $P$ is the maximizer up to
		translation. Thus
		$c_{(B^3)}(\tau/24)=|\sigma|/24=\pi/4$ and no exact solution exists.
		For datum $\eta$ the cube is weak for either reference $B^3$ or $P$, but in both
		cases $h_{B^3}=1$ violates the variational inequality.
		
		Even imposing equal mass on the weak identities does not suffice.
		With reference $B^3$, replace $\dd\theta$ on each arc by two atoms
		of mass $\pi/4$ at $\pi/4\pm\theta_0$, where
		$\cos\theta_0=2\sqrt2/\pi$ and $0<\theta_0<\pi/4$. The resulting
		measure $\beta$ has mass $6\pi$ and the same vector integral as $\sigma$
		on each arc, so $P$ is weak. Yet $\beta$ cannot equal $S(L,B^3,\cdot)$
		for any $L$. Its atoms are positive, whereas the mass of $\{u\}$ for
		$S(L,B^3,\cdot)$ is the planar mixed area of $F(L,u)$ and the singleton
		$F(B^3,u)$, by polarization of the surface area atom formula. This
		mixed area is zero.
	\end{example}
	
	\subsection{Weak solutions in prescribed subspaces}\label{flat:section}
	
	Xi \cite[Remark~3.6(3)]{xi} observes that different prescribed measures
	can have a common weak solution. We fix the measure $\mu$ and ask
	which subspaces occur as direction spaces of weak solutions.
	
	A weak solution $K$ of $S_\C(K)=\mu$ has \emph{direction space} $U$
	if $U$ is the linear subspace parallel to its affine hull, that is,
	\[
	U=\operatorname{span}\{x-y:x,y\in K\}.
	\]
	Equivalently, after translation, $K\subset U$ and $K$ has nonempty
	interior in $U$. The weak identities
	\[
	\int_{\Sph} f\dd S_\C(K)=\int_{\Sph} f\dd\mu
	\qquad(f\in\mathcal X_k(K))
	\]
	are still imposed on the ambient sphere $\Sph$. Recall that the
	tests $f$ are continuous on $\Sph$ and their positively one-homogeneous
	extensions are linear on each ambient normal cone $N(K,x)$ of dimension
	at most $n-k$.
	
	The positivity of $V_\C(K[k+1])$ for a weak solution implies
	$\dim K\ge k+1$ by the mixed volume positivity criterion. In this
	smallest dimension the weak identities reduce to the ordinary
	Minkowski problem in $U$ for a weighted projection of $\mu$.
	
	For a linear subspace $U$ of dimension $j$ with $k+1\le j\le n$
	let $P_U$ be the orthogonal projection onto $U$ and put $S(U)=U\cap\Sph$.
	For a finite positive measure $\eta$ on $\Sph$ define the measure
	$\eta_U$ on $S(U)$ by
	\begin{equation}\label{flat:projection}
		\eta_U(g)=\int_{\Sph}g(P_Uu)\dd\eta(u)
		\qquad(g\in C(S(U))),
	\end{equation}
	where $g$ is extended to $U$ by positive homogeneity of degree one,
	with $g(o)=0$. Thus $u$ contributes in the direction
	$P_Uu/\|P_Uu\|$ with weight $\|P_Uu\|$ if $P_Uu\ne o$. Directions
	in $U^\perp$ contribute nothing.
	The measure $\mu_U$ is centered by \eqref{flat:projection} applied to
	linear functions. Its support spans $U$, since for every $v\in U$
	with $v\ne o$,
	\[
	\int_{S(U)}|\langle v,w\rangle|\dd\mu_U(w)
	=\int_{\Sph}|\langle v,u\rangle|\dd\mu(u)>0 .
	\]
	
	\begin{theorem}[Weak solutions of dimension $k+1$]\label{flat:theorem}
		Let $1\le k\le n-2$, $V_\C(B^n[k+1])>0$ and $\mu(1)>0$ with
		$\mu/\mu(1)\in\PP$. For each $(k+1)$-dimensional subspace $U$ put
		\[
		a_U=\frac{V_{U^\perp}(\C|U^\perp)}{\binom{n-1}{k}} .
		\]
		A weak solution with direction space $U$ exists if and only if
		$a_U>0$. In that case it is unique up to translation among such
		solutions and, after translation into $U$, is characterized by
		\begin{equation}\label{flat:minkowski}
			a_U S_U(K[k],\cdot)=\mu_U ,
		\end{equation}
		where $S_U(K[k],\cdot)$ is the surface area measure of $K$ in $U$.
		
		The planes with $a_U>0$ form a nonempty open subset of the Grassmannian
		of $(k+1)$-planes in $\R^n$. If all reference bodies have interior,
		every such plane occurs. Consequently, for each $\mu$ as above there
		is a continuum of translation classes of weak solutions.
	\end{theorem}
	
	The reduction to a problem in $U$ extends beyond the smallest
	dimension. Write $N_U(K,x)$ for the normal cone relative to $U$.
	Let $\mathcal X_k^U(K)$ consist of those $g\in C(S(U))$ whose
	positively one-homogeneous extensions are linear on $N_U(K,x)$
	whenever $\dim N_U(K,x)\le j-k$, where $j=\dim U$. We denote
	the ordinary $k$th area measure within $U$ by $S_k^U(K,\cdot)$,
	in the mixed-volume normalization of \eqref{eq:normal}.
	
	\begin{auxlemma}[Projection of the weak identities]\label{flat:principle}
		Let $k+1\le j\le n$, let $K\subset U$ have interior in the $j$-plane
		$U$ and suppose $V_\C(K[k+1])>0$. Put $\alpha=S_\C(K)$.
		Then
		\[
		K\text{ is weak for }\mu\text{ in }\R^n
		\quad\Longleftrightarrow\quad
		\alpha_U(g)=\mu_U(g)\qquad(g\in\mathcal X_k^U(K)).
		\]
		For ball references one has
		\begin{equation}\label{flat:ordinary}
			\alpha_U=
			\frac{\kappa_{n-1-k}\binom{j-1}{k}}
			{\kappa_{j-1-k}\binom{n-1}{k}}\,
			S_k^U(K,\cdot).
		\end{equation}
	\end{auxlemma}
	\begin{proof}
		For each $x\in K$,
		\[
		N(K,x)=N_U(K,x)+U^\perp,\qquad
		\dim N(K,x)\le n-k\ \Longleftrightarrow\ \dim N_U(K,x)\le j-k .
		\]
		Thus $g\circ P_U$ belongs to $\mathcal X_k(K)$ for
		$g\in\mathcal X_k^U(K)$, which proves necessity.
		
		Conversely, let $D$ be the closure in $S(U)$ of the union of
		$N_U(K,x)\cap S(U)$ over all $x\in K$ with $\dim N_U(K,x)\le j-k$.
		By \eqref{weak:cones} and the cone decomposition above, $\alpha_U$
		is carried by $D$. This set is nonempty since
		$\alpha_U(h_K|_{S(U)})=nV_\C(K[k+1])>0$. The distance to $D$ on
		$S(U)$ is a relative weak test, as it vanishes on all these spherical
		sections. The projected identities imply that $\mu_U$ is also carried
		by $D$.
		
		Take $f\in\mathcal X_k(K)$. At a relative interior point of $K$
		the ambient normal cone is $U^\perp$, so $f$ is linear there.
		After subtracting a linear function, which integrates to zero against
		both centered measures, we may assume that $f$ vanishes on $U^\perp$.
		Then $g=f|_{S(U)}$ belongs to $\mathcal X_k^U(K)$, and linearity on
		the ambient cones followed by continuity gives
		\[
		f(rv+w)=r g(v)\qquad(v\in D,\ r\ge0,\ w\in U^\perp).
		\]
		The weight in \eqref{flat:projection} is strictly positive wherever
		$P_Uu\ne o$. Hence $f(u)=g(P_Uu)$ almost everywhere for both
		$\alpha$ and $\mu$, including on $U^\perp$. We conclude that
		$\alpha(f)=\alpha_U(g)=\mu_U(g)=\mu(f)$.
		
		Finally take ball references and $L\in\K$ contained in $U$. Then
		$h_L(u)=h_L(P_Uu)$, so \eqref{eq:mixed} and \eqref{eq:steiner} give
		\[
		\alpha_U(h_L|_{S(U)})
		=\frac{(k+1)\kappa_{n-1-k}}{\binom{n-1}{k}}\,
		V_{k+1}(K[k],L).
		\]
		Testing $S_k^U(K,\cdot)$ gives the same formula with $n$ replaced
		by $j$. Indeed $V_{k+1}(K[k],L)$ is independent of the ambient
		space by polarization of the corresponding fact for intrinsic
		volumes recalled in the proof of Proposition~\ref{prop:dimension}.
		Since support functions determine measures by Lemma~\ref{lem:dom}
		in $U$, this proves \eqref{flat:ordinary}.
	\end{proof}
	
	\begin{proof}[Proof of Theorem~\ref{flat:theorem}]
		Let $\dim U=k+1$ and $K\subset U$ have interior in $U$. Put $\alpha=S_\C(K)$.
		For every $L\in\K$ contained in $U$ we have $h_L(u)=h_L(P_Uu)$.
		The mixed volume product formula \eqref{eq:factor} gives
		\[
		\alpha_U(h_L|_{S(U)})=nV_\C(K[k],L)
		=(k+1)a_U V_U(K[k],L).
		\]
		Here $n/\binom n{k+1}=(k+1)/\binom{n-1}k$. Since support functions
		determine measures by Lemma~\ref{lem:dom} applied in $U$, we obtain
		\[
		\alpha_U=a_U S_U(K[k],\cdot),\qquad
		V_\C(K[k+1])=\frac{k+1}{n}\,a_U\HH^{k+1}(K),
		\]
		the second identity by taking $L=K$.
		
		Thus positive mixed volume is equivalent to $a_U>0$.
		In this dimension $\mathcal X_k^U(K)=C(S(U))$, since a relative
		normal cone of dimension at most one is either $\{o\}$ or a ray.
		For $a_U>0$, Lemma~\ref{flat:principle} therefore identifies the
		weak equations with $\alpha_U=\mu_U$, precisely \eqref{flat:minkowski}.
		
		Since $\mu_U$ is centered and spanning, Corollary~\ref{cor:minkowski}
		in $U$ and homogeneity give a solution of \eqref{flat:minkowski} with
		interior in $U$, unique up to translation in $U$.
		
		The function $U\mapsto a_U$ is continuous by continuity of mixed
		volumes, identifying nearby orthogonal complements by rotations
		tending to the identity. By the mixed volume positivity criterion
		applied to $V_\C(B^n[k+1])>0$, we may choose one segment in each
		reference body so that their directions are linearly independent.
		Let $W$ be the span of these $n-1-k$ directions and take $U=W^\perp$.
		Projection onto $W$ preserves the segment directions and lengths.
		Thus the projected reference bodies have positive mixed volume in
		$W$, so $a_U>0$. If all reference bodies have interior, every
		projection onto $U^\perp$ has interior there and $a_U>0$ for every $U$.
		Since $0<k+1<n$, any nonempty open set in this Grassmannian contains
		a continuum of planes. Distinct direction spaces give distinct
		translation classes.
	\end{proof}
	
	For smooth reference bodies, at most one of these translation classes
	is variational by Lemma~\ref{lem:linear} and
	Theorem~\ref{weak:selection}. The same conclusion holds under
	the hypotheses and tests of Theorem~\ref{xi:density}, since
	then every variational solution is exact and the exact solution
	is unique up to translation. If, in addition, all the projected
	densities are strictly positive, none of these classes can be variational or
	exact, since the solution then has interior. When zeros are
	allowed, a class of dimension $k+1$ can furnish the unique exact
	solution, as Examples~\ref{xi:disk} and~\ref{xi:analytic} show.
	Corollary~\ref{xi:flatcriterion} gives a finite test for deciding
	whether a prescribed $(k+1)$-plane is its direction space.
	
	\emph{Example.}
	Take ball references and $\mu=\HH^{n-1}\!\restriction\Sph$.
	The unit ball is exact. In every $j$-plane $U$ with $k+1\le j<n$
	there is also a weak solution which is a ball in $U$ of radius $R$
	given by
	\[
	R^k=\frac{\kappa_{n-1}}{\kappa_{j-1}}\,
	\frac{\kappa_{j-1-k}\binom{n-1}k}
	{\kappa_{n-1-k}\binom{j-1}k}.
	\]
	Indeed $\mu(S(U))=0$, but $\mu_U$ is rotation invariant in $U$ and
	equals $(\kappa_{n-1}/\kappa_{j-1})\HH^{j-1}\!\restriction S(U)$.
	To obtain the factor, test with $|\langle v,\cdot\rangle|$ for a
	unit vector $v\in U$. Its integrals over the unit spheres in $\R^n$
	and $U$ are twice the volumes of the respective unit equatorial balls
	by orthogonal projection of the two hemispheres. With the stated
	radius, \eqref{flat:ordinary} gives $\alpha_U=\mu_U$, so
	Lemma~\ref{flat:principle} applies. For instance, when $n=3$ and $k=1$,
	every plane through the origin contains a disk of radius $\pi/2$
	which is weak for the original problem in $\R^3$.
	
	For ball references, Theorem~\ref{gen:weak}\textup{(ii), (iii)}
	will give weak solutions in all dimensions from $k+1$ to $n$ for
	generic $\rho\in\PP$, without any symmetry assumption.
	
	\section{Comparison inequalities and the criterion of Hu and Xiong}\label{sec:comparison}
	
	The facet construction of Hu and Xiong \cite[Theorem~1.1]{hx}
	expresses a condition on an unknown maximizer entirely in terms of
	the datum. They split the measure among the facets of a simple
	polytope and compare two mean distances. They also show that one may
	restrict attention to rational defining inequalities and constant
	proportions on each normal cell \cite[\S4.1, Steps~2--4]{hx}.
	Their proof constructs a sequence of splittings from a maximizer for
	which the relative distance tends to zero and the multipliers converge
	to the mass ratio.
	
	We begin with a comparison between two arbitrary convex sets for
	fixed mixed references. The deficit in this comparison controls the
	difference between their normalized mixed area measures. As a result,
	\emph{every} sequence of splittings for which the relative distance
	tends to zero recovers both the scalar and the normalized measure of
	a maximizer, even for insoluble data.
	We then compare two distinct sharpness assertions, one for the
	inequality of \cite[(4.1)]{hx} and one for the quadratic bound in (C3).
	
	\subsection{Comparison on support functions}
	Throughout this section $\rho$ is a centered spanning probability measure and $V_\C(B^n[k+1])>0$. Write
	$\ell(L)=\rho(h_L)$. For any $P\in\K$ with $V_\C(P[k+1])>0$, put
	\[
	\nu_P=\frac{S(P[k],\C,\cdot)}{nV(P[k],B^n,\C)},\qquad
	H_P=\nu_P(h_P)=\frac{V_\C(P[k],P)}{V_\C(P[k],B^n)},\qquad
	r_P=\frac{H_P}{\ell(P)} .
	\]
	The denominator $V_\C(P[k],B^n)$ is positive by containment of $P$ in a dilate of $B^n$ up to
	translation. The probability measure $\nu_P$ is centered and may fail to span. Define
	\begin{equation}\label{cmp:factor}
		b_\rho(P)=\inf_{\substack{L\in\K\\ \nu_P(h_L)>0}}
		\frac{\ell(L)}{\nu_P(h_L)}.
	\end{equation}
	This is the largest $b\ge0$ such that $b\nu_P(h_L)\le\ell(L)$ for all $L\in\K$. Indeed, both
	functionals are translation invariant and nonnegative. Taking $L=B^n$ gives $b_\rho(P)\le1$.
	
	\begin{lemma}\label{cmp:continuous}
		The infimum in \eqref{cmp:factor} is positive and attained. The map $(\rho,P)\mapsto b_\rho(P)$ is
		continuous for weak convergence of the measures and Hausdorff convergence of the convex sets on
		the indicated domain.
	\end{lemma}
	\begin{proof}
		Translation and homogeneity give
		\[
		b_\rho(P)^{-1}=\max_{L\in\mathcal L}\frac{\nu_P(h_L)}{\ell(L)},\qquad
		\mathcal L=\{L\in\K:o\in L,\ \diam L=1\}.
		\]
		The denominator is bounded away from zero by Lemma~\ref{lem:compact}. The family $\mathcal L$ is
		compact by Blaschke's selection theorem, and the maximum is at least one by $L=B^n/2$. Thus a
		maximizing set attains the original infimum. The support functions form a compact family in
		$C(\Sph)$. Integrals against weakly convergent probabilities converge uniformly on this family, as
		is seen by taking a finite uniform $\varepsilon$-net. Apply this to both measures, using weak
		continuity of $P\mapsto\nu_P$. The denominators remain bounded away from zero, so the maxima
		converge.
	\end{proof}
	
	For centered probability measures $\mu,\nu$ on $\Sph$ put
	\[
	d_{\mathrm s}(\mu,\nu)=\max_{L\in\K,\ L\subset B^n}
	|\mu(h_L)-\nu(h_L)|.
	\]
	This measures the largest error on support functions of bodies in the
	unit ball. The maximum exists by Blaschke selection. Lemma~\ref{lem:dom}
	and dilation show that the distance separates measures. It induces
	the weak topology. Indeed weak convergence is uniform on the compact
	family of tests, as in Lemma~\ref{cmp:continuous}, and the space of
	centered probabilities is weakly compact.
	
	The comparison below results from replacing one argument of a mixed
	area measure at a time. We first isolate the estimate for one replacement.
	In the application $x$ and $y$ will be positive multiples of support
	functions. The difference $x-y$ is taken pointwise in the vector space of
	functions. In particular $h_E-h_H$ need not be a support function, whereas
	$h_{E+(-H)}(u)=h_E(u)+h_H(-u)$.
	
	\begin{auxlemma}[One-step estimate]\label{cmp:lemma}
		Let $Q$ be a symmetric bilinear form on a real vector space.
		Suppose $Q(b,b)=1$ and $Q(u,u)\le0$ whenever $Q(u,b)=0$.
		Let $x,y,z$ satisfy
		\[
		\begin{gathered}
			Q(x,b)=Q(y,b)=1,\qquad Q(x,y)>0,\qquad Q(x,x),Q(y,y),Q(z,z)\ge0,\\
			0\le Q(x,z),Q(y,z),Q(b,z)\le1 .
		\end{gathered}
		\]
		Then
		\[
		\big(Q(x,z)-Q(y,z)\big)^2
		\le \big(Q(b,z)-Q(z,z)\big)
		\left(2-\frac{Q(x,x)+Q(y,y)}{Q(x,y)}\right).
		\]
		Both factors on the right are nonnegative and the first is at most one.
	\end{auxlemma}
	\begin{proof}
		Subtracting $Q(u,b)b$ from $u$ shows that
		$G(u,v)=Q(u,b)Q(v,b)-Q(u,v)$ is positive semidefinite. Thus
		\[
		\big(Q(u,z)-Q(u,b)Q(b,z)\big)^2
		\le \big(Q(u,b)^2-Q(u,u)\big)\big(Q(b,z)^2-Q(z,z)\big).
		\]
		In particular $0\le Q(z,z)\le Q(b,z)^2\le Q(b,z)\le1$.
		Apply this Cauchy--Schwarz inequality to the half-difference
		$d=(x-y)/2$ and the midpoint $m=(x+y)/2$. Since $Q(d,b)=0$ and
		$Q(m,b)=1$, writing $t=Q(b,z)$ gives
		\[
		\begin{aligned}
			Q(d,z)^2&\le -Q(d,d)G(z,z),\\
			Q(m,m)G(z,z)&\le G(z,z)-\big(Q(m,z)-t\big)^2 .
		\end{aligned}
		\]
		The bounds $0\le Q(m,z)\pm Q(d,z)\le1$ imply that $Q(d,z)^2$ is
		at most both $Q(m,z)^2$ and $(1-Q(m,z))^2$. Hence
		\[
		\begin{aligned}
			Q(d,z)^2&\le(1-t)Q(m,z)^2+t\big(1-Q(m,z)\big)^2\\
			&=\big(Q(m,z)-t\big)^2+t(1-t).
		\end{aligned}
		\]
		Adding this to the estimate for $m$ cancels the square and gives
		\[
		Q(m,m)G(z,z)+Q(d,z)^2\le t-Q(z,z).
		\]
		Multiply the estimate for $d$ by $Q(m,m)>0$ and use $-Q(d,d)\ge0$ to obtain
		\[
		\big(Q(m,m)-Q(d,d)\big)Q(d,z)^2
		\le -Q(d,d)\big(t-Q(z,z)\big).
		\]
		Now $Q(m,m)-Q(d,d)=Q(x,y)$ and
		$-4Q(d,d)=2Q(x,y)-Q(x,x)-Q(y,y)\ge0$. This proves the assertion.
	\end{proof}
	
	For the mixed-volume form on support functions the Cauchy--Schwarz
	inequality for $G$ is the three-body determinant inequality of
	Minkowski \cite[Theorem~1.2 and the following paragraph]{vh}.
	For differences of support functions it is recorded explicitly in
	\cite[Lemma~2.8(2), (2.1)]{xz}. The lemma combines two applications
	of this inequality with the order bounds on the test. This is what
	allows the first factor to be independent of $x$ and $y$.
	
	\begin{proposition}[Stability of the two-body inequality]\label{cmp:twobody}
		If $V_\C(E[k+1]),V_\C(H[k+1])>0$, then
		\begin{equation}\label{cmp:two}
			\left(\frac{\nu_H(h_H)}{\nu_E(h_H)}\right)^{1/k}
			+\left(\frac{\nu_E(h_E)}{\nu_H(h_E)}\right)^{1/k}
			+\frac{d_{\mathrm s}(\nu_E,\nu_H)^2}{k^2}\le 2.
		\end{equation}
		Equality holds exactly when $\nu_E=\nu_H$. For ball references this is equivalent to positive
		homothety, meaning $H=x+tE$ for some $x\in\R^n$, $t>0$.
	\end{proposition}
	\begin{proof}
		Write $B=B^n$. Replace one copy of $E$ at a time by $H$. Let $\mu_i$ be the
		probability obtained by normalizing $S(H[i],E[k-i],\C,\cdot)$,
		$0\le i\le k$. Thus $\mu_0=\nu_E$ and $\mu_k=\nu_H$.
		For $0\le i<k$ fix the last arguments and put
		\[
		Q(U,W)=\frac{V_\C(U,W,H[i],E[k-1-i])}
		{V_\C(B,B,H[i],E[k-1-i])}.
		\]
		All mixed volumes of $k+1$ copies of $E$ and $H$ with $\C$ are
		positive by Aleksandrov--Fenchel interpolation. Replacing any of
		these copies by $B$ preserves positivity by comparison with dilates
		of $B$ and translation invariance.
		
		We identify each body with its support function in $Q$ and extend
		bilinearly to differences as in Section~\ref{sec:propagation}. 
		By \cite[Lemma~3.11(c)]{svh}, we have $Q(u,u)\leq 0$ whenever
		$Q(u,h_{B^n})=0$.
		For $L\subset B$ take
		\[
		b=h_B,\quad z=h_L,\quad x=\frac{h_E}{Q(E,B)},\quad
		y=\frac{h_H}{Q(H,B)} .
		\]
		Monotonicity gives the upper bounds in Lemma~\ref{cmp:lemma}. By the mixed area
		measure formula, $Q(x,z)=\mu_i(h_L)$ and $Q(y,z)=\mu_{i+1}(h_L)$.
		The same identities hold for any test body, whence
		\[
		\frac{Q(y,y)}{Q(x,y)}=\frac{\mu_{i+1}(h_H)}{\mu_i(h_H)},\qquad
		\frac{Q(x,x)}{Q(x,y)}=\frac{\mu_i(h_E)}{\mu_{i+1}(h_E)} .
		\]
		In fact $Q(B,L)-Q(L,L)<1$. If $Q(B,L)=1$, the functionals
		$Q(\cdot,L)\le Q(\cdot,B)$ on support functions have equal mass.
		By Lemma~\ref{lem:dom} they agree, so $Q(L,L)=Q(L,B)=1$.
		Dropping the first factor in the lemma therefore gives
		\begin{equation}\label{cmp:step}
			\big(\mu_{i+1}(h_L)-\mu_i(h_L)\big)^2\le
			2-\frac{\mu_{i+1}(h_H)}{\mu_i(h_H)}
			-\frac{\mu_i(h_E)}{\mu_{i+1}(h_E)},
		\end{equation}
		strictly when the left side is positive.
		
		Average \eqref{cmp:step} over $0\le i<k$. Jensen's inequality for $s\mapsto s^2$
		and the telescoping sum give
		\[
		\frac{|\nu_H(h_L)-\nu_E(h_L)|^2}{k^2}
		\le\frac1k\sum_{i=0}^{k-1}|\mu_{i+1}(h_L)-\mu_i(h_L)|^2 .
		\]
		For each of the two subtracted terms the arithmetic mean is at
		least the geometric mean. The two products telescope in opposite directions.
		\[
		\begin{aligned}
			\frac1k\sum_{i=0}^{k-1}\frac{\mu_{i+1}(h_H)}{\mu_i(h_H)}
			&\ge\left(\prod_{i=0}^{k-1}\frac{\mu_{i+1}(h_H)}{\mu_i(h_H)}\right)^{1/k}
			=\left(\frac{\nu_H(h_H)}{\nu_E(h_H)}\right)^{1/k},\\
			\frac1k\sum_{i=0}^{k-1}\frac{\mu_i(h_E)}{\mu_{i+1}(h_E)}
			&\ge\left(\prod_{i=0}^{k-1}\frac{\mu_i(h_E)}{\mu_{i+1}(h_E)}\right)^{1/k}
			=\left(\frac{\nu_E(h_E)}{\nu_H(h_E)}\right)^{1/k}.
		\end{aligned}
		\]
		
		Subtracting these lower bounds from two gives \eqref{cmp:two}
		upon choosing $L$ attaining $d_{\mathrm s}(\nu_E,\nu_H)$. If this
		distance is positive, at least one step in \eqref{cmp:step} is
		strict. Conversely, if $\nu_E=\nu_H$, both endpoint ratios equal one.
		For ball references the bodies have dimension at least $k+1$, so
		their normalized measures span by Proposition~\ref{prop:dimension}.
		Corollary~\ref{cor:ordinary} after dilation to unit mass gives the
		homothety assertion.
	\end{proof}
	
	We now apply the two-body inequality to obtain a quantitative
	version of \eqref{eq:trial}. Let $E$ be a maximizer and $H$
	a feasible trial body of positive value. With $q$ and $t$
	as in \eqref{eq:trial} and $c=c_\C(\rho)$, we obtain

	\begin{equation}\label{cmp:trial}
		\left(1-\left(\frac cq\right)^{1/k}\right)^2+
		\left(\frac cq\right)^{1/k}\frac{d_{\mathrm s}(\nu_E,\nu_H)^2}{k^2}
		\le 1-t^{1/k}.
	\end{equation}
	Equality here or in \eqref{eq:trial} holds precisely when $H$ maximizes.
	
	Indeed the first variation gives $V_\C(H,E[k])\le V_\C(E[k+1])$.
	By log-concavity the positive terms $T_i=V_\C(H[i],E[k+1-i])$,
	$0\le i\le k+1$, are therefore nonincreasing. Hence
	\[
	\frac{\nu_H(h_H)}{\nu_E(h_H)}=\frac{cT_0}{qT_1}\ge\frac cq,
	\qquad
	\frac{\nu_E(h_E)}{\nu_H(h_E)}=\frac{qT_{k+1}}{cT_k}\ge\frac{qt}c .
	\]
	Substituting these lower bounds into \eqref{cmp:two}, multiplying
	by $(c/q)^{1/k}$ and completing the square yields
	\eqref{cmp:trial}, from which \eqref{eq:trial} follows immediately.
	Equality in either estimate implies equality in \eqref{cmp:two}
	and in both bounds above. By Proposition~\ref{cmp:twobody},
	we then have $\nu_E=\nu_H$, so that $c/q=qt/c=1$ and hence
	$t=1$. Conversely, if $t=1$, equality follows immediately from
	\eqref{cmp:trial}. Thus equality in either estimate characterizes
	maximality of $H$, whereas solvability requires the additional
	condition $c=1$.
	
	Here is one way of obtaining bounds using only finitely many trial
	polytopes at each stage. Fix $a>0$. Cover the ball of radius
	$2/\lambda_{\min}(T_\rho)$ about $o$ by finitely many closed grid
	cubes of diameter at most $a$. Form the convex hulls $P$ of $o$ and
	subsets of their vertices, discarding singletons. Among the feasible
	bodies $P/\ell(P)$ choose one, $H$, of largest objective value.
	By Lemma~\ref{lem:compact} the cubes cover $E$. Taking the vertices
	of all cubes meeting $E$ gives a competitor before normalization
	with $E\subset P\subset E+aB^n$, so $\ell(P)\le1+a$. By monotonicity,
	\[
	V_\C(H[k+1])\ge\frac{V_\C(P[k+1])}{\ell(P)^{k+1}}
	\ge\frac{V_\C(E[k+1])}{(1+a)^{k+1}}.
	\]
	Thus $t\ge(1+a)^{-(k+1)}$. With $q$ evaluated at $H$, \eqref{eq:trial} gives
	\[
	q(1-\varepsilon_a)^k\le c_\C(\rho)\le q(1+\varepsilon_a)^k,
	\qquad \varepsilon_a=\sqrt{1-(1+a)^{-(k+1)/k}} .
	\]
	Since $0<c_\C(\rho)\le1$ and $\varepsilon_a\to0$, both endpoints
	converge to $c_\C(\rho)$. If $c_\C(\rho)<1$, the upper endpoint is
	eventually less than one. This construction presupposes evaluation
	of the constraint and mixed volumes. The number of trials can be
	large, and the argument gives no fixed bound on the number of vertices
	as $a$ tends to zero.
	
	\begin{theorem}[Comparison criterion]\label{cmp:criterion}
		Let $c=c_\C(\rho)$ be given by \eqref{eq:scalar}. For all $P\in\K$ with $V_\C(P[k+1])>0$,
		\begin{equation}\label{cmp:scaled}
			(c\,r_P)^{1/k}+\big(b_\rho(P)/c\big)^{1/k}\le2 .
		\end{equation}
		In particular the mixed equation is solvable if and only if
		\begin{equation}\label{cmp:test}
			r_P^{1/k}+ b_\rho(P)^{1/k}\le2
			\qquad\text{for all such } P.
		\end{equation}
		For solvable data equality in \eqref{cmp:test} holds exactly when $\nu_P=\rho$.
	\end{theorem}
	\begin{proof}
		At a maximizer $E$, \eqref{eq:domination} gives $c\nu_E(h_L)\le\ell(L)$ with equality for $L=E$. Hence
		\[
		c r_P\le\frac{\nu_P(h_P)}{\nu_E(h_P)},\qquad
		\frac{b_\rho(P)}c\le\frac{\nu_E(h_E)}{\nu_P(h_E)} .
		\]
		Here the second inequality uses $L=E$ in \eqref{cmp:factor}. Proposition~\ref{cmp:twobody} gives
		\eqref{cmp:scaled}. For solvable data $c=1$ and $\nu_E=\rho$ by Theorem~\ref{thm:main}. Equality
		therefore requires $\nu_P=\rho$, which also suffices. Conversely $b_\rho(E)=c$ and $r_E=1/c$. At
		$P=E$ the excess over two in \eqref{cmp:test} is
		\[
		c^{-1/k}+c^{1/k}-2=\frac{(1-c^{1/k})^2}{c^{1/k}}.
		\]
		Thus \eqref{cmp:test} forces $c=1$.
	\end{proof}
	
	By continuity we may restrict $P$ in \eqref{cmp:test} to polytopes with rational vertices.
	Likewise, the reciprocal of \eqref{cmp:factor} is the supremum of $\nu_P(h_L)/\ell(L)$ over
	nonsingleton rational polytopes $L$. Indeed such polytopes approximate each nonsingleton compact
	convex set by taking convex hulls of rational approximations to finite nets.
	
	\subsection{Splitting a measure among the facets}
	Let $P$ be a full-dimensional simple polytope, so exactly $n$ facets meet at every vertex. Then
	$V_\C(P[k+1])>0$ by the inclusion of a translated ball. Denote the facets by $F_1,\ldots,F_m$ and their
	outer unit normals by $u_1,\ldots,u_m$. For each nonempty proper face $F$ let $N_F$ be the set of
	unit directions exposing exactly $F$. These relatively open spherical cells partition $\Sph$. On
	$N_F$ write
	\[
	u=\sum_{j=1}^m a_j(u)u_j,\qquad
	a_j(u)\ge0,\qquad a_j(u)=0\ \text{if } F\not\subset F_j.
	\]
	The coefficients are unique since the incident normals generate the normal cone and are part of a
	basis at any vertex of $F$. They are linear on each cone, hence bounded and Borel on the sphere.
	As in \cite[(1.5)]{hx}, now with mixed reference bodies, define
	\[
	\beta_j=\int a_j\dd\nu_P,\qquad
	\gamma_P=\sum_{j=1}^m\beta_j\delta_{u_j}.
	\]
	The measure $\gamma_P$ is centered by the resolution of $u$. By sublinearity and the linearity of
	$h_P$ on every normal cone,
	\begin{equation}\label{cmp:gamma}
		\gamma_P(h_L)\ge\nu_P(h_L)\quad(L\in\K),
		\qquad \gamma_P(h_P)=H_P.
	\end{equation}
	
	Call $\lambda\ge0$ \emph{admissible} for $P$ if there exist nonnegative measures $\rho_j$ such that
	\begin{equation}\label{cmp:splitting}
		\sum_{j=1}^m\rho_j=\rho,\qquad
		\int u\dd\rho_j(u)=\lambda\beta_j u_j\quad(1\le j\le m).
	\end{equation}
	An atom may be divided between several parts. For $x\in P$, the distance to the supporting
	hyperplane with outer normal $u$ is $h_P(u)-\langle x,u\rangle$. Its integral against $\rho$ is
	$\ell(P)$ by centering. For any $x_j\in F_j$, \eqref{cmp:splitting} gives
	\begin{equation}\label{cmp:distance}
		\delta:=\frac{\sum_j\int \big(h_P(u)-\langle x_j,u\rangle\big)\dd\rho_j(u)}{\ell(P)}
		=\frac{\ell(P)-\lambda\sum_j\beta_j h_P(u_j)}{\ell(P)}
		=1-\lambda r_P .
	\end{equation}
	
	\begin{proposition}[Weak tests and facet moments]\label{cmp:xi}
		Let $P$ be simple as above. Write $D_P$ for the union of the spherical
		normal cones of its $k$-faces. Some positive dilate of $P$ is a weak
		solution for $\rho$ if and only if
		\begin{equation}\label{cmp:weak}
			\rho(D_P)=1,\qquad
			\int a_j\dd\rho=\frac{\beta_j}{r_P}\qquad(1\le j\le m).
		\end{equation}
		For an admissible splitting the relative distance in \eqref{cmp:distance}
		is zero exactly when $\rho=\lambda\gamma_P$. In that case $P/\ell(P)$,
		up to translation, is a maximizer and $c_\C(\rho)=\lambda$.
	\end{proposition}
	\begin{proof}
		The measure $\nu_P$ is carried by $D_P$ by \eqref{weak:cones}.
		The distance to $D_P$, extended homogeneously, vanishes on the
		normal cones of dimension at most $n-k$ and is a weak test.
		So is each $a_j$, since the cone coordinates agree on common faces.
		For $tP$ the identity \eqref{weak:scale} forces $S_\C(tP)=\nu_P/r_P$,
		since the integral of $h_P$ must be $\ell(P)$.
		This gives \eqref{cmp:weak}. Conversely on $D_P$ each weak test
		has the form $\sum_j a_j f(u_j)$ by linearity on the incident cones.
		Thus \eqref{cmp:weak} suffices on taking $t^k=1/(r_P|S_\C(P)|)$.
		
		Choose $x_j$ in the relative interior of its facet. Vanishing of
		\eqref{cmp:distance} forces each $\rho_j$ to be carried by the sole
		unit normal $u_j$ there. Its vector moment fixes its mass. Conversely
		$\rho=\lambda\gamma_P$ gives $\ell(P)=\lambda H_P$, hence zero
		relative distance. By \eqref{cmp:gamma} we then have
		$\rho(h_L)\ge\lambda\nu_P(h_L)$ with equality for $P$.
		Normalizing $P$ gives exactly \eqref{eq:variation}, with quotient
		$\ell(P)/H_P=\lambda$.
	\end{proof}
	
	The moment equalities \eqref{cmp:weak} constrain how much mass is
	represented at the facet normals. They allow redistribution inside
	the cones. The one-sided tests restrict that redistribution, as the
	examples in Sections~\ref{sec:polytopes} and~\ref{sec:generic} show.
	
	The following dual description keeps track of two kinds of splitting.
	For the cellwise restriction we use the first-moment polytope of
	Hu and Xiong \cite[\S3.3, (3.7)]{hx}. Their Lemma~3.4 gives the
	support-function comparison in the ordinary problem. We give both
	directions of the comparison with the discrete measure $\gamma_P$,
	including for unrestricted splittings.
	
	\begin{lemma}\label{cmp:dual}
		A number $\lambda\ge0$ is admissible if and only if
		\begin{equation}\label{cmp:gammaorder}
			\lambda\gamma_P(h_L)\le\ell(L)\qquad(L\in\K).
		\end{equation}
		If each $\rho_j$ must be a constant multiple of $\rho$ on each $N_F$, with the constant allowed to
		depend on $j,F$, the same characterization holds with $\ell(L)$ replaced by
		\[
		\ell_P(L)=\sum_F h_L(z_F),\qquad z_F=\int_{N_F}u\dd\rho(u).
		\]
		In either case the possible values form a closed interval beginning at zero. Denote the two upper
		endpoints by $\lambda_*(P)$ and $\widehat\lambda(P)$, respectively. Then
		\[
		0\le\widehat\lambda(P)\le\lambda_*(P)\le b_\rho(P)\le1.
		\]
	\end{lemma}
	\begin{proof}
		Apply the finite splitting criterion in the proof of
		Lemma~\ref{weak:contact} to the vectors $\lambda\beta_j u_j$ and
		the measure $\rho$. Since $\sum_j h_L(\lambda\beta_j u_j)=
		\lambda\gamma_P(h_L)$, the criterion gives \eqref{cmp:gammaorder}.
		
		For constant proportions replace $\rho$ by
		\[
		\sum_{F:z_F\ne o}\|z_F\|\,\delta_{z_F/\|z_F\|}.
		\]
		Its integral of $h_L$ is $\ell_P(L)$. Assigning a fraction of a cell
		to a part contributes that same fraction of $z_F$ to its moment.
		Hence any cellwise splitting gives a splitting of the atomic measure
		with the same moments. Conversely, use the fractions of each atom
		on every cell giving that direction. Cells with $z_F=o$ may be assigned
		arbitrarily. The finite criterion therefore applies again.
		The interval assertions follow from \eqref{cmp:gamma}, $\ell_P\le\ell$
		and nonnegativity of $\ell_P$ by $\sum_F z_F=o$.
	\end{proof}
	
	The distinction between $\lambda_*(P)$ and $b_\rho(P)$ matters. In the ordinary case $k<n-1$, take
	$\rho=\nu_P$. Then $b_\rho(P)=1$, while
	$\lambda_*(P)\le1/\sum_j\beta_j<1$ by testing with $B^n$. Indeed $\sum_j a_j(u)>1$ away from the
	facet normals by the strict triangle inequality, and those finitely many directions have zero
	$\nu_P$-mass by \eqref{eq:face}.
	
	\begin{lemma}[Approximation by facet tests]\label{cmp:approx}
		For every $Q\in\K$ with $V_\C(Q[k+1])>0$ there are simple polytopes $P_i$ defined by rational inequalities such that
		\[
		P_i\longrightarrow Q,\qquad r_{P_i}\longrightarrow r_Q,\qquad
		\widehat\lambda(P_i)\longrightarrow b_\rho(Q).
		\]
	\end{lemma}
	\begin{proof}
		We adapt the approximation of \cite[\S4.1, Steps 2--3]{hx} to an
		arbitrary $Q$ and identify the limit of the largest cellwise multiplier.
		First choose $P_i$ with
		maximal Euclidean diameter $\delta_i$ of the closed spherical vertex normal cones tending to zero.
		To do so, approximate $Q+\varepsilon B^n$ for fixed $\varepsilon>0$ by simple rational polytopes.
		Rational polytopes are dense by the finite net construction above. Their facet inequalities can be
		taken rational by solving linear systems through affinely independent rational vertices. Perturb
		the offsets by arbitrarily small rational amounts so that no $n+1$ bounding hyperplanes meet. Each
		forbidden concurrence places the offsets in a proper linear subspace. The polytopes converge as
		the perturbations vanish, since after translating an interior point to the origin they are trapped
		between two dilates with factors tending to one. At any vertex the active normals must span, so
		the resulting polytopes are simple.
		
		Every boundary point of $Q+\varepsilon B^n$ has a unique normal, given by the unit direction from
		its nearest point in $Q$. Indeed, if $v$ is a supporting unit normal at $x$, then $x-\varepsilon
		v\in Q$ is a nearest point. If the maximal diameters did not tend to zero, a subsequence of
		vertices with two separated supporting normals would converge, together with these normals, to a
		boundary point with two distinct supporting normals. This contradicts uniqueness, since supporting
		equalities pass to the limit. A diagonal choice as $\varepsilon\downarrow0$ gives the required
		$P_i$.
		
		Write $P=P_i$ and $\delta=\delta_i<1$. For $L\in\mathcal L$ the support function is $1$-Lipschitz
		on $\R^n$ and takes values in $[0,1]$ on $\Sph$. For $u\in N_F$ every incident $u_j$ lies within
		$\delta$ of $u$. Taking the inner product of the resolution with $u$ gives $\sum_j
		a_j(u)\le(1-\delta^2/2)^{-1}$. Thus
		\[
		0\le\gamma_P(h_L)-\nu_P(h_L)
		\le\frac{\delta+\delta^2/2}{1-\delta^2/2}.
		\]
		On each cell of positive mass, its conditional mean $z_F/\rho(N_F)$ lies within $\delta$ of every
		point in the cell. Hence $0\le\ell(L)-\ell_P(L)\le\delta$ by homogeneity and the Lipschitz bound.
		These estimates include cells of all dimensions.
		
		It follows that $\ell_P$ is uniformly positive on $\mathcal L$ for large $i$, and
		$\gamma_P(h_L)\to\nu_Q(h_L)$ uniformly there by weak continuity and the finite net argument of
		Lemma~\ref{cmp:continuous}. Both sides of the restricted comparison are translation invariant and
		homogeneous. Thus by Lemma~\ref{cmp:dual},
		\[
		\widehat\lambda(P_i)^{-1}
		=\max_{L\in\mathcal L}\frac{\gamma_{P_i}(h_L)}{\ell_{P_i}(L)}
		\longrightarrow b_\rho(Q)^{-1}.
		\]
		Finally $r_{P_i}\to r_Q$ by continuity of mixed volumes and support functions.
	\end{proof}
	
	\Needspace{17\baselineskip}
	\subsection{The sharp distance inequality}
	
	\begin{theorem}[Facet criterion]\label{cmp:facet}
		Let $c=c_\C(\rho)$. For every admissible pair $(P,\lambda)$,
		\begin{equation}\label{cmp:recovery}
			(c\,r_P)^{1/k}+(\lambda/c)^{1/k}\le2,\qquad
			\big(1-(\lambda/c)^{1/k}\big)^2\le 1-(\lambda r_P)^{1/k}.
		\end{equation}
		There exist admissible pairs with $\lambda r_P$ arbitrarily close to one, and along every sequence
		with $\lambda r_P\to1$ one has $\lambda\to c$.
		
		The mixed equation is solvable if and only if for every such pair
		\begin{equation}\label{cmp:strong}
			r_P^{1/k}+\lambda^{1/k}\le2.
		\end{equation}
		Equivalently, one can require for every pair
		\begin{equation}\label{cmp:quadratic}
			1-\lambda r_P\ge \frac{(1-\lambda)^2}{k}.
		\end{equation}
		In either criterion it suffices to take simple polytopes defined by rational inequalities and
		decompositions with constant proportions on each normal cell.
	\end{theorem}
	\begin{proof}
		The first bound in \eqref{cmp:recovery} follows from \eqref{cmp:scaled} and Lemma~\ref{cmp:dual}.
		Multiplication by $(\lambda/c)^{1/k}$ and completion of the square give the second, proving the
		assertion about every sequence. To produce one, apply Lemma~\ref{cmp:approx} to a maximizer $E$.
		Then $\widehat\lambda(P_i)\to c$ and $r_{P_i}\to1/c$.
		
		For solvable data $c=1$, which gives \eqref{cmp:strong}. Put $x=\lambda^{1/k}\in[0,1]$ and
		$z=x(2-x)\ge x^2$. Then $\lambda r_P\le z^k$ and by Cauchy--Schwarz,
		\[
		1-\lambda r_P\ge 1-z^k=(1-x)^2\sum_{j=0}^{k-1}z^j
		\ge \frac{(1-x)^2}{k}\left(\sum_{j=0}^{k-1}x^j\right)^2
		=\frac{(1-\lambda)^2}{k}.
		\]
		Conversely, applying \eqref{cmp:quadratic} to the restricted sequence just constructed gives
		$c=1$. In fact any fixed positive coefficient replacing $1/k$ suffices for this implication.
	\end{proof}
	
	We next show that the relative distance of an admissible splitting
	also controls the mixed volume of the normalized test polytope.
	For any maximizer $E$ and admissible pair $(P,\lambda)$ we have
	\begin{equation}\label{cmp:recoveryplus}
		(c r_P)^{1/k}+(\lambda/c)^{1/k}
		+\frac{d_{\mathrm s}(\nu_E,\nu_P)^2}{k^2}\le 2,
		\qquad c=c_\C(\rho).
	\end{equation}
	Equality holds exactly when the relative distance $\delta=1-\lambda r_P$
	vanishes. Moreover, translating $H=P/\ell(P)$ to contain the origin,
	\begin{equation}\label{cmp:recoveryshape}
		\frac{V_\C(H[k+1])}{V_\C(E[k+1])}\ge (1-\delta)^{k+1}.
	\end{equation}
	Consequently \emph{every} sequence of splittings with $\delta\to0$
	yields a maximizing sequence of normalized polytopes. Their normalized
	measures converge to $\nu_E$. Whenever the maximizing body is unique
	up to translation, this also gives convergence of the normalized
	polytopes up to translation.
	
	To prove \eqref{cmp:recoveryplus}, retain the distance term from
	\eqref{cmp:two} in the proof of \eqref{cmp:scaled} and use
	$\lambda\le b_\rho(P)$. Equality forces $\nu_P=\nu_E$, so that
	$c r_P=\lambda/c=1$ by equality in the two comparisons.
	Conversely, if $\delta=0$, the first two terms have product one,
	forcing equality. Now $\lambda\nu_P(h_E)\le\ell(E)=1$ by
	Lemma~\ref{cmp:dual}. Since $\nu_P(h_H)=r_P$, we obtain
	\[
	1\ge\lambda\nu_P(h_E)
	=(1-\delta)\frac{V_\C(H[k],E)}{V_\C(H[k+1])}
	\ge (1-\delta)
	\left(\frac{V_\C(E[k+1])}{V_\C(H[k+1])}\right)^{1/(k+1)}
	\]
	by \eqref{eq:mink}. This proves \eqref{cmp:recoveryshape}.
	By arithmetic--geometric mean in \eqref{cmp:recoveryplus},
	\[
	d_{\mathrm s}(\nu_E,\nu_P)
	\le k\sqrt{2\big(1-(1-\delta)^{1/(2k)}\big)} .
	\]
	Finally $\mathcal A_\rho$ is compact and every cluster point
	maximizes by \eqref{cmp:recoveryshape}. Thus the Hausdorff distance
	to the set of maximizers tends to zero, proving the last assertion.
	
	For realizable data $c=1$ and $\nu_E=\rho$, so
	\eqref{cmp:recoveryplus} depends only on the datum and the test.
	In this case equality in \eqref{cmp:strong} requires $\delta=0$.
	The same is true of \eqref{cmp:quadratic} when $\lambda>0$, since
	strictness in \eqref{cmp:strong} makes the first inequality in its
	derivation strict. At $\lambda=0$ the quadratic bound reads
	$1\ge1/k$. For ordinary measures with $k<n-1$, equality in
	\eqref{cmp:strong} cannot occur for a single admissible pair.
	Indeed $\delta=0$ forces an atomic datum by Proposition~\ref{cmp:xi},
	whereas a realizable datum has no atoms by \eqref{gen:atom}.
	
	\subsection{Recovery of the ordinary criterion}
	With $i=k$ in the notation of \cite{hx}, their area measure is
	$S(L[k],B^n[{n-1-k}],\cdot)=n\kappa_n\Psi_k(L,\cdot)/V_k(B^n)$ by \eqref{eq:normal}. In the same notation,
	\[
	W_{n-j}(L)=V(L[j],B^n[n-j])=\frac{\kappa_n V_j(L)}{V_j(B^n)}.
	\]
	Let $\mu$ be a nonzero finite positive measure and $\rho=\mu/|\mu|$. Condition (C1) of \cite{hx}
	says that $\rho$ is centered and spanning. Under this assumption the maximizers of
	$W_{n-k-1}^{1/(k+1)}$ in \cite[\S3.1]{hx} are exactly those of Corollary~\ref{cor:ordinary}. With
	the notation of \cite[(1.5), (2.3)]{hx} one has $\sigma_P^{\mathrm{HX}}=\nu_P$ and
	$\nu_L^{\mathrm{HX}}=\nu_L/H_L$. In particular their $q_C$ for a maximizer $C=E$ is
	\[
	\frac{W_{n-k}(E)}{W_{n-k-1}(E)}=\frac1{H_E}=c_\C(\rho),\qquad \C=B^n[n-1-k].
	\]
	In particular the equivalence in the first sentence below is explicit
	in \cite[\S4.1, Step~4, p.~21]{hx}. We include the deduction from the
	mixed comparison to identify exactly where the coefficient can be improved.
	
	\begin{corollary}\label{cmp:ordinary}
		Under (C1), condition (C3) of Hu and Xiong is equivalent to $c_\C(\rho)=1$. For a solution with
		nonempty interior one must in addition impose their condition
		\begin{equation*}\tag{C2}\label{cmp:cosine}
			\int_{\Sph}|\langle u,e\rangle|\dd\rho(u)
			<\frac{2\kappa_{n-k-1}}{(n-k)\kappa_{n-k}}
			\quad\text{for all }e\in\Sph .
		\end{equation*}
		In (C3) the coefficient $1/(2k)$ can be replaced by $1/k$ or the distance inequality can be
		replaced by \eqref{cmp:strong}.
	\end{corollary}
	\begin{proof}
		The parts in \cite[(1.7)]{hx} are $|\mu|\rho_j$ with \eqref{cmp:splitting}. By
		\eqref{cmp:distance} their condition (C3) reads
		\[
		1-\lambda r_P\ge \frac{(1-\lambda)^2}{2k}
		\quad\text{for every simple }P\text{ and admissible }\lambda.
		\]
		Theorem~\ref{cmp:facet} and its proof give all the asserted equivalences for compact convex
		solutions. Proposition~\ref{prop:dimension} identifies \eqref{cmp:cosine} with the strict tensor
		inequality on this range. Thus one recovers \cite[Theorem~1.1]{hx}, including uniqueness up to
		translation by Corollary~\ref{cor:ordinary}. For their normalization the solution is
		$(|\mu|/(nW_{n-k}(E)))^{1/k}E$ up to translation.
	\end{proof}
	
	The coefficient improves the estimate for an individual splitting.
	The full families of tests characterize the same data. To compare the
	constants, first observe that \eqref{cmp:strong} also implies the
	intermediate inequality $\lambda(1+k\,r_P^{(k+1)/k})\le k+1$ of \cite[(4.1)]{hx}. For
	$x=\lambda^{1/k}$ the left side is at most $g(x)=x^k(1+k(2-x)^{k+1})$. On $0<x<1$,
	\[
	\frac{g'(x)}{kx^{k-1}}
	=1-(2-x)^k\big(1-(2k+1)(1-x)\big)>0
	\]
	since $(2-x)^{-k}\ge1-k(1-x)$. Hence $g(x)\le g(1)=k+1$.
	
	Hu and Xiong \cite[\S4.3]{hx} prove that for each datum realized by
	a body with interior the supremum of
	$\lambda(1+k r_P^{(k+1)/k})/(k+1)$ over admissible pairs is one.
	This also follows from \eqref{cmp:recovery} by taking
	$\lambda r_P\to1$ and using $c=1$. The sharpness question for the
	quadratic estimate is different. How large a universal multiple of
	$(1-\lambda)^2$ is bounded above by the relative distance?
	
	\begin{proposition}[Optimal coefficient]\label{cmp:sharp}
		For every $1\le k\le n-1$, the coefficient $1/k$ in \eqref{cmp:quadratic} is best possible even
		for ordinary data realized by full-dimensional bodies, simple rational test polytopes and
		splittings with constant proportions on each normal cell.
	\end{proposition}
	\begin{proof}
		In a $(k+1)$-dimensional subspace $U$ take the cube $D=[-1,1]^k$ and a unit vector $e\in U$
		perpendicular to its span. For $\tau,t>0$ put
		\[
		K=\operatorname{conv}(D\cup\{\pm\tau e\}),\quad
		Q=K+[-te,te],\quad \rho=\nu_K,\quad
		a=\frac{\tau}{\sqrt{1+\tau^2}},\quad s=\frac t\tau .
		\]
		For each relative facet normal $u$ of $D$ the two corresponding facets of $K$ have normals
		$v_\pm=(\tau u\pm e)/\sqrt{1+\tau^2}$. Their combined $k$-volume is $2^k\sqrt{1+\tau^2}/k$, by the
		pyramid formula with base volume $2^{k-1}$ and height $\sqrt{1+\tau^2}$. In $Q$ they are
		translated and a new facet of $k$-volume $2^kt$ with normal $u$ joins them. The ratio of added to
		original volume of these facets is $d=ksa$.
		
		By \eqref{eq:face} each relative facet with unit normal $v$ contributes to $\Psi_k$ a common constant
		times its $k$-volume times the uniform probability measure on the hemisphere in $\R v\oplus U^\perp$
		facing $v$. Indeed the normal cone is $\R_+ v+U^\perp$. Write a random direction on this
		hemisphere as $Rv+Z$, with $R\ge0$, $Z\in U^\perp$ and the same law of $(R,Z)$ for all $v$. For
		$U=\R^n$ take $R=1$, $Z=o$. If $G(v)=\mathbb E h_L(Rv+Z)$, convexity gives
		\[
		\frac{G(v_+)+G(v_-)}2
		\ge\mathbb E h_L(Rau+Z)
		\ge\mathbb E h_L(Rau+aZ)=aG(u).
		\]
		In the second step the expectation with $\theta Z$ in place of $Z$ is even and convex in $\theta$,
		by reflection symmetry of $Z$ conditionally on $R$. Both inequalities are equalities for $L=D$,
		since $h_D(Rv_\pm+Z)=Ra$.
		
		Let $\eta$ average the hemisphere laws for the normals $u$ of the new facets with equal weights.
		Thus $\rho(h_L)\ge a\eta(h_L)$ with equality at $D$, and
		$\nu_Q=(\rho+d\eta)/(1+d)$. Consequently
		\[
		b:=b_\rho(Q)=\frac{1+d}{1+ks}<1,\qquad
		r_Q=\frac{1+(k+1)s}{(1+s)(1+d)}.
		\]
		Indeed the first ratio follows from $\nu_Q(h_L)\le(1+d/a)\rho(h_L)/(1+d)$ with equality at $D$,
		and the second from
		$\rho(h_Q)=(\mathbb E R)a(1+s)$ and $\eta(h_Q)=\mathbb E R$, since $Q\subset U$,
		$h_Q(v_\pm)=a(1+s)$ and $h_Q(u)=1$. Hence
		\[
		\frac{1-b\,r_Q}{(1-b)^2}=
		\frac{1+ks}{k(1+s)(1-a)^2}\longrightarrow\frac1k
		\qquad\text{as }s=\tau\downarrow0.
		\]
		For fixed $s,\tau$, replace $\rho$ by $\nu_{K+\varepsilon B^n}$ and let $\varepsilon\downarrow0$.
		The limit spans since $\dim K=k+1$. Thus Lemma~\ref{cmp:continuous} gives convergence of both test
		quantities. For each $\varepsilon>0$, approximate $Q$ using Lemma~\ref{cmp:approx} with the new
		datum and use the attained factor $\widehat\lambda$. Since $b<1$, the ratios for these admissible
		tests can be made arbitrarily close to the displayed ratio by choosing first $\varepsilon$ small,
		then a sufficiently close approximant. This proves sharpness.
	\end{proof}
	
	\subsection{Finite tests and their limitations}
	
	Hu and Xiong \cite[\S4.3]{hx} exhibit a cube with a zero-distance
	splitting of multiplier $\pi/4$. We identify the cube as the maximizer
	and the multiplier as the variational scalar. Take $P=[-1,1]^4$,
	$k=2$, and give each of the eight directions $\pm e_i$ mass $1/8$. The resulting probability measure
	$\rho$ is centered, $T_\rho=I/4$, and its largest cosine integral is $1/2<2/\pi$. Formula
	\eqref{eq:face} gives $\nu_P$ as the equally weighted average of the uniform probabilities on the
	six coordinate circles. Thus $H_P=4/\pi$ by integrating $|\cos s|+|\sin s|$ on a circle. Since
	$\ell(P)=1$, symmetry and \eqref{cmp:gamma} give $\gamma_P=H_P\rho$. Consequently
	$\nu_P(h_L)/H_P\le\rho(h_L)$ with equality at $P$. The converse to \eqref{eq:variation} shows that
	$P$ itself maximizes and $c_k(\rho)=\pi/4$. Assigning each atom to its own facet gives relative
	distance zero at $\lambda=\pi/4$.
	
	For each fixed $P$ the cellwise test of \cite[\S3.3 and \S4.1, Step~5]{hx}
	reduces to a linear program once the weights and cell moments are
	given. For ordinary measures \cite[(3.6)]{hx} expresses the weights
	in terms of face volumes, solid angles and incident normals. Indeed $\ell(P)=\sum_F\langle x_F,z_F\rangle$ for arbitrary $x_F\in F$, and
	\[
	\begin{aligned}
		\widehat\lambda(P)&=\max_{\lambda\ge0,\ \alpha_{Fj}\ge0}\lambda\\
		&\text{subject to}\quad \sum_j\alpha_{Fj}=1\ \text{for every }F,\qquad
		\sum_F\alpha_{Fj}z_F=\lambda\beta_j u_j\ \text{for every }j .
	\end{aligned}
	\]
	It suffices to test \eqref{cmp:strong} at this maximum by monotonicity. For the quadratic version
	the difference of the two sides is concave in $\lambda$ and nonnegative at zero, so the same
	reduction holds. Thus failure of the mixed equation has a finite witness, given exact integrals
	and comparisons.
	
	Hu and Xiong \cite[Theorem~5.1]{hx} construct positive zonal polynomial
	densities which defeat any fixed bound on the number of test facets
	even when finitely many prescribed integrals are available. In fact
	their proof (Step~4) gives $H_P<\ell(P)$ on that bounded class of
	simple polytopes. Since $b_\rho(P)\le1$, these examples already pass
	\eqref{cmp:test} there. For completeness we give a compactness argument
	covering all polytopes with boundedly many relative facets.
	\begin{proposition}\label{cmp:bounded}
		For $1\le k\le n-2$, no fixed bound on the number of facets suffices in the ordinary problem, even
		for \eqref{cmp:test}. This remains true for positive polynomial densities satisfying
		\eqref{cmp:cosine} and the strict tensor inequality, even if finitely many additional integrals
		against continuous functions are required to agree with those of the uniform probability.
	\end{proposition}
	\begin{proof}
		Fix $m\ge n+1$. There is a weak neighborhood of the uniform probability $\sigma=\nu_{B^n}$ in $\PP$
		where \eqref{cmp:test} holds strictly for all test polytopes with at most $m$ relative facets.
		Otherwise choose $\rho_i\to\sigma$ and such $P_i$ with left side at least two. Normalize $o\in
		P_i$, $\diam P_i=1$ by translation and dilation, which leave both terms unchanged.
		Each $P_i$ has at most $2^m$ vertices since a vertex is determined by the set of relative facets
		containing it. Passing to a subsequence of the vertex lists, repeating entries if necessary, gives
		a limiting polytope $P$ of diameter one.
		
		If $V_\C(P[k+1])=0$, then \eqref{eq:mink} with $L=B^n$ yields
		$H_{P_i}\le(V_\C(P_i[k+1])/V_\C(B^n[k+1]))^{1/(k+1)}\to0$. Since $\rho_i(h_{P_i})\to\sigma(h_P)>0$ and
		$b_{\rho_i}(P_i)\le1$, this is impossible. Otherwise continuity and Theorem~\ref{cmp:criterion}
		imply $\nu_P=\sigma$. Ordinary uniqueness makes $P$ a ball up to translation and dilation, again
		impossible.
		
		By \cite[Theorem~5.1]{hx} there are centered strictly positive polynomial densities relative to
		$\sigma$ arbitrarily close to one in $L^1(\sigma)$, agreeing with the given finitely many
		integrals, satisfying \eqref{cmp:cosine}, and admitting no full-dimensional solution. They can be
		taken in the neighborhood just found and with the strict tensor inequality by continuity. The
		latter condition precludes a lower-dimensional solution by Proposition~\ref{prop:dimension}. This
		proves the assertion, since $\lambda\le b_\rho(P)$ for every admissible splitting.
	\end{proof}
	
	\section{Polytopal solutions}\label{sec:polytopes}
	
	We return to ordinary area measures and put $d=n-k$. In Minkowski's
	problem, prescribing finitely many facet normals and areas determines
	the surface area measure, and a solution for such data is necessarily
	a polytope \cite[\S2.4]{schm}. For $k<n-1$ the face formula
	\eqref{eq:face} assigns to a $k$-face a measure on a
	$(d-1)$-dimensional spherical cell. A finite list of weighted cells
	is the corresponding finite datum. Even if the balance equations
	hold on every common boundary, it remains to fit the faces together.
	We shall also use the mixed version of the face formula
	\eqref{xi:faces} in the proof of Theorem~\ref{xi:density}.
	
	Polytopes enter the two recent variational approaches in different
	ways. Hu and Xiong \cite[Theorem~1.1 and \S4.1]{hx} use simple
	polytopes to test arbitrary data and to approximate the maximizer.
	At the surface area endpoint they move the test facets inwards
	\cite[\S4.2]{hx}. Xi \cite[(1.3)]{xi} uses a polytope to exhibit
	distinct one-sided derivatives for the constant Wulff perturbation.
	The linearity of his tests on normal cones gives the facet moment
	conditions of Proposition~\ref{cmp:xi} for a prescribed simple polytope.
	
	Here the polytope is the body sought. There is a precise limit to
	the classical approximation argument. Within the centered spanning
	probabilities, the weak closure of the normalized $k$th area measures
	of polytopes is exactly the realizable class. Indeed, approximate a
	solution by full-dimensional polytopes and use weak continuity in
	one direction. The reverse inclusion follows from the closedness
	in Proposition~\ref{gen:stable}. For $k=n-1$ this closure is the
	whole space. For $k<n-1$ it is nowhere dense by
	Theorem~\ref{gen:singular}. The trial polytopes in
	\eqref{eq:trial} approximate the variational value for every datum.
	
	We first describe when the support forces any solution to be polytopal.
	For $k=1$ we relate the balance equations to the convexity test of
	Corollary~\ref{cor:berg}. For general $k$, Proposition~\ref{pol:candidate}
	starts from a spherical subdivision. Theorem~\ref{pol:vertices}
	requires only a bound on the number of vertices of the solution,
	and Corollary~\ref{pol:bound} extracts such a bound from the support.
	
	\begin{corollary}\label{pol:support}
		Let $\rho$ be a centered spanning probability measure.  It is the $k$th area measure
		of a polytope if and only if the maximizer $E$ in
		Corollary~\ref{cor:ordinary} satisfies
		\[
		\frac{V_k(E)}{V_k(B^n)}=\frac{V_{k+1}(E)}{V_{k+1}(B^n)}
		\quad\text{and}\quad
		\supp\rho\subset\bigcup_{i=1}^m(L_i\cap\Sph)
		\]
		for finitely many $d$-dimensional linear subspaces $L_i$ of $\R^n$.
		When these conditions hold, the polytope has interior if and only if $\lambda_{\max}(T_\rho)<1/d$.
	\end{corollary}
	
	\begin{proof}
		For a $k$-face $F$ of a polytope $P$, the normal cone $N(P,F)$ spans the
		orthogonal complement of $\lin(F-F)$.  Thus
		\eqref{eq:face} gives the covering.  Conversely the scalar equality gives
		a solution $K$ by Corollary~\ref{cor:ordinary}.  Since $\rho$ spans,
		$\dim K\ge k+1$.  The covering theorem of Goodey and Schneider
		\cite{polGS}, in the form of \cite[Proposition~3.2]{polDS}, now implies
		that $K$ is a polytope.  For $\dim K=n$ see also
		\cite[Theorem~4.5.4]{sch}.  The assertion about interior follows from
		Corollary~\ref{cor:ordinary}.
	\end{proof}
	
	\subsection{Data on a fan and the balance equations}
	
	A \emph{fan} is a finite collection of closed polyhedral cones with apex
	at the origin, closed under taking faces, such that the intersection of
	two cones is a face of each.  A fan is complete if it covers $\R^n$, and
	pure of dimension $d$ if all its maximal cones have dimension $d$.
	We write $\Sigma_j$ for the $j$-dimensional cones of a fan $\Sigma$.
	For a pure $d$-dimensional fan of pointed cones (cones containing no line)
	consider the measure
	\begin{equation}\label{pol:data}
		\mu=\frac1{d\kappa_d}\sum_{\sigma\in\Sigma_d}
		w_\sigma\,\mathcal H^{d-1}\!\restriction(\sigma\cap\Sph),
		\qquad w_\sigma>0 .
	\end{equation}
	All polytopal area measures of positive mass have this form by
	\eqref{eq:face}.  One takes the normal cones of the $k$-faces and
	their faces, subdividing by the coordinate orthants if necessary to
	obtain pointed cones.  A subdivision carries the same weight on each
	piece of the original dimension.
	
	For $\tau\in\Sigma_{d-1}$ contained in $\sigma\in\Sigma_d$, let
	$u_{\sigma|\tau}$ be the unit generator of the ray obtained by projecting
	$\sigma$ orthogonally onto $(\lin\tau)^\perp$.
	
	\begin{lemma}\label{pol:flat}
		If $\mu$ in \eqref{pol:data} equals $\Psi_k(P,\cdot)$ for a polytope $P$,
		then $h_P$ is linear on each $\sigma\in\Sigma_d$.  Moreover,
		\begin{equation}\label{pol:balance}
			\sum_{\sigma\in\Sigma_d,\ \sigma\supset\tau}
			w_\sigma u_{\sigma|\tau}=0
			\qquad(\tau\in\Sigma_{d-1}).
		\end{equation}
	\end{lemma}
	
	\begin{proof}
		The union $X$ of the cones is the radial extension of $\supp\mu$.
		By \eqref{eq:face} it consists of the vectors $x$ for which the
		maximizing face $G=F(P,x)$ of the functional $\langle x,\cdot\rangle$
		has dimension at least $k$, with $F(P,o)=P$.  At a point in the relative
		interior of a cone in $\Sigma_d$, $X$ is locally a piece of a $d$-plane.
		
		If $\dim G>k$, put $U=\lin(G-G)$.  For fixed $v$ and
		sufficiently small $s>0$ the face $F(P,x+sv)$ is $F(G,v)$, since the
		finitely many vertices outside $G$ give strict inequalities at $x$.
		Thus $X$ contains short segments from $x$ in every direction of $U^\perp$
		and in the outer normal directions in $U$ of all facets of $G$.  The
		latter span $U$ by boundedness of $G$ in its affine hull.  Consequently
		$X$ cannot be locally contained in a $d$-plane at $x$.  On the relative
		interior of each $\sigma\in\Sigma_d$, the exposed face therefore has
		dimension $k$.  It is locally constant there by the same strict
		inequalities, hence constant by connectedness.  This proves linearity,
		including on the boundary by continuity.  It also shows that $\Sigma$
		subdivides the $k$-face normal cones and that each weight is the volume
		of the corresponding $k$-face.
		
		Choose $x$ in the relative interior of $\tau$ outside the original
		normal cones of dimension less than $d-1$.  This is possible by
		dimension.  In the interior relative to an original $d$-cone there are
		two opposite projected rays with equal weights.  Otherwise $x$ lies
		in the relative interior of an original $(d-1)$-cone, corresponding to
		a $(k+1)$-face $G$.  Here $\lin\tau$ equals the span of
		that cone, taking $x$ outside the finitely many intersections of smaller
		dimension.  The identity $F(P,x+sv)=F(G,v)$ identifies the incident
		projected rays with the outer unit normals of the facets of $G$ in
		$\lin(G-G)$.  Each ray occurs once since near $x$ a
		subdivision along a facet has just one incident piece on each original
		side.  The weights are the facet volumes.  Equation~\eqref{pol:balance}
		now follows by integrating a constant vector field over the boundary
		of $G$ in its affine hull.
	\end{proof}
	
	\Needspace{10\baselineskip}
	\subsection{The discrete Christoffel problem}
	
	For $k=1$ the balance equations suffice on the walls of a complete fan.
	This is Schneider's theorem \cite[pp.~81--85, conditions (2)--(4) and Satz]{polSch},
	also stated in \cite[Theorem~8.3.9]{sch}. Intersecting a complete pointed fan with
	$\Sph$ gives his spherical complex. The walls cut out its $(n-2)$-cells, and
	\eqref{pol:balance} at the $(n-2)$-cones is his condition~(4) at the $(n-3)$-cells.
	By \cite[formula~(1)]{polSch} and \eqref{eq:face}, his first area measure is
	$\kappa_{n-1}\Psi_1$ in our notation. Thus the edge length $w_\sigma$ and the
	density $\alpha_\sigma$ of our measure on a wall are related by
	\[
	w_\sigma=(n-1)\kappa_{n-1}\alpha_\sigma .
	\]
	
	\begin{theorem}[Schneider]\label{pol:schneider}
		Let $n\ge3$ and let $\Sigma$ be a complete fan of pointed cones.
		Assign a positive weight $w_\sigma$ to each wall $\sigma\in\Sigma_{n-1}$.
		Then the measure in \eqref{pol:data} on the walls and their faces, with $d=n-1$,
		is the first area measure of a polytope with normal fan $\Sigma$ if and only if
		\eqref{pol:balance} holds.
	\end{theorem}
	
	Schneider \cite[pp.~83--84]{polSch} uses balance to assign a vertex
	to each chamber by adding the prescribed edge vectors along paths of
	adjacent chambers. For a prescribed polytopal fan see also
	\cite[Theorem~4.3 and Remark~4.5]{polFI}. We give an analytic proof.
	The inverse in Section~\ref{sec:christoffel} gives a candidate for the
	support function. To see why it is convex, observe that across a wall
	the gradient of a continuous piecewise linear function can jump only
	in the normal direction. The prescribed edge length gives the size of this jump.
	We show that balance makes the resulting matrix measure the Hessian
	of the candidate.
	
	\begin{proof}
		Necessity follows from Lemma~\ref{pol:flat}. For sufficiency assume
		\eqref{pol:balance}. We allow $w_\sigma\ge0$ until the last step.
		
		\emph{The compatibility equations.}
		Choose either unit normal $\nu_\sigma$ to each wall $\sigma$. On
		$\R^n$ put
		\[
		T=\sum_{\sigma\in\Sigma_{n-1}}w_\sigma\,
		\nu_\sigma\otimes\nu_\sigma\,\HH^{n-1}\!\restriction\sigma,
		\qquad \lambda=\operatorname{tr}T.
		\]
		We claim that $\partial_iT_{j\ell}=\partial_jT_{i\ell}$ in distributions.
		Indeed, writing $\nu=\nu_\sigma$ in each summand, we have for
		$\varphi\in C_c^\infty(\R^n)$
		\[
		(\partial_iT_{j\ell}-\partial_jT_{i\ell})(\varphi)
		=-\sum_\sigma w_\sigma\nu_\ell
		\int_\sigma\langle \nu_j e_i-\nu_i e_j,\nabla\varphi\rangle
		\dd\HH^{n-1}.
		\]
		The vector $\nu_j e_i-\nu_i e_j$ is tangent to $\sigma$. At a facet
		$\tau$ of $\sigma$ the inward unit conormal is $u=u_{\sigma|\tau}$.
		Let $\Pi_\tau$ denote the orthogonal projection onto $(\lin\tau)^\perp$.
		After integration by parts the coefficient of
		$\int_\tau\varphi\dd\HH^{n-2}$ is
		\[
		\sum_{\sigma\supset\tau} w_\sigma\nu_\ell(u_i\nu_j-u_j\nu_i)
		=\sum_{\sigma\supset\tau} w_\sigma
		\big(u_i(\Pi_\tau)_{j\ell}-u_j(\Pi_\tau)_{i\ell}\big)=0 .
		\]
		Indeed $\Pi_\tau=u\otimes u+\nu\otimes\nu$ is independent of
		$\sigma$, and the last equality is \eqref{pol:balance}.
		Setting $j=\ell$ and summing, then using symmetry and the
		compatibility equations once more, we obtain
		\[
		\operatorname{div}T=\nabla\lambda,\qquad
		\Delta T_{ij}=\sum_\ell\partial_\ell\partial_i T_{\ell j}
		=\partial_i\partial_j\lambda .
		\]
		
		\emph{The Christoffel inverse.}
		First, $\mu$ is centered. Test the first identity componentwise
		against $\psi(|x|)$ with $0\le\psi\in C_c^\infty(0,\infty)$ and
		$\psi\ne0$. Since $Tx=0$, polar integration on each wall and
		\eqref{pol:data} give
		\[
		0=\int_{\R^n}\psi'(|x|)\frac{x}{|x|}\dd\lambda(x)
		=(n-1)\kappa_{n-1}
		\left(\int_0^\infty\psi'(r)r^{n-2}\dd r\right)
		\int_{\Sph}\theta\dd\mu(\theta).
		\]
		The radial integral is strictly negative by integration by parts
		since $n\ge3$.
		
		We may thus take the inverse $g_\mu$ of Section~\ref{sec:christoffel},
		which satisfies $(\Delta_S+n-1)g_\mu=(n-1)\kappa_{n-1}\mu$.
		Its homogeneous extension $H$ of degree one is defined by
		\[
		H(\varphi)=\int_0^\infty r^n g_\mu\big(\varphi(r\,\cdot)\big)\dd r .
		\]
		Using the polar formula for the Laplacian and integrating by parts
		in $r$, we obtain
		\[
		\begin{aligned}
			(\Delta H)(\varphi)
			&=\int_0^\infty r^{n-2}
			g_\mu\big((\Delta_S+n-1)\varphi(r\,\cdot)\big)\dd r\\
			&=(n-1)\kappa_{n-1}\int_0^\infty r^{n-2}
			\mu\big(\varphi(r\,\cdot)\big)\dd r=\lambda(\varphi).
		\end{aligned}
		\]
		This calculation is valid on all of $\R^n$, including the origin. The boundary terms
		there vanish since they contain factors $r^n$ or $r^{n-1}$ and
		$r\mapsto g_\mu(\varphi(r\,\cdot))$ is smooth at zero.
		Thus $\Delta(\nabla^2 H-T)=\nabla^2\lambda-\Delta T=0$.
		By Weyl's lemma each entry of $\nabla^2H-T$ is smooth. Since both
		terms are homogeneous of degree $-1$, their difference vanishes.
		We have proved the identity
		\[
		\nabla^2H=\sum_{\sigma\in\Sigma_{n-1}}w_\sigma\,
		\nu_\sigma\otimes\nu_\sigma\,\HH^{n-1}\!\restriction\sigma
		\succeq 0 .
		\]
		
		\emph{Recovery of the polytope.}
		On the interior of each chamber $A\in\Sigma_n$ the Hessian vanishes.
		Thus $H$ is affine there and, by homogeneity, equals
		$\langle p_A,\cdot\rangle$ for some $p_A\in\R^n$. Put
		$P=\operatorname{conv}\{p_A:A\in\Sigma_n\}$. To check that $H=h_P$
		on all of $\R^n$, convolve $H$ with an even nonnegative smooth
		mollifier of radius $\varepsilon$. The resulting function
		$H_\varepsilon$ is convex since its Hessian is positive semidefinite.
		At any interior point of $A$ it agrees with $\langle p_A,\cdot\rangle$
		in a neighborhood for all sufficiently small $\varepsilon$.
		Choosing one such point in each chamber, we see that all these
		linear forms support $H_\varepsilon$ for small $\varepsilon$.
		Thus $H_\varepsilon\ge h_P$, with eventual equality at each point
		off the walls. On a given compact set the functions are uniformly
		bounded above by their values at the vertices of a containing simplex
		chosen off the walls. Dominated convergence now gives $H=h_P$ in
		distributions. Testing with $\varphi(r\theta)=\chi(r)f(\theta)$ for
		$f\in C^\infty(\Sph)$ and $\chi\in C_c^\infty(0,\infty)$ with
		$\int_0^\infty r^n\chi(r)\dd r=1$
		gives $g_\mu=h_P$ on $\Sph$. Hence \eqref{eq:christoffel} yields
		$\Psi_1(P,\cdot)=\mu$.
		
		Finally orient $\nu_\sigma$ from a chamber $A$ into the adjacent
		chamber $A'$ across $\sigma$. Integrating the piecewise constant
		gradient of $h_P$ by parts shows that its Hessian has density
		$(p_{A'}-p_A)\otimes\nu_\sigma$ on the relative interior of $\sigma$.
		Comparison with $T$ gives
		\[
		p_{A'}-p_A=w_\sigma\nu_\sigma .
		\]
		For positive weights no two adjacent chambers can belong to a
		common domain of linearity. Since a larger full-dimensional convex
		domain of linearity would cross a wall in its relative interior,
		the maximal cones of the normal fan of $P$ are precisely the chambers
		of $\Sigma$.
	\end{proof}
	
	For nonnegative weights the same proof gives a polytope whose
	normal fan coarsens $\Sigma$. Two adjacent chambers merge precisely
	when their common wall has weight zero. This allows for subdivisions
	and lower-dimensional polytopes.
	
	The proof also identifies the variational maximizer. Suppose $\mu$
	has positive mass and spanning support, as is automatic for strictly
	positive weights since every extreme ray of a chamber lies in a wall.
	Put $\rho=\mu/\mu(1)$. By linearity $g_\rho=h_P/\mu(1)$ on $\Sph$.
	Corollary~\ref{cor:berg} therefore gives, for the maximizer $E$ of
	Corollary~\ref{cor:ordinary},
	\[
	\frac{V_1(E)}{V_1(B^n)}=\frac{V_2(E)}{V_2(B^n)},\qquad
	\frac{E}{V_1(E)}=\frac{P}{\mu(1)}\quad\text{up to translation}.
	\]
	Thus local balance implies the scalar equality \eqref{eq:ordinary}
	for $k=1$. The constraint $\rho(h_E)=1$ fixes the dilation explicitly.
	Up to translation $E=P/\rho(h_P)$, where \eqref{eq:intrinsic} gives
	$\rho(h_P)=V_1(B^n)V_2(P)/(\mu(1)V_2(B^n))$.
	
	\subsection{A variational test for data on spherical cells}
	
	Suppose now that $\rho$ is a centered spanning probability measure of the form
	\eqref{pol:data}.  Subdivide into simplicial cones, for instance by
	choosing a ray in the relative interior of each nonzero cone and
	triangulating successively from its already subdivided boundary.
	Write $v_1,\ldots,v_m$ for the unit ray generators of the resulting
	fan.  Each $u\in\supp\rho$ has the representation
	\[
	u=\sum_{i=1}^m a_i(u)v_i,\qquad a_i(u)\ge0,
	\]
	in the generators of its cone, with coefficients zero outside that cone.
	Simpliciality gives uniqueness within the cone, and the representations
	agree on common faces.  Put
	\[
	\beta_i=\int a_i\dd\rho,\qquad
	\gamma=\sum_i\beta_i\delta_{v_i},\qquad
	P(t)=\{x\in\R^n:\langle x,v_i\rangle\le t_i,\ 1\le i\le m\}.
	\]
	This is the discretization in \eqref{cmp:gamma} with the input law in place of $\nu_P$. For a
	simple polytope and its original $d$-dimensional normal cones it gives exactly $\gamma_P$ when the
	input is $\nu_P$. The following test requires no prior choice of the normal fan of the solution.
	
	\begin{proposition}\label{pol:candidate}
		Choose any maximizing $Q=P(t)$ in
		\begin{equation}\label{pol:program}
			\max\left\{ V_{k+1}(P(t))^{1/(k+1)}:
			t_i\ge0,\ \sum_i\beta_i t_i=1\right\}.
		\end{equation}
		This is maximization of a concave function over a compact simplex,
		and the maximum is attained.  A solution exists if and only if
		\begin{equation}\label{pol:check}
			\Psi_k(Q,\cdot)=V_k(Q)\rho.
		\end{equation}
		In this case $V_k(Q)^{-1/k}Q$ is a solution.  Condition~\eqref{pol:check}
		is a finite comparison of densities on a common subdivision.
	\end{proposition}
	
	\begin{proof}
		Each generator belongs to a maximal cone, on whose relative interior
		its coefficient is positive.  Thus $\beta_i>0$.  Integration gives
		$\sum_i\beta_i v_i=o$, and the generators span since $\rho$ spans.
		In particular $\gamma$ is centered and spanning, though its mass may
		differ from one.  The sets $P(t)$ for $t\ge0$ contain the origin and
		are bounded.  Indeed a nonzero recession direction $z$ would satisfy
		$\langle z,v_i\rangle\le0$ for every $i$, forcing equality for every
		$i$ by the positive dependence.  Concavity follows by monotonicity and
		the Brunn--Minkowski inequality for $V_{k+1}$ from
		\[
		(1-s)P(t)+sP(t')\subset P((1-s)t+st'),\qquad 0\le s\le1 .
		\]
		
		First maximize $V_{k+1}(L)$ over all $o\in L$ with $\gamma(h_L)=1$.
		By normalizing $\gamma$ and dilating the feasible bodies by its total
		mass, Corollary~\ref{cor:ordinary} gives a maximizer unique up to
		translation, with positive value.  Each such feasible $L$ is contained
		in $P(t)$ for $t_i=h_L(v_i)$, and $h_{P(t)}(v_i)=t_i$.  Conversely,
		for any feasible $t$ in \eqref{pol:program} one has
		$b=\gamma(h_{P(t)})\le1$.  If $P(t)$ has positive objective then
		$b>0$ by Lemma~\ref{lem:compact} applied to the normalized measure,
		and $b^{-1}P(t)$ is feasible for the unrestricted problem.  Hence the
		two problems have equal maximal $V_{k+1}$, the circumscription of an
		unrestricted maximizer attains \eqref{pol:program}, and every maximizer
		in \eqref{pol:program} has $b=1$ and solves the unrestricted problem.
		
		Sublinearity gives $\rho(h_L)\le\gamma(h_L)$ for every $L$.
		If $\rho$ is realizable, Corollary~\ref{pol:support} makes the solution
		a polytope.  Its normalized translate and dilate $E$ from
		Corollary~\ref{cor:ordinary} satisfies $\gamma(h_E)=\rho(h_E)=1$ by
		Lemma~\ref{pol:flat}.  For $\gamma(h_L)=1$ we have
		$0<\rho(h_L)\le1$ by spanning and the diameter bound.  Comparing $E$
		with $L/\rho(h_L)$ after translation gives
		$V_{k+1}(L)\le V_{k+1}(E)$.  Thus $Q$ is a translate of $E$, proving
		\eqref{pol:check}.  The converse follows by homogeneity.  For the
		finite check, refine the cones in \eqref{pol:data} and \eqref{eq:face}
		using a common arrangement of the hyperplanes defining them.  Compare
		the densities on each open spherical $(d-1)$-cell, recording zero
		where a measure is absent.  Lower-dimensional cells carry no mass.
	\end{proof}
	
	\begin{example}[Local balance and products of edge lengths]\label{pol:box}
		Let $n=4$, $k=2$. For the coordinate vectors $e_i$, write $\sigma_{ij}$
		for uniform probability on the unit circle in $\lin\{e_i,e_j\}$. Put
		\[
		\rho=\tfrac16\sum_{i<j} w_{ij}\sigma_{ij},\qquad
		w_{ij}>0,\qquad \sum_{i<j}w_{ij}=6.
		\]
		Subdivide the circles into quarter circles. At each signed coordinate
		axis the incident projected rays occur in opposite pairs of equal weights,
		so \eqref{pol:balance} holds. The exact condition for realizability is
		\begin{equation}\label{pol:products}
			w_{12}w_{34}=w_{13}w_{24}=w_{14}w_{23}.
		\end{equation}
		Indeed, the only ray directions in \eqref{pol:program} are $\pm e_i$,
		so Proposition~\ref{pol:candidate} gives a coordinate box whenever
		a solution exists. For side lengths $a_i$, the coefficient of $\sigma_{ij}$
		in $\Psi_2$ is $a_p a_q$ for the complementary pair $\{p,q\}$, by
		\eqref{eq:face} and continuity if a side vanishes. This proves necessity.
		Conversely, set $b_{ij}=w_{pq}/6$ for complementary pairs and take
		$a_1=(b_{12}b_{13}/b_{23})^{1/2}$ and $a_j=b_{1j}/a_1$ for $j>1$.
		Equation~\eqref{pol:products} gives $a_i a_j=b_{ij}$ for every pair,
		so this box realizes $\rho$. For earlier examples involving sums of
		area measures of parallelotopes see \cite{polGS} and
		\cite[\S8.4, Note~1]{sch}.
	\end{example}
	
	This example extends to every nonlinear intermediate order. Varying
	the weights while keeping their sums through each axis fixed preserves
	all of Xi's weak identities at a single cube. The resulting family
	distinguishes the scalar test at the unrestricted maximizer from the
	same test at the output of the finite program.
	
	\begin{theorem}[Rigidity within a family with a common weak solution]\label{pol:rigid}
		Let $2\le k\le n-2$, $d=n-k$ and $N=\binom nd$. For each $d$-element
		subset $A$ of $\{1,\ldots,n\}$ let $\sigma_A$ be uniform probability on
		the unit sphere of the coordinate subspace spanned by $e_i$, $i\in A$.
		Consider
		\begin{equation}\label{pol:rows}
			\rho_w=\frac1N\sum_A w_A\sigma_A,\qquad
			w_A>0,\qquad \sum_{A\ni i}w_A=\frac{Nd}{n}\quad(1\le i\le n).
		\end{equation}
		These are centered spanning probabilities satisfying the balance
		equations and both strict dimension bounds. With ball references they
		all admit the same cube $K$ as a weak solution in the sense of
		Section~\ref{sec:weak}, with $|S_k(K,\cdot)|=1$.
		Only the law with all weights one is realizable. For every other law
		some segment violates \eqref{weak:var} at $K$. In particular exact
		nonexistence is open and dense in this family.
	\end{theorem}
	
	\begin{proof}
		Summing the row equations gives $\sum_A w_A=N$. The measures are even,
		and $T_{\rho_w}=I/n$ since the tensor of each $\sigma_A$ is $1/d$
		times the corresponding orthogonal projection. For $v\in\R^n$ put
		$|v|_A=(\sum_{i\in A}v_i^2)^{1/2}$. Spherical integration gives
		\[
		\rho_w(h_{[-v,v]})=
		\frac{2\kappa_{d-1}}{d\kappa_d}\,\frac1N\sum_A w_A |v|_A
		\le \frac{2\kappa_{d-1}}{d\kappa_d}\sqrt{\frac dn}\,\|v\|
		\]
		by Cauchy--Schwarz and \eqref{pol:rows}. Thus \eqref{cmp:cosine} and
		the strict tensor bound hold. In the subdivision by coordinate orthants,
		each incident projected ray has an opposite ray of the same weight in
		the same coordinate subspace. This proves balance.
		
		Write $\rho_0$ for the law with all weights one. For a coordinate box
		$P$ with side lengths $a_i$, \eqref{eq:face} gives
		\[
		\Psi_k(P,\cdot)=\sum_A\Big(\prod_{i\notin A} a_i\Big)\sigma_A .
		\]
		Indeed each orthant in the subspace indexed by $A$ corresponds to a
		$k$-face of the indicated volume. Continuity covers zero side lengths.
		Hence we can dilate a coordinate cube $K$ so that
		$S_k(K,\cdot)=\rho_0$, using \eqref{eq:normal}.
		For $f\in\mathcal X_k(K)$, linearity on each of its $d$-dimensional
		normal cones gives, for $\sigma_A$-almost every $u$,
		\[
		f(u)=\sum_{i\in A}|u_i| f(\operatorname{sgn}(u_i)e_i).
		\]
		The integrals of the positive and negative coordinate parts on these
		spheres are equal and independent of $i\in A$ and $A$. Consequently
		\eqref{pol:rows} gives $\rho_w(f)=\rho_0(f)$, the required weak identity.
		
		The same coordinate integrals determine the coefficients $\beta_i$ for
		the signed axes in \eqref{pol:program}. Thus that program is unchanged
		throughout the family. For $\rho_0$ its maximizers are translates of
		$Q=K/\rho_0(h_K)$ by Proposition~\ref{pol:candidate} and its proof.
		Since $h_K\in\mathcal X_k(K)$, we still have $\rho_w(h_Q)=1$.
		The two intrinsic-volume ratios in \eqref{eq:ordinary} agree at $Q$
		by the case $\rho_0$, whereas \eqref{pol:check} requires $\rho_w=\rho_0$. The distinct spheres
		intersect in sets of zero $(d-1)$-dimensional measure, so this forces
		$w_A=1$ for all $A$.
		
		To see the obstruction directly on segments, suppose
		$\rho_w(h_{[-v,v]})\ge\rho_0(h_{[-v,v]})$ for all $v$. The difference
		is continuous and has spherical mean zero by rotation invariance and
		equality of masses. Hence $\sum_A(w_A-1)|v|_A=0$ for every $v$.
		Fix $A$ and $i\in A$. Along $v=\sum_{j\notin A}e_j+t e_i$ the term
		$|v|_A$ equals $|t|$, while all other terms are differentiable at zero.
		The jump of the derivative forces $w_A=1$.
		
		Finally take any $(d-2)$-element set $J\subset\{5,\ldots,n\}$ and
		write $Jij=J\cup\{i,j\}$. Starting from unit weights, add
		$\varepsilon$ to those at $J12,J34$ and subtract $\varepsilon$ at
		$J13,J24$, with $0<\varepsilon<1$. This preserves \eqref{pol:rows}
		and for $v=e_1+e_2$ gives
		\[
		(\rho_w-\rho_0)(h_{[-v,v]})
		=\frac{2\kappa_{d-1}}{d\kappa_d}
		\frac{\varepsilon}{N}(\sqrt2-2)<0 .
		\]
		Thus $\rho_0$ is not isolated. Its complement is relatively open and
		dense for weak convergence, as claimed.
	\end{proof}
	
	The family also illustrates the limitation of linear tests. For each
	$A$, let $Q_A$ be a unit $k$-cube in the complementary coordinate
	subspace. By \eqref{eq:face}, $\Psi_k(Q_A,\cdot)=\sigma_A$ and
	$V_k(Q_A)=1$. Thus \eqref{pol:rows} is a finite convex combination
	of normalized $k$th area measures. Every member satisfies every
	continuous linear inequality valid for such measures, even though
	only the equal weights are realizable. Theorem~\ref{gen:hull} treats
	this obstruction in the entire closed convex hull.
	
	\subsection{Prescribing a bound on the number of vertices}\label{pol:vertexsection}
	
	In Proposition~\ref{cmp:bounded} the bound is imposed on the auxiliary
	polytopes used to test unrestricted solvability. Here it is imposed
	on the solution being sought.
	
	A bound on the number of vertices allows us to use the scalar equality of
	Corollary~\ref{cor:ordinary} without specifying a fan or comparing face measures. For $\rho\in\PP$ and an integer $N\ge k+2$ put
	\begin{equation}\label{pol:maxN}
		M_N=M_N(\rho)=\max\{V_{k+1}(L):L\in\mathcal A_\rho,\
		L=\operatorname{conv}\{x_1,\ldots,x_N\}\}.
	\end{equation}
	Repetitions are allowed. The generating points lie in a fixed ball by
	Lemma~\ref{lem:compact}, and taking their convex hull is continuous in the
	Hausdorff metric. Hence the maximum is attained. It is positive, since a
	$(k+1)$-simplex can be translated to contain the origin and scaled to be feasible.
	A polytope with fewer than $k+2$ vertices cannot realize a spanning probability measure
	by Proposition~\ref{prop:dimension}.
	
	The convex hull of two homothetic copies of a polytope with at most
	$N$ vertices has at most $2N$ vertices. We shall use such hulls to
	vary a maximizer for $M_N$. The convex hull of $E$ and $E+x$ is
	$E+[o,x]$. Since $\rho(h_{[o,x]})=\frac12\rho(|\langle x,\cdot\rangle|)$
	by centering, the increment in the constraint depends only on the
	even part of $\rho$. A change of scale of the second copy will also
	detect the odd part.
	
	\begin{theorem}[At most $N$ vertices]\label{pol:vertices}
		Let $\rho\in\PP$ and $N\ge k+2$. Choose any maximizer $E$ in \eqref{pol:maxN}.
		Then
		\begin{equation}\label{pol:3N}
			\begin{gathered}
				\rho=\Psi_k(P,\cdot)\ \text{for a polytope $P$ with at most $N$ vertices}\\
				\Longleftrightarrow\\[-2pt]
				M_N=M_{2N}\qquad\text{and}\qquad
				\frac{V_k(E)}{V_k(B^n)}=\frac{M_N}{V_{k+1}(B^n)} .
			\end{gathered}
		\end{equation}
		Equivalently, one may retain the scalar equality and replace
		$M_N=M_{2N}$ by the condition
		\[
		\nu_E(h_{\operatorname{conv}(E\cup\{x\})})
		\le\rho(h_{\operatorname{conv}(E\cup\{x\})})\qquad(x\in\R^n),
		\]
		where $\nu_E=\Psi_k(E,\cdot)/V_k(E)$.
		When these conditions hold, all maximizers for $M_N$ are translates and
		$V_k(E)^{-1/k}E$ is a solution. It has interior precisely when
		$\lambda_{\max}(T_\rho)<1/(n-k)$.
	\end{theorem}
	
	\begin{proof}
		If $P$ realizes $\rho$, translate it to contain the origin.
		Then $P/\rho(h_P)$ maximizes $V_{k+1}$ on all of $\mathcal A_\rho$ by
		Corollary~\ref{cor:ordinary} and its proof. If $P$ has at most $N$ vertices,
		both maxima in \eqref{pol:3N} equal the unrestricted maximum. Every
		maximizer for $M_N$ is therefore a translate of this normalized solution,
		satisfies the scalar equality and has $\nu_E=\rho$.
		
		\emph{The variations.}
		Conversely, assume the scalar equality. Then $V_{k+1}(E)=M_N>0$
		and \eqref{eq:intrinsic} gives
		\[
		V_{k+1}(E[k],L)=M_N\nu_E(h_L)\qquad(L\in\K).
		\]
		In particular $\nu_E(h_E)=1=\rho(h_E)$. Write $\xi=\rho-\nu_E$.
		We first show that either of the remaining conditions implies
		\begin{equation}\label{pol:triangle}
			F(x,a):=\int_{\Sph}(\langle x,u\rangle+a h_E(u))_+\dd\xi(u)\ge0
			\qquad(x\in\R^n,\ a\in\R).
		\end{equation}
		
		Suppose $M_N=M_{2N}$. Fix $x,a$ and choose $\varepsilon>0$ with
		$1+\varepsilon a>0$. For $0\le t\le\varepsilon$ put
		\[
		Q_t=\operatorname{conv}\big(E\cup((1+ta)E+tx)\big),\qquad
		h_{Q_t}=h_E+t(\langle x,\cdot\rangle+a h_E)_+ .
		\]
		Since $Q_t$ contains $E$ and has at most $2N$ vertices,
		$Q_t/\rho(h_{Q_t})$ is feasible for $M_{2N}$. Thus
		\[
		V_{k+1}(Q_t)\le M_N\rho(h_{Q_t})^{k+1}
		\]
		with equality at zero. The support function identity gives
		$Q_t=(1-t/\varepsilon)E+(t/\varepsilon)Q_\varepsilon$.
		Taking right derivatives at zero and dividing by $(k+1)M_N$ gives
		\[
		\frac{\nu_E(h_{Q_\varepsilon}-h_E)}{\varepsilon}
		\le \frac{\rho(h_{Q_\varepsilon}-h_E)}{\varepsilon},
		\]
		which proves \eqref{pol:triangle}.
		
		Alternatively the test with $\operatorname{conv}(E\cup\{x\})$ says
		$F(x,-1)\ge0$, since its support function is
		$h_E+(\langle x,\cdot\rangle-h_E)_+$ and $\xi(h_E)=0$.
		Centering and this last equality give $F(x,a)=F(-x,-a)$ by
		$s_+-(-s)_+=s$. Positive homogeneity and continuity then yield
		\eqref{pol:triangle} for every $a$.
		
		\emph{The hemisphere integrals.}
		For each $x$ the average of $F(Rx,0)$ over rotations $R$ is zero.
		Indeed the rotation average of $\langle Rx,u\rangle_+$ is constant
		on $\Sph$ and $\xi(1)=0$. By nonnegativity and continuity,
		$F(x,0)=0$ for every $x$. For almost every unit vector $x$ with
		respect to spherical area the equator $x^\perp\cap\Sph$ is null
		for the total variation of $\xi$, by Fubini's theorem.
		At each such $x$, differentiate at the minimum $(x,0)$
		with respect to all components of $x$ and to $a$.
		The integrand is differentiable away from the equator and the
		difference quotients are bounded by $1$ or $\|h_E\|_\infty$,
		respectively. Thus for $H_x=\{u\in\Sph:\langle x,u\rangle>0\}$
		we obtain
		\[
		\int_{H_x}u\dd\xi(u)=o,\qquad
		\int_{H_x}h_E\dd\xi=0 .
		\]
		
		We claim that any finite signed measure $\zeta$ on $\Sph$ with
		$\zeta(H_x)=0$ for almost every unit $x$ is even. By homogeneity
		the identity holds for Lebesgue almost every $x\in\R^n$.
		For any $v\in\R^n$ and $t\in\R$, average over $x=tv+Z$ with $Z$
		a standard Gaussian vector in $\R^n$. Since $\langle Z,u\rangle$
		is standard normal for every unit $u$, Fubini's theorem gives
		\[
		0=\int_{\Sph}\Phi(t\langle v,u\rangle)\dd\zeta(u),\qquad
		\Phi(s)=\frac12+\frac{1}{\sqrt{2\pi}}\int_0^s e^{-r^2/2}\dd r.
		\]
		The Taylor series of $\Phi$ at zero has a nonzero coefficient at
		every odd degree and converges uniformly on compact intervals.
		Comparing coefficients of $t$ shows that $\zeta$ annihilates all
		odd powers of every linear function. Expanding in the components of
		$v$ gives all monomials of odd degree. By the Stone--Weierstrass
		theorem we can approximate each continuous odd function uniformly
		by polynomials on the sphere and then take their odd parts.
		Thus $\zeta$ annihilates all continuous odd functions, proving the claim.
		
		\emph{Recovery of the measure.}
		The claim shows that $u_j\xi$ is even for each coordinate $u_j$.
		Hence $\xi=\sum_{j=1}^n u_j(u_j\xi)$ is odd.
		Since $h_E\xi$ is even, it follows that
		\[
		\big(h_E(u)+h_E(-u)\big)\xi=0 .
		\]
		The width in parentheses vanishes precisely on $U_E^\perp\cap\Sph$.
		This set is $\nu_E$-null. Indeed $\dim E\ge k+1$ implies
		$\dim U_E^\perp\le n-1-k$, so $U_E^\perp\cap\Sph$ has zero
		$\HH^{n-1-k}$-measure, and \eqref{eq:face} applies.
		Thus $\xi$ is carried by a set on which it coincides with the positive
		measure $\rho$. Since $\xi(1)=0$, we have $\xi=0$.
		
		Homogeneity now gives $\Psi_k(V_k(E)^{-1/k}E,\cdot)=\rho$. The necessity
		argument applies to every maximizer for $M_N$, and the interior criterion
		follows from Corollary~\ref{cor:ordinary}.
	\end{proof}
	
	Both maxima in \eqref{pol:3N} involve finitely many real variables.
	For general $\rho$ the constraint still requires integrating the
	maximum of a variable family of linear functions. The alternative
	test dispenses with the second maximization but requires a comparison
	for every $x\in\R^n$.
	
	\begin{corollary}[A vertex bound from the support]\label{pol:bound}
		Suppose $\rho\in\PP$ and $\supp\rho\subset\bigcup_{i=1}^m L_i$ for
		$d$-planes $L_i$, where $d=n-k$. Let $\mathcal D$ be the set of all
		one-dimensional intersections of nonempty subfamilies of
		$L_1^\perp,\ldots,L_m^\perp$, including singletons. Let $R$ be the
		number of connected components of
		\[
		\R^n\setminus\bigcup_{D\in\mathcal D}D^\perp .
		\]
		Every solution is a polytope with at most $R$ vertices. Thus if $R<k+2$
		there is no solution, and otherwise \eqref{pol:3N} with $N=R$ decides
		existence.
	\end{corollary}
	
	\begin{proof}
		By Corollary~\ref{pol:support} any solution $P$ is a polytope, and
		$\dim P\ge k+1$.
		For a $k$-face $F$, \eqref{eq:face} gives $N(P,F)\subset\bigcup_i L_i$.
		The cone contains a relatively open subset of the $d$-plane $U_F^\perp$.
		Since finitely many proper subspaces cannot cover such a set, $U_F^\perp=L_i$
		for some $i$.
		
		For each edge $e$ we have
		\[
		U_e=\bigcap_{\substack{F\supset e\\ \dim F=k}} U_F .
		\]
		Indeed each relative facet containing $e$ contains such an $F$, by
		passing to successive facets containing $e$ until dimension $k$ is reached.
		A vector $v$ in the intersection is therefore parallel to every relative
		facet containing $e$. For $x$ in the relative interior of $e$, all other
		facet inequalities are strict. Thus $x\pm tv\in P$ for sufficiently small
		$t>0$, and both points lie in $e$ since their midpoint does. This proves
		the nontrivial inclusion and shows $U_e\in\mathcal D$.
		
		Outside the indicated hyperplanes every direction exposes a single
		vertex, since a positive-dimensional face contains an edge. This vertex
		is locally constant and hence constant on each component. Every vertex
		can be strictly separated from the convex hull of the other vertices.
		It is therefore uniquely exposed on a nonempty open set of directions
		and occurs on at least one component.
	\end{proof}
	
	For the six coordinate planes in Example~\ref{pol:box}, the lines in
	$\mathcal D$ are the four coordinate axes. The resulting bound $R=16$
	is attained by every four-dimensional coordinate box.
	
	\section{Bodies of revolution and the variational deficit}\label{sec:rotation}
	
	Fix $n\ge3$, $d=n-1$, $q=d-k$ and $e\in\Sph$. A body or a measure
	is \emph{zonal} if it is invariant under the group $G$ of rotations
	fixing $e$. Throughout this section the $C_i$ are zonal. Write
	$\lambda=S(B^n[k],\C,\cdot)$, $t=\langle u,e\rangle$ and
	$b(u)=\sqrt{1-t^2}$. For a centered finite positive measure $\eta$ set
	\[
	A_\eta=\int t_+\dd\eta=\int(-t)_+\dd\eta,\qquad
	m_\eta=\eta\{t=0\},\qquad D_\eta=\int b\dd\eta ,
	\]
	where $a_+=\max\{a,0\}$. For $\sigma\in\{+1,-1\}$ put
	\[
	Z_{\eta,\sigma}(x)=
	\int_{\{\sigma t>1/\sqrt{1+x^2}\}} |t|\dd\eta(u)
	\quad(0<x<\infty),\qquad Z_{\eta,\sigma}(\infty)=A_\eta .
	\]
	With $\tan(\pi/2)=+\infty$, the variable $x=\tan\alpha$ corresponds to an \emph{open} cap of angular radius
	$\alpha\in(0,\pi/2]$. In particular the functions $Z_{\eta,\sigma}$ are
	left continuous, even at a latitude carrying mass. The two functions
	and $m_\eta$ determine a zonal measure. Indeed, the cap integrals give
	the distribution of $t$ weighted by $|t|$ on each open hemisphere. Divide
	by $|t|$ there and add the mass at zero. The resulting distribution
	determines $\eta$ since the $G$-average of each continuous function
	depends only on $t$.
	
	\Needspace{14\baselineskip}
	\begin{theorem}[Cap criterion]\label{rot:criterion}
		Let $\rho$ be a centered spanning zonal probability measure. If $A_\lambda=0$,
		there is no solution. If $A_\lambda>0$, the following are equivalent.
		\begin{enumerate}
			\item $S(K[k],\C,\cdot)=\rho$ for some $K\in\K$.
			\item $c_\C(\rho)=1$.
			\item One has $m_\rho/A_\rho\ge m_\lambda/A_\lambda$. For each sign,
			$Z_{\rho,\sigma}$ vanishes wherever $Z_{\lambda,\sigma}$ vanishes and
			\begin{equation}\label{rot:criterionquot}
				\alpha\longmapsto
				(\sin\alpha)^k\,\frac{Z_{\rho,\sigma}(\tan\alpha)}
				{Z_{\lambda,\sigma}(\tan\alpha)}
			\end{equation}
			is nondecreasing on the subset of $(0,\pi/2]$ where the denominator is positive.
		\end{enumerate}
		In this case a zonal solution can be chosen.
	\end{theorem}
	
	This is an integral formulation of the mixed problem treated by
	Brauner, Hofst\"atter and Ortega-Moreno \cite[Theorem~6.11]{bho}.
	We explain its relation to their conditions and to the cap quotients of
	Mussnig and Ulivelli \cite[\S5.2]{mu} below. When $A_\lambda>0$ we also compute $1-c_\C(\rho)$ for
	data failing the conditions.
	
	Translate $K$ into $MB^n$ and test its mixed area measure against
	$h_{[o,e]}=t_+$. Monotonicity gives
	$nV(K[k],[o,e],\C)\le M^k A_\lambda$, proving the first assertion
	since $A_\rho>0$. Henceforth $A_\lambda>0$, so
	$nV_\C(B^n[k+1])=\lambda(\Sph)>0$. Theorem~\ref{thm:main} gives (i)$\Leftrightarrow$(ii).
	Moreover we may choose a zonal maximizer $E$. Each rotation of a
	maximizer by an element of $G$ is again a maximizer. Their Minkowski
	average, obtained by integrating the support functions against Haar
	probability measure on $G$, is feasible. By concavity of $K\mapsto V_\C(K[k+1])^{1/(k+1)}$ it
	also maximizes, first for finite averages and then by uniform approximation
	of the integral. Under (ii), dilating $E$ gives a zonal solution.
	
	\subsection{Meridian profiles and cap integrals}
	
	Let $D=B^n\cap e^\perp$, fix a unit vector $v\in e^\perp$ and let $L$ be
	zonal. Its projection onto $e^\perp$ is a disk $R_LD$. Write $\ell_L$
	for the length of its vertical fibre above $R_Lv$. Put
	\[
	f_{L,\sigma}(x)=h_L(xv+\sigma e),\qquad
	r_{L,\sigma}(x)=\partial_- f_{L,\sigma}(x)\quad(x>0),
	\]
	where $\partial_-$ is the left derivative.
	
	\begin{lemma}\label{rot:profiles}
		The two radii $r_{L,\sigma}$ are nonnegative, nondecreasing and left
		continuous, with limit $R_L$ at infinity and integrable tails
		$R_L-r_{L,\sigma}$. If $R_L>0$, define probabilities $\pi_{L,\sigma}$
		on $[0,\infty)$ by
		$\pi_{L,\sigma}([0,x))=r_{L,\sigma}(x)/R_L$.
		After a translation along the axis,
		\begin{equation}\label{rot:profile}
			f_{L,\sigma}(x)=\frac{\ell_L}{2}
			+R_L\int_{[0,\infty)}\max\{x,y\}\dd\pi_{L,\sigma}(y)
			\qquad(x\ge0).
		\end{equation}
		Conversely any two probabilities with finite first moments, any radius
		$R_L>0$ and any $\ell_L\ge0$ occur in this way.
	\end{lemma}
	
	\begin{proof}
		Write $R=R_L$. By rotation, $f_{L,\sigma}$ is the maximum of affine
		functions $ax+\sigma z$ with $av+ze\in L$ and $0\le a\le R$.
		Its left derivative selects the smallest maximizing $a$, by the
		directional derivative formula for support functions
		\cite[Theorem~1.7.2]{sch}. Convexity gives the stated monotonicity and
		continuity. The function $f_{L,\sigma}(x)-Rx$ decreases to the largest
		signed height $b_\sigma$ of the outer fibre. The fibre gives a lower
		bound, and compactness forces every limiting maximizing point as
		$x\to\infty$ to have $a=R$, giving the reverse bound. Hence
		\begin{equation}\label{rot:tail}
			f_{L,\sigma}(x)=b_\sigma+Rx+
			\int_x^\infty(R-r_{L,\sigma}(y))\dd y,\qquad b_++b_-=\ell_L .
		\end{equation}
		This proves integrability and the limit of the radii. Center the fibre
		at height zero. The tail integral is $R\int(y-x)_+\dd\pi_{L,\sigma}(y)$
		by Tonelli's theorem, proving \eqref{rot:profile}.
		
		Conversely, take independent $Y_\sigma$ with the prescribed laws. The function
		\[
		h(u)=R\,\mathbb E\max\{b(u),tY_+,-tY_-\}+\tfrac12\ell_L |t|
		\]
		extends homogeneously to a finite sublinear function. Indeed, the
		maximum is the support function of
		$\operatorname{conv}(D\cup\{Y_+e,-Y_-e\})$. The corresponding zonal
		body projects onto $RD$ and has profiles \eqref{rot:profile}.
		Left differentiation under the integral is justified by the bound
		one on the difference quotients of the maximum. Letting $x\to\infty$
		in $f_{L,\sigma}(x)-Rx$ now proves the fibre assertion.
	\end{proof}
	
	\begin{lemma}[Mixed cap identity]\label{rot:capid}
		For zonal $L_1,\ldots,L_d$ and $\mu=S(L_1,\ldots,L_d,\cdot)$,
		\begin{equation}\label{rot:product}
			Z_{\mu,\sigma}(x)=\kappa_d\prod_{i=1}^{d}r_{L_i,\sigma}(x),
			\qquad
			m_\mu=\kappa_d\sum_{i=1}^{d}\ell_{L_i}\prod_{j\ne i}R_{L_j}.
		\end{equation}
	\end{lemma}
	
	\begin{proof}
		We first compute volume. At radius $0\le a\le R=R_L$ the largest
		signed height in $L$ is
		\[
		z_\sigma(a)=\inf_{x\ge0}\{f_{L,\sigma}(x)-ax\}
		=b_\sigma+\int_0^\infty
		(R-\max\{a,r_{L,\sigma}(y)\})\dd y .
		\]
		The first formula follows by intersecting the supporting halfspaces
		with the fibre, using rotational symmetry to take horizontal direction
		$v$. For the second, \eqref{rot:tail} gives the integrand $R-a$
		before the cut $x$ and $R-r_{L,\sigma}(y)$ after it. Monotonicity of
		$r_{L,\sigma}$ permits the smaller value throughout by a single cut,
		possibly in the limit at infinity. Integrate $z_++z_-$ on $RD$ and use
		\[
		\int_{RD}(R-\max\{|w|,a\})\dd w
		=\int_a^R\kappa_d s^d\dd s=\frac{\kappa_d}{n}(R^n-a^n).
		\]
		Thus $nV_n(L)/\kappa_d=n\ell_L R^d+
		\sum_\sigma\int_0^\infty(R^n-r_{L,\sigma}^n)\dd y$.
		The radii and fibre lengths are Minkowski additive by the support
		formula and addition of the exposed faces with normal $v$. Polarization
		therefore gives, abbreviating the quantities for $L_i$ by indices,
		\begin{equation}\label{rot:mv}
			\frac n{\kappa_d}V(L_1,\ldots,L_n)=
			\sum_{i=1}^n\ell_i\prod_{j\ne i}R_j+
			\sum_\sigma\int_0^\infty
			\left(\prod_{i=1}^nR_i-\prod_{i=1}^n r_{i,\sigma}(y)\right)\dd y .
		\end{equation}
		All coefficients are integrable by telescoping the products and using
		Lemma~\ref{rot:profiles}.
		
		Take $L_n=\operatorname{conv}(D\cup\{\sigma x e\})$ and subtract the
		identity with $L_n=D$. The radii agree except on side $\sigma$ up to
		$x$, where the cone has radius zero in place of one. Consequently
		\[
		\int_0^x Z_{\mu,\sigma}(y)\dd y
		=\int(\sigma xt-b(u))_+\dd\mu(u)
		=\kappa_d\int_0^x\prod_{i=1}^d r_{i,\sigma}(y)\dd y .
		\]
		The first equality follows by Tonelli. Take left derivatives, then
		limits at infinity, to obtain the cap formula. For any centered
		$\eta$, another application of Tonelli gives
		\begin{equation}\label{rot:D}
			D_\eta=m_\eta+\sum_\sigma
			\int_0^\infty(A_\eta-Z_{\eta,\sigma}(x))\dd x ,
		\end{equation}
		since on $\{\sigma t>0\}$ the missing weighted mass at $u$ is counted
		for a length $b(u)/|t|$. Test \eqref{rot:mv} with $L_n=D$ and compare
		with \eqref{rot:D} for $\mu$ to obtain the equatorial formula.
	\end{proof}
	
	\subsection{The deficit from the prescribed measure}
	
	The cap identity determines the meridian radii if a solution exists.
	We now ask what happens when the cap quotients fail the monotonicity
	test. The first variation then replaces the integrated cap functions by
	convex minorants in a coordinate determined by the references. The area
	between each function and its minorant, with an explicit weight, gives
	the loss in the ball variation.
	
	Since $r_{B^n,\sigma}(x)=x/\sqrt{1+x^2}$ and $\ell_{B^n}=0$,
	Lemma~\ref{rot:capid} gives, with $x=\tan\alpha$,
	\[
	A_\lambda=\kappa_d\prod_{i=1}^q R_{C_i}>0,\quad
	\beta=\frac{m_\lambda}{A_\lambda}=\sum_{i=1}^q\frac{\ell_{C_i}}{R_{C_i}},
	\quad
	w_\sigma(x)=\prod_{i=1}^q\frac{r_{C_i,\sigma}(x)}{R_{C_i}}
	=\frac{Z_{\lambda,\sigma}(x)}{A_\lambda(\sin\alpha)^k}.
	\]
	Here and below an empty product is one. Put $A=A_\rho$, $Z_\sigma=Z_{\rho,\sigma}$ and
	\[
	P_\sigma(x)=\int_0^x Z_\sigma(y)\dd y,\qquad
	W_\sigma(x)=\int_0^x w_\sigma(y)\dd y .
	\]
	For $0\le a\le A$ define
	\begin{align*}
		M_\sigma(a)&=\sup_{x\ge0}\{aW_\sigma(x)-P_\sigma(x)\},\\
		\Phi(a)&=a\left(\beta+\sum_\sigma\int_0^\infty(1-w_\sigma(x))\dd x\right)
		+\sum_\sigma M_\sigma(a).
	\end{align*}
	These quantities are finite. Indeed, \eqref{rot:D} gives
	$P_\sigma(x)=Ax+O(1)$ and Lemma~\ref{rot:profiles} gives
	$W_\sigma(x)=x+O(1)$. Each $M_\sigma$ is convex, nondecreasing and
	lower semicontinuous as a supremum of affine functions. Convexity
	and lower semicontinuity imply continuity also at the endpoints.
	
	\begin{proposition}\label{rot:deficit}
		Set
		\[
		\tau=\max\{a\in[0,A]:\Phi(a)\le D_\rho\},\qquad
		J_\sigma(x)=\max_{0\le a\le\tau}\{aW_\sigma(x)-M_\sigma(a)\}.
		\]
		Then
		\begin{equation}\label{rot:gap}
			1-c_\C(\rho)=\sum_\sigma\int_0^\infty
			\frac{P_\sigma(x)-J_\sigma(x)}{(1+x^2)^{3/2}}\dd x .
		\end{equation}
		In particular the variational deficit can be evaluated by one-dimensional
		operations on the data. Here $J_\sigma$ is the greatest minorant of $P_\sigma$ of the form
		$\psi\circ W_\sigma$ with $\psi$ convex on $[0,\infty)$ and all its secant slopes in $[0,\tau]$.
	\end{proposition}
	
	\begin{proof}
		For the zonal maximizer $E$ chosen above let
		\[
		\theta=\frac{S(E[k],\C,\cdot)}{nV_\C(E[k+1])},\quad
		\tau_0=A_\theta,\quad s_\sigma=r_{E,\sigma}/R_E,\quad
		J^0_\sigma(x)=\int_0^x Z_{\theta,\sigma}(y)\dd y .
		\]
		Here $R_E>0$ since a point or axial segment would give $V_\C(E[k+1])=0$
		as $k+1\ge2$. By \eqref{rot:product},
		\begin{equation}\label{rot:theta}
			\tau_0=\frac{A_\lambda R_E^k}{nV_\C(E[k+1])}>0,\qquad
			Z_{\theta,\sigma}=\tau_0 w_\sigma s_\sigma^k,\qquad
			m_\theta=\tau_0(\beta+k\ell_E/R_E).
		\end{equation}
		
		\emph{Contact.}
		For a zonal $L$ of radius one, formula \eqref{rot:profile} and Tonelli
		give, with $P_{\eta,\sigma}(x)=\int_0^x Z_{\eta,\sigma}(y)\dd y$,
		\[
		\eta(h_L)=A_\eta\ell_L+D_\eta+
		\sum_\sigma\int P_{\eta,\sigma}\dd\pi_{L,\sigma} .
		\]
		Indeed, after subtracting the disk and segment terms from the support
		function, the integrands are $(\sigma yt-b(u))_+$ as in the proof of
		Lemma~\ref{rot:capid}. The translation term integrates to zero.
		Thus with $g_\sigma=P_\sigma-J^0_\sigma$, \eqref{eq:variation} reads
		\begin{equation}\label{rot:contact}
			0\le \rho(h_L)-\theta(h_L)
			=(A-\tau_0)\ell_L+D_\rho-D_\theta+
			\sum_\sigma\int g_\sigma\dd\pi_{L,\sigma}.
		\end{equation}
		Equality holds at $L=E/R_E$. By Lemma~\ref{rot:profiles} the length
		and the two laws can be varied independently. Letting the length
		increase gives $\tau_0\le A$ and setting it to zero at the minimizer
		gives $(A-\tau_0)\ell_E=0$. Replacing either law at the minimum by a
		point mass at any $x\ge0$ shows that its integral of $g_\sigma$ is at
		most $g_\sigma(x)$. By continuity $g_\sigma$ takes its minimum throughout
		$\supp\pi_{E,\sigma}$. At the smallest point $x_0$ of this support,
		$J^0_\sigma(x_0)=0$ by \eqref{rot:theta}, so the minimum is nonnegative.
		Since $g_\sigma(0)=0$, it is zero. It follows that $D_\rho=D_\theta$.
		For $L=B^n$, both laws have density $(1+x^2)^{-3/2}$ and $\ell_{B^n}=0$.
		As $\theta(\Sph)=c_\C(\rho)$, \eqref{rot:contact} gives \eqref{rot:gap}
		with $J^0_\sigma$ in place of $J_\sigma$.
		
		\emph{The minorant.}
		Fix a sign and suppress it. The identity
		$\mathrm dJ^0=\tau_0 s^k\,\mathrm dW$ shows that $J^0$ is a convex
		function of $W$ with slopes in $[0,\tau_0]$. It is constant on every
		interval on which $W$ is constant, and successive nondegenerate
		secant slopes are ordered since $s$ is nondecreasing. By contact,
		$J^0\le P$. On any component of $\{J^0<P\}$ the law $\pi_E$ has no
		mass, so $s$ is constant there and $J^0$ is affine in $W$.
		A bounded component has contact at both ends, including the possible
		endpoint zero. Any competing minorant lies below the chord, or below
		the common value if $W$ is constant. On an unbounded component $s=1$,
		so no competing minorant can exceed $J^0$ starting from the left
		endpoint. This proves maximality. For a line of slope $a$ the greatest
		allowed intercept is $-M(a)$. Supporting lines of $J^0$ in the
		$W$-coordinate, including the constant support at zero, now give
		$J^0(x)=\max_{0\le a\le\tau_0}\{aW(x)-M(a)\}$.
		
		\emph{The upper slope.}
		The difference $\tau_0 W-J^0$ increases to
		$\tau_0\int_0^\infty w(1-s^k)\dd x$. This limit is reached or approached
		on the contact set. Indeed, if the support of $\pi_E$ is bounded,
		$s=1$ beyond its last point. Otherwise take a sequence of support
		points tending to infinity. Since $P\ge J^0$ with equality at those
		points,
		\[
		M_\sigma(\tau_0)=\tau_0\int_0^\infty w_\sigma(1-s_\sigma^k)\dd x .
		\]
		Using \eqref{rot:D} and \eqref{rot:theta} in $D_\rho=D_\theta$ yields
		$D_\rho=\Phi(\tau_0)+k\tau_0\ell_E/R_E$.
		If $\tau_0=A$ this gives $\tau_0=\tau$. Otherwise $\ell_E=0$ by contact.
		Since $\Phi$ is convex with $\Phi(0)=0$ and $\Phi(\tau_0)=D_\rho>0$
		by spanning, $\Phi(a)>D_\rho$ for $a>\tau_0$. Thus again $\tau_0=\tau$,
		which completes the proof.
	\end{proof}
	
	\begin{proof}[Conclusion of the proof of Theorem~\ref{rot:criterion}]
		If $c_\C(\rho)=1$, the continuous nonnegative gaps in \eqref{rot:gap}
		vanish identically. Taking left derivatives in $P_\sigma=J_\sigma$
		and using \eqref{rot:theta} gives $Z_\sigma=\tau w_\sigma s_\sigma^k$.
		At infinity this yields $\tau=A$. Now \eqref{rot:criterionquot}
		equals $A s_\sigma^k/A_\lambda$ wherever defined. The vanishing
		condition holds, and $D_\rho=D_\theta$ together with \eqref{rot:D}
		gives $m_\rho=m_\theta\ge A\beta$.
		
		Conversely, (iii) implies $Z_\sigma\le A w_\sigma$, since the quotients
		$Z_\sigma/w_\sigma$ increase to $A$. Consequently $AW_\sigma-P_\sigma$
		is nondecreasing and $M_\sigma(A)=\int_0^\infty(Aw_\sigma-Z_\sigma)\dd x$.
		Formula \eqref{rot:D} gives $\Phi(A)=A\beta+D_\rho-m_\rho\le D_\rho$.
		Thus $\tau=A$. Each $P_\sigma$ is constant where $W_\sigma$ is flat
		and convex in $W_\sigma$ with slopes in $[0,A]$, since its increments
		are integrals of the nondecreasing quotient against $\mathrm dW_\sigma$.
		It is therefore its own greatest minorant. By \eqref{rot:gap},
		$c_\C(\rho)=1$.
	\end{proof}
	
	\subsection{Reconstruction and comparison with earlier criteria}
	
	The formulas also describe \emph{all zonal solutions}. For the reconstruction formula $\rho$ may
	be any centered finite positive zonal measure
	with $A_\rho>0$. No spanning or normalization is needed for the
	reconstruction. For $A_\lambda>0$, condition (iii) of
	Theorem~\ref{rot:criterion} characterizes solvability in the zonal class.
	Indeed, \eqref{rot:product} forces
	\begin{equation}\label{rot:explicit}
		R_K=\left(\frac{A_\rho}{A_\lambda}\right)^{1/k},\qquad
		\ell_K=\frac{R_K}{k}\left(\frac{m_\rho}{A_\rho}-\beta\right),\qquad
		\frac{r_{K,\sigma}}{R_K}
		=\left(\frac{Z_{\rho,\sigma}}{A_\rho w_\sigma}\right)^{1/k}
		\quad(w_\sigma>0)
	\end{equation}
	and the vanishing condition. Conversely, under (iii) extend the last
	quotient after taking the root by zero wherever $w_\sigma=0$. The
	resulting $s_\sigma$ is nondecreasing, left continuous and tends to
	one. Its tail is integrable since
	$Z_{\rho,\sigma}/A_\rho=w_\sigma s_\sigma^k\le s_\sigma$
	and \eqref{rot:D} holds. Lemma~\ref{rot:profiles} constructs $K$,
	and \eqref{rot:product} gives precisely the prescribed cap integrals
	and equatorial mass. Hence the mixed area measure equals $\rho$.
	Any other nonnegative, nondecreasing, left continuous extension works
	as well, since the initial zero interval is bounded. If both weights
	are positive everywhere, \eqref{rot:profile} gives uniqueness up to
	translation along the axis. When a weight vanishes, the possible
	extensions describe the exact freedom at the corresponding pole.
	
	\paragraph{Nonspanning data.}
	We now also allow $A_\rho=0$. A nonzero centered nonspanning zonal measure is either uniform on
	the equator up to scale, or a pair of equal polar masses. Indeed,
	an orbit off the poles and equator already spans $\R^n$, as does the union of the poles and the
	equator. If $A_\lambda=0$ and $V_\C(B^n[k+1])>0$, the segment test at the start of this section forces
	every attainable measure to be equatorial. Conversely $\lambda$ is itself a nonzero multiple of
	the uniform equatorial law, so $(m_\rho/m_\lambda)^{1/k}B^n$ realizes any such $\rho$. Now assume
	$A_\lambda>0$. If $\rho$ is equatorial, the indices of Theorem~\ref{thm:subspace}
	are $r=1$, $j=0$ since every reference has positive horizontal
	radius. Hence $k=1$ is necessary, and an axial segment of length
	$m_\rho/A_\lambda$ suffices by \eqref{rot:product}. For equal polar
	masses, $r=d$ and $j\le d-k$, so that $j=d-k$ is necessary.
	All references must therefore be horizontal disks up to translation.
	Conversely the disk $R_KD$ with radius from \eqref{rot:explicit}
	gives a solution. Thus in both cases these existence tests apply even
	when no symmetry of the solution is assumed.
	
	\paragraph{Ball and disk references.}
	For ball references, $\beta=0$ and $w_\sigma(\tan\alpha)=\sin^q\alpha$.
	Thus for the ordinary problem the only tests, besides centering and
	$A_\rho>0$, are that
	\begin{equation}\label{rot:ordinary}
		F_\sigma(\alpha)=
		\frac{\displaystyle\int_{\{\sigma t>\cos\alpha\}}|t|\dd\rho(u)}
		{(\sin\alpha)^{n-1-k}},\qquad 0<\alpha\le\pi/2,
	\end{equation}
	be nondecreasing for both signs. The normalization of $\Psi_k$ only
	changes the dilation of the solution. This recovers
	\cite[Theorem~1.1]{mu} in ambient dimension $n$ and, for $k<n-1$,
	the integral form of \cite[Corollary~A]{bho}. The case $k=n-1$ is
	automatic by inclusion of caps. To see the support formula in \cite{mu},
	use the unscaled measure $S(K[k],B^n[q],\cdot)=\rho$ and translate $K$ so
	$f_{K,-}(0)=0$. Integrating the radii in \eqref{rot:explicit} gives
	\[
	f_{K,\sigma}(\tan\alpha)=f_{K,\sigma}(0)+
	\int_0^\alpha\left(\frac{F_\sigma(s)}{\kappa_d}\right)^{1/k}
	\frac{\dd s}{\cos^2s},\qquad
	f_{K,+}(0)=\ell_K+\sum_\sigma\int_0^\infty(R_K-r_{K,\sigma})\dd x .
	\]
	The last equality follows from \eqref{rot:tail}. Each tail integral is
	the supremum of its truncations, giving the two suprema in the constant
	of \cite[Theorem~1.1]{mu}. Multiply by $\cos\alpha$ on the hemispheres
	and take the value $R_K$ on the equator. For disk references $C_i=D$,
	$w_\sigma=1$ and $\beta=0$, so every centered zonal datum with
	$A_\rho>0$ is obtained, as in \cite[Theorem~5.1]{mu} and
	\cite[Theorem~6.4]{bho}. In general \eqref{rot:explicit} uses the
	quotients proposed in \cite[(5.1)]{mu}, with the separate conditions
	at zero denominators and at the equator.
	
	\paragraph{The differential formulation.}
	We give the passage to the conditions of \cite[Theorem~A,
	Lemma~6.6 and Theorem~6.11]{bho}, specifying the representatives at
	jumps. Reflect the lower hemisphere across the equator when working with the minus sign. Let
	$\zeta$ be the image of
	$\rho|_{\{\sigma t>0\}}$ under $u\mapsto |t|$. For $0<y<1$ put
	\[
	x(y)=\sqrt{1-y^2}/y,\quad
	G(y)=\int_{(y,1]}s\dd\zeta(s),\qquad
	H(y)=\prod_i r_{C_i,\sigma}(x(y)).
	\]
	Thus $G=Z_{\rho,\sigma}\circ x$ and $H$ is the product of the
	reference radii taken from the polar side, the $t^\times$ convention
	of \cite[\S6.2]{bho} at $t=\sigma y$. Indeed the support profile on
	this hemisphere is $y f_{C_i,\sigma}(x(y))$. Applying
	$\sqrt{1-y^2}(1-y\partial_+)$ to it gives $r_{C_i,\sigma}(x(y))$ by
	the one-sided chain rule. Both $G$ and $H$ are right continuous.
	Write $a=\sup\{y\in(0,1):H(y)>0\}$, which is positive.
	The support condition is $\zeta((a,1])=0$, exactly the zero-denominator
	condition. At the equator the required inequality is
	$m_\rho\prod_i R_{C_i}\ge
	A_\rho\sum_i\ell_{C_i}\prod_{j\ne i}R_{C_j}$, by \eqref{rot:explicit}
	and \cite[(3.8)]{bho}.
	
	On $(0,a)$ the quotient $G/H$ must be nonincreasing. This is equivalent
	to nonnegativity of the Stieltjes measure
	\begin{equation}\label{rot:stieltjes}
		-\frac1y\dd(G/H)=\frac1{H(y)}\dd\zeta(y)
		+G(y-)\left(-\frac1y\dd(1/H)(y)\right).
	\end{equation}
	Indeed, $\mathrm dG=-y\,\mathrm d\zeta$ and the product rule uses the
	right value of $1/H$ with the left value of $G$ at a common jump
	\cite[Lemma~2.8]{bho}. Thus in comparing with \cite[(6.12)]{bho}
	we take the coefficient of $\dd\zeta$ in the polar-side representative
	as in \cite[Theorem~A(iii)]{bho}. This matters on the lower hemisphere,
	where the signed coordinate $t$ decreases towards the pole.
	Positivity implies finiteness. Near zero the right side is
	bounded above by $H^{-1}\mathrm d\zeta$, since $1/H$ is nondecreasing
	and bounded there. Away from zero use the bounded variation of the
	nonnegative nonincreasing quotient. At zero the equatorial atom divided
	by $\prod_i R_{C_i}$ is nonnegative. The endpoint limit also follows,
	since
	\[
	y\,\zeta((y,1])\le G(y)\le a\,\zeta((y,1])
	\quad\Longrightarrow\quad
	\lim_{y\uparrow a}\frac{\zeta((y,1])}{H(y)}
	=\frac1a\lim_{y\uparrow a}\frac{G(y)}{H(y)} .
	\]
	
	Here open caps are paired with $H(y)$ as in \cite[Lemma~6.6]{bho}.
	For the closed caps in \cite[Theorem~6.11(iv)]{bho} we take left
	limits of both numerator and denominator in $y$.
	The distinction matters for accumulating jumps. For instance let
	$n=3$, $k=1$, $K=D$ and take a reference of radius one with upper
	law $\mathbb P(Y=2^{-j})=2^{-j}$ for $j\ge1$ in
	Lemma~\ref{rot:profiles}. For its mixed area measure $G=\kappa_2H$
	by \eqref{rot:product}. At $y_j=(1+4^{-j})^{-1/2}$ one has
	$H(y_j-)=2H(y_j)$. Pairing the closed cap with $H(y_j)$ would give
	limit $2\kappa_2$ along these latitudes and $\kappa_2$ at continuity
	points tending to one. The matched convention gives the single limit $\kappa_2$.
	
	\paragraph{The smooth criterion.}
	For $q>0$ and ball references, $H(y)=(1-y^2)^{q/2}$.
	If $\rho$ has continuous zonal density $\varphi(t)$ with respect to spherical
	area, differentiation shows that $(G/H)'(y)\le0$ is equivalent to
	\[
	(1-y^2)^{(n-1)/2}\varphi(\sigma y)
	\ \ge\ q\int_y^1 s(1-s^2)^{(n-3)/2}\varphi(\sigma s)\dd s .
	\]
	The strict version is the inequality in Firey's smooth problem
	\cite{fireyrev}, in the form recalled in \cite[Theorem~1.1]{bho}.
	The distinction between the two solution classes can be seen directly.
	
	The non-strict inequality for $\sigma=+1$ is also the necessary
	cap estimate used by Hu and Xiong \cite[(5.1)]{hx} in constructing
	their polynomial examples.
	
	Suppose $\varphi>0$ and use the unscaled equation $S(K[k],B^n[q],\cdot)=\rho$.
	For $0<\alpha<\pi/2$ write $r(\alpha)=r_{K,\sigma}(\tan\alpha)$,
	$a=r/\sin\alpha$ and $c=r'/\cos\alpha$, suppressing the sign.
	Assume the weak inequalities, which already give a zonal solution.
	Every zonal solution has the same radii. By \eqref{rot:explicit} and the spherical area element,
	\[
	a^k=\frac{d}{\sin^d\alpha}
	\int_{\cos\alpha}^1 s(1-s^2)^{(d-2)/2}\varphi(\sigma s)\dd s,
	\qquad
	k a^{k-1} c=d\varphi(\sigma\cos\alpha)-q a^k .
	\]
	The second identity follows by differentiating $r^k=a^k\sin^k\alpha$.
	Thus strictness is equivalent to $c>0$, including at the equator by
	continuity. Indeed $a$ has the same equatorial value on both sides by
	centering, and at the pole both $a$ and $c$ tend to
	$\varphi(\sigma)^{1/k}$ by the integral formula.
	
	For completeness let $h(\alpha)=h_K(v\sin\alpha+\sigma e\cos\alpha)$.
	The identity $h(\alpha)=\cos\alpha\,f_{K,\sigma}(\tan\alpha)$ gives
	$r=h\sin\alpha+h'\cos\alpha$, so $c=h+h''$ and
	$a=h+h'\cot\alpha$. These are the eigenvalues of
	$\nabla^2_S h+hI$ in the meridional and transverse directions, respectively,
	by the spherical metric $\mathrm d\alpha^2+\sin^2\alpha\,\mathrm d\omega^2$
	with $\mathrm d\omega^2$ the unit metric on $S^{d-1}$. The first derivatives
	match across the equator because $\ell_K=0$ makes the horizontal
	support face a singleton. The second derivatives match by the formula
	for $c$. At each pole $h'\to0$ and $h''$ has a limit, so the radial
	function is $C^2$ in geodesic normal coordinates there
	($h'(\alpha)/\alpha\to h''(0)$). Consequently the strict inequalities
	for $0\le y<1$ characterize solutions with $C^2$ support function and
	positive definite $\nabla^2_S h+hI$, whereas weak inequalities give
	existence in the class of compact convex sets.
	
	\subsection{Weak cylinders and an explicit maximization}\label{rot:xi}
	
	Take $1\le k<d$ and ball references, so $q=d-k>0$. We work with
	$S_k(K,\cdot)=\mu=M\rho$, where $\rho\in\PP$ is zonal and $M>0$.
	This is the normalization in Xi's weak identities. The scalar criterion
	uses the probability $\rho$ and is unaffected by the change of scale
	in \eqref{eq:normal}. Write $\omega=\HH^d\!\restriction\Sph$.
	First we explain why the same datum can have very different weak
	solutions, even when it satisfies Xi's sufficient condition.
	
	\begin{proposition}[Weak cylinders]\label{rot:cylinder}
		Let $R=(A_\mu/\kappa_d)^{1/k}$ and $\delta=S_k(RD,\cdot)$.
		If $D_\mu>D_\delta$, the cylinder
		\begin{equation}\label{rot:xicylinder}
			Z=RD+s[-e,e],\qquad s=\frac{D_\mu-D_\delta}{2k\kappa_d R^{k-1}}
		\end{equation}
		is a weak solution in Xi's sense.
		
		The inequality $D_\mu>D_\delta$ holds whenever $\mu$ admits
		an exact solution which is not a translate of a cylinder about
		$\R e$ (possibly of zero height). In this case
		$|S_k(Z,\cdot)|>M$, so that $Z$ is not variational.
	\end{proposition}

	\begin{proof}
		Put $\eta=S_k(Z,\cdot)$. Both the disk and the cylinder have
		$r_{L,\sigma}(x)=R$ for $x>0$. By \eqref{rot:product},
		\[
		Z_{\eta,\sigma}(\tan\alpha)=Z_{\delta,\sigma}(\tan\alpha)
		=A_\mu\sin^q\alpha,\qquad
		m_\eta=2k\kappa_d R^{k-1}s,\qquad m_\delta=0 .
		\]
		Thus $A_\eta=A_\mu$ and \eqref{rot:D} gives $D_\eta=D_\mu$.
		For any unit $v\in e^\perp$, the normal cone at $Rv\pm se$ is generated
		by $v$ and $\pm e$. Its dimension is two, at most $n-k$. Hence
		$f\in\mathcal X_k(Z)$ satisfies
		\[
		f(bv+te)=b f(v)+t_+ f(e)+(-t)_+ f(-e),\qquad b=\sqrt{1-t^2}.
		\]
		Averaging over the rotations fixing $e$ reduces the test to a linear
		combination of $b,t_+,(-t)_+$. The two measures agree on these three
		functions by centering and the preceding identities.
		
		Now let $K$ be a zonal exact solution, which exists under the second
		hypothesis by Theorem~\ref{rot:criterion} and scaling. It is unique
		up to translation by Corollary~\ref{cor:ordinary}. By \eqref{rot:product},
		$R_K=R$ and
		\[
		Z_{\mu,\sigma}(\tan\alpha)=A_\mu\sin^q\alpha\,
		\big(r_{K,\sigma}(\tan\alpha)/R\big)^k
		\le Z_{\delta,\sigma}(\tan\alpha).
		\]
		Equality everywhere for both signs would give a cylinder by
		\eqref{rot:tail}. Thus the inequality is strict on an interval for at
		least one sign, by left continuity. Formula~\eqref{rot:D} gives
		$D_\mu>D_\delta$. Applying the support integral formula used in
		\eqref{rot:contact} to $B^n$ and using $D_\mu=D_\eta$ gives
		\[
		|\eta|-M=\sum_\sigma\int_0^\infty
		\frac{\int_0^x(Z_{\delta,\sigma}(y)-Z_{\mu,\sigma}(y))\dd y}
		{(1+x^2)^{3/2}}\dd x>0 .
		\]
		This violates \eqref{weak:var} at $B^n$, a test also available in
		\cite[Theorem~5.4]{xi}. The homogeneous extension of $1$ is the
		Euclidean norm and fails linearity on the rim cones.
	\end{proof}
	
	Consequently, in the relative weak topology on exactly realizable
	zonal probabilities in $\PP$, an open dense set admits both an exact
	solution and a nonvariational weak cylinder. Indeed the data of
	cylinders, including disks, form a relatively closed set. For $M=1$
	the radius and half-height in \eqref{rot:xicylinder} vary continuously
	with the datum since $A_\rho>0$. Weak continuity of the area measure
	gives closedness. For density of the complement, take a zonal solution
	$K$ and normalize $S_k(K+\varepsilon B^n,\cdot)$ to mass one.
	Both meridian radii are strictly increasing by Minkowski additivity.
	Uniqueness therefore excludes a cylinder, and the probabilities tend
	to the original datum.
	
	For example, $\mu=\omega$ satisfies Xi's density hypothesis and
	$B^n$ is exact. In dimension three for $k=1$, \eqref{rot:xicylinder}
	gives $R=1$, $s=\pi/2-1$ and $|S_1(Z,\cdot)|=2\pi(\pi-1)>4\pi$.
	Indeed $D_\omega=\pi^2$ by spherical integration and $D_\delta=2\pi$
	by \eqref{rot:D}, since $\int_0^\infty(1-x/\sqrt{1+x^2})\dd x=1$.
	Also $|S_1(Z,\cdot)|=\omega(h_Z)$ by symmetry of mixed volumes.
	For the probability $\omega/(4\pi)$ the corresponding ball and
	cylinder are $B^3/(4\pi)$ and $Z/(4\pi)$, respectively. The latter
	has first area measure of mass $(\pi-1)/2$.
	
	\begin{example}[An exact solution outside Xi's density hypothesis]\label{rot:example}
		For every $1\le k<d$ consider the even, smooth positive density
		\begin{equation}\label{rot:xidensity}
			\dd\mu=\varphi(t)\dd\omega,\qquad
			\varphi(t)=w(t)^{k-1}\big(w(t)+\tfrac{k}{d}(1-t^2)\big),
			\qquad w(t)=1-\tfrac12t^2.
		\end{equation}
		The individual projection test of Theorem~\ref{xi:density} fails
		on every $(n-k)$-plane containing $e$. For $k=1$ take the two
		hyperplanes equal. In any such subspace choose a unit vector $v\perp e$.
		Indeed, for ball references Corollary~\ref{xi:ball} requires
		convexity of $p(y)=|y|\varphi(\langle y,e\rangle/|y|)^{-1/k}$, $p(o)=0$.
		Here $p(e)=2$ while $p(e\pm v)\le4\sqrt2/3<2$.
		The midpoint value exceeds both endpoint values.
		
		\emph{Evaluating the deficit.}
		For either sign the cap integral of the datum is
		\[
		Z_{\mu,\sigma}(\tan\alpha)
		=d\kappa_d\int_{\cos\alpha}^1
		y(1-y^2)^{(d-2)/2}\varphi(y)\dd y
		=\kappa_d\sin^d\alpha\, w(\cos\alpha)^k ,
		\]
		by differentiation of $(1-y^2)^{d/2}w(y)^k$. Thus $A_\mu=\kappa_d$
		and $m_\mu=0$. The quotient in \eqref{rot:ordinary} for $\rho$ equals
		$\kappa_d(\sin\alpha\,w(\cos\alpha))^k/M$ and is increasing.
		Consequently $\tau=A_\rho$ and $J_\sigma=P_\sigma$ in
		Proposition~\ref{rot:deficit}. Hence $c_k(\rho)=1$.
		
		\emph{Constructing the maximizer directly.}
		There is a second way to see the equality which explains how to
		find the maximizer before using the measure equation. Put
		$a(x)=x/\sqrt{1+x^2}$ and $r_*(x)=a(x)w(1/\sqrt{1+x^2})$. The
		calculation above expresses both prescribed cap integrals as
		$\kappa_d a^q r_*^k$. For a zonal competitor $L$ of radius one
		abbreviate $r_\sigma=r_{L,\sigma}$. Then
		\begin{align}
			\frac{\mu(h_L)}{\kappa_d}
			&=\ell_L+\sum_\sigma\int_0^\infty(1-a^q r_*^k r_\sigma)\dd x ,
			\label{rot:constraint}\\
			\frac{nV_\C(L[k+1])}{\kappa_d}
			&=(k+1)\ell_L+\sum_\sigma\int_0^\infty(1-a^q r_\sigma^{k+1})\dd x .
			\label{rot:objective}
		\end{align}
		Indeed, use the integral formula preceding \eqref{rot:contact} for
		$\mu$ and substitute \eqref{rot:D}. In each hemisphere the term
		from the law $\pi_{L,\sigma}$ is
		$\int_0^\infty Z_{\mu,\sigma}(x)(1-r_\sigma(x))\dd x$ by Tonelli,
		since the law has at most countably many atoms. This proves
		\eqref{rot:constraint}, and \eqref{rot:mv} gives \eqref{rot:objective}.
		
		Subtracting $k+1$ times the constraint from the objective eliminates
		$\ell_L$. For fixed $x$, the minimum of $y^{k+1}-(k+1)r_*^k y$ over
		$y\ge0$ occurs at $y=r_*$. Both profiles $r_\sigma=r_*$ are feasible
		with $\ell_K=0$ by Lemma~\ref{rot:profiles}. In fact $r_*$ increases
		from zero to one and $1-r_*=O(x^{-2})$ at infinity. The resulting
		body $K$ has $h_K=1+t^2/2$ after translation, since
		$\sqrt{1+x^2}+1/(2\sqrt{1+x^2})$ has derivative $r_*$ and differs
		from $x$ by a quantity tending to zero. Apply \eqref{rot:tail}.
		At this body \eqref{rot:constraint}--\eqref{rot:objective} give
		$J:=\mu(h_K)=nV_\C(K[k+1])>0$. We have proved
		\[
		nV_\C(L[k+1])\le (k+1)\mu(h_L)-kJ
		\le \frac{\mu(h_L)^{k+1}}{J^k},
		\]
		where the second inequality is the tangent inequality for $y^{k+1}$ at
		one. The outer bound is homogeneous, hence holds for arbitrary radii
		(the objective vanishes at radius zero). Rotational averaging as in
		the proof of Theorem~\ref{rot:criterion} extends it to all bodies.
		
		It follows that $E=MK/J$ maximizes under $\rho(h_E)=1$.
		Taking $L=B^n$ in \eqref{rot:constraint} and comparing with
		\eqref{rot:mv} for $(K[k],B^n,\C)$ gives $M=nV_\C(K[k],B^n)$.
		Consequently
		\[
		\frac{V_k(E)}{V_k(B^n)}
		=\frac{M^{k+1}}{n\kappa_n J^k}
		=\frac{V_{k+1}(E)}{V_{k+1}(B^n)} .
		\]
		Thus the maximization and two mixed volumes alone give $S_k(K,\cdot)=\mu$
		by Theorem~\ref{thm:main}, without computing that measure in advance.
		
		Since both meridian radii increase strictly, Proposition~\ref{rot:cylinder}
		gives a nonvariational weak cylinder $Z$ of radius one for every
		order in this example. Off the poles and the equator its measure
		$S_k(Z,\cdot)$ has strictly positive density $(q/d)b^{-k}$ with respect
		to $\omega$. Indeed by the cap formula the weighted mass of the cap
		above latitude $y\in(0,1)$ is $\kappa_d(1-y^2)^{q/2}$.
		Differentiate and divide by $y$ and the spherical area factor
		$d\kappa_d(1-y^2)^{(d-2)/2}$, and use reflection for the lower cap.
		
		\emph{Direct maximization in dimension three.}
		For $n=3$ and $k=1$ we can compute both sides of the scalar test without
		first reconstructing $K$. Write $\bar\omega=\omega/(4\pi)$ and
		$P=(3t^2-1)/2$. Here $\varphi=3/2-t^2$, $M=14\pi/3$ and
		$\dd\rho=(1-4P/7)\dd\bar\omega$. For $h=h_L$ we have
		\[
		\frac{V_1(L)}{V_1(B^3)}=\int h\dd\bar\omega,\qquad
		\frac{V_2(L)}{V_2(B^3)}
		=\int \big(h^2-\tfrac12|\nabla_S h|^2\big)\dd\bar\omega.
		\]
		Use \eqref{eq:mixed} for the first formula. For the second,
		\eqref{eq:christoffel} gives the expression after integration by parts
		for smooth $h$. Rotation averages approximating the identity converge
		uniformly and in $H^1$ since $h$ is Lipschitz and rotations act
		continuously on $H^1$ by density of smooth functions. Mixed volumes
		are continuous.
		
		Decompose $h=a+xP+\ell+g$ orthogonally in $L^2(\bar\omega)$, where
		$\ell$ is linear and $g$ is orthogonal to constants, $P$ and all
		linear functions. Since $\int P^2\dd\bar\omega=1/5$, the constraint
		is $a-4x/35=1$. The eigenvalues of $-\Delta_S$ in degrees zero, one
		and two are $0,2,6$, with all higher eigenvalues larger. Hence
		\begin{align*}
			\frac{V_2(L)}{V_2(B^3)}
			&\le (1+4x/35)^2-\tfrac25 x^2-2\|g\|_2^2\\
			&=\frac{245}{237}-\frac{474}{1225}
			\left(x-\frac{70}{237}\right)^2-2\|g\|_2^2 .
		\end{align*}
		The upper bound is attained by
		$h_E=245/237+(70/237)P=(70/79)(1+t^2/2)$.
		Indeed its curvature matrix is
		$\tfrac{70}{79}(w I+\nabla_S t\otimes\nabla_S t)\succ0$
		since $\nabla^2_S t=-tI$. The constant coefficient and the maximum
		therefore give
		\[
		\frac{V_1(E)}{V_1(B^3)}=\frac{245}{237}
		=\frac{V_2(E)}{V_2(B^3)} .
		\]
		Since $M/(3V_\C(E[2]))=79/70$, Theorem~\ref{thm:main} and scaling
		give $S_1((79/70)E,\cdot)=\mu$.
		
		\emph{The weak cylinder at the same normalization.}
		Here $R=1$, $D_\delta=2\pi$ as before and
		$D_\mu=2\pi\int_{-1}^1\sqrt{1-t^2}(3/2-t^2)\dd t=5\pi^2/4$.
		Hence $s=5\pi/8-1$ and $\mu(h_Z)=5\pi^2/2-2\pi$.
		The weak identity at $h_Z$ gives $3V_\C(Z[2])=\mu(h_Z)$.
		For $E_Z=Z/\rho(h_Z)$, the ball already gives a larger objective value since
		\[
		\frac{V_2(E_Z)}{V_2(B^3)}
		=\frac{M^2}{4\pi\mu(h_Z)}=\frac{98}{9(5\pi-4)}
		<1<\frac{245}{237}=\frac{V_2(E)}{V_2(B^3)} .
		\]
		Thus the weak identities and the sufficient hypothesis on the density
		play distinct roles. The former allow a nonminimizing candidate even
		for uniform data. The latter can fail for a datum for which the
		variational equality can be verified explicitly.
	\end{example}
	
	\subsection{Stationary weak solutions near an exact solution}\label{rot:stationary}
	
	The weak cylinder of Proposition~\ref{rot:cylinder} may be far from
	the exact solution. We now change the meridian radius on a single
	short interval. This gives weak solutions arbitrarily close to the
	exact one, even if we impose the first variation identity in every
	two-sided direction. We keep ball references and $1\le k\le n-2$.
	
	\emph{Tests on a meridian sector.}
	Suppose $L$ is zonal with interior and $r_{L,+}$ is constant and
	positive on an open interval $I\subset(0,\infty)$. For each unit
	$v\in e^\perp$ consider the closed sector generated by
	$xv+e$, $x\in I$. We claim that every $f\in\mathcal D(L,\C)$
	is linear on this sector. The analogous assertion holds on the
	lower hemisphere.
	
	Indeed $h_L(xv+e)$ is affine in $x$ on $I$, so $h_L$ is linear
	on the sector by homogeneity and continuity. At any direction $u$
	in its relative interior, each point of $F(L,u)$ maximizes in both
	boundary directions, by writing $u$ as a positive combination of
	the two boundary vectors. Its horizontal component is a positive
	multiple of $v$, by rotational symmetry and the positive slope of
	the profile. Hence all normals there lie in $\operatorname{lin}\{v,e\}$.
	Thus $N(L,F(L,u))$ is two-dimensional and contains the sector,
	so $u$ is in the relative interior of this normal cone.
	
	By Theorem~\ref{wul:main} the test $f$ is therefore linear on
	the sector for $S_k(L,\cdot)$-almost every such $u$, with $v$
	determined by $u$. To pass to all meridians, put
	$p(x)=x/\sqrt{1+x^2}$. By \eqref{rot:product} the cap integral on
	$I$ is a positive constant times $p^q$, which is strictly increasing
	since $q>0$. Thus every open subband has positive measure. By
	rotation invariance the measure has full support in the open band,
	since finitely many rotations of any open patch cover a narrower
	band. The identity expressing $f(u)$ by linear interpolation from
	the two boundary vectors of its sector is continuous in $u$ there.
	It therefore holds throughout the band, and by continuity up to the
	boundary. In particular the rotation average of $f$ on this band
	is a linear combination of $b(u)$ and $t$.
	
	\begin{proposition}[Non-isolation of the exact solution]\label{rot:nonisolated}
		Let $K$ be a zonal body with interior which is not a translate of
		a cylinder about $\R e$. For $\mu=S_k(K,\cdot)$, every Hausdorff
		neighbourhood of $K$ contains a continuum of pairwise nontranslate
		weak solutions with interior that are stationary in all two-sided
		directions and are not variational. In particular this holds for
		$K=B^n$ and $\mu=\omega$.
	\end{proposition}
	\begin{proof}
		By \eqref{rot:tail}, at least one meridian radius is nonconstant.
		Reversing $e$ if necessary, take $r=r_{K,+}$ and choose $x_0>0$
		at which $r$ is not locally constant. For $0<a_1<x_0<a_2<\infty$
		replace $r$ on $(a_1,a_2]$ by the constant $c$ given by
		\[
		c^k=\frac{\int_{a_1}^{a_2}r(x)^k p(x)^q\dd x}
		{\int_{a_1}^{a_2}p(x)^q\dd x}.
		\]
		Since $r$ is nondecreasing and nonconstant on $(a_1,a_2)$, it
		exceeds $r(a_1)$ on a subinterval and is less than $r(a_2)$ on
		another. Hence $r(a_1)<c<r(a_2)$, even for a single jump from zero.
		The modified radius is nondecreasing and left continuous. Keep
		$r_{K,-}$, $R_K$ and $\ell_K$ unchanged. Lemma~\ref{rot:profiles}
		gives a body $L$ with these profiles. Choosing the same height
		for the centre of the outer fibre, we have by \eqref{rot:tail}
		\[
		\|h_L-h_K\|_\infty\le\int_{a_1}^{a_2}|r(x)-c|\dd x\le R_K(a_2-a_1).
		\]
		Thus $L$ belongs to the prescribed neighbourhood and has interior
		if $a_2-a_1$ is sufficiently small.
		
		Put $\eta=S_k(L,\cdot)$. By \eqref{rot:product} the lower cap
		integrals and equatorial masses of $\eta$ and $\mu$ coincide, and
		\[
		Z_{\eta,+}(x)-Z_{\mu,+}(x)
		=\kappa_d\big(c^k-r(x)^k\big)p(x)^q\,\mathbf1_{(a_1,a_2]}(x).
		\]
		Consequently $\eta-\mu$ is carried by the closed band
		$t>0$, $a_1\le b(u)/t\le a_2$, including both boundary latitudes.
		Its integral of $t$ vanishes since $A_\eta=A_\mu$, and its integral
		of $b(u)$ vanishes by \eqref{rot:D} and the choice of $c$. The
		meridian sector argument shows that the rotation average of each
		$f\in\mathcal D(L,\C)$ is a linear combination of these two functions
		on the entire closed band. Hence $\eta(f)=\mu(f)$ by rotation
		invariance. This proves stationarity and thus weak solvability
		by Theorem~\ref{wul:main}.
		
		Fix $a_1$ close to $x_0$ and vary $a_2$ just above $x_0$. The mean
		defining $c^k$ increases strictly, since each additional interval
		has $r\ge r(a_2)>c$ for the old endpoint $a_2$. Thus the modified
		profiles differ from one another and from the original profile.
		Any translation between these bodies would be axial, since their
		horizontal projections coincide, and axial translation leaves the
		meridian radii unchanged. By Theorem~\ref{weak:selection} only the
		translates of $K$ are variational.
	\end{proof}
	
	\section{Stability and generic nonexistence}\label{sec:generic}
	
	Goodey \cite{good} studied weak limits of intermediate area measures and
	the size of their range in the sense of Baire category. See also
	\cite[\S 8.4, Note~3]{sch} for the results of Weil and Goodey. We consider
	the relative topology on the data for the variational problem. The
	restriction to spanning measures is important for compactness.
	
	We call a property \emph{generic} if it holds on a set containing a countable
	intersection of open dense sets. The space $\PP$ of centered
	spanning probabilities is open in the compact metrizable space of
	centered probabilities, since spanning is equivalent to $T_\rho\succ0$.
	In particular $\PP$ is a Baire space, as are its relatively
	closed subsets and their open subsets.
	
	\subsection{Continuity at spanning data}
	
	For $\rho\in\PP$ let $E$ be any maximizer in
	Theorem~\ref{thm:main}. Define
	\[
	R_{\C}(\rho)=\nu_E=\frac{S(E[k],\C,\cdot)}{nV(E[k],B^n,\C)},
	\qquad
	\mathcal R_{\C}=\{\rho\in\PP:\rho=S(K[k],\C,\cdot)
	\text{ for some }K\in\K\}.
	\]
	In general $R_{\C}(\rho)$ need not be spanning. With ball references
	write $R_k$ and $\mathcal R_k$ for the corresponding map and range. Homogeneity and \eqref{eq:normal} ensure that $\mathcal R_k$
	is also the range in $\PP$ for the normalization $\Psi_k$.
	
	\begin{proposition}\label{gen:stable}
		The maps $c_\C$ and $R_\C$ are continuous on $\PP$ and
		$\mathcal R_\C$ is relatively closed. This range is nonempty if
		and only if
		\begin{equation}\label{gen:rank}
			\dim\sum_{i\in I}U_{C_i}\ge |I|+1
			\qquad(\varnothing\ne I\subseteq\{1,\ldots,n-1-k\}).
		\end{equation}
		In that case $R_\C$ is a retraction of $\PP$ onto $\mathcal R_\C$.
		For $\rho_t=(1-t)\rho+tR_\C(\rho)$, $0\le t\le1$, we have
		\[
		R_\C(\rho_t)=R_\C(\rho),\qquad
		c_\C(\rho_t)=(1-t)c_\C(\rho)+t .
		\]
		Thus $\rho\mapsto\rho_t$ defines a strong deformation retraction.
	\end{proposition}
	
	\begin{proof}
		Suppose $\rho_j\to\rho$ in $\PP$, and choose corresponding
		maximizers $E_j$ containing the origin. Lemma~\ref{lem:compact} gives
		$\diam E_j\le 2/\lambda_{\min}(T_{\rho_j})$, uniformly
		bounded since $T_{\rho_j}\to T_\rho\succ0$. By Blaschke selection every
		subsequence has a further subsequence converging to some $E\in\K$.
		Uniform convergence of the support functions gives $\rho(h_E)=1$.
		For any $\rho$-feasible $L$, the sets $L/\rho_j(h_L)$ are eventually
		$\rho_j$-feasible and converge to $L$. Comparing their objective values
		with those of $E_j$ and passing to the limit proves maximality of $E$.
		By continuity of mixed volumes and weak continuity of mixed area measures
		we obtain the asserted convergence along this subsequence. Theorem~\ref{thm:main}
		makes both limits independent of $E$, so convergence holds for the whole
		sequence. Moreover $\mathcal R_{\C}=\{c_{\C}=1\}$.
		
		If \eqref{gen:rank} fails, essentiality of $\C$ gives a sublist of
		size $p$ whose direction spaces span a $p$-space. For any nonzero
		$v$ in this space, adjoining $[-v,v]$ to $(K[k],\C)$ destroys
		essentiality. Hence $S_\C(K)$ is carried by $v^\perp$ for every $K$.
		
		Conversely, assume \eqref{gen:rank} and let $E$ be a maximizer.
		The list $(E[k+1],\C)$ is essential. Every sublist of $(E[k],\C)$
		containing a copy of $E$ spans at least one dimension more than its
		size, since we may adjoin another $E$ without enlarging that span.
		For the remaining nonempty sublists this is \eqref{gen:rank}.
		Adjoining any nondegenerate segment to $(E[k],\C)$ therefore
		preserves essentiality. Thus $\nu_E$ spans, so belongs to
		$\mathcal R_\C$ by dilation. For $\rho\in\mathcal R_\C$ we have
		$\nu_E=\rho$ by Theorem~\ref{thm:main} and its proof.
		
		Put $c=c_\C(\rho)$ and $a=(1-t)c+t$. By \eqref{eq:variation},
		$\rho_t(h_L)\ge a\nu_E(h_L)$ for every $L\in\K$, with equality at
		$E$. Since $\nu_E(h_E)=1/c$, the dilate $(c/a)E$ is feasible for
		$\rho_t$. At this dilate the quotient in \eqref{eq:scalar} is $a$
		and the normalized measure is $\nu_E$. Hence the last inequality
		is the first variation inequality for $\rho_t$ at $(c/a)E$.
		Its converse proves maximality and both formulas. The segment
		depends continuously on $\rho,t$ and fixes $\mathcal R_\C$ pointwise.
	\end{proof}
	
	In particular the conclusion holds for ordinary area measures.
	Condition~\eqref{gen:rank} concerns the existence of some spanning
	measure in the range. The stronger rank condition in
	Theorem~\ref{thm:allunique}, together with full support of
	$S_\C(B^n)$, concerns uniqueness of the maximizer for every
	$\rho\in\PP$.
	
	\subsection{A common null set for the mixed area measures}
	
	For the singularity assertion it suffices to keep \emph{one}
	argument fixed. All other bodies can be chosen after the prescribed
	measure is known.
	
	\begin{theorem}\label{gen:singular}
		Let $1\le k\le n-2$ and $\C=(C_1,\ldots,C_{n-1-k})$ be as in
		Theorem~\ref{thm:main}. The set $\mathcal R_\C$ is closed and nowhere
		dense in $\PP$. For generic $\rho\in\PP$ there is a Borel set
		$N\subset\Sph$ of Hausdorff dimension zero such that
		\[
		\rho(N)=1,\qquad
		S(C_1,L_2,\ldots,L_{n-1},N)=0\quad(L_2,\ldots,L_{n-1}\in\K).
		\]
		Both conclusions hold also with $T_\rho$ prescribed. If every
		support face of $C_1$ is a singleton, one may instead prescribe any
		finite list of continuous moments. In particular for $C_1=B^n$ the
		same $N$ works simultaneously for all ordinary orders
		$1\le k\le n-2$. These assertions remain valid on relatively open
		subsets of the indicated spaces.
	\end{theorem}
	
	\begin{proof}
		Write $D$ for the set of directions $v$ for which $F(C_1,v)$
		is a singleton. It has full spherical measure by differentiability
		almost everywhere of $h_{C_1}$ and homogeneity. Indeed at a point of
		differentiability every $x$ in the face equals $\nabla h_{C_1}(v)$,
		since $h_{C_1}-\langle x,\cdot\rangle$ has a minimum there.
		For $v\in D$ we have
		\begin{equation}\label{gen:atom}
			S(C_1,L_2,\ldots,L_{n-1},\{v\})=0\qquad (L_i\in\K).
		\end{equation}
		Put $H=B^n+s_1C_1+\sum_{i=2}^{n-1}s_i L_i$ with positive
		coefficients. The surface area atom at $v$ is the $(n-1)$-volume
		of $F(H,v)$. Varying $s_1$ translates this face. The coefficient of
		$\prod_{i=1}^{n-1}s_i$ in the area polynomial thus vanishes, proving
		\eqref{gen:atom} by multilinearity.
		
		\emph{Finite approximation.}
		Let $X$ be one of the indicated spaces before imposing open
		conditions. Finitely supported probabilities in $X$ carried by $D$
		are dense in $X$. To begin, apply Carath\'eodory's theorem to the
		vector of the prescribed moments, the coordinate functions, the
		entries of $uu^\top$ and the tests defining a basic weak
		neighbourhood of $\rho\in X$. Its integral belongs to the convex
		hull of its compact image. A finite convex representation thus
		matches all these integrals, including the spanning tensor.
		This suffices for arbitrary prescribed moments when $D=\Sph$.
		
		For the restriction to $D$ with $T=T_\rho$ fixed we give a
		perturbation argument also used in Theorem~\ref{gen:weak}.
		More generally we can require that, for a prescribed $j$-plane
		$U$, $1\le j\le n$, every subfamily of at most $j$ projected
		support vectors is linearly independent. Put $G(u)=(u,uu^\top)$
		and $y=(o,T)$. A full-support probability with these moments exists.
		Indeed subtract a small positive multiple $\varepsilon I/n$ from
		$T$, realize the remaining positive matrix by antipodal pairs along
		its eigenvectors with total weights equal to the eigenvalues, and
		add $\varepsilon$ times uniform probability. Thus $y$ is in the
		relative interior of $\operatorname{conv}G(\Sph)$. A supporting
		affine function nonnegative on the hull and vanishing at $y$ must
		vanish on the whole image by integration.
		
		Take a small simplex about $y$ in this affine hull, contained in the
		convex hull, and represent its vertices by finite convex combinations.
		The resulting finite set of directions has images whose convex hull
		contains a relative neighbourhood of $y$. They carry a probability
		with moments $y$ and all weights positive, since one can first
		allocate a small equal mass to each and represent the remaining
		normalized moment. Mix an arbitrarily small proportion of this
		probability into the finite approximation constructed above.
		Perturb all its directions into $D$, avoiding at each step the inverse
		images under $P_U$ of the spans of at most $j-1$ previously chosen
		projections, including the zero space. These are finitely many
		proper subspaces, so the perturbations can be arbitrarily small.
		Correct the weights on an affinely independent spanning subfamily
		of the chosen images to restore both the mass and $y$. In affine
		coordinates the system stays invertible, and the changes tend to
		zero with the perturbations. Thus positivity is preserved. This
		proves the asserted density. By \eqref{gen:atom} the finite
		approximants carried by $D$ are outside the range, which is
		relatively closed by Proposition~\ref{gen:stable}.
		
		\emph{A common carrier.}
		For each $j\ge1$ put
		\[
		\mathcal F_j=\{S(C_1,L_2,\ldots,L_{n-1},\cdot):
		L_i\in\K,\ L_i\subset jB^n\}.
		\]
		These families are weakly compact by Blaschke selection and weak
		continuity. Let $\mathcal U_j$ consist
		of those $\rho\in X$ for which there are finitely many open spherical
		balls $D_l$, with union $U$, satisfying
		\[
		\sum_l(\diam D_l)^{1/j}<2^{-j},\qquad
		\sup_{\eta\in\mathcal F_j}\eta(U)<2^{-j},\qquad
		\rho(U)>1-2^{-j}.
		\]
		The last inequality is open in $\rho$ for fixed $U$, so $\mathcal U_j$
		is open. Every finite support in $D$ has arbitrarily small neighborhoods
		of uniformly small $\mathcal F_j$-mass. Indeed, for closed neighborhoods
		decreasing to that support the mass functions on $\mathcal F_j$ are
		upper semicontinuous and decrease pointwise to zero by \eqref{gen:atom}.
		Compactness gives uniform convergence by the nested closed set property.
		Thus sufficiently small balls about the support points witness
		membership in $\mathcal U_j$, proving density.
		
		For $\rho\in\bigcap_j\mathcal U_j$ choose such unions $U_j$ and take
		$N=\limsup_j U_j$. The bounds on $\rho(U_j^c)$ are summable, as are
		those on $S(C_1,L_2,\ldots,L_{n-1},U_j)$ for each fixed tuple once
		$jB^n$ contains all the $L_i$.
		Hence $N$ has the required masses. For any $s>0$ the balls from
		$j\ge J$ cover $N$ with sum of $s$th powers of diameters bounded by
		$\sum_{j\ge J}2^{-j}$ for $J>1/s$. Their largest diameter tends to
		zero as $J\to\infty$, so $\mathcal H^s(N)=0$. Restricting the open
		dense sets to any relatively open subset proves the last assertion.
	\end{proof}
	
	One can even prescribe a countable family of choices for $C_1$.
	Take for $D$ the intersection of the corresponding sets of full
	measure and at stage $j$ use the union of the first $j$ compact
	families with bound $jB^n$. In the version with arbitrary prescribed
	moments we require singleton support faces for every such choice.
	For $C_1=B^n$ the same null set also works with any $H$ sliding
	freely inside a ball in the first position. Indeed $H+H'=RB^n$
	implies $S(H,L_2,\ldots,\cdot)\le R S(B^n,L_2,\ldots,\cdot)$
	by multilinearity and positivity.
	
	\begin{remark}\label{gen:full}
		In $\PP$, also with $T_\rho=T\succ0$ fixed, one can additionally
		require $\rho$ to be atomless with full support. These are $G_\delta$
		conditions. Indeed, if $\rho_i\to\rho$ and $\rho_i(\{v_i\})\ge a>0$,
		pass to a subsequence with $v_i\to v$. Every closed ball of positive
		radius about $v$ has $\rho$-mass at least $a$ by weak convergence,
		so $\rho(\{v\})\ge a$. Full support amounts to positivity on each
		nonempty member of a countable open base. To see density, average $\rho$
		over rotations with normalized Haar measure restricted to shrinking
		neighborhoods of the identity. The averages remain centered, are
		atomless and tend to $\rho$. Write $T_i$ for their tensors.
		Choose $\delta_i\downarrow0$ with $\|T_i-T\|/\delta_i\to0$.
		Then $A_i=(T-(1-\delta_i)T_i)/\delta_i$ tends to $T$ and is
		eventually positive definite of trace one. For each such $A_i$,
		let $w$ be uniformly distributed on $\Sph$ and put $x=A_i^{1/2}w$.
		The law of $x/|x|$ weighted by $n|x|^2$ is a centered probability
		with tensor $n\mathbb E(xx^\top)=A_i$. It is atomless and has full
		support because the direction map is a diffeomorphism. Mixing this
		probability into the $i$th average with weight $\delta_i$ restores
		$T$ without affecting convergence.
	\end{remark}
	
	In particular the first variation can compare mutually singular
	probabilities. More precisely,
	for $1\le k\le n-2$ and generic $\rho$ we have
	\[
	c_{\C}(\rho)\,\nu_E(h_L)\le\rho(h_L)\quad(L\in\K),
	\qquad \rho\perp\nu_E .
	\]
	This follows from \eqref{eq:variation} and Theorem~\ref{gen:singular}
	because the exceptional set $N$ works for all $K$, including the
	maximizer selected by $\rho$.
	
	\subsection{Which solutions persist for generic data?}\label{sec:weakgeneric}
	
	Throughout this subsection $1\le k\le n-2$. Theorem~\ref{gen:singular}
	concerns equality of measures. A generic nonexistence statement for
	weak solutions without further qualification is impossible.
	Theorem~\ref{flat:theorem} already gives a family of them for every
	datum. The situation for solutions with interior is more informative.
	
	\begin{theorem}\label{gen:weak}
		In $\PP$, also with a positive definite tensor $T_\rho$ prescribed,
		the following hold for generic $\rho$.
		\begin{enumerate}
			\item Every weak solution $K$ for $\rho$ satisfies
			\begin{equation}\label{gen:cones}
				\overline{\bigcup_{\substack{x\in\bd K\\2\le\dim N(K,x)\le n-k}}
					\big(N(K,x)\cap\Sph\big)}=\Sph .
			\end{equation}
			In particular no weak solution is smooth or polytopal.
			\item If the reference bodies are smooth, the variational solution is
			unique up to translation and has interior. Its mixed area measure is
			mutually singular with $\rho$. There is no exact solution.
			\item For ordinary area measures there are weak solutions of every
			dimension from $k+1$ to $n$. More precisely, for each $k+1\le j<n$
			the direction spaces of the $j$-dimensional weak solutions contain
			an open dense subset of the Grassmannian of $j$-planes.
		\end{enumerate}
		The assertion about interior in \textup{(ii)} holds on a relatively
		open dense set, which can be chosen simultaneously for all ordinary
		orders $1\le k\le n-2$.
	\end{theorem}
	\begin{proof}
		Use Theorem~\ref{gen:singular} and Remark~\ref{gen:full} to assume
		$\rho$ has full support and is singular to every $S_\C(K)$. Suppose that a nonempty open patch is disjoint from the
		union in \eqref{gen:cones}. Shrinking the patch if necessary,
		we may assume that it is disjoint from $U_K^\perp\cap\Sph$.
		Every continuous function supported in the patch is then an
		admissible weak test. Indeed, its homogeneous extension is
		linear on every ray and vanishes on every normal cone which
		is a line, as well as on all cones in \eqref{gen:cones}.
		Weak equality forces agreement of the two measures on the patch.
		Singularity then forces both to vanish there, a contradiction.
		For a smooth body the union is empty. For a polytope it is contained
		in finitely many proper linear subspaces.
		
		For \textup{(ii)} use the finite approximations in the proof of
		Theorem~\ref{gen:singular}, taking $U=\R^n$. Thus we have density
		of finite data whose support directions are in general linear
		position, meaning that any set of at most $n$ such directions
		is linearly independent. This holds also with $T_\rho$ prescribed.
		
		For such a finite datum, circumscribe a maximizer $E$ by the halfspaces
		$\langle x,u\rangle\le h_E(u)$ for $u\in\supp\rho$. Their intersection
		$P$ is bounded, since centering and spanning preclude any nonzero
		recession direction. It contains $E$ and is feasible, hence is another
		maximizer by monotonicity. It has interior. Otherwise the normals active
		at a relative interior point of $P$ would lie in $U_P^\perp$ and admit
		a nontrivial positive dependence. Indeed without such a dependence
		one could move strictly into all active halfspaces by separation,
		leaving the inactive inequalities strict. Since $\dim P\ge k+1$,
		Carath\'eodory's theorem in $U_P^\perp$ gives a dependence among at
		most $n$ normals, a contradiction.
		
		For smooth references all maximizers are translates by
		Lemma~\ref{lem:linear}. Interior is then an open condition on $\rho$.
		Otherwise along a convergent sequence with lower-dimensional maximizers,
		the compactness argument of Proposition~\ref{gen:stable} would yield
		a lower-dimensional maximizer at the limit, by continuity of volume.
		Use \eqref{weak:extremum} and intersect with the residual set above.
		For ball references we may take the finite intersection over the
		indicated orders.
		
		For \textup{(iii)} it remains to consider $k+1\le j<n$. Fix a
		$j$-plane $U$ and use the weighted projection $\rho_U$ of
		\eqref{flat:projection}. It is centered and spanning in $U$.
		In $U$ take the variational solution for the ordinary $k$th area
		measure with right hand side $\rho_U$ divided by the positive
		factor in \eqref{flat:ordinary}. It exists and is unique up to
		translation by Theorem~\ref{weak:selection}. Whenever it has
		interior relative to $U$, Lemma~\ref{flat:principle} gives a weak
		solution of the ambient problem with direction space $U$.
		
		Having relative interior here is open jointly in $\rho$ and $U$.
		Indeed, identify nearby planes by rotations tending to the identity.
		The projected measures then vary weakly continuously by
		\eqref{flat:projection}, since the corresponding test functions
		converge uniformly on $\Sph$. After normalization to probabilities,
		apply the compactness argument for \textup{(ii)} in $U$. Dilation
		does not change dimension. For fixed $U$ the condition is dense
		in $\rho$, also with $T_\rho$ prescribed. Use the approximations in
		the proof of Theorem~\ref{gen:singular} with this $U$. The projected
		directions are in general linear position in $U$, and their weights
		are positive. The circumscription argument in \textup{(ii)} therefore
		applies in $U$ as well, including the surface area case $j=k+1$.
		
		Intersect the resulting open dense sets of measures over a
		countable dense set of planes of each dimension. For every measure
		in the intersection, openness in $U$ gives the asserted open dense
		sets of planes. Intersecting also with the set in \textup{(ii)}
		supplies dimension $n$ and completes the proof.
	\end{proof}
	
	In \textup{(ii)} smoothness was used only to ensure uniqueness up
	to translation of the maximizer for every datum. Thus the same
	conclusion holds under condition \textup{(iii)} of
	Theorem~\ref{thm:allunique}. In particular it holds if the fixed
	references satisfy the hypotheses and tests of Theorem~\ref{xi:density}
	for even one strictly positive continuous centered density, by the
	uniqueness argument in Section~\ref{xi:conclusion}.
	
	There is also a rigidity statement with the roles of the datum and
	the body interchanged. In the Hausdorff space of bodies with interior,
	a generic body is smooth. Indeed the condition that two outer unit
	normals at the same point have distance at least $1/j$ is closed by
	compactness and continuity of support functions. It has empty interior
	by approximation with $K+\varepsilon B^n$, whose boundary points have
	unique normals by nearest-point projection onto $K$. Taking the union
	over $j$ proves the assertion. Thus for generic $K$ the weak identities determine the measure
	uniquely even among all finite positive measures. It must equal
	$S_\C(K)$, so there is no spanning datum for such a $K$ if
	\eqref{gen:rank} fails. For any fixed nonzero
	datum the weak solutions with interior form a meagre set of bodies,
	since the exact solutions form a closed set with empty interior by
	dilation, and the nonsmooth bodies form a meagre set.
	
	\subsection{A continuum of full-dimensional weak solutions for zonal data}\label{gen:axial}
	Let $1\le k\le n-2$, take ball references and fix the axis
	as in Section~\ref{sec:rotation}. Within the centered spanning
	zonal probabilities consider the open set
	\[
	\mathcal O=\{\rho:D_\rho>D_\delta\},\qquad
	\delta=S_k(RD,\cdot),\quad R=(A_\rho/\kappa_{n-1})^{1/k},
	\quad D=B^n\cap e^\perp .
	\]
	It contains the uniform probability by Proposition~\ref{rot:cylinder}.
	Proposition~\ref{rot:nonisolated} gives many stationary weak solutions
	near an exact one. We now show that such multiplicity also occurs
	when there is no exact solution. Genericity here concerns the
	relative weak topology on zonal data.
	
	\begin{proposition}\label{gen:two}
		For every $\rho\in\mathcal O$ the variational solution is unique
		up to translation and has interior. On an open dense subset of
		$\mathcal O$ there is no exact solution and there is a continuum
		of translation classes of nonvariational weak solutions with interior
		which are stationary in all two-sided directions. One of these
		classes is represented by the cylinder in \eqref{rot:xicylinder}.
	\end{proposition}
	\begin{proof}
		Uniqueness follows from Theorem~\ref{weak:selection}. Choose a zonal
		maximizer and let $\theta$ be the area measure of the rescaled
		variational solution as in \eqref{rot:theta}. From \eqref{rot:contact}
		and its proof we have $A_\theta\le A_\rho$ and $D_\theta=D_\rho$.
		A lower-dimensional zonal variational solution would have to be
		a translate of a disk $rD$, since its dimension is at least two and its
		direction space is rotation invariant. Then $r\le R$ by the first
		inequality, giving $D_\theta\le D_\delta$, a contradiction.
		
		\emph{Adding a rim to the cylinder.}
		Write $d=n-1$, $q=d-k$, $A=A_\rho$, $\Delta=D_\rho-D_\delta>0$.
		With $t=\langle u,e\rangle$, $b(u)=\sqrt{1-t^2}$ and
		$p(y)=y/\sqrt{1+y^2}$, put
		\[
		P(x)=\int_0^x Z_{\rho,+}(y)\dd y
		=\int(xt-b(u))_+\dd\rho(u),\qquad W(x)=\int_0^x p(y)^q\dd y .
		\]
		Suppose for some $x>0$ that
		\begin{equation}\label{gen:rim}
			0<P(x)<AW(x),\qquad AW(x)-P(x)<\Delta .
		\end{equation}
		Choose $0<r<R$ and $\ell>0$ by
		\[
		\frac{r^k}{R^k}=\frac{P(x)}{AW(x)},\qquad
		\ell=\frac{\Delta-AW(x)+P(x)}{k\kappa_d R^{k-1}} .
		\]
		Set
		\[
		L_x=rD+(R-r)\operatorname{conv}(D\cup\{xe\})+\tfrac{\ell}{2}[-e,e].
		\]
		This body has interior. Its lower meridian radius is $R$. The upper
		radius is $r$ on $(0,x]$ and $R$ thereafter, since the upper support
		profile of the cone is $\max\{x,y\}$ at $yv+e$. The outer fibre
		has length $\ell$. Thus for $\eta=S_k(L_x,\cdot)$, \eqref{rot:product}
		gives $A_\eta=A$, $m_\eta=k\kappa_dR^{k-1}\ell$ and
		$Z_{\eta,+}=\kappa_dr^kp^q$ on $(0,x]$. The remaining cap values
		agree with those of $\delta$. Hence $\int_0^x Z_{\eta,+}(y)\dd y=P(x)$
		and by \eqref{rot:D}
		\[
		D_\eta-D_\delta=k\kappa_dR^{k-1}\ell+AW(x)-P(x)=\Delta .
		\]
		
		It follows that $\eta$ and $\rho$ agree on
		\[
		b(u),\quad t_+,\quad(-t)_+,\quad (xt-b(u))_+ .
		\]
		The rotation average of each test in $\mathcal D(L_x,\C)$ belongs
		to their span. Indeed by Section~\ref{rot:stationary}
		such an average is linear in $b(u),t$ on the lower meridian
		sector and on each of the two upper sectors separated by $b(u)=xt$.
		The first three functions give the linear pieces on both sectors
		adjacent to the equator, since the values agree there. On the
		remaining sector the difference vanishes along $b(u)=xt$, hence
		is a multiple of the fourth function. This proves stationarity
		and weak solvability. The cylinder of Proposition~\ref{rot:cylinder}
		is stationary by the same argument with just the first three functions.
		
		The strict inequalities \eqref{gen:rim} persist on an interval of
		$x$. Distinct jump locations distinguish the bodies $L_x$ up to
		translation as in Proposition~\ref{rot:nonisolated}. At most one
		class is variational. In fact the cylinder itself cannot be
		variational under \eqref{gen:rim}. Its area measure integrates
		$(xt-b(u))_+$ to $AW(x)>P(x)$ and integrates $b(u)$ to $D_\rho$.
		Adding these two functions gives the support function of
		$\operatorname{conv}(D\cup\{xe\})$, contradicting \eqref{weak:var}.
		
		\emph{Open dense sets.}
		For each fixed $x$, condition \eqref{gen:rim} is open in $\rho$
		by the continuous test defining $P(x)$. Nonexistence of an exact
		solution is also open by Proposition~\ref{gen:stable}.
		Approximate the distribution of $t$ by finitely supported laws in
		$(-1,1)$ of mean zero. For instance, first multiply $t$ by
		$1-\varepsilon$, then replace it on each interval of a fine partition
		by its conditional mean. Spread each mass uniformly over its latitude.
		The resulting measures converge weakly by continuity of the latitude
		average of any continuous test and eventually belong to $\mathcal O$.
		Since $A_\rho>0$ for the approximants, on some interval the numerator
		of \eqref{rot:ordinary} is a positive constant while its denominator
		increases strictly. There is no exact solution.
		
		For each such approximant choose $x>0$ small enough that $P(x)=0$
		and $0<AW(x)<\Delta$. This is possible since the support misses
		a polar cap and $W(x)$ tends to zero as $x$ decreases to zero.
		Mixing in an arbitrarily small positive proportion of uniform
		probability makes $P(x)>0$ while preserving the other strict
		inequalities and nonexistence of an exact solution. This proves
		density and completes the proof.
	\end{proof}
	
	\subsection{A prescribed weak solution}
	Fix a polytope $P$ with interior. Requiring a dilate of this particular
	body to solve the weak equations leaves room for generic failure of
	both exact solvability and selection of the prescribed shape.
	
	Here stationarity means equality of the two measures on all
	directions in which the mixed volume of the Wulff family admits a
	two-sided derivative, as defined in Section~\ref{sec:wulff}.
	
	\begin{theorem}[Weak solutions of a fixed polytopal shape]\label{gen:fibre}
		Let $1\le k\le n-2$ and take ball references. In the relative weak
		topology on the $\rho\in\PP$ for which some positive dilate of $P$
		is weak in Xi's sense, both of the following sets are closed and nowhere dense.
		\begin{enumerate}
			\item the data admitting an exact solution of any shape,
			\item the data for which the weak dilate of $P$ is variational.
		\end{enumerate}
		The common null set conclusion of Theorem~\ref{gen:singular} holds
		generically in this space. The statement is unchanged if weak
		solvability is replaced by stationarity in all two-sided directions.
	\end{theorem}
	\begin{proof}
		Translate $P$ so that $o\in\operatorname{int}P$ and put
		$\alpha=S_k(P,\cdot)$, $a=\alpha(h_P)>0$. Testing with $h_P$ shows that
		the required dilate is $tP$ with $t^k=\rho(h_P)/a$. Thus the weak
		conditions are
		\[
		\rho(f)=\rho(h_P)\,\alpha(f)/a
		\qquad(f\in\mathcal X_k(P)).
		\]
		In fact these amount to finitely many continuous moment conditions.
		Let $D$ be the union of the spherical normal cones of the $k$-faces
		of $P$. The distance to $D$ on the sphere is in $\mathcal X_k(P)$,
		since it vanishes on all the relevant cones. As $\alpha$ is carried
		by $D$ by \eqref{eq:face}, the distance test forces $\rho(D)=1$.
		On $D$ the restrictions of the tests form a finite-dimensional
		space, by linearity on each of finitely many cones. It suffices to
		impose the displayed identities for representatives of a basis and
		the distance test. Hence the space is relatively closed in $\PP$,
		and Theorem~\ref{gen:singular} gives (i) and the common null set.
		
		For (ii) work at the scale of $P$ by setting
		$\mu=a\rho/\rho(h_P)$. Since $t^k=\rho(h_P)/a$, condition
		\eqref{weak:var} for $tP,\rho$ is equivalent to that for $P,\mu$.
		The change of scale is a homeomorphism onto the spanning
		positive measures agreeing with $\alpha$ on $\mathcal X_k(P)$, with
		inverse $\mu\mapsto\mu/|\mu|$. The measures are centered since linear
		functions are tests. The variational inequalities at $P$ are closed
		conditions on $\mu$. Suppose they hold. By Lemma~\ref{weak:contact}
		we may split $\mu$ into measures $\mu_F$ indexed by the $k$-faces
		by integrating $q_u$ against $\alpha$ over the intersection of $\Sph$
		with the relative interior of $N(P,F)$. These pieces account for all of $\mu$ by \eqref{eq:face}.
		By \eqref{weak:kernel}--\eqref{weak:faces}, $\mu_F$ is supported on
		$N(P,F)\cap\Sph$ and its vector integral $m_F$ is the integral of $u$
		over the same relative interior against $\alpha$. Thus $m_F$ belongs
		to the relative interior of $N(P,F)$, since each proper supporting
		hyperplane of the cone misses the relative interior and this piece has
		positive mass.
		
		For $0<\varepsilon<1$ replace each $\mu_F$ by the measure obtained by
		sending $v$ to $z/\|z\|$ with weight $\|z\|$, where
		\[
		z=(1-\varepsilon)v+\varepsilon m_F/|\mu_F|.
		\]
		The vector $z$ is in the relative interior of the pointed cone and
		is nonzero. Its integral is $m_F$, so this operation preserves all
		weak identities by linearity on each cone. The sum $\mu_\varepsilon$
		tends weakly to $\mu$ by bounded convergence and is spanning for small
		$\varepsilon$. Its support misses a neighborhood of each facet normal.
		Indeed, the new supports are compact subsets of the relative interiors of
		cones of dimension $n-k\ge2$, and facet normals generate rays that are
		faces of any such cone containing them.
		
		Choose a facet normal $v_0$ and $x$ in the relative interior of its
		facet. Put $Q=\operatorname{conv}(P\cup\{x+s v_0\})$. For $s>0$
		small, $h_Q-h_P$ vanishes on $\supp\mu_\varepsilon$ because
		$h_P(v)-\langle x,v\rangle$ has positive minimum there. But
		$h_Q-h_P\ge0$ is positive at $v_0\in\supp\alpha$ by \eqref{eq:face}.
		Thus $\alpha(h_Q)>\mu_\varepsilon(h_Q)$, proving (ii) after
		normalization. Finally Example~\ref{wul:poly} identifies the two-sided
		directions with $\mathcal X_k(P)$.
	\end{proof}
	
	\subsection{Rigidity and convex combinations in the ordinary problem}
	
	Fix $1\le k\le n-2$ and put
	\[
	\mathcal D_k=\{\rho\in\PP:
	\lambda_{\max}(T_\rho)<1/(n-k)\}.
	\]
	This is a relatively open convex set. By Corollary~\ref{cor:ordinary},
	$\mathcal R_k\cap\mathcal D_k$ is the range for bodies with interior.
	In fact each tensor occurring in $\mathcal D_k$ is attained by a
	normalized $k$th area measure of a centered ellipsoid by
	Dare \cite[Theorem~2.1]{dare}, since normalizing the rank-two tensor
	by its trace gives $T_{\nu_K}$. Thus the nowhere density on each of
	these fixed tensor sets concerns a nonempty range. One may also impose
	the strict cosine bound of \cite[Theorem~1.1, (C2)]{hx}. It is relatively
	open since the functions $u\mapsto|\langle u,v\rangle|$, $v\in\Sph$,
	form a compact set in the uniform norm, on which weak convergence of
	probabilities is uniform by a finite net argument.
	
	For the next two results we consider full-dimensional bodies with the
	Hausdorff metric. They form an open subset of the complete space $\K$.
	
	Let $\mathcal W_k$ be the weakly closed convex hull of all
	$\nu_K=\Psi_k(K,\cdot)/V_k(K)$ with $V_k(K)>0$. Equivalently, by
	Hahn--Banach separation, $\mathcal W_k$ consists of the probabilities
	satisfying every inequality $\rho(f)\le b$, with $f$ continuous, valid
	for all such $\nu_K$. The same hull results if one uses only
	full-dimensional polytopes, by approximation and weak continuity.
	The comparison following Proposition~\ref{prop:dimension} passes
	to convex combinations and weak limits. Thus on $\mathcal W_k$
	the strict cosine bound implies the strict tensor bound.
	
	The next result extends the domination phenomenon in
	\cite[Theorem~8.1.7]{sch} to this larger class. The key is that the
	balance equations \eqref{pol:balance} admit an integral formulation
	which survives convex combinations and weak limits.
	
	\begin{proposition}[Rigidity in the closed convex hull]\label{gen:rigid}
		Let $1\le k\le n-2$.
		\begin{enumerate}
			\item For every full-dimensional simplicial polytope $P$, the only
			$\rho\in\mathcal W_k$ carried by $\supp\nu_P$ is $\nu_P$. In particular
			$\nu_P$ is an exposed point of $\mathcal W_k$.
			\item For a generic full-dimensional $K$, the only $\rho\in\mathcal W_k$
			satisfying $\rho\le A\nu_K$ as measures for some finite $A$ is $\nu_K$.
			In particular $\nu_K$ is an extreme point of $\mathcal W_k$. There
			are smooth positive multipliers arbitrarily close to one which preserve
			the mass, center and tensor of $\nu_K$ and take it outside $\mathcal W_k$.
		\end{enumerate}
	\end{proposition}
	
	\begin{proof}
		Put $m=n-1-k\ge1$. We first retain the tangent $m$-plane along each
		spherical cell of a polytopal area measure. This gives a probability
		measure on the compact space
		\[
		\mathcal G_m=\{(u,T):u\in\Sph,\ T\subset u^\perp
		\text{ a linear subspace of dimension }m\},
		\]
		where subspaces are identified with their orthogonal projections.
		For a smooth tangent vector field $X$ on $\Sph$ put
		$\operatorname{div}_T X(u)=\sum_{i=1}^m
		\langle D_{v_i}X(u),v_i\rangle$, with $(v_i)$ any orthonormal basis
		of $T$. This is the trace on $T$ of the tangential derivative, hence
		is continuous on $\mathcal G_m$.
		
		For each $\rho\in\mathcal W_k$ there exists a probability $\gamma$
		on $\mathcal G_m$ with first marginal $\rho$ satisfying
		\begin{equation}\label{gen:stationary}
			\int_{\mathcal G_m}\operatorname{div}_T X(u)\dd\gamma(u,T)=0
			\quad\text{for every such }X .
		\end{equation}
		Indeed, for a full-dimensional polytope give each cell in \eqref{eq:face}
		its normalized weight and attach to almost every point its tangent
		$m$-plane. On a cell in a great $m$-sphere the integrand is the
		intrinsic divergence of the projection of $X$ onto that sphere's
		tangent spaces. This follows by projecting $X$ onto the fixed linear
		span of the cell before differentiating. The divergence theorem gives
		boundary integrals whose outward unit conormals are the negatives of
		the vectors in \eqref{pol:balance}. Summing with the face weights
		cancels them. The probabilities satisfying \eqref{gen:stationary}
		form a compact convex set. Its image under the continuous affine
		first-marginal map therefore contains $\mathcal W_k$.
		
		We record how \eqref{gen:stationary} determines $T$ on a great sphere.
		Fix a linear subspace $L$ and write $Q$ for the orthogonal
		projection onto $L^\perp$. With $a(u)=|Qu|^2/2$, test against
		\[
		X_\varepsilon(u)=\chi(a(u)/\varepsilon)\nabla_S a(u),
		\]
		where $\chi$ is smooth, compactly supported and one near zero. The
		derivatives are bounded independently of $\varepsilon>0$, since
		$|\nabla_S a|^2\le2a$ and $\chi'$ has compact support. Off $L$ they
		eventually vanish. On $L\cap\Sph$ the gradient vanishes and the
		spherical Hessian is the restriction of $Q$ to $u^\perp$. Dominated
		convergence in \eqref{gen:stationary} gives
		\[
		\int_{\{u\in L\}}\sum_{i=1}^m |Qv_i|^2\dd\gamma(u,T)=0 .
		\]
		Thus $T\subset L\cap u^\perp$ almost everywhere over $L$. In
		particular $\rho$ gives zero mass to every subspace of dimension
		at most $m$. If $\dim L=m+1$, then $T=L\cap u^\perp$ almost
		everywhere over $L$.
		
		For the polytope $P$ in (i), suppose $\rho\in\mathcal W_k$
		is carried by $\supp\nu_P$, the union of the spherical normal cells
		of its $k$-faces. The preceding argument excludes mass on the cell
		boundaries and fixes the tangent planes on each cell. On the relative
		interior of each cell we have
		$\int\operatorname{div} Y\dd\rho=0$ for every smooth intrinsically
		tangent field $Y$ with compact support there. Indeed, extend $Y$ by
		zero on the rest of the great sphere. In a neighborhood of its support
		compose it with the normalized orthogonal projection onto that sphere,
		project the resulting field onto $u^\perp$ at each $u$, and multiply
		by a smooth cutoff equal to one near the support and disjoint from all
		other cells. Formula \eqref{gen:stationary} gives the assertion.
		
		It follows that $\rho$ has constant density relative to $\HH^m$ on each
		cell. To see this in coordinates with area element $J(x)\dd x$, take
		$Y=(f/J)\partial_i$ for arbitrary smooth compactly supported $f$.
		Then $\int(\partial_i f)/J\dd\rho=0$ in these coordinates. All
		distributional derivatives of the measure $J^{-1}\rho$ vanish.
		Convolving with smooth approximate identities gives constant functions
		on every relatively compact coordinate ball for all sufficiently small
		smoothing radii. Passing to the limit gives a constant multiple of
		Lebesgue measure there. Overlaps and connectedness of the cell interior
		give a single constant.
		
		Applying the divergence theorem again, these constants satisfy
		\eqref{pol:balance}. Indeed, localize $X$ near a relative interior point of
		a common boundary cell with cone $\tau$ of dimension $m$, missing all
		other boundary cells of that dimension. Take $X$ to be a nonnegative
		smooth bump positive at that point times the tangential projection of
		an arbitrary constant vector in $(\lin\tau)^\perp$. The sum of the
		boundary integrals gives precisely the scalar product of that vector
		with the balance sum, up to a common nonzero factor. This also applies
		for $m=1$ with counting measure on the boundary.
		
		Each $(k+1)$-face is a simplex. Its $k+2$ outer facet normals in its
		direction space span that $(k+1)$-space, so their only relation up to
		scale is weighted by the $k$-face volumes. Thus the ratios of the cell
		densities to those volumes agree on all $k$-faces of each $(k+1)$-face.
		Within a simplicial facet any two $k$-faces can be joined by exchanging
		one vertex at a time. Adjacent facets share a face of dimension
		$n-2\ge k$, and the facet adjacency graph is connected, as follows
		from the connected edge graph of the polar after translating $P$ to contain the origin in its interior. Hence all
		ratios coincide. Normalization gives $\rho=\nu_P$. The continuous
		functional $\eta\mapsto-\int\operatorname{dist}(u,\supp\nu_P)\dd\eta(u)$
		therefore attains its maximum on $\mathcal W_k$ uniquely at $\nu_P$.
		
		For (ii) choose a metric $\delta$ for weak convergence of probabilities.
		For positive integers $a,j$, consider the full-dimensional $K$ for
		which some $\rho\in\mathcal W_k$ satisfies
		$\rho\le a\nu_K$ and $\delta(\rho,\nu_K)\ge1/j$. This set is relatively
		closed by compactness of $\mathcal W_k$ and continuity of $K\mapsto\nu_K$,
		since domination is tested by nonnegative continuous functions.
		By (i) it misses all full-dimensional simplicial polytopes. These are
		dense by polytopal approximation and small perturbations of vertices
		into affine general position. Taking the complement of the countable
		union gives the domination assertion. In a nontrivial convex combination
		equal to $\nu_K$ each summand is dominated by a multiple of $\nu_K$,
		which proves extremality.
		
		Finally choose a smooth $f$, nonzero in $L^\infty(\nu_K)$, with
		\[
		\int f\dd\nu_K=0,\qquad
		\int uf\dd\nu_K=o,\qquad
		\int uu^\top f\dd\nu_K=0 .
		\]
		Since $\nu_K$ has no atoms by \eqref{gen:atom}, take more disjointly
		supported smooth bumps, each positive at a support point, than there
		are scalar equations, and solve the homogeneous system for their
		coefficients. For $0<|t|\|f\|_\infty<1$ the probability $(1+tf)\nu_K$
		is distinct from $\nu_K$ and dominated by $2\nu_K$. The assertion just
		proved excludes it from $\mathcal W_k$.
	\end{proof}
	
	\begin{theorem}\label{gen:hull}
		For $2\le k\le n-2$, a generic pair $(K,M)$ of full-dimensional bodies
		satisfies
		\[
		(1-t)\nu_K+t\nu_M\notin\mathcal R_k\qquad(0<t<1).
		\]
		Moreover, $\mathcal R_k\cap\mathcal D_k$ is closed and nowhere dense
		relative to $\mathcal W_k\cap\mathcal D_k$.
	\end{theorem}
	
	\begin{proof}
		Schneider's generic result on sums \cite[Theorem~8.4.1]{sch} is based
		on the following polytopal theorem \cite[Theorem~8.4.2]{sch}. For
		full-dimensional polytopes $P,Q$ in general relative position,
		$\Psi_k(P,\cdot)+\Psi_k(Q,\cdot)$ cannot be a $k$th area measure. Here
		general relative position means that for any two faces in parallel
		supporting hyperplanes, one of each polytope, the linear spaces
		parallel to their affine hulls intersect trivially. This property
		survives independent positive dilations, so all positive linear
		combinations are excluded. Such pairs are dense by polytopal
		approximation and an arbitrarily small rotation of one polytope
		\cite[Lemma~4.4.1 and proof of Theorem~8.4.1]{sch}.
		
		For each $j\ge2$ the condition
		\[
		\max_{1/j\le t\le 1-1/j} c_k\big((1-t)\nu_K+t\nu_M\big)<1
		\]
		is open in $(K,M)$ by Proposition~\ref{gen:stable} and compactness
		of the parameter interval. Indeed the segment lies in $\mathcal D_k$
		and the expression being maximized is jointly continuous. The condition
		holds for the dense family of polytopal pairs just described. Taking
		the intersection over $j$ proves the first assertion.
		
		Relative closedness follows from Proposition~\ref{gen:stable} and closedness of the hull. To
		prove empty interior, approximate $(K,K)$ by the polytopal pairs above.
		The corresponding midpoints converge to $\nu_K$, lie in
		$\mathcal W_k\cap\mathcal D_k$ and are unrealizable.
	\end{proof}
	
	The restriction on $k$ is essential. For $k=1$ the range is convex
	by Minkowski additivity, and for $k=n-1$ it is all of $\PP$
	by Minkowski's existence theorem. A second exception occurs within the class of measures invariant
	under rotations about a common axis. The cap inequalities \eqref{rot:ordinary} are preserved by
	positive linear combinations, as observed in \cite[\S5.5]{mu}. The same conclusion holds for fixed
	zonal references and zonal data with $A_\rho>0$, since after multiplication by the fixed
	denominators all the tests in Theorem~\ref{rot:criterion}\textup{(iii)} are linear in the datum.
	
	\subsection{Testing rotational averages}\label{gen:axes}
	The preceding exception suggests averaging a prescribed measure
	about each axis and testing the resulting zonal problems separately.
	Even if every one of them is solvable, the original measure can
	fail to be realizable.
	
	We first derive a linear inequality which will also be useful for
	densities in $L^p$. Put $m=n-1-k$, fix $e\in\Sph$ and write
	$s=\langle e,u\rangle$. For every $\rho\in\mathcal W_k$ and every
	smooth nondecreasing function $\phi$ on $[-1,1]$,
	\begin{equation}\label{gen:band}
		m\int s\phi(s)\dd\rho\le\int(1-s^2)\phi'(s)\dd\rho .
	\end{equation}
	Indeed apply \eqref{gen:stationary} to $X=\phi(s)\nabla_S s$.
	Since $\nabla_S^2s=-sI$ and $|\nabla_Ss|^2=1-s^2$, the trace along
	$T$ is $\phi'(s)|P_T\nabla_Ss|^2-ms\phi(s)$. Integration and
	$\phi'\ge0$ give the bound.
	
	\begin{corollary}[Rotational averages]\label{gen:averages}
		For $1\le k\le n-2$, the rotational average of every
		$\rho\in\mathcal W_k\cap\PP$ about every axis belongs to
		$\mathcal R_k$. For $2\le k\le n-2$, a generic probability in
		$\mathcal W_k\cap\mathcal D_k$ has this property but does not belong
		to $\mathcal R_k$. There are also smooth strictly positive densities
		with this property and no exact solution.
	\end{corollary}
	\begin{proof}
		Let $\beta$ be the distribution of $s$ under $\rho$ and set
		$A(y)=\int_{(y,1]}s\dd\beta(s)$ for $0\le y<1$. In
		\eqref{gen:band} take $\phi(s)=\int_0^s\psi(y)\dd y$ with $\psi$
		smooth, nonnegative and compactly supported in $(0,1)$, extended
		by zero. Fubini's theorem gives the measure inequality
		\[
		mA(y)\dd y\le (1-y^2)\dd\beta(y)
		\qquad(0<y<1).
		\]
		Since $\dd A=-y\dd\beta$ on this interval, the distributional
		derivative of $A(y)/(1-y^2)^{m/2}$ is nonpositive. This quotient
		is right continuous, hence nonincreasing, also across atoms of
		$\beta$ and up to $y=0$. Replacing $e$ by $-e$ gives the other
		hemisphere.
		
		Average $\rho$ over rotations fixing $e$ with respect to Haar
		probability. The average is centered and spanning, since these
		properties are preserved by rotation and averaging. Its distribution
		of $s$ is still $\beta$. With $y=\cos\alpha$ the two monotonicity
		conditions are precisely \eqref{rot:ordinary}, so
		Theorem~\ref{rot:criterion} gives the first assertion. The second
		follows from Theorem~\ref{gen:hull}.
		
		For the last assertion take one of the unrealizable polytopal
		midpoints in the proof of Theorem~\ref{gen:hull}. Average its
		rotations against a smooth nonnegative approximate identity on
		$\mathrm{SO}(n)$ of integral one. For each fixed starting direction
		the resulting distribution has a smooth density, obtained locally by
		integrating the smooth kernel over the compact stabilizer. Indeed one
		can choose a rotation to the target direction smoothly on a small
		patch by completing it to an orthonormal frame. Differentiation
		under the integral is uniform in the starting direction by compactness
		of the rotation group. Adding a small uniform component makes the
		density strictly positive. These approximations remain in
		$\mathcal W_k$ by rotation invariance, convexity and closedness and
		converge weakly to the midpoint. For small perturbations they remain
		in $\mathcal D_k$ and outside the relatively closed range.
	\end{proof}
	
	For the area measure of a single body the cap monotonicity also
	follows from the transformation formula of Brauner, Hofst\"atter
	and Ortega-Moreno \cite[Proposition~5.8 and proof of
	Theorem~5.11]{bho}. After division by $(1-y^2)^{m/2}$ their
	formula gives a weighted cap integral with disk references,
	monotone by inclusion of caps. The argument above derives it from
	\eqref{gen:band} on the entire closed convex hull.
	
	\subsection{Densities in different topologies}
	
	\begin{proposition}\label{gen:lp}
		For ordinary area measures of order $1\le k\le n-2$, the densities
		in $\mathcal R_k$ and even those in $\mathcal W_k$ are relatively
		closed and nowhere dense in
		the space of centered probability densities in $L^p$ for every $1\le p<\infty$. This remains true
		among smooth strictly positive densities with the relative $L^p$ topology, also if the tensor is
		prescribed.
	\end{proposition}
	\begin{proof}
		A probability density with respect to uniform probability measure $\sigma$ is spanning, since every great
		subsphere is $\sigma$-null. Thus relative closedness follows from Proposition~\ref{gen:stable} and closedness of the hull. To prove that
		both sets have empty interior, we use \eqref{gen:band} with $s=\langle e,u\rangle$.
		A spanning probability measure giving zero mass to an open band about
		$s=0$ violates this inequality by choosing $\phi$ equal to the sign of $s$ outside the band.
		
		Let $f$ be a centered probability density in $L^p$. Let $\Psi$ be a column of functions chosen
		from $1,u_i,u_i u_j$ that form a basis of their span in $L^2(f\dd\sigma)$. Let $0\le
		q_\varepsilon\le1$ be smooth, zero for $|s|<\varepsilon$ and one for $|s|>2\varepsilon$. Set
		\[
		b_\varepsilon=\left(\int f q_\varepsilon\Psi\Psi^\top\dd\sigma\right)^{-1}
		\int f(1-q_\varepsilon)\Psi\dd\sigma,\qquad
		g_\varepsilon=fq_\varepsilon(1+b_\varepsilon^\top\Psi).
		\]
		The limiting Gram matrix is positive definite by the choice of basis. Thus $b_\varepsilon\to0$,
		$g_\varepsilon\ge0$ eventually, and $g_\varepsilon\to f$ in $L^p$ by dominated convergence. The
		defining equation preserves all the indicated moments. The gap violates \eqref{gen:band}. For
		smooth positive $f$, mixing a sufficiently small positive fraction of $f$ back into
		$g_\varepsilon$ restores strict positivity and preserves the strict violation.
	\end{proof}
	
	\begin{remark}[Dependence on the topology]
		For comparison, in the $C^\alpha$ topology,
		$0<\alpha<1$, every centered probability density sufficiently close to one relative to the uniform
		probability measure is realizable. Here is the local argument at the ball. Work in the spaces
		$C^{2,\alpha}$ and $C^\alpha$ orthogonal to the coordinate functions. For $h$ close to one in the
		first space, $Q_h=\nabla^2_S h+hI$ is positive definite, so $h$ is the support function
		of a convex body by the convexity criterion in \cite[proof of Lemma~1.7.8]{sch}. Comparing
		the coefficient of $t^k$ in $\det(I+tQ_h)$ as in the proof of \eqref{eq:christoffel}, we find that the density of the
		body's area measure $\Psi_k$ divided by $V_k(B^n)$ relative to uniform probability measure is
		\[
		\binom{n-1}{k}^{-1} e_k(Q_h),
		\]
		where $e_k$ is the $k$th elementary symmetric function of the eigenvalues. Centering places
		this density in the second space. This polynomial map has derivative $kD$ at one, since each
		eigenvalue enters $\binom{n-2}{k-1}$ of the products at the identity. The kernel of $D$ consists
		of the coordinate harmonics. The harmonic inversion in Section~\ref{sec:ordinary} and elliptic
		Schauder regularity on the sphere give an isomorphism on the indicated complements. The inverse
		function theorem and dilation prove the assertion. See also \cite[\S8.4, Note~2]{sch} for the
		local result on even data.
	\end{remark}
	
	\Needspace{6\baselineskip}
	\section{Wulff variations and the space of differentiability
		directions}\label{sec:wulff}
	
	Aleksandrov's variation formula for the volume of a Wulff shape
	allows arbitrary continuous perturbations of the support function.
	For mixed volumes the situation changes substantially. A perturbation
	of a support function can destroy subadditivity, and passage to the
	Wulff shape can alter the prescribed first variation. In particular,
	the two one-sided derivatives of the mixed volume need no longer
	agree, even for the constant perturbation~$1$ and a polytope
	\cite[(1.3)]{xi}.
	
	An important observation of Xi \cite[(1.4), Lemma~3.2 and
	Theorem~A]{xi} is that linearity of the perturbation on certain
	normal cones of the body ensures the validity of the familiar
	variation formula. More precisely, his space
	$\mathcal F_k^S(K)$, denoted here by $\mathcal X_k(K)$, consists
	of the continuous functions on $\Sph$ whose positively
	one-homogeneous extensions are linear on every normal cone
	$N(K,x)$ of dimension at most $n-k$. This condition depends on
	$K$ and $k$ alone. It ensures that the support function of the
	Wulff shape has the prescribed derivative at every normal
	considered in \cite[Lemma~3.2]{xi}, and hence that the mixed
	volume has the prescribed two-sided derivative for every choice
	of full-dimensional reference bodies.
	
	In \cite[Remark~3.6(2)]{xi}, Xi proposes a geometric
	interpretation of this function space as a tangent space at $K$.
	It is therefore natural to ask how far his sufficient condition
	is also necessary. Two questions arise.
	\begin{enumerate}
		\item Which continuous perturbations give the prescribed
		pointwise derivative of the support function at all the
		normals considered in \cite[Lemma~3.2]{xi}?
		\item Which continuous perturbations give a two-sided derivative
		of a specified mixed volume?
	\end{enumerate}
	For bodies with interior, Theorem~\ref{wul:main} answers both questions.
	
	The answer to the first question is precisely
	$\mathcal X_k(K)$. In particular, we obtain a converse to
	\cite[Lemma~3.2]{xi}. The answer to the second question involves
	both the geometry of the normal cones and the distribution of
	the mixed area measure. We determine the two one-sided
	derivatives for every continuous perturbation and show that
	they agree precisely when the perturbation is linear on the
	touching cones at almost every direction with respect to the
	mixed area measure.
	
	The resulting space $\mathcal D(K,\mathcal C)$ can be strictly
	larger than $\mathcal X_k(K)$. Already for a polytope it may
	depend essentially on the choice of the reference bodies
	(Example~\ref{wul:poly}). One might nevertheless expect Xi's space to be
	recovered by requiring differentiability simultaneously for
	all choices of reference bodies. Example~\ref{wul:tips} shows that even
	this is false. For every $1\le k\le n-2$ there is a strictly
	convex body $K$ with interior for which
	\[
	\mathcal X_k(K)
	\subsetneq
	\bigcap_{\mathcal C}\mathcal D(K,\mathcal C)
	= C(\Sph),
	\]
	where the intersection extends over all admissible tuples
	of reference bodies.
	
	The formulas for the one-sided derivatives also provide a
	variational interpretation of the order on support functions
	used in Section~\ref{sec:weak}. They explain the distinction between the
	variational inequalities, stationarity in all two-sided
	directions and the weak identities in Xi's sense.

	Suppose first that $K$ has interior. By translation we may take
	$o\in\operatorname{int}K$. Put $h=h_K$, $\alpha=S_\C(K)$ and, for $f\in C(\Sph)$
	and small $|t|$, write
	\[
	K_t=[h+tf],\qquad
	[g]=\{x\in\R^n:\langle x,v\rangle\le g(v)\ \text{for all }v\in\Sph\},
	\qquad J_f(t)=V_\C(K_t[k+1]).
	\]
	Here $J_f(0)>0$ by the standing assumption on $\C$. We use the positively
	one-homogeneous extension of each test function, with value zero at $o$.
	
	For $u\in\Sph$ consider the normal cone $N(K,F(K,u))$ of its support
	face. It equals $N(K,x)$ at any $x$ in the relative interior of $F(K,u)$.
	Indeed a linear functional attaining its maximum there is constant on
	the face. Write $T(u)$ for the \emph{touching cone}, the unique face of
	$N(K,F(K,u))$ containing $u$ in its relative interior. A direction on
	the relative boundary of the normal cone can be decomposed inside that
	cone only by using vectors from this smaller face.
	
	\Needspace{12\baselineskip}
	\begin{theorem}[Two-sided Wulff variations]\label{wul:main}
		For $f\in C(\Sph)$ the following statements hold.
		\begin{enumerate}
			\item $f\in\mathcal X_k(K)$ if and only if $t\mapsto h_{K_t}(u)$ is
			differentiable at zero for every $u$ with
			$\dim N(K,F(K,u))\le n-k$.
			\item Both one-sided derivatives of $J_f$ exist at zero. The space of
			directions in which they agree is
			\[
			\mathcal D(K,\C)=\{f\in C(\Sph):
			f\text{ is linear on }T(u)\text{ for }\alpha\text{-almost every }u\}.
			\]
			It contains $\mathcal X_k(K)$. On this space
			$J_f'(0)=(k+1)\alpha(f)/n$.
		\end{enumerate}
	\end{theorem}
	
	For bodies with interior, the inclusion
	$\mathcal X_k(K)\subseteq\mathcal D(K,\mathcal C)$
	and the derivative formula in (ii) recover
	\cite[Theorem~A]{xi}. They also allow reference bodies of
	smaller dimension under our standing positivity assumption.
	The case of a lower-dimensional candidate body, for which
	Xi uses a relative Wulff construction, is treated separately
	in Section~\ref{wul:relative}.
	
	Our proof proceeds by determining the pointwise one-sided
	derivatives of the support function through a minimization
	and a maximization over measures. We then pass to the mixed
	volume by means of the concavity of the Wulff family and
	Minkowski's inequality. This permits us to work throughout
	with the single mixed area measure $S_{\mathcal C}(K)$.
	The difference of the one-sided derivatives is thereby
	expressed as the integral of a nonnegative function.
	This observation is essential for the necessity assertion
	in (ii).
	
	\subsection{The pointwise calculation}
	The decompositions of $u$ that preserve the supporting value are encoded
	by finite positive measures
	\[
	\mathcal Q(u)=\left\{q:\int_{\Sph}v\dd q(v)=u,\quad q(h)=h(u)\right\}.
	\]
	This set contains $\delta_u$ and is weakly compact, since $h$ has positive
	minimum. These are precisely the individual measures allowed by the
	moment and face conditions in \eqref{weak:kernel}--\eqref{weak:faces}. In fact for
	$x\in F(K,u)$ the nonnegative function $h(v)-\langle x,v\rangle$
	integrates to zero. Thus every $v\in\supp q$ belongs to $N(K,F(K,u))$.
	Conversely this support condition and the vector integral imply
	$q(h)=h(u)$.
	
	Xi \cite[Lemma~3.4]{xi} uses concavity in the variation parameter.
	The next formula identifies both slopes, including at a direction
	on the boundary of a normal cone.
	
	\begin{lemma}[Pointwise derivatives]\label{wul:point}
		The right and left derivatives at zero of $h_{K_t}(u)$ are
		\[
		D_+f(u)=\min_{q\in\mathcal Q(u)}q(f),\qquad
		D_-f(u)=\max_{q\in\mathcal Q(u)}q(f),
		\]
		respectively. They coincide precisely when $f$ is linear on $T(u)$.
		Their common value is then $f(u)$. The right derivative formula also
		holds for bounded lower semicontinuous $f$.
	\end{lemma}
	\begin{proof}
		For lower semicontinuous $g$ bounded above and bounded away from zero
		by a positive constant, one has
		\begin{equation}\label{wul:min}
			h_{[g]}(u)=\min\left\{q(g):q\ge0,\ \int_{\Sph}v\dd q(v)=u\right\}.
		\end{equation}
		Integrating the defining inequalities gives $\le$. For the reverse
		inequality, $[g]$ is the polar of the convex hull of
		$\{a v:v\in\Sph,\ 0\le a\le 1/g(v)\}$. This hull is compact and contains
		$o$ in its interior. By polarity its radial endpoint in direction $u$ is
		$u/h_{[g]}(u)$. Write this point as a convex combination
		$\sum_i\lambda_i a_i v_i$ of elements of the generating set.
		Then $h_{[g]}(u)\sum_i\lambda_i a_i\delta_{v_i}$ has the specified vector
		integral and its integral of $g$ is at most $h_{[g]}(u)$.
		
		For $g=h+tf$ and $t>0$ small choose a minimizer $q_t$ in \eqref{wul:min}.
		Applying the formula also at $h$ gives
		\[
		q_t(f)\le\frac{h_{K_t}(u)-h(u)}{t}\le D_+f(u)\le f(u).
		\]
		The minimum defining $D_+f$ exists by lower semicontinuity under weak
		convergence. Since $q_t(g)\le g(u)$, the masses are at most
		$\sup g/\min g$, bounded uniformly in $u,t$. Thus the
		quotients are uniformly bounded, and $q_t(h)\to h(u)$ for fixed $u$.
		Any weak limit along a subsequence as $t\downarrow0$ belongs to
		$\mathcal Q(u)$. Lower semicontinuity of the integral of $f$ proves
		the right derivative assertion. Apply it to $-f$ for the left derivative
		when $f$ is continuous.
		
		Every $q\in\mathcal Q(u)$ is supported on $T(u)$. Indeed, if $u$ is
		on the relative boundary of $N(K,F(K,u))$, a supporting linear functional
		nonnegative on the cone and vanishing at $u$ has zero integral.
		Its zero set cuts out a proper face carrying $q$. Repeating in successively
		smaller spans gives the assertion. This proves sufficiency of linearity.
		Conversely, if all $q(f)$ agree, let $y,z\in T(u)$ and take
		$\varepsilon>0$ small enough that $w=u-\varepsilon(y+z)\in T(u)$.
		The expressions
		\[
		u=w+\varepsilon y+\varepsilon z=w+\varepsilon(y+z)
		\]
		give two measures in $\mathcal Q(u)$ by replacing each nonzero summand
		$v$ by $\|v\|\delta_{v/\|v\|}$. Equality of the integrals yields
		$f(y)+f(z)=f(y+z)$. Together with homogeneity this gives a linear
		extension to the span by taking differences.
	\end{proof}
	
	We now use the pointwise variation formula of
	Lemma~\ref{wul:point} to establish Theorem~\ref{wul:main}.
	The main step is to pass from the one-sided derivatives
	of the support function to those of the mixed volume.
	
	\begin{proof}[Proof of Theorem~\ref{wul:main}]
		Linearity on the normal cones in \eqref{weak:classes} implies the
		pointwise differentiability in (i) by Lemma~\ref{wul:point}. Conversely,
		for $x\in\bd K$ choose a unit vector $u$ in the relative interior of
		$N(K,x)$. For every $y\in F(K,u)$ the functional
		$v\mapsto\langle x-y,v\rangle$ is nonnegative on $N(K,x)$ and vanishes
		at $u$, hence throughout the cone. Thus
		$T(u)=N(K,F(K,u))=N(K,x)$. The lemma gives the converse.
		
		For the right derivative in (ii) we allow bounded lower semicontinuous
		$f$. Write $d_t=(h_{K_t}-h)/t$ for $t>0$. By the lemma $d_t\to D_+f$
		pointwise with a uniform bound. For fixed small $s>0$ and $0<t<s$,
		the defining inequalities give
		\[
		K_t\supset (1-t/s)K+(t/s)K_s .
		\]
		Monotonicity and the derivative of the mixed-volume polynomial on the
		right show that
		\[
		\liminf_{t\downarrow0}\frac{n}{k+1}\frac{J_f(t)-J_f(0)}{t}
		\ \ge\ \frac{n}{s}\left(V_\C(K[k],K_s)-V_\C(K[k+1])\right)
		\ =\ \alpha(d_s).
		\]
		For the opposite bound use \eqref{eq:mink} with $K,K_t$ to obtain
		\[
		J_f(t)\le J_f(0)\left(1+\frac{t\,\alpha(d_t)}{nJ_f(0)}\right)^{k+1}.
		\]
		Sending $s,t$ to zero and using bounded convergence gives the first
		formula below. The second follows by replacing $f$ by $-f$ for continuous $f$.
		\begin{equation}\label{wul:int}
			\frac{n}{k+1}J_f'(0+)=\alpha(D_+f),\qquad
			\frac{n}{k+1}J_f'(0-)=\alpha(D_-f).
		\end{equation}
		Since $D_+f\le f\le D_-f$, the integrals agree exactly when the two
		pointwise derivatives coincide $\alpha$-almost everywhere. Now apply the
		lemma. The inclusion $\mathcal X_k(K)\subseteq\mathcal D(K,\C)$ follows
		from the concentration property \eqref{weak:cones} of van Handel and
		Wang \cite[Theorem~1.8]{vw}.
	\end{proof}
	
	This proves Xi's Theorem~A for bodies with interior. Both proofs
	use the concentration theorem of van Handel and Wang, also recorded
	in \cite[(2.4)]{xi}. Here the two bounds preceding \eqref{wul:int}
	allow us to pass to the limit against the single fixed measure $\alpha$.
	If $f$ is bounded and lower semicontinuous on the sphere and its extension
	is convex on the cones in \eqref{weak:classes}, then $D_+f=f$ almost
	everywhere for $\alpha$. Indeed Jensen's inequality for $q/q(1)$ and
	homogeneity give $q(f)\ge f(u)$ on these cones. Thus \eqref{wul:int}
	also gives the full-dimensional formula in \cite[Proposition~5.3]{xi},
	allowing either sign for $f$.
	
	\subsection{The order on support functions and the interval of derivatives}
	The measures satisfying the first variation inequalities at a given
	body have an interpretation independent of the datum. Let $\Gamma_K$
	be the set of positive measures $\gamma$ satisfying \eqref{weak:var}
	with $\mu$ replaced by $\gamma$. It is convex, contains $\alpha$, and
	is weakly compact because $\gamma(h)=\alpha(h)$ bounds the masses.
	For every continuous $f$ one has
	\begin{equation}\label{wul:global}
		\frac{n}{k+1}J_f'(0+)=\min_{\gamma\in\Gamma_K}\gamma(f),\qquad
		\frac{n}{k+1}J_f'(0-)=\max_{\gamma\in\Gamma_K}\gamma(f).
	\end{equation}
	Indeed, for $t>0$ the inequalities $d_t\le f$ and
	$\gamma(h_{K_t})\ge\alpha(h_{K_t})$ imply $\gamma(f)\ge\alpha(d_t)$.
	Thus every $\gamma\in\Gamma_K$ dominates the functional
	$f\mapsto\alpha(D_+f)$.
	By Lemma~\ref{wul:point} this functional is positively homogeneous and
	superadditive, and its absolute value is bounded by a constant times
	$\|f\|_\infty$ because the masses in all $\mathcal Q(u)$ are uniformly
	bounded. For each fixed $f$, Hahn--Banach applied to its negative gives
	a dominating linear functional with equality at $f$, starting on the
	span of $f$. Indeed the choice of equality is admissible on this line
	since $\alpha(D_+f)+\alpha(D_+(-f))\le0$. The bound for both signs ensures continuity. It is positive
	because $D_+f\ge0$ for $f\ge0$, and so is represented by a finite measure. For every $Q\in\K$ one has
	$D_+h_Q=h_Q$ by subadditivity and $D_+(-h)=-h$ by the definition of
	$\mathcal Q(u)$. The representing measure therefore belongs to $\Gamma_K$.
	This proves the minimum formula, and the maximum follows by a sign change.
	
	Consequently \eqref{weak:var} holds exactly when $\mu(f)$ lies between
	the expressions in \eqref{wul:global} for every continuous $f$. For the
	converse it suffices to take $f=h_Q$ and $f=h$. The identity
	$\mu(f)=\alpha(f)$ for all $f\in\mathcal D(K,\C)$ will be called
	\emph{stationarity in all two-sided directions}. It tests only the
	directions for which the interval in \eqref{wul:global} is a singleton.
	
	\begin{corollary}[Inward and outward ball variations]\label{wul:gap}
		Let $K$ be a variational solution for $\mu=M\rho$, with interior. Then
		\[
		0\le 1-c_\C(\rho)
		\le\frac{n}{(k+1)M}\big(J_1'(0-)-J_1'(0+)\big).
		\]
		The two derivatives coincide precisely when $\alpha$-almost every $u$
		generates an extreme ray of $N(K,F(K,u))$. This geometric condition
		implies exactness.
	\end{corollary}
	\begin{proof}
		For $f=1$, the right variation is addition of $tB^n$ and
		$nJ_1'(0+)/(k+1)=\alpha(1)=M c_\C(\rho)$. For the left derivative,
		\eqref{wul:global} gives $nJ_1'(0-)/(k+1)\ge M$. The same bounds
		follow by integrating $1\le q_u(1)\le D_-1(u)$ for the measures
		in Lemma~\ref{weak:contact}, which encode the deficit in \eqref{weak:deficit}.
		The extension of $1$ is the Euclidean norm. It is linear on the pointed
		cone $T(u)$ exactly when that face is a ray. Apply
		Theorem~\ref{wul:main} and the scalar criterion.
	\end{proof}
	
	If $u$ occurs as the unique outer unit normal at $x$, then
	$N(K,F(K,u))\subseteq N(K,x)$ is a ray. This recovers
	Proposition~\ref{prop:inward}.
	For a fixed prescribed measure the geometric condition need
	not be necessary.
	For example a cube in $\R^3$ realizes its own first area measure, although
	almost every edge normal with respect to that measure is a positive
	combination of two adjacent facet normals.
	
	If instead we fix $K$ and vary the measure for which it is
	variational, the condition is also necessary for exactness in
	\emph{every} such problem. Indeed, under the assumptions of
	Corollary~\ref{wul:gap},
	\[
	\inf_{\substack{\gamma\in\Gamma_K\\ \gamma\ \mathrm{spanning}}}
	c_\C(\gamma/|\gamma|)=\frac{J_1'(0+)}{J_1'(0-)} .
	\]
	By \eqref{wul:global} the largest mass in $\Gamma_K$ is
	$nJ_1'(0-)/(k+1)$, while $|\alpha|=nJ_1'(0+)/(k+1)$.
	All members are centered by testing linear functions with both
	signs. Mixing any member with an arbitrarily small proportion of
	$\mu$ gives a spanning member by convexity. The assertion follows
	since $c_\C(\gamma/|\gamma|)=|\alpha|/|\gamma|$ for each spanning
	member. If $\alpha$ spans, segment tests show that every member
	spans, so the infimum is attained.
	
	\subsection{The relative family for a body of smaller dimension}\label{wul:relative}
	Suppose $k+1\le\dim K<n$ and $V_\C(K[k+1])>0$. Translate so that
	$o$ lies in the relative interior of $K$, and put $U=\lin K$.
	For $f\in\mathcal X_k(K)$, Xi's Theorem~A imposes the Wulff inequalities
	only on $U\cup U^\perp$. Since $U^\perp=N(K,o)$ has dimension at most
	$n-k$, there is $z_0\in U^\perp$ such that
	$f(w)=\langle z_0,w\rangle$ on $U^\perp$. Thus the resulting body is
	$K_t^U+tz_0$ as in \cite[(3.1)]{xi}, where $K_t^U$ is the Wulff shape in $U$ determined by
	$h+tf$ on $U\cap\Sph$. In particular the family exists for small
	$|t|$ because $K$ contains a relative ball about $o$.
	
	To check the derivative, write $v=u|U$ for the orthogonal projection.
	For $\alpha$-almost every $u$ choose $x$ in the relative interior of
	$F(K,u)$. By \eqref{weak:cones} one has
	\[
	N(K,x)=(N(K,x)\cap U)+U^\perp,\qquad
	\dim N(K,x)\le n-k .
	\]
	Thus $f(u)=f(v)+\langle z_0,u\rangle$. For $v\ne o$ the support face
	relative to $U$ at $v$ is $F(K,u)$, and its normal cone in $U$ is
	$N(K,x)\cap U$. Applying Lemma~\ref{wul:point} within $U$ and rescaling
	shows that the derivative of $h_{K_t^U}(v)$ is $f(v)$. At $v=o$ both
	sides vanish. The relative difference quotients are uniformly bounded,
	also after multiplication by $\|v\|\le1$ when passing from unit vectors
	to projections. Hence the ambient support functions of $K_t^U+tz_0$
	have uniformly bounded quotients tending to $f$ almost everywhere for
	$\alpha$. The inclusion and mixed-volume bounds used in
	\eqref{wul:int} apply unchanged to this family. They give the derivative
	$(k+1)\alpha(f)/n$ in the ambient space, as asserted in Theorem~A.
	
	\begin{example}[The choice of constraints for a flat body]\label{wul:flat}
		The restriction in the preceding argument matters. In $\R^3$ take
		$K=[-1,1]^2\times\{0\}$, $k=1$, $C_1=B^3$ and
		\[
		f(a,b,c)=\left(|a|+|b|-\sqrt{|c|\min\{|a|,|b|\}}\right)_+ ,
		\qquad s_+=\max\{s,0\}.
		\]
		This continuous homogeneous function agrees with $h_K$ on all normal
		cones of dimension at most two, and on the plane of $K$. Thus it belongs
		to $\mathcal X_1(K)$ and the relative variation gives $(1+t)K$, with
		derivative $2V_\C(K[2])>0$ for the mixed volume. If the inequalities
		are imposed in all directions instead, then $[h_K+tf]=K$ for $t\ge0$.
		Indeed $f\ge0$ gives one inclusion. The vertical constraints force the
		third coordinate to vanish. For $ab\ne0$, keeping $a,b$ fixed and
		taking $|c|$ sufficiently large makes $f(a,b,c)=0$. This recovers the
		original planar constraints for a dense set of directions, hence all of
		them.
		
		This also distinguishes the relative family of Xi's Theorem~A from
		the ambient one-sided family in \cite[Lemma~5.1 and Proposition~5.3]{xi}.
		Indeed $f$ satisfies the requirements in \cite[(5.1)]{xi}, with
		boundedness understood on the sphere. At $e_1$, in the relative
		interior of an edge normal cone, the ambient right derivative of the
		support function is zero although $f(e_1)=1$. The ambient mixed
		volume is constant although $(2/3)\alpha(f)=2V_\C(K[2])>0$.
		Thus those one-sided derivative assertions need a qualification for
		flat bodies. The inequality for a minimizer in \cite[Theorem~5.4]{xi}
		remains valid in this setting by Proposition~\ref{weak:tests}, which
		uses only Minkowski addition and contact.
	\end{example}
	
	For Lipschitz $f\in\mathcal X_k(K)$ the ambient family does
	give the same two-sided derivative as the relative one.
	To see this, subtract a linear function to make $f$ vanish on
	$U^\perp$, which merely translates each Wulff shape. The homogeneous
	extension is Lipschitz by the triangle inequality and boundedness
	on the sphere. For $v\in U$ put
	\[
	b_\pm(v)=\inf_{w\in U^\perp}(\pm f(v+w)).
	\]
	These functions are finite, Lipschitz and positively homogeneous,
	since $|f(v+w)|\le L|v|$ for a Lipschitz constant $L$ and the
	functions under the infimum have the same Lipschitz bound in $v$.
	For $t>0$ the constraints on $U^\perp$ force the ambient Wulff
	shapes into $U$, whence $[h_K\pm tf]=[h_K|_U+t b_\pm]_U$.
	On each relative normal cone of dimension at most $\dim U-k$,
	linearity on the ambient cone gives $b_\pm(v)=\pm f(v)$.
	Thus Lemma~\ref{wul:point} in $U$ gives the same right derivatives
	for each sign at the directions used in the relative argument
	above. The same uniform bound and the argument leading to
	\eqref{wul:int} give the claim.
	
	No smaller H\"older exponent suffices. For $0<\beta<1$ replace
	the square root in Example~\ref{wul:flat} by
	$|c|\,\|(a,b,c)\|^{-\beta}\min\{|a|,|b|\}^{\beta}$, with value
	zero at the origin. On the sphere the resulting test is
	$\beta$-H\"older. The replacement vanishes on the same relevant
	cones and still tends to infinity as $|c|\to\infty$ for fixed
	$ab\ne0$, so the counterexample applies unchanged.
	
	\subsection{Examples of differentiability spaces}\label{wul:examples}
	We conclude this section with examples illustrating the relation between
	$\mathcal X_k(K)$ and $\mathcal D(K,\C)$. For the remainder
	of this section let $K$ again have interior. A function $f$ is the uniform derivative of
	some two-sided curve of support functions through $h_K$ exactly when
	it is linear on \emph{every} normal cone of $K$. Indeed, for $y,z$
	in a common normal cone the subadditivity gap at $y,z$ is nonnegative
	along such a curve and vanishes at zero. Differentiating gives
	$f(y+z)=f(y)+f(z)$. Conversely Lemma~\ref{wul:point} then gives
	pointwise convergence of the Wulff difference quotients to $f$ everywhere.
	They converge monotonically on either side by concavity in $t$ in
	\eqref{wul:min}. Dini's theorem along monotone sequences gives uniform
	convergence. Already for a polytope one can lose this property by
	passing to $\mathcal X_k(K)$. For instance on $[-1,1]^3$ the homogeneous
	function $\min_i|u_i|$ vanishes on all edge and facet cones but is
	nonlinear on a vertex cone.
	
	\begin{example}[Polytopes and the choice of references]\label{wul:poly}
		Let $P$ be a polytope with interior. For ball references,
		$\mathcal D(P,\C)=\mathcal X_k(P)$. By \eqref{eq:face} the relative
		interior of the normal cone of every $k$-face has positive spherical
		measure of dimension $n-1-k$ there, and at its directions $T(u)$ is the
		whole cone. Hence Theorem~\ref{wul:main} forces linearity on each of
		these cones. The normal cone of a face of dimension at least $k$ is
		contained in one of them, since the face contains a $k$-face.
		In particular, for $k<n-1$ the constant function $1$ is excluded
		since the Euclidean norm is nonlinear on each of the $k$-face cones.
		This recovers the unequal one-sided derivatives in \cite[(1.3)]{xi}.
		The argument still applies if each reference has a positive ball
		summand, by multilinearity and positivity. If all references
		equal $P$, the measure is $S_{n-1}(P,\cdot)$, carried by facet normals.
		Then $\mathcal D(P,\C)=C(\Sph)$.
		
		Thus for full-dimensional candidates each implication in
		\[
		\text{exact}\ \Longrightarrow\ \text{variational}\
		\Longrightarrow\ \text{stationary in all two-sided directions}\
		\Longrightarrow\ \text{weak in Xi's sense}
		\]
		can be strict. Indeed the variational but nonexact cube in
		Example~\ref{weak:cube} gives the first distinction. In the same example,
		with the ball as reference, the weak cube failing the ball inequality
		is stationary in all two-sided directions. With the cube as reference
		a weak but nonexact cube fails stationarity, since all continuous tests
		are then available.
	\end{example}
	
	For $k\le n-2$ with ball references, the cylinders
	$Z=RD+s[-e,e]$ of Section~\ref{rot:xi} with $R,s>0$ also satisfy
	$\mathcal D(Z,\C)=\mathcal X_k(Z)$. Indeed both meridian radii
	are constant and positive. The sector argument of
	Section~\ref{rot:stationary} gives linearity on every rim cone,
	and all other boundary normal cones are rays. In particular
	both the weak cylinder for uniform measure following
	Proposition~\ref{rot:cylinder} and the cylinder in
	Example~\ref{rot:example} are stationary in every two-sided direction.
	
	The following example shows that the inclusion
	$\mathcal X_k(K)\subseteq\mathcal D(K,\C)$ can be strict
	simultaneously for all reference tuples $\C$.
	
	\begin{example}[Strict inclusion for every choice of references]\label{wul:tips}
		For $1\le k\le n-2$ take coordinates $(a,y,b)\in\R\times\R^{n-2}\times\R$ and put
		\[
		K=\{(a,y,b):a^2+\|y\|^2+b^2+\sqrt{a^2+\|y\|^4}\le1\}.
		\]
		The radical is convex, being the Euclidean norm of $(|a|,\|y\|^2)$
		and increasing in each coordinate on the positive quadrant. Thus $K$
		is strictly convex with interior and has a unique outer unit normal
		except at $x=\pm e_n$. At such a point the directional derivative of
		the defining function is $\pm2\dot b+|\dot a|$. The tangent cone is
		the closure of the directions of strict decrease, since the directions
		towards interior points are dense in it. Taking the polar gives the
		normal cone generated by $\pm2e_n+e_1$ and $\pm2e_n-e_1$ with the
		sign fixed. Hence $1\notin\mathcal X_k(K)$.
		
		Put $E=N(K,x)\cap\Sph$ at either exceptional point. For $u\in E$
		one has $F(K,u)=\{x\}$. For any $L$ with interior the union of the
		support faces of $K+tL$ over $E$ equals $x+t\bigcup_{u\in E}F(L,u)$.
		Taking boundary area gives
		\[
		S_{n-1}(K+tL,E)=t^{n-1}S_{n-1}(L,E)\qquad(t>0),
		\]
		since the nonregular boundary points are $\HH^{n-1}$-null.
		Coefficient comparison yields $S(K[k],L[n-1-k],E)=0$.
		Substitute $L=B^n+\sum_i s_i C_i$ and take the coefficient of
		$\prod_i s_i$ to obtain $S_\C(K)(E)=0$ for every reference tuple.
		Off the two exceptional sets all touching cones are rays. Thus
		$\mathcal D(K,\C)=C(\Sph)$ for every admissible $\C$, although
		$\mathcal X_k(K)$ is a proper subspace.
	\end{example}
	
	\Needspace{4\baselineskip}
	\section{A projection criterion for positive densities}\label{sec:density}
	
	Xi's condition \cite[(1.12)]{xi} couples the prescribed density to
	the Hessians of the reference support functions through an auxiliary
	positive definite matrix. Theorem~\ref{xi:density} replaces these
	matrices by tests on projections. This raises a regularity question.
	The projections may have continuous mixed densities even when some
	reference support functions have no second-order expansion at certain
	directions. How can one compare Hessians in a subspace consisting
	entirely of exceptional directions?
	
	We first use the projected densities to control the mixed area
	measure of every body. At a variational solution this gives absolute
	continuity. Next we establish a formula for the projected densities
	on \emph{all} subspaces through almost every direction. By rotating
	a whole configuration of subspaces we can then transfer the
	inequalities for mixed discriminants to arbitrary directions.
	Finally the contact kernel of Lemma~\ref{weak:contact} allows us to
	compare densities at finitely many normals of a single boundary point.
	The comparison uses Xi's insight that the inverse of the Hessian
	on its image satisfies a concavity inequality along a normal cone
	\cite[Lemmas~6.1 and~6.2]{xi}.
	
	Throughout this section $d=n-1$, $1\le k<d$, $m=d-k$ and
	$\omega=\HH^d\!\restriction\Sph$. We use the standing positivity
	assumption on $\C=(C_1,\ldots,C_m)$. The case $k=d$ is covered by
	Corollary~\ref{cor:minkowski} after scaling. As in
	Section~\ref{sec:weak}, $\mu=M\rho$ with $M>0$ and $\rho\in\PP$.
	A variational solution $K$ satisfies \eqref{weak:var} and
	$V_\C(K[k+1])>0$. We write $\alpha=S_\C(K)$. Unless specified
	otherwise, $E$ denotes an $(m+1)$-dimensional linear subspace.
	Hessians of support functions are taken in the ambient space off
	the origin.
	
	\subsection{Mixed measures of projections}\label{xi:projections}
	We start with a mixed version of \eqref{eq:face}. For a $k$-face $F$
	of a polytope $P$ put
	\[
	E_F=\big(\lin(F-F)\big)^\perp,\qquad A_F=N(P,F)\cap S(E_F).
	\]
	The mixed area measure of the projections onto $E_F$ supplies the
	weight within the spherical cell $A_F$.
	
	\begin{lemma}[Comparison by projections]\label{xi:control}
		Assume \eqref{xi:projected} with nonnegative continuous densities
		for every $E$. For any full-dimensional polytope $P$,
		\begin{equation}\label{xi:faces}
			S_\C(P)=\binom{d}{k}^{-1}
			\sum_{F\in\mathcal F_k(P)}\HH^k(F)\,s_{E_F}\,\HH^m\!\restriction A_F .
		\end{equation}
		If $c\le s_E(u)\le C$ for all $E$ and $u\in S(E)$, then
		\begin{equation}\label{xi:dom}
			c S_k(L,\cdot)\le S_\C(L)\le C S_k(L,\cdot)
			\qquad(L\in\K).
		\end{equation}
		If the individual tests of Theorem~\ref{xi:density} hold for a
		strictly positive continuous $\varphi$, then $s_E(u)$ is jointly
		continuous in $(E,u)$. Thus we may take the minimum and maximum
		over all such pairs in \eqref{xi:dom}.
	\end{lemma}
	
	\begin{proof}
		First replace the references by full-dimensional polytopes $Q_i$
		in general position relative to $P$. The right hand side of
		\eqref{xi:faces} is then understood with the projected mixed measures
		of the $Q_i$ restricted to $A_F$. The general position required is that
		the direction spaces of simultaneously exposed faces of
		$P,Q_1,\ldots,Q_m$ form a direct sum. This is obtained by arbitrarily
		small independent rotations of the $Q_i$. Indeed, for any fixed tuple
		of faces the dimension of the sum is generically the minimum of $n$
		and the sum of their dimensions. At each step the rotated space has
		the smallest possible intersection with the preceding sum, since the
		exceptional rotations are given by vanishing of maximal minors.
		There are only finitely many tuples. In the presence of a common
		normal the sum has dimension at most $d$. Here the face of $P$
		is counted only once.
		
		The mixed facet weight at $u$ is the mixed volume in $u^\perp$ of
		the exposed faces, translated into $u^\perp$, with the $P$-face
		repeated $k$ times \cite[\S5.1]{sch}. For positive weight their
		dimensions must be at least $k,1,\ldots,1$, respectively, so equality
		holds throughout. For $F=F(P,u)$ the product formula
		\eqref{eq:factor} gives the factor $\HH^k(F)/\binom dk$ times the
		projected weight, since exposure in $u\in E_F$ commutes with
		projection onto $E_F$. Conversely a positive projected atom in
		$A_F$ requires every $Q_i$-face to have dimension at least one.
		The $P$-face contains $F$ and the same count forces it to equal $F$.
		This accounts for all atoms on both sides.
		
		Approximate each $C_i$ by such polytopes. The boundary of $A_F$
		relative to $S(E_F)$ is $\HH^m$-null, hence null for the limiting
		measure by \eqref{xi:projected}. Weak continuity therefore permits
		restriction to each $A_F$ in the limit. This proves \eqref{xi:faces}.
		For ball references the projected densities are one. Comparison
		gives \eqref{xi:dom} for $P$ and hence for arbitrary $L$ by
		approximation and weak continuity.
		
		For the last assertion put $p_E=(s_E/\varphi)^{1/k}$ on $S(E)$,
		taking equal hyperplanes and $a=1$, $b=0$ when $k=1$. The nonnegative support
		function $p_E$ belongs to a body in $E$ containing the origin.
		If its maximum is $R_E$, some unit vector $v\in E$ satisfies
		$p_E(u)\ge R_E\langle u,v\rangle_+$. The integrals of $p_E^k$ are
		uniformly bounded by \eqref{xi:projected}, positivity of $\min\varphi$
		and boundedness of the projected mixed volumes. Integrating the lower
		bound shows that the $R_E$ are uniformly bounded. This also bounds
		the Lipschitz constants. For $E_j\to E$ identify the subspaces by
		rotations tending to the identity. Every subsequence has a further
		subsequence with a uniform limit of the support functions. By weak
		continuity of the projected mixed measures the limit has $k$th power
		$s_E/\varphi$, hence equals $p_E$. This proves joint continuity.
		The space of pairs is compact.
	\end{proof}
	
	The requirement in \eqref{xi:projected} concerns \emph{every}
	$(m+1)$-plane. This already forces the following dimension bound,
	which we shall use for uniqueness and to study solutions of
	dimension $k+1$.
	
	\begin{auxlemma}[Dimensions of the reference bodies]\label{xi:ranklemma}
		Suppose the projected mixed measure in \eqref{xi:projected} is
		absolutely continuous with respect to spherical area in each $E$.
		Then
		\begin{equation}\label{xi:rankbound}
			\dim L_I\ge |I|+k+1,\qquad
			L_I=\sum_{i\in I}U_{C_i}\qquad
			(\varnothing\ne I\subseteq\{1,\ldots,m\}).
		\end{equation}
		In particular $V_W(\C|W)>0$ for every $m$-plane $W$.
	\end{auxlemma}
	\begin{proof}
		Put $r=\min_{I\ne\varnothing}(\dim L_I-|I|)$, which is nonnegative
		by essentiality. Suppose $r\le k$ and fix a minimizing $I$.
		Choose an $r$-dimensional subspace $H\subseteq L_I$.
		Projection onto $H^\perp$ reduces the dimension of each $L_J$
		by at most $r$ and that of $L_I$ by exactly $r$. Thus the projected
		tuple is still essential and $\dim P_{H^\perp}L_I=|I|$.
		
		Project further onto an $(m+1)$-plane $E$ in $H^\perp$ so that
		each $P_{H^\perp}L_J$ projects with maximal possible rank. This is
		possible since $\dim H^\perp\ge m+1$ and the maximal rank condition
		for each of the finitely many spaces is open and dense, by the
		minor argument in the proof of Lemma~\ref{xi:control}. The composite
		is $P_E$. As $|J|\le m$, the tuple $\C|E$ is essential and the
		space $R=P_E L_I$ has dimension $|I|$.
		
		Consequently $S_E(\C|E,\cdot)$ is nonzero by testing with the unit
		ball in $E$. Yet it integrates $|P_Ru|$ to zero. Indeed, the unit
		ball of $R$ has this support function and gives, together with the
		projected entries indexed by $I$, a list of $|I|+1$ arguments in
		a space of dimension $|I|$, up to translation. The corresponding
		mixed volume vanishes. Thus the projected measure is carried by
		the proper subsphere $S(E\cap R^\perp)$, contradicting absolute
		continuity. This proves \eqref{xi:rankbound}. Projection onto $W$
		reduces dimensions by at most $k+1$, so $\C|W$ is essential.
	\end{proof}
	
	\subsection{Absolute continuity and a simultaneous density formula}
	Xi \cite[Corollary~5.9]{xi} establishes absolute continuity for
	bounded prescribed densities and $C^{2,+}$ references using his
	normal bundle decomposition and the integral identity in
	\cite[Corollary~5.8]{xi}. We first give a sufficient condition for
	absolute continuity that can be checked at the ball. It applies also
	when the candidate body has empty interior.
	
	For a support function $h$ let $H(u)$ denote the symmetric positive
	semidefinite form in the second-order expansion
	\[
	h(u+p)=h(u)+\langle\nabla h(u),p\rangle
	+\tfrac12 H(u)[p,p]+o(|p|^2).
	\]
	It exists almost everywhere on the sphere by Aleksandrov's
	differentiability theorem \cite[Chs.~1--2]{sch} and homogeneity.
	We write $D^2h(u)=H(u)$ at such points, identifying forms and
	self-adjoint operators by the Euclidean inner product.
	
	On a Euclidean space $U$ of dimension $q$ write $D_U$ for the
	mixed discriminant, the symmetric multilinear polarization of
	the determinant normalized by $D_U(A[q])=\det A$. We restrict
	forms to $U$ when necessary. Nonnegativity on positive semidefinite
	arguments follows by decomposing each into rank-one terms and using
	\[
	q!\,D_U(z_1z_1^\top,\ldots,z_qz_q^\top)=\det(z_1,\ldots,z_q)^2
	\]
	in an orthonormal basis. In particular $D_U$ is increasing in each
	argument in the order of quadratic forms.
	
	\begin{lemma}[Absolute continuity under contact]\label{xi:ac}
		Let $K$ be a variational solution. If $\mu\ll\omega$ and
		$S_\C(B^n)\ll\omega$, then $\alpha\ll\omega$ and
		\begin{equation}\label{xi:formula}
			\frac{\mathrm d\alpha}{\mathrm d\omega}(u)
			=D_{u^\perp}\big(D^2h_K(u)[k],D^2h_{C_1}(u),\ldots,D^2h_{C_m}(u)\big)
			\quad\text{for }\omega\text{-almost every }u .
		\end{equation}
		If \eqref{xi:projected} holds with jointly continuous densities,
		then $S_\C(B^n)\ll\omega$ and for $\omega$-almost every $u$,
		simultaneously for all $E$ containing $u$,
		\begin{equation}\label{xi:sE}
			s_E(u)=D_{E\cap u^\perp}
			\big(D^2h_{C_1}(u),\ldots,D^2h_{C_m}(u)\big).
		\end{equation}
		The latter assertions concern the references alone.
	\end{lemma}
	
	\begin{proof}
		\emph{Transfer of a quadratic estimate.}
		For a convex body $L$ and an integer $j\ge1$ let $G_j(L)$ consist of
		the directions $u\in\Sph$ for which some $x\in F(L,u)$ satisfies
		\begin{equation}\label{xi:quad}
			\langle u,x-z\rangle\ge j^{-1}|x-z|^2\qquad (z\in L).
		\end{equation}
		These sets are compact by projection of closed subsets of
		$\Sph\times L$. The support point $X_L(u)=x$ is unique since every
		other point of $F(L,u)$ would violate \eqref{xi:quad}. Adding the
		inequalities at $u,v\in G_j(L)$ with each other's support points gives
		$|X_L(u)-X_L(v)|\le(j/2)|u-v|$. Every direction of second-order
		expansion belongs to $G(L)=\bigcup_j G_j(L)$. Indeed for
		$x=\nabla h_L(u)$ we have
		$h_L(u+p)\le h_L(u)+\langle x,p\rangle+c|p|^2$ locally.
		Compare with $\langle z,u+p\rangle$ at $p=s(z-x)$. A fixed
		sufficiently small $s>0$ works for every $z\in L$ by compactness,
		giving \eqref{xi:quad} with constant $s-cs^2>0$ in place of $j^{-1}$.
		
		Thus $\mu$ is carried by $G(K)$. Apply Lemma~\ref{weak:contact} to
		$\alpha,\mu$ at $K$. For $\alpha$-almost every $u$, the nonzero
		measure $q_u$ is carried by $G(K)$, has vector integral $u$,
		and every $x\in F(K,u)$ belongs to $F(K,w)$ for $q_u$-almost every $w$.
		Choose $j$ with $q_u(G_j(K))>0$. Integrate
		$\langle w,x-z\rangle\ge0$, using \eqref{xi:quad} on $G_j(K)$. This gives
		$\langle u,x-z\rangle\ge q_u(G_j(K))|x-z|^2/j$ for all $z\in K$.
		Hence $\alpha$ too is carried by $G(K)$.
		
		\emph{Comparison with the ball.}
		Fix $j$ with $G_j(K)\ne\emptyset$, put $R=j/2$ and let
		\[
		L=\operatorname{conv}\{Ru-X_K(u):u\in G_j(K)\}.
		\]
		Expanding $|z+Ru-X_K(u)|^2$ in \eqref{xi:quad} shows that
		$K+L\subseteq RB^n$. Since $Ru\in K+L$ for $u\in G_j(K)$, the
		two bodies have the same support face $\{Ru\}$ in every such
		direction. This equality of faces persists after adding
		$tB^n+\sum_i b_iC_i$ to both bodies, with all coefficients positive.
		Their surface area measures then agree on $G_j(K)$ by the boundary
		representation \cite[\S4.2]{sch}. Indeed the unions of the
		corresponding support faces over any Borel subset coincide, and
		the points with more than one normal form a boundary null set.
		Comparing the coefficients of $t^0b_1\cdots b_m$ gives, on $G_j(K)$,
		\[
		\alpha\le S_\C(K+L)=R^k S_\C(B^n),
		\]
		where the inequality follows by multilinearity and positivity.
		Since $G(K)$ carries $\alpha$, this proves absolute continuity.
		
		\emph{The mixed density.}
		We give the local calculation in arbitrary dimension so that it
		also applies to the projections. In a Euclidean space of dimension
		$q+1$ take $q$ bodies $L_1,\ldots,L_q$ and intersect their sets
		$G_j(L_i)$, obtaining an increasing sequence of compact sets $A_j$.
		Their union has full spherical measure. With $B$ the unit ball
		in that space and $t,b_i>0$, the support point of
		$Z=tB+\sum_i b_iL_i$ on $A_j$ is
		\[
		tu+\sum_i b_iX_{L_i}(u).
		\]
		This map is Lipschitz and injective. Indeed $Z$ is a parallel body
		and the segment from the nearest point of $\sum_i b_iL_i$ to a
		boundary point of $Z$ determines its unique outer unit normal.
		
		At a direction of second-order expansion of $h_L$, one has
		\[
		x_p=\nabla h_L(u)+D^2h_L(u)p+o(|p|)
		\qquad(x_p\in F(L,u+p)).
		\]
		To see this, bound $\langle x_p,e\rangle$ for a unit vector $e$ by
		the one-sided difference quotients at $u+p$ with increments
		$\pm\delta|p|e$. Subtract the expansion polynomial. After division by
		$|p|$, the error is bounded by $O(\delta)+o(1)/\delta$ with fixed
		$\delta>0$. First let $p\to o$, then $\delta\downarrow0$, and use
		a basis of vectors $e$. Homogeneity gives $D^2h_L(u)u=o$.
		Thus at density points of $A_j$ with the expansions the tangential
		derivative of the displayed map is the restriction of
		$tI+\sum_i b_iD^2h_{L_i}(u)$ to $u^\perp$.
		
		By the Lipschitz area formula \cite[\S3.2]{fed}, the surface area
		measure of $Z$ on $A_j$ has density
		$\det_{u^\perp}(tI+\sum_i b_iD^2h_{L_i}(u))$ there.
		All polynomial coefficients are nonnegative, so they are integrable
		by setting all parameters equal to one. The coefficient of
		$t^0 b_1\cdots b_q$ on each side has multiplier $q!$. Consequently
		the mixed area measure on $A_j$ has the mixed discriminant as its
		density. If the mixed measure is absolutely continuous the formula
		holds on the whole sphere up to a null set. Applying this with $k$
		copies of $K$ and the $m$ references proves \eqref{xi:formula}.
		
		\emph{All subspaces through almost every direction.}
		Joint continuity implies boundedness, so Lemma~\ref{xi:control}
		gives $S_\C(B^n)\ll\omega$. Fix a Borel set of full spherical
		measure on which all the ambient reference expansions exist.
		Their Hessians there are Borel measurable by taking second
		differences in the basis directions and their pairwise sums.
		Consider the Borel set of pairs $(E,u)$ with $u$ in this set,
		$u\in S(E)$ and \eqref{xi:sE} false. For \emph{each fixed} $E$
		its section is $\HH^m$-null. Indeed the preceding calculation
		applies in $E$ to the projected bodies by \eqref{xi:projected},
		and wherever the ambient expansions exist they restrict to the
		relative ones since $h_{C_i|E}=h_{C_i}|_E$.
		
		The rotation invariant probability on the pairs is obtained by
		rotating a single pair with Haar probability. Equivalently, choose
		$E$ uniformly first and then $u$ uniformly on $S(E)$, or choose $u$
		uniformly first and then $E$ uniformly among the spaces containing
		$u$. Both procedures give the invariant probability by transitivity.
		Fubini's theorem now gives \eqref{xi:sE} for almost every $u$ and
		almost every $E$ through $u$. At each such $u$ both sides are
		continuous in $E$. The conditional invariant probability has full
		support, which proves the simultaneous assertion.
	\end{proof}
	
	If all reference support functions are $C^2$, formula \eqref{xi:sE}
	gives jointly continuous densities everywhere. Indeed add
	$\varepsilon B^n$ to every reference. In each $E$ the projected
	bodies then have positive definite tangential Hessians. Polarizing
	the usual surface area density formula \cite[\S\S2.5, 4.2]{sch}
	and letting $\varepsilon\downarrow0$ gives the assertion by weak
	continuity and uniform convergence of the densities. For $C^{2,+}$
	references the mixed discriminants are strictly positive.
	
	\subsection{Xi's condition and the projected densities}\label{xi:conditions}
	For the comparison of the tests let $\varphi>0$ be continuous on
	$\Sph$. Centering plays no role here. Assume \eqref{xi:projected}
	with $s_E(u)$ jointly continuous in $(E,u)$. We have this continuity
	for $C^2$ support functions and also whenever the individual
	projection tests hold, by Lemma~\ref{xi:control}. Denote by $p_E$
	the positively one-homogeneous extension to $E$ of
	$(s_E/\varphi)^{1/k}$ on $S(E)$.
	
	For $C^{2,+}$ references Xi \cite[(1.12) and~(7.3)]{xi}
	extends $\varphi$ by $\varphi(y)=|y|^{-d}\varphi(y/|y|)$ for
	$y\ne o$. With this convention, for a linear subspace $W$ with
	$1\le\dim W\le n-k$, $y\in W\setminus\{o\}$ and a positive
	definite symmetric operator $T$ on $W^\perp$, his function is
	\begin{equation}\label{xi:ratio}
		\Xi_W(y,T)=
		\frac{D_{y^\perp}\big((T^{-1}\oplus 0)[k],
			D^2h_{C_1}(y),\ldots,D^2h_{C_{d-k}}(y)\big)}
		{\varphi(y)} .
	\end{equation}
	The first form is $T^{-1}$ on $W^\perp$ and zero on $W$.
	We give a formula which extends this function to the present
	setting, including directions at which the reference Hessians
	are unavailable.
	
	Fix a basis $z_1,\ldots,z_r$ of $W^\perp$, with
	$r=n-\dim W$. The basis need not be orthogonal. For every $k$-element
	subset $J$ of $\{1,\ldots,r\}$ put
	\[
	E_J=\big(\lin\{z_j:j\in J\}\big)^\perp,\qquad
	b_J(y)=
	\left(\frac{\det(\langle z_i,z_j\rangle)_{i,j\in J}}{\binom dk}\right)^{1/k}
	p_{E_J}(y),\qquad y\in W .
	\]
	Thus $W\subseteq E_J$. If $T^{-1}=\sum_j z_jz_j^\top/\lambda_j$ with
	$\lambda_j>0$, then
	\begin{equation}\label{xi:expansion}
		\Xi_W(y,T)=\sum_{|J|=k}
		\frac{b_J(y)^k}{\prod_{j\in J}\lambda_j}.
	\end{equation}
	We take the right side as the definition in general. Such a
	decomposition of $T^{-1}$ always exists, for example with
	$z_j=T^{-1/2}v_j$ for an orthonormal basis $(v_j)$ of $W^\perp$ and all
	$\lambda_j=1$.
	
	First let $y=u\in S(W)$ be a point with the ambient expansions
	and the simultaneous identity \eqref{xi:sE}.
	Write $A_i=D^2h_{C_i}(u)|_{u^\perp}$. For a fixed $J$ compare the
	coefficient of $\prod_{j\in J}t_j\prod_{i=1}^{d-k}r_i$ in
	\[
	\det\nolimits_{u^\perp}
	\left(\sum_{j\in J}t_j z_jz_j^\top+\sum_{i=1}^{d-k}r_i A_i\right).
	\]
	In the splitting $u^\perp=E_J^\perp\oplus(E_J\cap u^\perp)$ the first
	sum acts only on the $k$-dimensional first summand. Taking all $k$
	of its terms uses the first $k$ rows and columns. Its determinant
	there is the Gram determinant times $\prod_{j\in J}t_j$.
	Thus the coefficient is the Gram determinant times $(d-k)!\,s_{E_J}(u)$.
	It also equals $d!$ times the mixed discriminant of the indicated
	$d$ forms. In the expansion of \eqref{xi:ratio} repeated rank-one
	terms vanish, and every $J$ occurs $k!$ times. This proves agreement
	of \eqref{xi:expansion} with \eqref{xi:ratio} at $u$ for every
	decomposition. In particular for $C^2$ reference support functions
	the two formulas agree everywhere off the origin by homogeneity.
	
	Now take any $u\in S(W)$. By Lemma~\ref{xi:ac} there are rotations
	$R_l\to I$ taking $u$ to directions with these properties. Rotate
	$W$, $u$, $T$ and two given decompositions together. For each $l$
	the right sides of \eqref{xi:expansion} agree for the two rotated
	decompositions, with $R_lTR_l^{-1}$ acting on $(R_lW)^\perp$.
	Joint continuity of the projected densities gives agreement in
	the limit. It is important to rotate the entire configuration,
	since a fixed $S(W)$ could be contained in the exceptional set.
	The expansion now defines a continuous function of $(y,T)$, as is
	seen by taking $z_j=T^{-1/2}v_j$ as above. Its degrees in $y$ and
	$T$ are $k$ and $-k$, respectively, with $\Xi_W(o,T)=0$.
	
	Xi's condition is joint quasiconvexity, meaning that all sublevel
	sets are convex for every such $W$. By homogeneity it suffices
	to check the unit sublevel
	\begin{equation}\label{xi:level}
		\big\{(y,T):y\in W,\ T\succ0\text{ on } W^\perp,\ \Xi_W(y,T)\le1\big\}.
	\end{equation}
	
	Indeed all positive sublevels are obtained by dilating $T$, and
	the zero sublevel is their intersection. It may now contain
	pairs with $y\ne o$.
	
	\Needspace{10\baselineskip}
	\begin{theorem}[Equivalent tests for Xi's condition]\label{xi:planes}
		Assume \eqref{xi:projected} with jointly continuous densities
		$s_E(u)\ge0$ and let $\varphi>0$ be continuous on $\Sph$.
		For $\Xi_W$ defined by \eqref{xi:expansion} the following
		are equivalent.
		\begin{enumerate}
			\item The set \eqref{xi:level} is convex for every $W$ with
			$1\le\dim W\le n-k$.
			\item The set \eqref{xi:level} is convex for every two-dimensional $W$.
			\item The projection test in Theorem~\ref{xi:density} holds at order $k$.
		\end{enumerate}
	\end{theorem}
	
	\begin{proof}
		Clearly (i) implies (ii).
		
		\smallskip
		\noindent\emph{From two-planes to the projection tests.}
		Assume (ii). First consider $\dim W>2$. To check the inequality
		for two pairs $(y_i,T_i)$, $i=0,1$, choose a two-plane $P\subset W$
		containing $y_0,y_1$. On $P^\perp=W^\perp\oplus(W\cap P^\perp)$
		replace $T_i$ by $T_i\oplus sI$ for $s>0$. This commutes with
		interpolation. For each interpolated operator extend the basis
		in \eqref{xi:expansion} by an orthonormal basis of $W\cap P^\perp$,
		using denominator $s$ for each new vector. All terms involving
		a new vector vanish as $s\to\infty$, leaving precisely the
		expansion for $W$.
		Passing to the limit in the quasiconvexity inequality for $\Xi_P$
		gives it for $\Xi_W$.
		
		In particular take $W=E$ of dimension $n-k\ge2$ and $T=tI$ on
		$E^\perp$. With an orthonormal basis, \eqref{xi:expansion} gives
		\[
		\Xi_E(y,tI)=\binom dk^{-1}p_E(y)^k/t^k.
		\]
		Thus the unit sublevel restricted to scalar matrices is the
		epigraph of $\binom dk^{-1/k}p_E$ with $t>0$. Its closure is the
		full epigraph, proving convexity of $p_E$. This proves (iii) for
		$k\ge2$ and also gives the test for equal hyperplanes when $k=1$.
		
		Let $k=1$ and let $E,F$ be distinct hyperplanes. Put $W=E\cap F$.
		If $\dim W=1$, the test holds since every nonnegative positively
		one-homogeneous function on a line is convex. Otherwise take a basis
		$z_1,z_2$ of $W^\perp$ normal to $E,F$, respectively, with
		$|z_1|=\sqrt d\,a$ and $|z_2|=\sqrt d\,b$, where $a,b>0$.
		With $z_1^*,z_2^*$ the dual basis in $W^\perp$ we have
		\[
		T^{-1}=z_1z_1^\top/s+z_2z_2^\top/t
		\quad\Longleftrightarrow\quad
		T=s z_1^*(z_1^*)^\top+t z_2^*(z_2^*)^\top .
		\]
		In particular $T$ depends linearly on $(s,t)$.
		Consequently
		\[
		\left\{(y,s,t):y\in W,\ s,t>0,\
		\frac{a^2p_E(y)}s+\frac{b^2p_F(y)}t\le1\right\}
		\]
		is convex. At fixed $y$ the infimum of $s+t$ over this set is
		$(a\sqrt{p_E(y)}+b\sqrt{p_F(y)})^2$ by Cauchy--Schwarz. If both
		numerators are positive, take $s:t=a\sqrt{p_E(y)}:b\sqrt{p_F(y)}$.
		For a zero numerator let the corresponding variable tend to zero.
		This infimum is convex in $y$, by interpolating feasible pairs
		arbitrarily close to the infima. Zero coefficients follow by
		continuity. This proves (iii).
		
		\smallskip
		\noindent\emph{From the projection tests to joint quasiconvexity.}
		Assume (iii) and fix any admissible $W$, including a line.
		Take $(y_0,T_0),(y_1,T_1)$ in \eqref{xi:level}. For
		$\theta_0,\theta_1>0$ with $\theta_0+\theta_1=1$ write
		\[
		y=\theta_0y_0+\theta_1y_1,\qquad
		T=\theta_0T_0+\theta_1T_1 .
		\]
		We may assume $y\ne o$. We choose the basis in \eqref{xi:expansion}
		so that
		\begin{equation}\label{xi:diag}
			T^{-1}=\sum_j z_jz_j^\top,\qquad
			T_i^{-1}=\sum_j\frac{z_jz_j^\top}{\lambda_{ij}},\qquad
			\theta_0\lambda_{0j}+\theta_1\lambda_{1j}=1 .
		\end{equation}
		Indeed, the two operators $T^{-1/2}T_iT^{-1/2}$ commute since their
		convex combination is the identity. Take common orthonormal eigenvectors
		$v_j$ with eigenvalues $\lambda_{ij}>0$ and put $z_j=T^{-1/2}v_j$.
		
		\smallskip
		\noindent\emph{Orders $k\ge2$.}
		Each $b_J$ is convex on $W$ by (iii). Put
		$\lambda_{iJ}=\prod_{j\in J}\lambda_{ij}$ and $F=\Xi_W(y,T)$.
		We may suppose $F>0$. By \eqref{xi:expansion} and \eqref{xi:diag},
		\[
		F=\sum_J b_J(y)^k
		\le\sum_{i=0}^1\theta_i\sum_J b_J(y)^{k-1}b_J(y_i),
		\qquad
		\sum_J\frac{b_J(y_i)^k}{\lambda_{iJ}}\le1 .
		\]
		For each endpoint H\"older's inequality gives
		\begin{align*}
			\sum_J b_J(y)^{k-1}b_J(y_i)
			&\le
			\left(\sum_J\frac{b_J(y_i)^k}{\lambda_{iJ}}\right)^{1/k}
			\left(\sum_J b_J(y)^k\lambda_{iJ}\right)^{1/k}
			F^{(k-2)/k}\\
			&\le\left(\sum_J b_J(y)^k\lambda_{iJ}\right)^{1/k}F^{(k-2)/k}.
		\end{align*}
		The three weights are $1/k,1/k,(k-2)/k$. For $k=2$ the last
		factor is omitted and this is Cauchy--Schwarz.
		
		The point is that the remaining factor is the value at
		$(\lambda_{ij})_j$ of a \emph{concave} function,
		\[
		(x_1,\ldots,x_r)\longmapsto
		\left(\sum_J b_J(y)^k\prod_{j\in J}x_j\right)^{1/k},
		\qquad x_j>0 .
		\]
		When the reference Hessians and \eqref{xi:sE} are available at
		$y/|y|$, the $k$th power is the mixed discriminant in
		\eqref{xi:ratio} with $\sum_jx_jz_jz_j^\top$ in the $k$ repeated
		positions, divided by $\varphi(y)$. Concavity follows from Aleksandrov's
		mixed discriminant inequality \cite[Theorem~1.3]{svhbochner}.
		Indeed, with the remaining forms fixed, the numbers
		$D(A[k-j],B[j],\ldots)$ are log-concave in $j$ for positive definite
		forms. They are therefore bounded below by the geometric interpolation
		of the endpoint values. Expanding the discriminant of a convex
		combination of $A$ and $B$ and using the binomial theorem gives
		concavity of the $k$th root. Approximation by positive definite forms
		gives the assertion for semidefinite forms as well. For any
		remaining direction rotate the entire configuration as in the
		proof of \eqref{xi:expansion}. Joint continuity gives the stated
		concavity by passage to the limit.
		
		Applying concavity and the last identity in \eqref{xi:diag} yields
		\[
		F\le F^{(k-2)/k}
		\sum_{i=0}^1\theta_i\left(\sum_J b_J(y)^k\lambda_{iJ}\right)^{1/k}
		\le F^{(k-2)/k}F^{1/k}.
		\]
		Thus $F\le1$.
		
		\smallskip
		\noindent\emph{Order $k=1$.}
		Write $f_j=\sqrt{b_{\{j\}}}$ on $W$. By (iii),
		$(a f_j+b f_l)^2$ is convex for each pair of indices and $a,b\ge0$.
		We claim that $(\sum_j c_j f_j)^2$ is convex for all $c_j\ge0$.
		To prove the convexity inequality at $y$, maximize $\sum_j d_j f_j(y)$
		over $d_j\ge0$ subject to
		\[
		\sum_j d_j f_j(y_i)=\sum_j c_j f_j(y_i),\qquad i=0,1 .
		\]
		Discard any column with $f_j(y_0)=f_j(y_1)=0$. Convexity of
		$f_j^2$ gives $f_j(y)=0$ as well, so those columns play no role.
		The remaining feasible set contains the corresponding entries
		of $(c_j)_j$ and is compact, since adding the two constraints
		bounds each remaining coefficient.
		A maximum is attained with at most two nonzero coefficients.
		Indeed, if more than two are positive, the corresponding columns
		$(f_j(y_0),f_j(y_1))$ are dependent. Moving in either direction
		along this dependence preserves the two sums and, at a maximum,
		also the objective. Move until a coefficient vanishes and repeat.
		Applying the pair inequality at the resulting maximum proves the claim.
		
		Take $c_j=f_j(y)$ and put $F=\Xi_W(y,T)=\sum_j f_j(y)^2$.
		The claim and Cauchy--Schwarz give
		\begin{align*}
			F^2
			&\le \sum_{i=0}^1\theta_i\left(\sum_j f_j(y)f_j(y_i)\right)^2\\
			&\le \sum_{i=0}^1\theta_i
			\left(\sum_j\lambda_{ij} f_j(y)^2\right)
			\left(\sum_j\frac{f_j(y_i)^2}{\lambda_{ij}}\right)
			\le \sum_j f_j(y)^2=F .
		\end{align*}
		Here the second factor is $\Xi_W(y_i,T_i)\le1$ and the last step
		uses \eqref{xi:diag}. This proves (i) also at order one.
		
		In fact, for a fixed $W$ the converse argument used convexity of
		the functions in (iii) only on $W$ and only for subspaces
		containing $W$. If $W$ is a line, this is automatic by
		nonnegativity and positive homogeneity of degree one. Thus the
		one-dimensional conditions hold without any further hypothesis.
	\end{proof}
	
	\subsection{Why two hyperplanes occur at order one}\label{xi:pairs}
	
	The proof for $k\ge2$ uses the convexity of one function for each
	subspace separately. At order one the comparison of two projections
	in Theorem~\ref{xi:density} cannot in general be omitted. This is
	a property of Xi's hypothesis. Its failure alone does not decide
	the existence of an exact solution.
	
	\begin{example}[Individual hyperplane tests do not suffice]\label{xi:pair-example}
		Let $n=4$, $k=1$ and write $y=(y_1,z)$ with $z\in\R^3$. Put
		\[
		p(y)=(|y_1|^3+|z|^3)^{1/3},\qquad
		\varphi(u)=1/p(u)\quad(u\in S^3).
		\]
		The function $p$ is a norm, by the triangle inequality in $\ell^3$.
		The density is even, strictly positive and continuous, so the measure
		is centered. We take the references $B^4$ and a small perturbation $C$
		of $B^4$.
		
		Choose a smooth cutoff $\chi$ on $\R^3$ equal to one near $o$ and
		supported in $\{|z|<1/2\}$. Define an even, positively one-homogeneous
		function $f$ by
		\[
		f(1,z)=\chi(z)z_1(z_2^2-z_3^2)
		\]
		and put $f=0$ on $y_1=0$. It is smooth off the origin. For sufficiently
		small $\varepsilon>0$, $h_C(y)=|y|+\varepsilon f(y)$ is a support
		function of class $C^{2,+}$, since the tangential Hessian of $|\cdot|$
		on the unit sphere is the identity.
		
		For a unit vector $v$ and $E=v^\perp$, \eqref{xi:sE} gives
		\begin{equation}\label{xi:pair-func}
			p_E(y)=p(y)\left(1+\frac{\varepsilon|y|}{2}
			\big(\operatorname{tr}D^2f(y)-D^2f(y)[v,v]\big)\right),
			\qquad y\in E\setminus\{o\}.
		\end{equation}
		Indeed, on the two-dimensional space $E\cap y^\perp$ the mixed
		discriminant with the identity is half the trace, and
		$D^2 f(y)y=o$.
		
		We verify that all $p_E$ are convex for the same sufficiently small
		$\varepsilon$. By homogeneity it suffices near $e_1$ to work in the
		affine chart $y=(1,z)$. Indeed, a convex function on a slice extends
		by positive homogeneity to a convex function on the cone over that
		slice, as is seen by normalizing the two endpoints of a segment.
		Put $r=|z|$. For $r>0$ the transverse and radial eigenvalues of the
		Hessian of $p(1,z)$ are
		\[
		r(1+r^3)^{-2/3},\qquad 2r(1+r^3)^{-5/3}.
		\]
		Thus the Hessian is bounded below by $c r I$ near zero for some $c>0$.
		
		To check the order of the perturbation, put $A(z)=D_z^2 f(1,z)$
		and write $A[w]=\langle Aw,w\rangle$. Near zero $A$ is linear in $z$.
		Homogeneity gives $D^2 f(1,z)[(a,b),(a,b)]=A(z)[b-az]$.
		For $v=(a,b)$ the slice in $E$ satisfies $a=-\langle b,z\rangle$.
		Hence on this slice the trace difference in \eqref{xi:pair-func} equals
		\[
		\operatorname{tr}A(z)+A(z)[z]-A(z)[b+\langle b,z\rangle z].
		\]
		For fixed $b$ this is a linear form plus terms of degree at least
		three, uniformly for $|b|\le1$. Multiplication by
		$(1+r^2)^{1/2}p(1,z)$ leaves its second derivatives $O(r)$,
		since the factor has bounded second derivatives and gradient $O(r)$.
		The perturbation of the Hessian on the slice is therefore
		$O(\varepsilon r)$ uniformly in $E$. On the compact annulus between
		this neighbourhood and $r=1/2$ the unperturbed Hessian is uniformly
		positive definite, and the perturbing second derivatives are uniformly
		bounded before multiplication by $\varepsilon$. Evenness treats the
		opposite chart. Elsewhere $p_E$ agrees locally with $p|_E$.
		This proves convexity along every segment avoiding $o$, and along
		lines through $o$ it follows from nonnegativity and homogeneity.
		
		Now take $E=e_3^\perp$, $F=e_4^\perp$ and $y=e_1+t e_2$.
		For small $|t|$, \eqref{xi:pair-func} gives
		\[
		p_E(y)=p(y)(1-\varepsilon t\sqrt{1+t^2}),\qquad
		p_F(y)=p(y)(1+\varepsilon t\sqrt{1+t^2}).
		\]
		Since $p(y)=(1+|t|^3)^{1/3}$,
		\[
		\big(\sqrt{p_E(y)}+\sqrt{p_F(y)}\big)^2
		=4-\varepsilon^2t^2+O(|t|^3).
		\]
		The midpoint inequality fails at $t=0$ for the endpoints $\pm t$
		when $t>0$ is small. Thus the individual tests all hold, while the
		test with $a=b=1$ fails for this pair.
	\end{example}
	
	\subsection{Excluding lower-dimensional variational solutions}
	The preceding tests will imply exactness even for a flat variational
	solution. We first give a separate criterion for interior. Here
	$\mu=M\rho$ is general and quasiconvexity is not assumed.
	
	For bounded densities Xi \cite[Lemma~5.7(2)]{xi} uses concentration
	of area measure near the orthogonal complement of the direction
	space to exclude a lower-dimensional minimizer. His proof uses
	a uniform positive lower bound on the principal radii of the
	references \cite[(5.10)]{xi}. The $C^{2,+}$ hypothesis of
	\cite[Theorem~7.2]{xi} supplies this bound, although it is not
	explicit in the statement of \cite[Lemma~5.7]{xi}.
	Example~\ref{xi:disk} below explains why the distinction matters.
	
	We use the same concentration phenomenon. A single test with
	$\operatorname{conv}(K\cup tB^n)$ gives an estimate on $\mu$ itself.
	The only comparison we need is a lower bound by a positive multiple
	of the ordinary area measure of the same order. By \eqref{xi:dom}
	this holds if the projected densities are jointly continuous and
	strictly positive. It also holds if $C_i=C'_i+r_iB^n$ with $r_i>0$
	for all $i$, since multilinearity and positivity give
	$S_\C(L)\ge(\prod_i r_i)S_k(L,\cdot)$ for every $L$.
	
	\begin{proposition}[A sharp integrability condition for interior]\label{xi:interior}
		Suppose $S_\C(L)\ge cS_k(L,\cdot)$ for all $L\in\K$ and some $c>0$.
		If a variational solution $K$ has dimension $\ell<n$, let
		$U=\lin\{x-y:x,y\in K\}$ and let $P_U$ be orthogonal projection onto $U$. For all
		sufficiently small $s>0$ there is a bound, with $a>0$ independent of $s$,
		\begin{equation}\label{xi:tube}
			\mu\{u:|P_Uu|\le s\}\ge a s^{\ell-k}.
		\end{equation}
		Consequently $\mu=\varphi\omega$ with $\varphi\in L^{\ell/k}(\omega)$
		excludes dimension $\ell$ for $k+1\le\ell\le d$. In particular
		$\varphi\in L^{d/k}(\omega)$ forces every variational solution to
		have interior. These exponents are sharp even for ball references.
	\end{proposition}
	\begin{proof}
		We have $\ell\ge k+1$ by mixed volume positivity. Translate $K$ so that
		$o$ belongs to its relative interior. Put $z=|P_Uu|$. Then
		$rz\le h_K(u)\le Rz$ for some $R\ge r>0$. We have
		$\alpha\ge c S_k(K,\cdot)$ by hypothesis. The image of $S_k(K,\cdot)$ under
		$u\mapsto z$ is a positive constant times
		\begin{equation}\label{xi:product}
			z^{\ell-k-1}(1-z^2)^{(n-\ell-2)/2}\dd z,\qquad 0<z<1 .
		\end{equation}
		This is the radial part of the lifting formula of Goodey, Kiderlen
		and Weil \cite[Theorem~6.2]{gkw}, used in \cite[Lemma~5.6]{xi}.
		We give the short derivation for this marginal. For a polytope $P$
		spanning $U$ and a $k$-face $F$,
		$N(P,F)=(N(P,F)\cap U)\oplus U^\perp$. In the face formula
		\eqref{eq:face} use $u=zv+\sqrt{1-z^2}\,w$ on the spherical section of
		this cone. Here $v$ belongs to the unit section of $N(P,F)\cap U$
		and $w\in U^\perp\cap\Sph$. The angular factors in the area element
		are $z^{\ell-k-1}$ and $(1-z^2)^{(n-\ell-1)/2}$ and the meridian factor
		is $(1-z^2)^{-1/2}$. The endpoint sections have smaller dimension.
		Summing and applying \eqref{eq:normal} proves \eqref{xi:product} for
		polytopes. Approximate $K$ within $U$ and use weak continuity, with total
		mass fixing the constant.
		
		Test \eqref{weak:var} on $\operatorname{conv}(K\cup tB^n)$ and subtract
		the contact equality at $K$. Then
		\[
		t\mu\{z\le t/r\}\ge\mu((t-h_K)_+)
		\ge\alpha((t-h_K)_+)\ge \tfrac t2\alpha\{z\le t/(2R)\}.
		\]
		Taking $t=rs$ and integrating \eqref{xi:product} proves \eqref{xi:tube}.
		The same spherical coordinates on the entire sphere give
		$\omega\{z\le s\}=O(s^\ell)$. For $\varphi\in L^{\ell/k}(\omega)$,
		H\"older's inequality gives
		\[
		\mu\{z\le s\}
		\le \|\varphi\,\mathbf1_{\{z\le s\}}\|_{\ell/k}
		\,\omega\{z\le s\}^{1-k/\ell}=o(s^{\ell-k}),
		\]
		a contradiction. Since $\ell\le d$, the asserted threshold follows.
		
		For sharpness let $U$ be any $\ell$-plane, $k+1\le\ell\le d$,
		and take $K=B^n\cap U$ and all references equal
		to $B^n$. By invariance under orthogonal transformations preserving $U$,
		the two measures $S_k(K,\cdot)$ and $\omega$ have the same normalized
		angular distributions at a given $z$. Equivalently, one can average any
		continuous test over that group before integrating. Comparing
		\eqref{xi:product} with the image of $\omega$ shows that
		$\mu=S_k(K,\cdot)$ has density a positive constant times $z^{-k}$.
		The integral near $z=0$ is finite precisely when
		$\ell-1-kp>-1$, so this density belongs to $L^p$ exactly for
		$1\le p<\ell/k$. The measure is centered and spanning, and $K$ is
		itself an exact and hence variational solution. Taking $\ell=d$
		gives sharpness of the threshold for interior.
	\end{proof}
	
	Every $C^{2,+}$ reference has a positive ball summand, since
	subtracting a sufficiently small multiple of the Euclidean norm
	from its support function preserves convexity by the uniform lower
	bound on the tangential Hessian \cite[proof of Lemma~1.7.8]{sch}.
	
	\subsection{The inverse Hessians at finitely many normals}
	For two directions and an intermediate direction in the relative
	interior of a normal cone, Xi \cite[Lemma~6.1]{xi} proves that the
	Hessians, when they exist, have the same image and that the inverses
	on it satisfy a concavity inequality. We use both his Taylor
	inequality \cite[(6.1)]{xi} and his quadratic duality argument
	\cite[Lemma~6.1, Step~4]{xi}. In the application below the normals can
	lie on the relative boundary, their Hessians can have different ranks
	and no expansions are given at intermediate sums. We compare all the
	forms on the image of the Hessian at the final sum.
	
	For a positive semidefinite self-adjoint operator $A$ on $\R^n$,
	write $A^\dagger$ for its Moore--Penrose inverse. With respect
	to the orthogonal decomposition $\R^n=\operatorname{im}A\oplus\ker A$
	we have
	\[
	A^\dagger=(A|_{\operatorname{im}A})^{-1}\oplus0 .
	\]
	Indeed $A$ maps its image bijectively onto itself and is positive
	definite there. Thus $A^\dagger$ inverts the positive eigenvalues
	and leaves zero eigenvalues at zero.
	
	For $w\in N(K,x)$ at which $h_K$ admits a second-order expansion,
	the kernel of $D^2h_K(w)$ contains $w$ by homogeneity. In fact
	\[
	\lin N(K,x)\subseteq\ker D^2h_K(w).
	\]
	For $v\in N(K,x)$ we have $h_K(w+tv)=\langle x,w+tv\rangle$ for
	$t\ge0$. The quadratic term in direction $v$ vanishes, and
	positive semidefiniteness gives $D^2h_K(w)v=o$. Thus even the
	restriction to $w^\perp$ can be singular.
	
	\begin{lemma}[Inverse Hessians at finitely many normals]\label{xi:finite}
		Let $u=\sum_{i=1}^s a_i w_i$ with $a_i>0$, $u,w_i\in\Sph$ and
		$u,w_i\in N(K,x)$ for a common $x\in K$. Assume $h_K$ has second-order
		expansions with Hessians $H$ at $u$ and $H_i$ at $w_i$. Let
		$U=\operatorname{im}H\ne\{o\}$. Then $U\subseteq\operatorname{im}H_i$
		for each $i$. The compressions $T_i=P_UH_i^\dagger|_U$ are
		positive definite on $U$ and
		\begin{equation}\label{xi:inv}
			(H|_U)^{-1}\succeq\sum_i a_i T_i,\qquad
			H_i\succeq T_i^{-1}\oplus0 .
		\end{equation}
		The second form on the right vanishes on $U^\perp$.
	\end{lemma}
	\begin{proof}
		Write $T[z]=\langle Tz,z\rangle$. By subadditivity,
		\[
		h_K\Big(u+t\sum_i a_i z_i\Big)\le\sum_i a_i h_K(w_i+t z_i).
		\]
		The constant and linear terms agree since all support points equal $x$.
		Therefore
		\[
		H\Big[\sum_i a_i z_i\Big]\le\sum_i a_i H_i[z_i] .
		\]
		Taking just $z_i\in\ker H_i$ and setting the other vectors to zero
		shows $\ker H_i\subseteq\ker H$. Taking orthogonal complements gives
		the image inclusion and hence $T_i\succ0$.
		
		For any positive semidefinite $T$ and $p\in\operatorname{im}T$,
		completing the square on the image gives
		$T^\dagger[p]=\sup_z(2\langle p,z\rangle-T[z])$.
		For $p\in U$ substitute $z=\sum_i a_i z_i$ in this identity for $H$.
		The quadratic inequality and separate maximization give
		\[
		H^\dagger[p]\ge\sum_i a_i\sup_{z_i}
		\big(2\langle p,z_i\rangle-H_i[z_i]\big)=\sum_i a_i T_i[p].
		\]
		Also $H_i[z]\ge\sup_{p\in U}(2\langle p,z\rangle-H_i^\dagger[p])
		=T_i^{-1}[P_Uz]$. These are the two inequalities of \eqref{xi:inv}.
	\end{proof}
	
	\subsection{From the projection tests to equality of measures}\label{xi:conclusion}
	\begin{proof}[Proof of Theorem~\ref{xi:density}]
		\emph{Exactness.}
		Fix a variational solution $K$, which exists by
		Theorem~\ref{weak:selection}. Lemma~\ref{xi:control} gives joint
		continuity of $s_E(u)$ and Lemma~\ref{xi:ac} gives $\alpha=g\omega$.
		Translate $K$ so that $o$ belongs to its relative interior.
		It has dimension at least $k+1$ by mixed volume positivity.
		Since it contains a relative ball about $o$, we have
		\[
		\{u\in\Sph:h_K(u)=0\}=(\lin K)^\perp\cap\Sph.
		\]
		Thus $h_K>0$ almost everywhere, even if $K$ has empty interior.
		Cancel the common part of the measures in \eqref{weak:var}, leaving
		\[
		\lambda=(g-\varphi)_+\omega,\qquad
		\gamma=(\varphi-g)_+\omega .
		\]
		We have $\lambda(h_L)\le\gamma(h_L)$ for every $L\in\K$, with equality
		at $K$. If $\lambda=0$ then $\gamma(h_K)=0$, so $\gamma=0$ since
		$\gamma\ll\omega$. Suppose $\lambda\ne0$.
		
		\emph{Choice of normals.}
		Fix a Borel representative of $g$. Let $G$ be a Borel set of full
		spherical measure on which $h_K>0$, the functions
		$h_K,h_{C_1},\ldots,h_{C_m}$ have second-order expansions and
		both \eqref{xi:formula} and the
		simultaneous identity \eqref{xi:sE} hold. Apply
		Lemma~\ref{weak:contact} to $\lambda,\gamma$. We have
		\[
		\lambda(G^c)=0,\qquad
		\int q_u(G^c)\dd\lambda(u)=\gamma(G^c)=0.
		\]
		Consequently we may choose $u\in G$ with $g(u)>\varphi(u)$ and
		$\int w\dd q_u(w)=u$ such that $q_u$ is carried by
		\[
		\{w\in G:g(w)<\varphi(w),\ w\in N(K,x)\},
		\qquad x=\nabla h_K(u).
		\]
		Indeed the strict inequality holds $\gamma$-almost everywhere,
		and the normal cone condition follows from \eqref{weak:faces}.
		No absolute continuity of the individual $q_u$ is required.
		
		We need a finite representation using points of this set itself,
		since its closure might contain exceptional directions. The
		barycenter of a probability carried by a bounded
		set belongs to its convex hull. It lies in the closed convex hull by
		separation. In the relative interior it belongs to the convex hull by
		approximating the vertices of a small surrounding simplex by points of
		that hull. On the relative boundary a supporting hyperplane carries the
		whole probability, so induction in the affine dimension applies. Applying
		this fact to $q_u/|q_u|$ and multiplying by $|q_u|$ gives
		$u=\sum_i a_iw_i$ with finitely many $w_i$ in the displayed set
		and $a_i>0$.
		
		\emph{Comparison.}
		Put $H=D^2h_K(u)$, $H_i=D^2h_K(w_i)$ and $U=\operatorname{im}H$.
		Since $g(u)>0$, \eqref{xi:formula} gives $\dim U\ge k$.
		A form of smaller rank repeated $k$ times has zero mixed
		discriminant by the rank-one formula.
		Set $W=U^\perp$. As observed before Lemma~\ref{xi:finite},
		the common normal cone is contained in $\ker H=W$.
		The scalar products of $u,w_i$ with $x$ are positive since these
		directions belong to $G$. Thus $\dim W=1$ would force all $w_i=u$,
		contrary to the opposite strict inequalities for $g-\varphi$.
		Hence $2\le\dim W\le n-k$.
		We can keep at most $\dim W$ of the $w_i$. Indeed, given a dependence
		$\sum_i b_iw_i=o$ with some $b_i>0$, subtract
		$(\min_{b_i>0}a_i/b_i)b_j$ from each $a_j$. The coefficients remain
		nonnegative and at least one vanishes. Repeat and apply
		Lemma~\ref{xi:finite} to the resulting representation.
		
		On $G$, \eqref{xi:expansion} agrees with \eqref{xi:ratio}.
		Thus monotonicity and \eqref{xi:inv} give
		$\Xi_W(w_i,T_i)\le g(w_i)/\varphi(w_i)<1$.
		The unit sublevel is convex by Theorem~\ref{xi:planes} and invariant
		under positive dilations, hence closed under positive combinations.
		Inverting the first inequality in \eqref{xi:inv} reverses the order,
		so we obtain the contradiction
		\[
		1<\frac{g(u)}{\varphi(u)}
		=\Xi_W\big(u,(H|_U)^{-1}\big)
		\le\Xi_W\Big(u,\sum_i a_i T_i\Big)\le1 .
		\]
		Hence $S_\C(K)=\mu$ and $c_\C(\rho)=1$.
		
		\emph{Uniqueness.}
		From \eqref{eq:supp} and positivity of $\varphi$ we obtain
		$\Sph=\supp\mu\subseteq\Omega=\supp S_\C(B^n)$.
		Since $k\ge1$, \eqref{xi:rankbound} implies \eqref{eq:super}.
		Thus Theorem~\ref{thm:allunique} gives uniqueness up to translation
		of the maximizer, hence also of the exact solution by
		\eqref{weak:extremum} and Theorem~\ref{weak:selection}.
		
		\emph{Interior.}
		If every $s_E$ is strictly positive, Lemma~\ref{xi:control} gives
		\eqref{xi:dom} with $c>0$. Since $\varphi$ is bounded,
		Proposition~\ref{xi:interior} gives the assertion.
	\end{proof}
	
	For $C^{2,+}$ references we thus recover the density assertion
	of Xi's Theorem~B. In that case the references are smooth, since
	they have positive ball summands, and uniqueness also follows
	directly from Lemma~\ref{lem:linear}. Together with the weak
	existence result of Section~\ref{sec:weak} this recovers both
	assertions of his theorem.
	The density assertion gives equality of measures for the normalized
	minimizers in \cite[(3.6)--(3.7)]{xi}. The weak identities alone
	allow the cylinder in Section~\ref{rot:xi} even for uniform spherical measure.
	
	Both proofs combine Xi's quasiconvexity condition with his
	inverse-Hessian inequality. Xi uses a decomposition of measure
	on the normal bundle \cite[Theorem~4.1]{xi} to choose a representative
	of the Hessian on almost every normal cone \cite[Lemma~6.2]{xi}.
	On sections of these cones he obtains a convex set of directions
	where the mixed density is at most the prescribed one. He approximates
	the distance to these sets to obtain one-sided tests
	\cite[Lemma~7.1 and proof of Theorem~7.2]{xi}. Here, after cancellation,
	the kernel supplies normals on opposite sides of the density
	inequality at a common support point. The comparison uses only
	their second-order expansions. It requires neither Xi's variation
	formulas nor his decomposition of the normal bundle. The latter
	also describes the individual fibres without reference to a
	variational problem.
	
	\subsection{Rolling balls and regularity of the references}\label{xi:rolling}
	
	There are two different comparisons with a ball
	\cite[\S3.2]{sch}. A ball of radius $r>0$ rolls freely inside
	$C$ if it can be placed in $C$ touching each prescribed boundary
	point. This is equivalent to $C=C'+rB^n$. Indeed the set $C'$ of
	centres of balls of radius $r$ contained in $C$ is convex, and
	$C'+rB^n$ then contains the whole boundary of $C$. Conversely,
	the summand representation supplies such a ball at every boundary
	point.
	
	In the other direction,
	$C$ slides freely inside a ball of radius $R$ if it is a summand
	of that ball, that is, $C+D=RB^n$. Equivalently, for every
	$u\in\Sph$ there is a ball of radius $R$ containing $C$ with
	the same supporting hyperplane in direction $u$. Indeed, if
	such balls exist, the convex set $D$ of all $z$ with
	$C+z\subseteq RB^n$ satisfies $h_D(u)=R-h_C(u)$ for every unit
	$u$. Conversely, take a support point of $D$ in direction $u$.
	A ball touching $C$ from outside and disjoint from its interior
	would impose no restriction, since the ball with centre $x+Ru$
	through $x\in F(C,u)$ always has this property.
	
	For a body with interior the containing ball condition is
	equivalent to $h_C\in C^{1,1}(\Sph)$ by a result of Hug
	\cite[Proposition~2.3]{howard}. In particular it follows from
	$h_C\in C^2(\Sph)$. If $C_i+D_i=R_iB^n$ for every $i$, projection,
	multilinearity and positivity give
	\[
	S_E(C_1|E,\ldots,C_m|E,\cdot)
	\le \Big(\prod_i R_i\Big)\HH^m\!\restriction S(E),\qquad
	S_\C(L)\le \Big(\prod_i R_i\Big)S_k(L,\cdot).
	\]
	Thus Lemma~\ref{xi:ac} applies for $\mu\ll\omega$.
	With inner ball summands the inequalities are reversed with the
	corresponding radii, giving the comparison for
	Proposition~\ref{xi:interior}. The upper bound alone need not give
	continuous projected densities, even if a lower bound is also available.
	
	\emph{A jump in the projected density.}
	Let $e$ be a unit vector, set $t=\langle u,e\rangle$, and take
	one reference with $h_C(u)=1+\varepsilon(t_+)^2$ on the sphere,
	$0<\varepsilon<1$, and all the others equal to $B^n$.
	For a zonal support function $f(t)$ the tangential restriction
	of its ambient Hessian at $u$ is
	\begin{equation}\label{xi:zonal}
		(f-tf')I+f''vv^\top,\qquad v=e-tu ,
	\end{equation}
	since the spherical Hessian of $t$ is $-tI$.
	Here the form is $I$ for $t<0$ and
	$(1-\varepsilon t^2)I+2\varepsilon vv^\top$ for $t>0$.
	Its eigenvalues lie between $1-\varepsilon$ and $1+2\varepsilon$.
	The first derivatives agree across the equator. Consequently
	$h_C$, $h_C-(1-\varepsilon)$ and $(1+2\varepsilon)-h_C$ are
	support functions on the sphere. Indeed their homogeneous extensions
	are convex along lines off the origin by the second derivative
	test on each side and continuity of first derivatives, and along
	lines through the origin by nonnegativity. Both ball conditions
	therefore hold. In an $E$ containing $e$, the projected density
	off the equator is the normalized trace on $E\cap u^\perp$, namely
	\[
	s_E(u)=
	\begin{cases}
		1, &t<0,\\
		1-\varepsilon t^2+(2\varepsilon/m)(1-t^2), &t>0 .
	\end{cases}
	\]
	It has no continuous representative.
	
	The next examples distinguish positivity from continuity and show
	that the tests can hold without any containing ball of fixed radius
	tangent in every direction.
	
	\begin{example}[An interior reference and a flat exact solution]\label{xi:disk}
		Interior of the references alone does not suffice in
		Proposition~\ref{xi:interior}. Take $n=3$, $k=1$ and the equatorial
		unit disc $K$. In the colatitude $\theta$ put
		\[
		h_K=\sin\theta,\qquad h_C=\sin\theta+(\pi/2-\theta)\cos\theta .
		\]
		The second function is positive and $C^2$ even at the poles. Near zero
		the difference from $(\pi/2)\cos\theta$ is
		$\sin\theta-\theta\cos\theta$, vanishing to order three, and the same
		holds at the other pole by symmetry. Its meridional and transverse radii
		$h_C''+h_C$ and $h_C+h_C'\cot\theta$ are $2\sin\theta$ and $\sin\theta$.
		Thus it is the support function of a body with interior, with radii
		vanishing at the poles. Off the poles the radii of $K$ are $0$ and
		$1/\sin\theta$. The surface area density of $C+tK$ there is
		$2\sin^2\theta+2t$, by the normal parametrization used in the proof of
		\eqref{eq:christoffel}. Each polar face has area $\pi t^2$.
		Comparison of the coefficients of $t$ gives $S(K,C,\cdot)=\omega$.
		Since $3V(K[2],C)=\omega(h_K)>0$, $K$ is a variational
		solution by Theorem~\ref{weak:selection} and hence a normalized
		minimizer in Xi's problem by \eqref{weak:extremum}.
		Thus interior of the references, even with $C^2$ support functions,
		cannot replace the lower bound used in \cite[(5.10)]{xi}.
		
		In fact all the tests of Theorem~\ref{xi:density} hold here for
		$\varphi=1$.
		Let $e$ be the polar axis, $t=\langle u,e\rangle$ and $a=|P_Ee|^2$.
		On the unit circle of the plane $E$, with primes denoting
		arclength derivatives, $(t')^2=a-t^2$ and $t''=-t$. For $a<1$,
		restriction of \eqref{xi:zonal} to the unit tangent and differentiation
		give
		\[
		s_E=\frac{1+a-2t^2}{\sqrt{1-t^2}},\qquad
		s_E''+s_E=\frac{(1-a)^2(1+2t^2)}{(1-t^2)^{5/2}}\ge0 .
		\]
		Thus $s_E$ is a support function on the circle. When $a=1$ the
		function $s_E=2\sqrt{1-t^2}$ is the support function of a segment.
		Distinct planes meet in a line, where the additional tests are
		automatic. This also shows why the interior assertion in
		Theorem~\ref{xi:density} needs a further hypothesis.
	\end{example}
	
	\Needspace{10\baselineskip}
	\begin{example}[A flat solution with an analytic reference support function]\label{xi:analytic}
		Let $n=4$, $k=2$, $\varphi=1$ and $K=B^4\cap e^\perp$.
		With $t=\langle u,e\rangle$ and $r=\sqrt{1-t^2}$ put $h_C(u)=1+t^2$.
		By \eqref{xi:zonal} the tangential Hessian is
		$r^2I+2(e-tu)(e-tu)^\top$, so this is a support function with
		radii $3r^2,r^2,r^2$.
		For any two-plane $E$ put $a=|P_Ee|^2$. The radius of $C|E$ is
		$s_E(u)=1+2a-3t^2$. Hence
		\[
		p_E(y)=\sqrt{(1+2a)|y|^2-3\langle y,e\rangle^2}
		\qquad(y\in E).
		\]
		This is a seminorm since the radicand is at least $(1-a)|y|^2$.
		All the tests hold. Off the poles the radii of $K$ in the same
		frame are $0,1/r,1/r$, so the surface area density of $C+sK$ is
		\[
		3r^2(r^2+s/r)^2=3r^6+6sr^3+3s^2 .
		\]
		The two polar faces contribute only atoms of mass $\kappa_3s^3$.
		Comparing the coefficients of $s^2$ gives $S(K[2],C,\cdot)=\omega$.
		
		We can see explicitly how Theorem~\ref{weak:selection} selects
		$K$ among the weak solutions of dimension three. For every
		$U=v^\perp$ with $v\in S^3$, we have
		\[
		a_U=\frac{h_C(v)+h_C(-v)}{3}
		=\frac23(1+\langle v,e\rangle^2),\qquad
		\mu_U=\frac{\kappa_3}{\kappa_2}\HH^2\!\restriction S(U)
		=\frac43\HH^2\!\restriction S(U)
		\]
		by the calculation following Theorem~\ref{flat:theorem}. Since a
		three-dimensional ball of radius $R$ has surface area density $R^2$,
		\eqref{flat:minkowski} gives the weak solution in $U$, up to translation,
		\[
		K_U=R_U(B^4\cap U),\qquad
		R_U=\sqrt{\frac{2}{1+\langle v,e\rangle^2}} .
		\]
		By \eqref{weak:scale} and rotation invariance,
		\[
		4V_\C(K_U[3])=\omega(h_{K_U})=R_U\,\omega(h_K).
		\]
		The mixed volume is minimized within this family precisely at
		$U=e^\perp$, where $K_U=K$. The equality $S(K[2],C,\cdot)=\omega$
		proved above and Theorem~\ref{weak:selection} show that this is
		also the minimum over \emph{all} weak solutions. By
		Theorem~\ref{xi:density} only translates of $K$ attain it.
	\end{example}
	
	\begin{example}[Continuous mixed densities with a nonsmooth support function]\label{xi:rough}
		Let $m\ge2$ and take as references $D=B^n\cap e^\perp$, the body
		$C$ with the profile of Example~\ref{xi:disk} in dimension $n$,
		and $m-2$ unit balls. This tuple is essential. Off the poles put
		$r=\sin\theta$ and let $w$ be the unit meridional tangent.
		The two tangential Hessians are
		\[
		r^{-1}(I-ww^\top),\qquad r(I+ww^\top).
		\]
		Upon restriction to $E\cap u^\perp$ the scalar factors cancel
		in the mixed discriminant, the terms linear in the restricted
		rank-one form cancel, and the term containing it twice vanishes.
		Thus $s_E=1$ off the poles. If $E$ contains the polar axis, only
		$D|E$ has a positive-dimensional polar face, so the mixed atom at
		either pole vanishes. We obtain $s_E=1$ everywhere with the
		continuous representative. In fact \eqref{xi:dom} gives
		$S_\C(L)=S_k(L,\cdot)$ for every $L$.
		
		One can also take all references to have interior. Let $n=5$,
		$k=2$ and replace $D$ by $D+C$, keeping $C$ as the second reference.
		For $a=|P_Ee|^2$ and $t=\langle u,e\rangle$, the determinant of
		the second form above restricted to $E\cap u^\perp$ is
		$r^2+(a-t^2)=1+a-2t^2$, by continuity also at the poles.
		By additivity $s_E=2+a-2t^2\ge1$. For $\varphi=1$ every test is
		the ellipsoidal norm
		\[
		p_E(y)=\sqrt{(2+a)|y|^2-2\langle y,e\rangle^2}.
		\]
		Yet $D+C$ has a facet at each pole. Its support function is not
		differentiable there and it cannot slide freely inside any ball.
	\end{example}
	
	\begin{example}[Positive projected densities and a zero radius]\label{xi:positive}
		Let $n=5$, $k=2$, $\C=(B^5,C)$, $\varphi=1$ and
		$h_C(u)=1-\langle u,e\rangle^2/2$. In the notation of \eqref{xi:zonal}
		the Hessian on $u^\perp$ is $(1+t^2/2)I-vv^\top$. Its meridional
		eigenvalue $3t^2/2$ vanishes along the equator. For a three-plane
		$E$ the mixed density is half the trace on $E\cap u^\perp$, so
		\[
		s_E(u)=1-\tfrac12|P_Ee|^2+t^2\ge\tfrac12,\qquad
		p_E(y)=\sqrt{(1-\tfrac12|P_Ee|^2)|y|^2+\langle y,e\rangle^2}.
		\]
		Thus even among $C^2$ support functions the positivity assumption
		for interior in Theorem~\ref{xi:density} is weaker than requiring
		all references to be of class $C^{2,+}$.
	\end{example}
	
	\subsection{One reference body and ball references}
	For one reference body the projections in \eqref{xi:projected} are
	planar. Here $k=n-2$. Xi \cite[Proposition~7.3]{xi} considers
	one occurrence of the unknown body, $k=1$. The two orders coincide
	only for $n=3$. Under the regularity assumptions of his proposition,
	Xi shows that the differential inequality of Colesanti, Focardi,
	Guan and Salani \cite[(15)]{cfgs} implies his quasiconvexity condition.
	
	In the following two corollaries $\varphi$ is strictly positive
	and continuous. Centering is needed only for the application to
	the measure equation.
	
	\Needspace{11\baselineskip}
	\begin{corollary}[One reference body]\label{xi:circle}
		Suppose $k=n-2$ and $\C=(C)$. For every two-plane $W$ parametrize
		its unit circle by arclength $u(\theta)$ and set
		$h(\theta)=h_C(u(\theta))$. The projected density assumption and
		the tests of Theorem~\ref{xi:density} are equivalent to
		$h_C\in C^2(\Sph)$ and
		\[
		p_W''+p_W\ge0\quad\text{in distributions on every such circle},
		\qquad
		p_W(\theta)=\left(\frac{h''(\theta)+h(\theta)}
		{\varphi(u(\theta))}\right)^{1/k}.
		\]
		In this case all projected densities are strictly positive if and
		only if $C$ is of class $C^{2,+}$.
	\end{corollary}
	\begin{proof}
		Suppose the projected densities exist and the tests hold. On
		each circle the support function of $C|W$ is $h$, so $h''+h=s_W$
		in distributions by the planar case of \eqref{eq:christoffel}
		with the normalization \eqref{eq:normal}. Hence $h$ is $C^2$ there.
		Lemma~\ref{xi:control} gives joint continuity of $s_W(u)$.
		For fixed $v$ and $y\ne o$ the second derivative of $h_C(y+tv)$
		at $t=0$ is
		\[
		|y|^{-1}|P_{y^\perp}v|^2
		s_{\lin\{y,v\}}(y/|y|)
		\]
		when $y,v$ are independent, and is zero for parallel vectors.
		This follows by taking the homogeneous extension within the plane.
		It is continuous in $y$, also at parallel directions by boundedness
		of the densities. Integration by parts on lines parallel to $v$
		identifies this function with the distributional second derivative.
		Polarization gives continuous distributional second partial
		derivatives and hence $h_C\in C^2$ off the origin, for instance by
		local mollification. Every unit tangent direction occurs on a
		great circle, proving the assertion about strict positivity.
		
		Conversely, for $h_C\in C^2(\Sph)$ the planar formula gives the
		continuous density $h''+h$. The individual tests in either case ask
		precisely that $p_W$ be a planar support function. If $n=3$ and
		$k=1$, equal hyperplanes give precisely this test. For distinct
		hyperplanes their intersection is a line, where the additional
		condition is automatic. For smooth $p_W$ the planar support
		function criterion is $p_W''+p_W\ge0$. For continuous $p_W$,
		convolution with smooth nonnegative approximate identities on
		the circle preserves both the support function property and the
		distributional inequality. The two implications follow by uniform
		convergence of the functions and distributional convergence of
		their derivatives.
	\end{proof}
	
	For example, let $h_C(y)=\sqrt{\langle Ay,y\rangle}$ with $A\succ0$.
	On a circle, differentiation gives
	$h''+h=(\langle Au,u\rangle\langle Au',u'\rangle-
	\langle Au,u'\rangle^2)/h^3=\det(P_WA|_W)/h^3$.
	For every strictly positive even support function $a$, the density
	$\varphi=h_C^{-3}a^{-k}$ on $\Sph$ is centered and satisfies the
	criterion, since $p_W$ is a positive multiple of $a$ on each circle.
	No differentiability of $a$ is needed.
	
	Xi \cite[p.~6]{xi} observes that for ball references his hypothesis
	reduces to the Guan--Ma condition \cite{gm}.
	
	\begin{corollary}[Xi, ball references]\label{xi:ball}
		For $\C=B^n[d-k]$, Xi's condition is equivalent to convexity of
		$p(y)=|y|\varphi(y/|y|)^{-1/k}$ for $y\ne o$, with $p(o)=0$.
	\end{corollary}
	\begin{proof}
		Every projection of a unit ball is the unit ball of the
		subspace, so $s_E=1$ for every $E$ in \eqref{xi:projected}.
		For $k\ge2$ the test in Theorem~\ref{xi:planes} is convexity of
		$p$ on each $(n-k)$-space. For $k=1$ equal hyperplanes require
		convexity of $p$ on each hyperplane, and the other tests are then
		automatic since their functions are $(a+b)^2p$ on the intersection.
		Any two vectors belong to some $(n-k)$-space, proving the assertion.
	\end{proof}
	
	This recovers existence under the Guan--Ma hypothesis. Regularity
	for smooth data requires additional arguments \cite{gm,stw}.
	Example~\ref{rot:example} verifies the scalar equality beyond this hypothesis.
	
	\Needspace{13\baselineskip}
	\subsection{When is a weak solution of minimal dimension exact?}\label{xi:flatsection}
	
	Theorem~\ref{flat:theorem} constructs a weak solution in each
	$(k+1)$-plane $U$ for which $a_U>0$. Under the hypotheses of
	Theorem~\ref{xi:density} we have $a_U>0$ for every $U$ and the
	exact solution is unique up to translation. Which plane, if any,
	contains a translate of that solution? In Example~\ref{xi:analytic}
	we compared the mixed volumes of the weak solutions. We can
	decide the question for a given $U$ without constructing the
	weak solution in $U$. Only the zeros of the projected densities
	enter the criterion.
	
	\begin{corollary}[Exactness in a prescribed subspace]\label{xi:flatcriterion}
		Assume the hypotheses and tests of Theorem~\ref{xi:density}.
		For every $(k+1)$-plane $U$ there is, up to translation, a unique
		weak solution $K_U$ with direction space $U$. Put $W=U^\perp$ and
		$E_v=W\oplus\R v$ for $v\in S(U)$. Then
		\begin{equation}\label{xi:flatzeros}
			S_\C(K_U)=\mu
			\quad\Longleftrightarrow\quad
			s_{E_v}(w)=0\quad\text{for all }v\in S(U),\ w\in S(W).
		\end{equation}
		For orthonormal bases $(v_i)$ of $U$ and $(w_j)$ of $W$ it suffices
		to check $s_{E_{v_i}}(\pm w_j)=0$ for all $i,j$.
	\end{corollary}
	
	\begin{proof}
		Lemma~\ref{xi:ranklemma} gives $a_U>0$, so Theorem~\ref{flat:theorem}
		gives $K_U$. Translate it into $U$.
		
		\emph{The two measures in spherical coordinates.}
		Write $\sigma_U,\sigma_W$ for spherical area on $S(U),S(W)$,
		respectively. For $m=1$ use counting measure on $S(W)$. For
		$0<z<1$ and $v\in S(U)$, $w\in S(W)$ put
		\[
		u=zv+\sqrt{1-z^2}\,w,\qquad
		\dd\tau(z,w)=(1-z^2)^{(m-2)/2}\dd z\dd\sigma_W(w).
		\]
		On the hemisphere of $S(E_v)$ where $\langle u,v\rangle>0$ the
		area element is $\dd\tau$, since the angular and meridional factors
		are $(1-z^2)^{(m-1)/2}$ and $(1-z^2)^{-1/2}$. On $\Sph$ the
		additional angular factor is $z^k$. Thus
		\[
		\dd\mu(u)=z^k\varphi(u)\dd\sigma_U(v)\dd\tau(z,w).
		\]
		By \eqref{flat:projection} the weighted projection is
		$\mu_U=b\sigma_U$, with continuous strictly positive density
		\[
		b(v)=\int_{(0,1)\times S(W)} z^{k+1}\varphi(u)\dd\tau(z,w).
		\]
		
		For any $L\subset U$ with interior in $U$ we claim that
		\begin{equation}\label{xi:flatmeasure}
			\dd S_\C(L)(u)=\binom dk^{-1}s_{E_v}(u)\,\dd S_U(L[k],v)\dd\tau(z,w).
		\end{equation}
		First take polytopes $P\subset U$, $Q\subset W$ with affine hulls
		$U,W$, respectively, and apply \eqref{xi:faces} to
		$P+\varepsilon Q$. Its $k$-faces are products of faces of the two
		factors. Those involving a positive-dimensional face of $\varepsilon Q$
		have $k$-volume tending to zero, while their normal cones are fixed.
		The remaining products pair a facet of $P$ of relative normal $v$
		with each vertex of $\varepsilon Q$. Their normal cones are the sums
		of the ray through $v$ and the relative vertex cones of $Q$.
		The latter partition
		$W$ up to their boundaries. Hence the facet area weights the entire
		hemisphere in $S(E_v)$, with the factor $s_{E_v}/\binom dk$.
		Neither $z=0$ nor $z=1$ carries mass. Letting $\varepsilon\downarrow0$
		gives \eqref{xi:flatmeasure} for $P$. For any continuous test, its
		integral against $s_{E_v}(u)\dd\tau(z,w)$ is continuous in $v$ by
		Lemma~\ref{xi:control}. Approximation in $U$ and weak continuity of
		both area measures give \eqref{xi:flatmeasure} for $L$.
		
		\emph{Exactness.}
		By \eqref{flat:minkowski} and \eqref{xi:flatmeasure},
		\[
		\dd S_\C(K_U)(u)=
		\frac{b(v)s_{E_v}(u)}{\binom dk a_U}\,\dd\sigma_U(v)\dd\tau(z,w).
		\]
		If $S_\C(K_U)=\mu$, comparison gives
		$b(v)s_{E_v}(u)=\binom dk a_U z^k\varphi(u)$.
		This holds everywhere in the indicated coordinates by continuity
		and full support of $\sigma_U\otimes\tau$. Letting $z\downarrow0$
		proves necessity in \eqref{xi:flatzeros}.
		
		Conversely, suppose the zeros in \eqref{xi:flatzeros} occur. The
		support function $p_{E_v}=(s_{E_v}/\varphi)^{1/k}$ on $S(E_v)$
		then vanishes on $S(W)$, so its homogeneous extension vanishes on
		$W$. Applying subadditivity with both
		signs of each vector of $W$ gives $p_{E_v}(u)=z p_{E_v}(v)$. Thus
		\[
		s_{E_v}(u)=z^k p_{E_v}(v)^k\varphi(u),\qquad
		\dd S_\C(K_U)(u)=\frac{b(v)p_{E_v}(v)^k}{\binom dk a_U}\dd\mu(u).
		\]
		Since the factor depends only on $v=P_Uu/|P_Uu|$, it also relates
		the weighted projections of the two measures onto $U$. These agree
		by Theorem~\ref{flat:theorem}, so the factor equals one
		$\mu_U$-almost everywhere, hence everywhere by continuity and
		$b>0$. This proves \eqref{xi:flatzeros}.
		
		\emph{Reduction to finitely many directions.}
		For each fixed $w\in S(W)$ the function
		\[
		v\longmapsto |v|^2 s_{W\oplus\R v}(w),\qquad v\in U\setminus\{o\},
		\]
		extends to a positive semidefinite quadratic form on $U$.
		Indeed, first take a direction $w$ where \eqref{xi:sE} holds
		simultaneously for all $E$ containing $w$. Expand the $m$ reference
		Hessians into rank-one terms and use the determinant formula preceding
		Lemma~\ref{xi:ac}. In an orthonormal basis of $W\cap w^\perp$
		completed by $v/|v|$, only the last row of each determinant depends
		on $v/|v|$, and it does so linearly. Multiplication of its square
		by $|v|^2$ gives the square of a linear form. For any other $w$,
		choose rotations tending to the identity that send $w$ to directions
		where the simultaneous formula holds. Rotate $U,W$ and $v$ with $w$.
		The resulting quadratic forms pulled back to $U$ converge pointwise
		by joint continuity. Their coefficients converge by polarization,
		proving the assertion for every $w$.
		
		A positive semidefinite quadratic form vanishing on a basis is zero.
		Thus the finite tests imply $s_{E_v}(\pm w_j)=0$ for every $v\in S(U)$
		and every $j$. For each such $v$ the nonnegative support function
		$p_{E_v}$ then vanishes on $W$ by subadditivity. This proves the
		sufficiency of the finite tests.
	\end{proof}
	
	The $2m(k+1)$ evaluations test a prescribed plane once the hypotheses
	of Theorem~\ref{xi:density} have been verified. By uniqueness at most
	one plane can pass. For a single reference body, $k+1=n-1$ is the
	only possible dimension of a solution with empty interior.
	
	\begin{corollary}[Interior for one reference body]\label{xi:oneinterior}
		Suppose $k=n-2$ and $\C=(C)$, and assume the hypotheses and tests
		of Theorem~\ref{xi:density}. The solution $K$ satisfies
		\[
		\operatorname{int}K\ne\varnothing
		\quad\Longleftrightarrow\quad
		\operatorname{tr}D^2h_C(w)+\operatorname{tr}D^2h_C(-w)>0
		\quad\text{for every }w\in\Sph .
		\]
	\end{corollary}
	\begin{proof}
		By Corollary~\ref{xi:circle}, $h_C$ is $C^2$ off the origin. For
		$U=w^\perp$ and $v\in S(U)$ we have
		$s_{E_v}(\pm w)=D^2h_C(\pm w)[v,v]$. Both Hessians are positive
		semidefinite and annihilate $w$. Thus all the zeros required in
		\eqref{xi:flatzeros} occur precisely when the two traces sum to zero.
		Now apply Corollary~\ref{xi:flatcriterion}, since $\dim K\ge k+1=n-1$.
	\end{proof}
	
	In Example~\ref{xi:analytic} both Hessians vanish at the poles.
	For an example with some zero projected radii and a solution with
	interior, take $n=4$, $k=2$, $\varphi=1$ and
	$h_C(u)=1-\langle u,e\rangle^2/2$ on $\Sph$. As in
	Example~\ref{xi:positive}, this is a support function. For a
	two-plane $E$, \eqref{xi:zonal} gives
	\[
	s_E(u)=1-|P_Ee|^2+\tfrac32\langle u,e\rangle^2,\qquad
	\operatorname{tr}D^2h_C(u)=2+\tfrac52\langle u,e\rangle^2 .
	\]
	The square roots of the projected densities extend to seminorms.
	The radii vanish when $e\in E$ and $u\perp e$, but the traces are
	strictly positive. Corollary~\ref{xi:oneinterior} gives interior.

\end{document}